\documentclass[aos]{imsart}

\usepackage{float}

\usepackage{amsmath}
\usepackage{amsfonts}

\usepackage{amssymb}

\usepackage{amsthm}
\usepackage{mathtools}
\usepackage{verbatim}
\usepackage{newtxtext}
\usepackage{newtxmath}

\usepackage{bm}
\usepackage{placeins}
\usepackage{enumitem}
\usepackage{algorithm}
\usepackage{algpseudocode}
\usepackage[authoryear]{natbib}

\usepackage{graphicx}
\usepackage{booktabs}
\usepackage{tabularx}
\usepackage{array}
\usepackage{multirow}

\usepackage{tikz}
\usetikzlibrary{arrows.meta}

\usepackage[
    colorlinks=true,
    citecolor=blue,
    linkcolor=blue,
    urlcolor=blue
]{hyperref}

\startlocaldefs

\theoremstyle{plain}
\newtheorem{theorem}{Theorem}[section]
\newtheorem{lemma}[theorem]{Lemma}
\newtheorem{proposition}[theorem]{Proposition}
\newtheorem{corollary}[theorem]{Corollary}

\theoremstyle{definition}
\newtheorem{definition}[theorem]{Definition}
\newtheorem{assumption}[theorem]{Assumption}
\newtheorem{example}[theorem]{Example}

\theoremstyle{definition}
\newtheorem{remark}[theorem]{Remark}

\definecolor{cMah}{HTML}{0072B2}
\definecolor{cPWm}{HTML}{D55E00}
\definecolor{cPWs}{HTML}{CC79A7}
\definecolor{cPB}{HTML}{009E73}

\newcommand{\inputifexists}[1]{%
  \IfFileExists{#1}{\input{#1}}{%
    \begin{center}\fbox{\parbox{0.86\textwidth}{\centering\small
      \textbf{Missing generated file:}
      \texttt{\detokenize{#1}}\\[2pt]
      Produce it with the simulation code, or comment out this call.}}%
    \end{center}}}

\newcommand{\includegraphicsifexists}[2][width=\linewidth]{%
  \IfFileExists{#2}{\includegraphics[#1]{#2}}{%
    \fbox{\parbox{0.86\textwidth}{\centering\small
      \textbf{Missing generated figure:}
      \texttt{\detokenize{#2}}\\[2pt]
      Produce it with the simulation code, or comment out this call.}}}}

\newcommand{\True}{\textbf{true}}
\newcommand{\False}{\textbf{false}}

\newcommand{\R}{\mathbb{R}}

\newcommand{\Prob}{\mathbb{P}}
\newcommand{\Exp}{\mathbb{E}}
\newcommand{\Var}{\operatorname{Var}}
\newcommand{\Cov}{\operatorname{Cov}}

\newcommand{\ind}{\mathbf{1}}

\newcommand{\norm}[1]{\left\lVert #1 \right\rVert}
\newcommand{\abs}[1]{\left| #1 \right|}

\newcommand{\argmin}{\operatorname*{arg\,min}}

\DeclareMathOperator{\pdet}{pdet}
\DeclareMathOperator{\rank}{rank}
\DeclareMathOperator{\range}{range}
\DeclareMathOperator{\tr}{tr}

\newcommand{\Ell}{\mathrm{Ell}}
\newcommand{\CI}{\mathrm{CI}}
\newcommand{\Leb}{\mathrm{Leb}}
\newcommand{\symdiff}{\mathbin{\triangle}}
\newcommand{\dto}{\overset{d}{\longrightarrow}}
\newcommand{\pto}{\overset{P}{\longrightarrow}}
\newcommand{\Ieff}{I_{\beta\cdot\eta}}

\newcommand{\Aeff}{{A_{\mathrm{eff}}}}
\newcommand{\Jid}{{J_{\ast,I}}}
\newcommand{\Vperp}{{V_0}}

\endlocaldefs

\makeatletter
\@ifundefined{funding}{\newenvironment{funding}{\section*{Funding}}{}}{}
\@ifundefined{supplement}{%
  }{}
\makeatother

\begin{document}

\begin{frontmatter}

\title{Finite-Sample Valid and Asymptotically Efficient\\
Simulation-Based Inference}

\runtitle{Efficient Simulation-Based Inference}

\begin{aug}

\author[A]{
\fnms{Behrooz}
\snm{Moosavi Ramezanzadeh}
\ead[label=e1]{behroozmoosavi@pitt.edu}
}

\author[B]{
\fnms{Jordan}
\snm{Awan}
\ead[label=e2]{jordanawan@pitt.edu}
}

\address[A]{
Department of Economics,
University of Pittsburgh,
\printead{e1}
}

\address[B]{
Department of Statistics,
University of Pittsburgh,
\printead{e2}
}

\end{aug}

\begin{abstract}
The simulation-based inference method of \citet{awan2024simulation} gives confidence sets and tests that are valid in finite samples whenever data can be simulated from a parametric model, which makes it well suited to privatized data with intractable likelihoods.
Validity holds for any test statistic that treats the observed and simulated data symmetrically, but the statistic determines the size of the confidence sets.
Under a local elliptical limit, we show that the projected Mahalanobis  statistic
gives the smallest joint confidence regions within natural classes of procedures, while intervals for subsets of the parameters obtained from these regions are wider than necessary.
For such subsets, we propose the Penalized Wald statistic, whose confidence sets are valid in finite samples, and asymptotically have the smallest first-order size within analogous classes. We demonstrate our results in three problems motivated by differential privacy: In privatized location--scale, linear regression and logistic regression models, the Penalized Wald statistic gives shorter intervals and more powerful tests than Mahalanobis.
\end{abstract}



\end{frontmatter}

\section{Introduction}
\label{sec:introduction}

Many statistical methods rely on the likelihood function or on asymptotic approximations, yet in many settings the likelihood is intractable and asymptotic approximations are unreliable in small samples. A key motivating example is inference from differentially private (DP) data releases. To obscure the contribution of any single individual, DP mechanisms introduce randomness, and often bias, beyond that due to sampling. As a result, the likelihood of the released data is typically intractable, and standard asymptotic approximations can be poor~\citep{williams2010probabilistic,wang2018statistical}. Simulation-based methods offer an alternative, because a model can be compared with the observed data by generating synthetic data, without evaluating the likelihood.
Existing simulation-based inference methods include approximate Bayesian computation, indirect inference, and the parametric bootstrap which construct estimators, posterior distributions, confidence intervals and/or tests. 
The frequentist guarantees of these methods hold only approximately or in large samples.

The simulation-based repro method of \citet{awan2024simulation}--which we call \textsc{SimBaRepro}, based on the corresponding R package \citep{du2025simbarepro}--uses simulation to construct confidence sets and hypothesis tests that are valid in finite samples.
The method requires a parametric model from which the data can be simulated and a low-dimensional summary statistic of the data, such as a privatized release.
For each candidate value of the parameter, \textsc{SimBaRepro} simulates many copies of the summary statistic and uses a test statistic to rank the observed summary among the simulated ones.

\textsc{SimBaRepro} is especially well-suited to inference on privatized data, because the privacy mechanism is known and can be simulated exactly.
Simulating the confidential data and then applying the mechanism reproduces the whole process that generated the release, so no approximation is needed.
Because the method uses only the released statistics, it is \emph{post-processing}, which does not affect the DP guarantee. 

The validity of the simulation-based method of \citet{awan2024simulation} holds for any test statistic that treats the observed and simulated summaries symmetrically, but the choice of statistic affects the size of the confidence sets and the power of the tests.
\citet{awan2024simulation} proposed Mahalanobis depth (MH) as a default statistic and showed promising performance, but the resulting intervals exhibited significant over-coverage, making them less informative than they could be.
In a toy binomial example, they showed that a statistic tailored to the model can do substantially better \citep[Appendix~B]{awan2024simulation}; in general, however, there is no known prescription for choosing an (even asymptotically) optimal statistic within \textsc{SimBaRepro}.

Our goal is to construct a general-purpose test statistic that retains the finite-sample validity of this method and is also asymptotically optimal, in the sense of yielding the smallest confidence sets in large samples, under regularity conditions that hold for a wide variety of models.
We pursue this goal in two settings, which differ in which parameters are of interest.
In the first, all parameters are of interest, and the goal is to produce a joint confidence region for the full parameter vector.
In the second, only some of the parameters are of interest; the remaining parameters, called nuisance parameters, must be accounted for but are not included in the confidence region.
Although our motivating examples come from differential privacy, our methodology applies to any problem with a parametric model that can be simulated, which produces a summary statistic of fixed dimension.
\subsection{Contributions}
\label{subsec:contributions}

Our main contributions are the following.

\begin{itemize}

\item Under regularity conditions, we show that for inference on the full parameter vector, a projected version of the Mahalanobis  statistic gives the smallest confidence regions in large samples.
For general elliptical limits our result holds within the regular cylindrical class of Definition~\ref{def:MH-cylindrical-class} (Theorem~\ref{thm:MH-optimal-cyl}), and when the summary and parameter dimensions coincide or the limit is Gaussian it extends, in terms of expected volume, to all equivariant procedures in the limit experiment (Theorem~\ref{thm:MH-optimal}).

\item  We propose a fully simulation-based Penalized Wald statistic, which, under regularity conditions, is optimal for inference on a subset of the parameters in the presence of nuisance parameters.
The penalized statistic consists of a weighted combination of a MH restricted to the direction of greatest variability due to the parameters of interest, penalized by a full MH, which ensures that nuisance parameters can be consistently estimated.
The resulting confidence sets are valid in finite samples, have exact coverage in large samples (Corollary~\ref{cor:PW-exact}), and asymptotically attain the smallest volume within broad classes of procedures (Theorems~\ref{thm:PW-optimal-lin} and~\ref{thm:PW-optimal}). For general elliptical limits, they have the smallest large-sample volume within a class of procedures based on a linear coordinate of the release (Theorem~\ref{thm:PW-optimal-lin}), and when the dimensions coincide or the limit is Gaussian, this extends, in terms of expected volume, to all equivariant target procedures in the limit experiment (Theorem~\ref{thm:PW-optimal}); under the same tail bound the Penalized Wald set attains this bound in expected volume (Corollary~\ref{cor:PW-expected}).

\item We compare the Penalized Wald statistic with Mahalanobis  in simulations of differentially private inference for location--scale normal, linear regression, and logistic regression models.
The simulations support our theoretical results: the Penalized Wald statistic generally gives shorter intervals and more powerful tests while keeping coverage above the finite-\(R\) bound, except near a clamping boundary (Supplement~\ref{app:add-boundary}). They also show that both procedures can be implemented on problems of practical interest.

\end{itemize}

\subsection{Related literature}
\label{subsec:related_literature}

There is a long line of literature on simulation-based inference, when the likelihood is intractable.
Indirect inference estimates parameters by matching statistics computed from the observed data with the same statistics computed from simulated data \citep{gourieroux1993indirect}, and it has robust versions \citep{genton2003robust} and versions based on auxiliary estimating functions \citep{heggland2004estimating}.
Related simulation-based methods correct the bias of estimators in complex and high-dimensional models \citep{guerrier2018properties,guerrier2019simulation,guerrier2020asymptotically}.
The confidence statements of these frequentist methods rely on large-sample theory.
Approximate Bayesian computation replaces the likelihood by simulation within a Bayesian analysis; its credible sets can have asymptotically correct frequentist coverage when the tolerance shrinks fast enough \citep{frazier2018asymptotic}, but they carry no finite-sample coverage guarantee.

Frequentist inference for privatized data has followed two main approaches.
The first develops procedures with exact or finite-sample guarantees for specific models, including normal means \citep{karwa2018finite} and binomial data \citep{awan2018differentially,awan2020differentially,awan2023canonical}.
The second relies on large-sample approximations that apply more broadly, such as the parametric bootstrap \citep{du2020differentially,ferrando2022parametric} and asymptotically valid tests for linear regression \citep{alabi2022hypothesis}.
Procedures of the first kind are limited to the model for which they were designed, and those of the second kind are valid only in large samples.

Several Bayesian methods compute posterior distributions given privatized data.
They include methods for exponential families and regression models \citep{bernstein2018differentially,bernstein2019differentially,kulkarni2021differentially}, approximate Bayesian computation \citep{gong2022exact}, data augmentation \citep{ju2022data}, and particle methods \citep{chen2025particle}.
These methods address similar computational difficulties, but they target a posterior distribution and do not come with finite-sample frequentist coverage guarantees for the parameter.

The work closest to ours is the simulation-based method of \citet{awan2024simulation}, which is inspired by the repro samples framework of \citet{xie2022repro}.
In this framework, a confidence set consists of the parameter values under which artificial samples can reproduce the observed data.
The framework has been applied to high-dimensional linear regression \citep{wang2026finite}, high-dimensional logistic regression \citep{hou2024repro}, model-free high-dimensional binary classification \citep{hou2025modelfree}, and meta-analysis with zero-total-event studies \citep{chen2024exact}.
Several of these papers choose a test statistic suited to their problem, and \citet{xie2022repro} show that uniformly most powerful tests and uniformly most powerful unbiased tests yield uniformly most accurate and uniformly most accurate unbiased confidence sets, respectively.
For general low-dimensional privatized summaries, however, no such test is available.
\citet{awan2024simulation} compared several depth functions, approximated the extra width that arises when a joint region is projected onto a single parameter, and designed an improved statistic for one example in their supplementary material, but the general question of how to design a test statistic within \textsc{SimBaRepro} is an open question.

\citet{wang2025optimal} prove an asymptotic optimality result for a different simulation-based procedure, which combines indirect inference with the parametric bootstrap. They construct an adaptive indirect estimator that corrects for the bias introduced by privatization, establish a covariance comparison for smooth post-processings of the released statistic, and use it in a debiased parametric bootstrap.
They prove that, under regularity conditions, their method is asymptotically optimal; however, its validity holds only in large samples, whereas the method of \citet{awan2024simulation} is valid in finite samples.

\subsection{Organization}
\label{subsec:organization}

Section~\ref{sec:background} reviews differential privacy and \textsc{SimBaRepro}.
Section~\ref{sec:setup} sets up the local asymptotic framework, states the assumptions, and defines the classes of procedures within which we compare test statistics. Section~\ref{sec:joint} treats joint inference on the whole parameter, and Section~\ref{sec:nuisance} treats inference on a subset of the parameters, in the presence of nuisance parameters.
Section~\ref{sec:simulations} reports the simulation studies, and Section~\ref{sec:discussion} discusses limitations and open problems. Proofs, technical details, and additional simulation results are given in the Supplementary Materials.

\section{Background}
\label{sec:background}

This section reviews the two ingredients of the paper: differential privacy, which serves as our source of motivating problems, and \textsc{SimBaRepro}, which is our simulation-based framework to produce confidence sets and hypothesis tests.
Section~\ref{subsec:notation} then fixes notation and the asymptotic quantities used in the rest of the paper.
Throughout, \(S\) denotes the statistic seen by the analyst, written \(S_n\) when the sample size matters, and for \(x\in\R\), \([x]_a^b=\min\{\max\{x,a\},b\}\) is the clamping operator onto the interval $[a,b]$.

\subsection{Differential privacy}
\label{subsec:dp}

A privacy mechanism publishes a noisy version of a statistic computed from confidential data.
The data holder has a dataset \(D=(x_1,\ldots,x_n)\) of known size \(n\) and wants to publish some summary about the data. 
Differential privacy requires the introduction of randomness, which limits how much the distribution of the published output can change when one record changes, so that the output reveals little about any single individual \citep{dwork2006calibrating,dwork2014algorithmic}.

Two datasets \(D\) and \(D'\) of the same size are adjacent, written \(d(D,D')=1\), if they differ in exactly one record, that is, if their Hamming distance is one.
A mechanism is a randomized map \(M\) from datasets to outputs in a space \(\mathcal Y\), and we use two versions of the definition.

\begin{definition}[\(\epsilon\)-differential privacy; {\citealp{dwork2006calibrating}}]
\label{def:epsilon_dp}
For \(\epsilon\ge0\), a mechanism \(M\) satisfies \(\epsilon\)-differential privacy (\(\epsilon\)-DP) if \(\Prob\{M(D)\in A\}\le e^\epsilon\Prob\{M(D')\in A\}\) for all adjacent \(D,D'\) and all measurable \(A\subseteq\mathcal Y\).
\end{definition}

\begin{definition}[\(\epsilon\)-Gaussian differential privacy; {\citealp{dong2022gaussian}}]
\label{def:gaussian_dp}
For \(\epsilon\ge0\), a mechanism \(M\) satisfies \(\epsilon\)-Gaussian differential privacy (\(\epsilon\)-GDP) if, for every pair of adjacent datasets, any test of \(H_0:Z\sim M(D)\) against \(H_1:Z\sim M(D')\) with Type~I error \(\alpha\) has Type~II error at least \(\Phi\{\Phi^{-1}(1-\alpha)-\epsilon\}\), where \(\Phi\) is the standard normal distribution function.
\end{definition}

While $\epsilon$-DP bounds how much the probability of any event can change when changing one record, $\epsilon$-GDP requires that testing between $H_0: M(D)$ versus $H_1: M(D')$ is at least as difficult as testing between $H_0: N(0,1)$ versus $H_1: N(\epsilon,1)$.
In both definitions, smaller values of \(\epsilon\) give stronger privacy. 

Both guarantees can be obtained by adding noise scaled to the \emph{sensitivity} of the statistic, the largest change in \(g\) that one record can cause.
The \(\ell_r\)-sensitivity \(\Delta_r(g)\), \(r\in\{1,2\}\), is the largest value of \(\norm{g(D)-g(D')}_r\) over adjacent datasets \(D\) and \(D'\).
The Laplace mechanism adds independent Laplace noise with scale \(\Delta_1(g)/\epsilon\) to each coordinate and satisfies \(\epsilon\)-DP, and the Gaussian mechanism adds independent normal noise with standard deviation \(\Delta_2(g)/\epsilon\) to each coordinate and satisfies \(\epsilon\)-GDP \citep{dong2022gaussian}.
Sometimes if the records are unbounded, one record can change \(g\) arbitrarily and the sensitivity is infinite; in this case, it is common to first clamp the data to a fixed and bounded range before \(g\) is computed; for example, the mean of \(n\) real values clamped to \([a,b]\) has sensitivity \((b-a)/n\). Note that clamping can introduce bias.

Two properties of these definitions matter for inference.
The first is post-processing: any function of a private release that does not use the confidential data is differentially private at the same level, so inference computed from \(S\) alone uses no additional privacy budget.
The second is composition: independent \(\epsilon_j\)-DP releases are jointly \((\sum_j\epsilon_j)\)-DP, and independent \(\epsilon_j\)-GDP releases are jointly \((\sum_j\epsilon_j^2)^{1/2}\)-GDP \citep{dwork2014algorithmic,dong2022gaussian}.

\subsection{SimBaRepro}
\label{subsec:repro}
\label{subsec:conventions}

\textsc{SimBaRepro} \citep{awan2024simulation} decides whether a candidate parameter value is ``plausible'' by comparing the observed release with releases simulated from the parameter.
It requires a generative representation
\begin{equation}
\label{eq:generating_equation}
S\overset{d}{=}G(\theta^\ast,U),
\qquad U\sim P_U,
\end{equation}
in which \(G\) is a known deterministic map and the distribution \(P_U\) does not depend on \(\theta^\ast\).
We call \(U\) the seed: it is the source of randomness that produced \(S\).
For a privatized release, we can write \(G(\theta,U)=G_M\{G_X(\theta,U_X),U_M\}\), where \(G_X\) generates the confidential data and \(G_M\) applies the mechanism.

Seeds \(U_1,\ldots,U_R\) are drawn once, independently of the data, and reused at every candidate value, so each simulated release \(S_r(\theta)=G(\theta,U_r)\) is a deterministic function of \(\theta\).
We call these simulated releases the inference cloud, and write
\[
Z_0(\theta)=S,
\qquad
Z_r(\theta)=S_r(\theta)\quad(r=1,\ldots,R),
\]
for the augmented sample at \(\theta\).
Note that at \(\theta=\theta^\ast\) its \(R+1\) members are i.i.d.

\textsc{SimBaRepro} ranks the observed release within the augmented sample, using a statistic that measures how ``unusual'' a release is relative to that sample.

\begin{definition}[Comparison statistic]
\label{def:comparison-statistic}
Let \(\mathcal Y\) be the space of releases.
A \emph{comparison statistic} is a family of measurable maps \(Q_\theta:\mathcal Y\times\mathcal Y^{R+1}\to[0,\infty)\), \(\theta\in\Theta\), that is \emph{permutation invariant} in its second argument:
\[
Q_\theta(z;z_{\pi(0)},\ldots,z_{\pi(R)})=Q_\theta(z;z_0,\ldots,z_R)
\]
for every permutation \(\pi\) of \(\{0,\ldots,R\}\) and all \(z,z_0,\ldots,z_R\in\mathcal Y\).
The value \(Q_\theta(z;z_0,\ldots,z_R)\) is the \emph{discrepancy} of \(z\); large values mark \(z\) as unusual.
\end{definition}

Applied to each member of the augmented sample, a comparison statistic gives the discrepancies
\begin{equation}
\label{eq:T_scores}
Q_r(\theta)
=
Q_\theta\{Z_r(\theta);Z_0(\theta),\ldots,Z_R(\theta)\},
\qquad r=0,\ldots,R,
\end{equation}
and we write \(Q_{\mathrm{obs}}(\theta)=Q_0(\theta)\) for the discrepancy of the observed release.
Permutation invariance in the second argument is equivalent to \emph{permutation equivariance} of the vector \((Q_0(\theta),\ldots,Q_R(\theta))\): permuting the augmented sample permutes the discrepancies in the same way.
Because the augmented sample is i.i.d.\ at \(\theta^\ast\), the discrepancies are therefore exchangeable under \(\theta^\ast\).

A candidate value is accepted unless the observed discrepancy is among the largest.
Let \(a_{R,\alpha}=\lfloor\alpha(R+1)\rfloor+1\), and let \(Q_{(1)}(\theta)\le\cdots\le Q_{(R+1)}(\theta)\) be the ordered discrepancies.
The empirical critical value is
\begin{equation}
\label{eq:empirical-cutoff}
\widehat c_{\theta}=Q_{(R+2-a_{R,\alpha})}(\theta),
\end{equation}
and \(\theta\) is accepted when
\begin{equation}
\label{eq:acceptance-Q}
Q_{\mathrm{obs}}(\theta)\le\widehat c_{\theta},
\end{equation}
equivalently when
\(p_R(\theta)=(R+1)^{-1}\{1+\sum_{r\le R}\ind(Q_r(\theta)\ge Q_{\mathrm{obs}}(\theta))\}>\alpha\);
the two forms agree whether or not there are ties (Lemma~\ref{lem:app-inclusive-rank}).
In words, \(\theta\) is rejected only when fewer than \(\lfloor\alpha(R+1)\rfloor\) of the \(R\) simulated discrepancies are at least as large as the observed one, so ties count in favor of acceptance.
We write \(Q_{n,\theta}\) and \(\widehat c_{n,\theta}\) when the sample size matters.
Exchangeability then gives (Theorem~\ref{thm:repro_coverage})
\begin{equation}
\label{eq:repro_finite_validity}
\Prob_{\theta^\ast}\{\theta^\ast\in\Gamma_\alpha\}\ge1-\alpha,
\qquad
\Gamma_\alpha=\{\theta\in\Theta:p_R(\theta)>\alpha\},
\end{equation}
for every finite \(R\); with \(R=200\) and \(\alpha=0.05\) the bound is \(1-10/201=0.95025\).
The guarantee holds for the exact set \(\Gamma_\alpha\).
A numerical method keeps this finite-sample guarantee whenever the set it returns contains \(\Gamma_\alpha\) (Supplement~\ref{app:search}).

For a target parameter, the \(p\)-value is maximized over the nuisance parameter.
If \(\theta=(\beta,\eta)\) with target \(\beta\) and nuisance \(\eta\in\mathcal H\), the profiled \(p\)-value
\begin{equation}
\label{eq:profile_pvalue}
p_R(\beta_0)=\sup_{\eta\in\mathcal H}p_R(\beta_0,\eta),
\end{equation}
gives a confidence set for \(\beta\) with the same guarantee (Remark~\ref{rem:nuisance}).
Computing the supremum is the main numerical burden of the method.

The comparison statistic used primarily by \citet{awan2024simulation} is based on the Mahalanobis distance,
\[
Q^{\mathrm{Mah}}_\theta(z)
=
(z-\overline Z_\theta)^\top\widehat\Sigma_\theta^{-1}(z-\overline Z_\theta),
\]
where \(\overline Z_\theta\) and \(\widehat\Sigma_\theta\) are the mean and the covariance of the augmented sample; both are symmetric functions of that sample, so \(Q^{\mathrm{Mah}}\) is permutation invariant.
\citet{awan2024simulation} state the method for depth scores in \((0,1]\), with small values unusual, and Mahalanobis depth is the score
\begin{equation}
\label{eq:Q-to-T}
T_\theta(z)=\{1+Q_\theta(z)\}^{-1}
\end{equation}
with \(Q_\theta=Q^{\mathrm{Mah}}_\theta\).
The map \eqref{eq:Q-to-T} is strictly decreasing, so it reverses every ordering and leaves every acceptance decision unchanged; the algorithms and finite-sample results of Supplement~\ref{app:repro}, written for depth scores, therefore apply directly to discrepancies.

The statistics we propose in Sections~\ref{sec:joint} and~\ref{sec:nuisance} have the same form as \(Q^{\mathrm{Mah}}\): a quadratic form in the deviation of a release from the augmented-sample mean, with a weight matrix computed from simulations.
Some of these weights are computed from a second, auxiliary cloud of simulations, drawn independently of the observed release and of the inference cloud.
Conditionally on the auxiliary cloud, the statistic is a fixed comparison statistic, so the guarantee \eqref{eq:repro_finite_validity} is unchanged (Proposition~\ref{prop:conditional-validity}).

\subsection{Notation and asymptotic quantities}
\label{subsec:notation}

The parameter is \(\theta=(\beta,\eta)\in\Theta\subseteq\R^m\), with target \(\beta\in\R^p\) and nuisance parameter \(\eta\in\R^q\), \(m=p+q\).
We assume that the release \(S_n\in\R^k\) has \(k\ge m\) coordinates, and we call \(\theta^\ast\) the true parameter.

Write \(\mu_n(\theta)=\Exp_\theta(S_n)\) for the mean of the release and \(\mu(\theta)=\lim_{n\to\infty}\mu_n(\theta)\) for its limit, and write \(\Sigma(\theta)=\lim_{n\to\infty}n\Var_\theta(S_n)\) for the limiting covariance of the rescaled release; we assume that these moments and limits exist and are finite.
Both are limits of finite-sample moments, so \(\Sigma(\theta)\) can differ from the covariance of the limit law of \(\sqrt n\{S_n-\mu_n(\theta)\}\); the two agree when \(n\norm{S_n-\mu_n(\theta)}^2\) is uniformly integrable, and Assumption~\ref{ass:local-elliptical} requires them to agree at \(\theta^\ast\).
In indirect inference the map \(\theta\mapsto\mu(\theta)\) is called the binding function \citep{gourieroux1993indirect}. We do not assume that \(S_n\) is unbiased or even consistent for the parameters; for example, clamping within DP introduces biases.
Let \(J(\theta)=D_\theta\mu(\theta)\) be the Jacobian of the binding function, write \(\mu_\ast=\mu(\theta^\ast)\) and \(\Sigma_\ast=\Sigma(\theta^\ast)\), and let

\begin{equation}
\label{eq:sec3-Jstar}
J_\ast=J(\theta^\ast)=D_\theta\mu(\theta^\ast)\in\R^{k\times m}.
\end{equation}
For symmetric matrices, \(A\succ0\) and \(A\succeq0\) mean positive definite and positive semidefinite, and \(A\succeq B\) means \(A-B\succeq0\).
Finally, \(\Leb_d\) denotes \(d\)-dimensional volume, \(\omega_d=\pi^{d/2}/\Gamma(d/2+1)\) is the volume of the unit ball in \(\R^d\), and \[d_H(A,B)=\max\{\sup_{a\in A}\inf_{b\in B}\norm{a-b},\,\sup_{b\in B}\inf_{a\in A}\norm{a-b}\}\] is the Hausdorff distance between nonempty bounded sets \(A,B\subseteq\R^d\); Supplement~\ref{app:notation} lists the notation for reference.

\section{Problem Setup}
\label{sec:setup}
This section sets up the large-sample framework which we use to evaluate our comparison statistics.
Section~\ref{subsec:local-model} defines the local alternatives and the limit experiment, in which the release
behaves approximately linearly on the local parameter, and Section~\ref{subsec:setup} states the assumptions under which our results hold.
Section~\ref{subsec:goals} states the comparison criterion: the limit of \(n^{d/2}\) times the \(d\)-dimensional volume of the confidence set, with \(d=m\) for the whole parameter and \(d=p\) for a target, which for a scalar target is the width of the interval.
It also explains why the competing procedures must be restricted, introduces the fixed-shape and equivariant comparison classes used in Sections~\ref{sec:joint} and~\ref{sec:nuisance}, and illustrates in Figure~\ref{fig:geometry} how Mahalanobis, the Penalized Wald statistic and PB--ADI differ.

\subsection{The local model}
\label{subsec:local-model}

Under the regularity conditions of Section~\ref{subsec:setup}, the confidence sets we study shrink at rate \(n^{-1/2}\) around the true parameter (Lemmas~\ref{thm:MH-hausdorff} and~\ref{thm:PW-target-Hausdorff}), so we compare them after rescaling around the truth.
We write a candidate near the truth as
\begin{equation}
\label{eq:sec3-local-param}
\theta_n(h)=\theta^\ast+\frac{h}{\sqrt n},
\end{equation}
so the local parameter \(h\) is the distance from \(\theta^\ast\) in units of \(n^{-1/2}\), and we compare the rescaled sets \(\sqrt n(\Gamma-\theta^\ast)\).
Such local alternatives are the standard device of local asymptotic theory \citep[Chapters~7 and~9]{vandervaart1998asymptotic}.

In most applications the limit law of the rescaled release is normal, \(N_k(0,\Sigma_\ast)\), but our results also allow general elliptical limits.

A random vector \(B\in\R^k\) is elliptical with scatter matrix \(\Sigma\succ0\) and generator \(g\), written \(B\sim\Ell_k(0,\Sigma,g)\), if its density is proportional to \(\det(\Sigma)^{-1/2}g(b^\top\Sigma^{-1}b)\); the normal case is \(g(t)=e^{-t/2}\), and we scale \(g\) so that \(\Sigma\) is the covariance matrix of \(B\).
Elliptical limits may arise when the privacy noise is as large as the sampling error (Remark~\ref{rem:elliptical-scope}).

\begin{definition}[Local asymptotic equivariance and the limit experiment]
\label{def:local-experiment}
The release is \emph{locally asymptotically equivariant} at \(\theta^\ast\) if there is a random vector \(B\sim\Ell_k(0,\Sigma_\ast,g)\) such that, for every fixed \(h\in\R^m\), under \(P_{\theta_n(h)}\),
\[
\sqrt n\{S_n-\mu_n(\theta_n(h))\}\dto B.
\]
The \emph{limit experiment} at \(\theta^\ast\) is the family of laws of
\begin{equation}
\label{eq:limit-experiment}
Z=J_\ast h+B,
\qquad
B\sim\Ell_k(0,\Sigma_\ast,g),
\qquad
h\in\R^m,
\end{equation}
indexed by the local parameter \(h\).
\end{definition}

Local asymptotic equivariance is the property that \citet{beran1997diagnosing} relates to the convergence of bootstrap distributions; \citet{wang2025optimal} use it for the same purpose.
If the release is locally asymptotically equivariant, \(\sqrt n\{\mu_n(\theta_n(h))-\mu(\theta_n(h))\}\to0\) and \(\mu\) is differentiable at \(\theta^\ast\), then Slutsky's theorem gives \(B_n=\sqrt n(S_n-\mu_\ast)\dto J_\ast h+B\) along each local sequence, so the limit experiment describes the asymptotic law of the release under the local alternatives.

It is a linear model: the observation \(Z\) is the known matrix \(J_\ast\) times the unknown local parameter \(h\), plus noise \(B\) whose law does not depend on \(h\).
The limit experiment is thus the linear approximation to the rescaled release under the local alternatives.
Our optimality statements are local: Sections~\ref{sec:joint} and~\ref{sec:nuisance} compare procedures through their behavior under the local alternatives \(\theta_n(h)\), that is, in the limit experiment \eqref{eq:limit-experiment}.

In the linear model \eqref{eq:limit-experiment}, the natural estimate of \(h\) is generalized least squares (GLS), \(\widehat h(Z)=K_\ast^{-1}J_\ast^\top\Sigma_\ast^{-1}Z\).
Its precision matrix is
\begin{equation}
\label{eq:sec3-Kstar}
K_\ast=J_\ast^\top\Sigma_\ast^{-1}J_\ast,
\end{equation}
which is positive definite when \(J_\ast\) has full column rank.
Since \(B\) has covariance \(\Sigma_\ast\), the GLS estimate has covariance \(K_\ast^{-1}\), and \(K_\ast\) is the matrix that determines the shape of the joint confidence ellipsoids \(\{h:(h-\widehat h)^\top K_\ast(h-\widehat h)\le c\}\) studied in Section~\ref{sec:joint}.
A confidence ellipsoid also needs a radius, and the right radius depends on the dimension of the ellipsoid and on the generator.
For \(1\le j\le k\) and any matrix \(A\in\R^{k\times j}\) of rank \(j\), the standardized vector \((A^\top\Sigma_\ast A)^{-1/2}A^\top B\) is elliptical with a generator \(g_{k\to j}\) that does not depend on \(A\) (Lemmas~\ref{lem:app-marginal-generator} and~\ref{lem:app-elliptical-image}).
For a generator \(\widetilde g\), write \(\rho_{j,\alpha}(\widetilde g)\) for the \((1-\alpha)\)-quantile of the squared length of a standardized \(j\)-dimensional elliptical vector with generator \(\widetilde g\).
The GLS estimate computed from the observed release, on the scale of the local parameter, and the radii used throughout are
\begin{equation}
\label{eq:sec3-hhat}
\widehat h_n=K_\ast^{-1}J_\ast^\top\Sigma_\ast^{-1}B_n,
\qquad
c_{j,\alpha}=\rho_{j,\alpha}(g_{k\to j})\quad(1\le j\le k),
\end{equation}
so \(c_{j,\alpha}\) is the squared radius of a \(j\)-dimensional confidence ellipsoid.
Under a normal limit, \(c_{j,\alpha}\) is the \((1-\alpha)\)-quantile of the \(\chi^2_j\) distribution.
In every case \(c_{j,\alpha}\) increases with \(j\) (Lemma~\ref{lem:app-radial-monotonicity}), and this growth is what makes projected regions too large.

When the release has more coordinates than the parameter(s) of interest, only some directions of the release carry information.
A small change of the parameter moves the mean of the release only along the columns of \(J_\ast\); in the other directions the release carries noise whose distribution does not change with \(h\).
Formally, let
\begin{equation}
\label{eq:sec3-Vperp}
V_\ast=\range(J_\ast),
\qquad
\Vperp=\{v\in\R^k:J_\ast^\top\Sigma_\ast^{-1}v=0\},
\end{equation}
so \(V_\ast\) contains the informative directions and \(\Vperp\) the directions orthogonal to them in the inner product \(\langle x,y\rangle=x^\top\Sigma_\ast^{-1}y\).
The matrices
\begin{equation}
\label{eq:sec3-Pstar}
P_\ast=J_\ast K_\ast^{-1}J_\ast^\top\Sigma_\ast^{-1},
\qquad
M_\ast=\Sigma_\ast^{-1}P_\ast
\end{equation}
project the release onto \(V_\ast\) along \(\Vperp\) and measure the length of the projection (Lemma~\ref{lem:app-MH-identity}).
We call \(W(z)=(I_k-P_\ast)z\) the uninformative part of a release \(z\).
Under a normal limit the uninformative part \(W(B)\) of the limit is independent of its informative part \(P_\ast B\); under other elliptical limits \(W(B)\) may carry information about the spread of \(P_\ast B\), a point we return to in Section~\ref{subsec:joint-eq}.
When \(k=m\), we have \(V_\ast=\R^k\), \(\Vperp=\{0\}\), and there is nothing to discard.

\subsection{Assumptions}
\label{subsec:setup}

Our efficiency and optimality results rely on three assumptions, which concern the local alternatives of Definition~\ref{def:local-experiment} on a neighborhood that is small in the parameter space but large in local units.
Fix \(L_n\to\infty\) with \(L_n/\sqrt n\to0\) and let \(\Theta_n^L=\{\theta_n(h):\norm h\le L_n\}\).
On this neighborhood the finite-\(n\) binding function must be close to its limit,
\begin{equation}
\label{eq:sec3-binding-limit}
\sup_{\theta\in\Theta_n^L}
\sqrt n\,\norm{\mu_n(\theta)-\mu(\theta)}
\longrightarrow0 ,
\end{equation}
which holds with no error when \(\Exp_\theta(S_n)\) does not depend on \(n\), as for averages of clamped values with additive noise.
At each candidate \(\theta\), we write \(\widehat\mu_{n,\theta}\) and \(\widehat\Sigma_{n,\theta}\) for the mean and the covariance, with divisor \(R_n+1\), of the augmented cloud \(S_n,S_1(\theta),\ldots,S_{R_n}(\theta)\).

The first assumption says that the release is approximately normal, or more generally elliptical, around a smooth mean whose Jacobian has full rank.

\begin{assumption}[Local elliptical experiment]
\label{ass:local-elliptical}
The point \(\theta^\ast\) is interior to \(\Theta\); \(\mu\) is continuously differentiable near \(\theta^\ast\), with \(J_\ast\) in \eqref{eq:sec3-Jstar} of full column rank \(m\); \(\Sigma(\cdot)\) is continuous near \(\theta^\ast\) with \(\Sigma_\ast=\Sigma(\theta^\ast)\succ0\); and
\[
    B_n=\sqrt n\{S_n-\mu_\ast\}\dto B,
    \qquad
    B\sim N_k(0,\Sigma_\ast)\ \text{or, more generally,}\ B\sim\Ell_k(0,\Sigma_\ast,g),
\]
where the release is locally asymptotically equivariant at \(\theta^\ast\) with limit \(B\) (Definition~\ref{def:local-experiment}), the generator is positive, continuous and strictly decreasing on \([0,s_g)\) and zero on \([s_g,\infty)\) for some \(s_g\in(0,\infty]\)
(a density is determined only up to null sets, so setting \(g(s_g)=0\) when \(s_g<\infty\) is a convention that does not change the law of \(B\)) and for every \(1\le j\le k\) the squared radius of the standardized \(j\)-dimensional marginal has a density that is continuous and strictly positive on a neighborhood of its \((1-\alpha)\)-quantile \(c_{j,\alpha}\).
\end{assumption}

The second assumption requires that the binding function is linear in the local parameter in the first order, uniformly over the neighborhood.

\begin{assumption}[Uniform local linearization]
\label{ass:local-linearization}
Uniformly for \(\norm h\le L_n\),
\[
    \sqrt n\{\mu(\theta_n(h))-\mu_\ast\}-J_\ast h
    =
    o(1+\norm h),
    \qquad
    J(\theta_n(h))=J_\ast+o(1),
\]
and \(J(\theta)\) has full column rank \(m\) on \(\Theta_n^L\) for all large \(n\).
\end{assumption}

The third says that the simulated cloud estimates the mean and the covariance of the release accurately, uniformly over the local neighborhood.

\begin{assumption}[Uniform cloud approximation]
\label{ass:cloud-approximation}
The Monte Carlo size satisfies \(R_n\to\infty\) and \(L_n^2/R_n\to0\), and the augmented-cloud mean and covariance satisfy
\[
\sup_{\theta\in\Theta_n^L}
\norm{\sqrt n\{\widehat\mu_{n,\theta}-\mu(\theta)\}}=o_P(1),
\qquad
\sup_{\theta\in\Theta_n^L}
\norm{n\widehat\Sigma_{n,\theta}-\Sigma(\theta)}_{\mathrm{op}}=o_P(1).
\]
\end{assumption}

The condition \(L_n^2/R_n\to0\) is needed because the augmented cloud at a candidate \(\theta\) is not drawn entirely from \(\theta\): its \(R_n\) simulated releases are generated at \(\theta\), but the observed release \(S_n\) was generated at \(\theta^\ast\).
At \(\theta=\theta_n(h)\), the observed release lies at a distance of order \((1+\norm h)/\sqrt n\) from the mean of the simulated releases, so including it in the cloud shifts the rescaled cloud mean by order \((1+\norm h)/R_n\) and the rescaled cloud covariance by order \((1+\norm h)^2/R_n\).
Over \(\Theta_n^L\), where \(\norm h\le L_n\), both shifts are at most of order \(L_n^2/R_n\), and the condition makes them negligible.
The condition plays no role in finite-sample validity, because at \(\theta=\theta^\ast\) all members of the cloud are i.i.d.

Our asymptotic efficiency and optimality results rely on these assumptions; when \(k=m\), they can be derived from conditions on the simulator and the simulation sizes (Remark~\ref{rem:verify-assumptions}).
The finite-sample validity of the procedures does not require them (Remark~\ref{rem:app-finite-validity}).
The efficiency results also use technical conditions on the empirical cutoff and on localization, which we describe when they are needed and state in Supplement~\ref{app:technical-conditions}.

\subsection{Comparison classes and overview of results}
\label{subsec:goals}

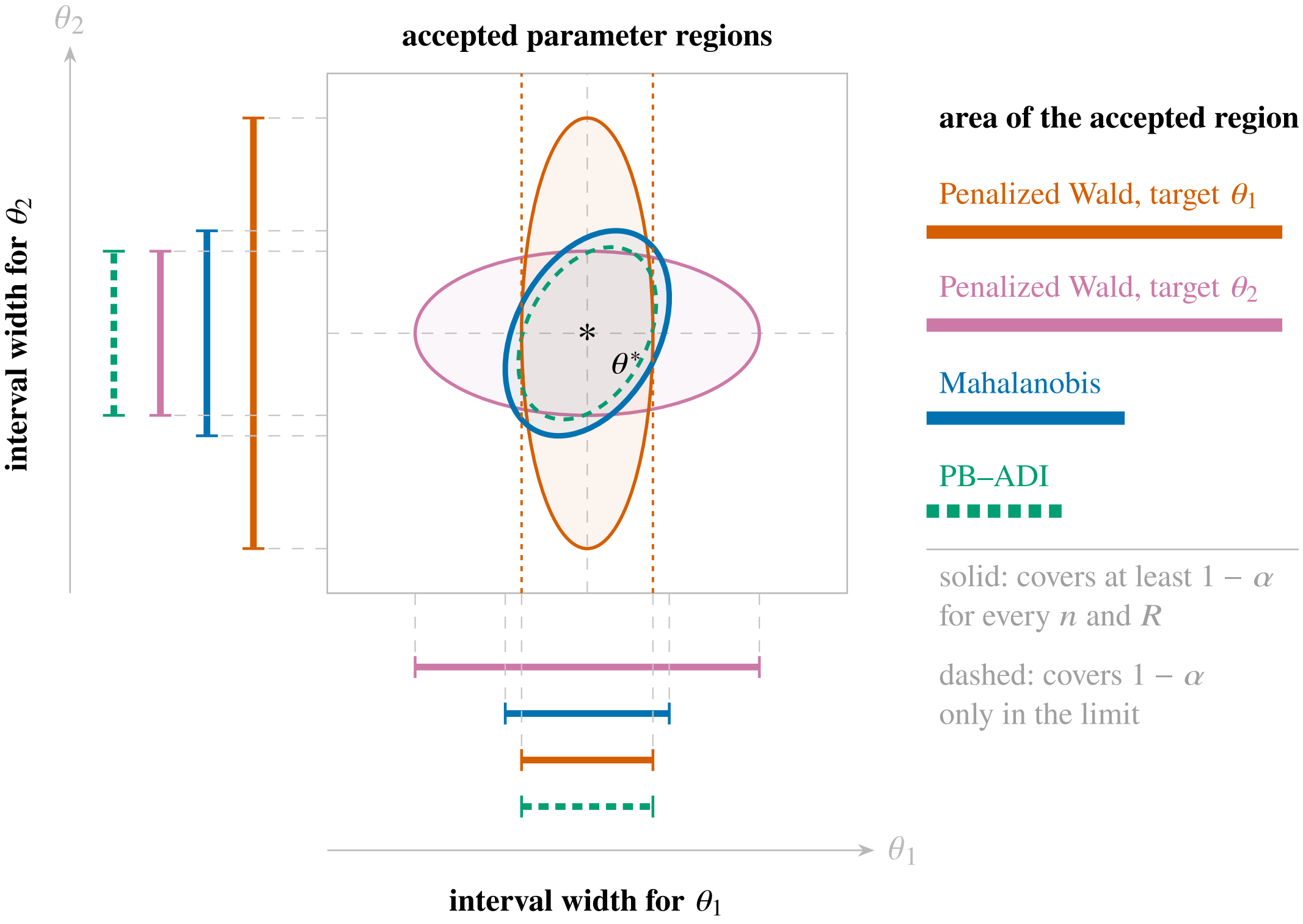
\begin{figure}[!tbp]
\centering
\resizebox{\textwidth}{!}{%
\begin{tikzpicture}[
  x=2.45cm,y=2.45cm,
  frame/.style={gray!55,line width=0.4pt},
  reg/.style={line width=0.85pt},
  bar/.style={line width=1.7pt},
  barA/.style={line width=1.7pt,dash pattern=on 2.6pt off 1.7pt},
  abar/.style={line width=3.4pt},
  abarA/.style={line width=3.4pt,dash pattern=on 3.2pt off 2.0pt},
  tick/.style={line width=0.7pt},
  drop/.style={gray!45,dashed,line width=0.35pt},
  lbl/.style={font=\footnotesize},
  sml/.style={font=\scriptsize},
  tit/.style={font=\scriptsize\bfseries}
]

\def\L{-0.95}\def\R{0.95}\def\B{-0.95}\def\T{0.95}

\draw[frame] (\L,\B) rectangle (\R,\T);
\draw[gray!45,dashed,line width=0.35pt] (0,\B) -- (0,\T);
\draw[gray!45,dashed,line width=0.35pt] (\L,0) -- (\R,0);
\node[tit] at (0,\T+0.13) {accepted parameter regions};

\fill[cPWs,opacity=0.07] (0,0) ellipse [x radius=0.629,y radius=0.300];
\draw[cPWs,reg]          (0,0) ellipse [x radius=0.629,y radius=0.300];
\fill[cPWm,opacity=0.07] (0,0) ellipse [x radius=0.240,y radius=0.787];
\draw[cPWm,reg]          (0,0) ellipse [x radius=0.240,y radius=0.787];
\fill[cMah,opacity=0.06,rotate around={61.4:(0,0)}]
      (0,0) ellipse [x radius=0.4023,y radius=0.2615];
\draw[cMah,line width=1.4pt,rotate around={61.4:(0,0)}]
      (0,0) ellipse [x radius=0.4023,y radius=0.2615];
\draw[cPB,line width=1.0pt,dash pattern=on 2.6pt off 2.2pt,
      rotate around={61.4:(0,0)}]
      (0,0) ellipse [x radius=0.3380,y radius=0.2197];

\draw[cPWm,dash pattern=on 1.3pt off 1.5pt,line width=0.6pt]
      (-0.240,\B) -- (-0.240,\T);
\draw[cPWm,dash pattern=on 1.3pt off 1.5pt,line width=0.6pt]
      ( 0.240,\B) -- ( 0.240,\T);

\node[font=\normalsize] at (0,0) {$\ast$};
\node[sml,anchor=north west] at (0.03,-0.02) {$\theta^\ast$};

\def\ma{-1.22}\def\mb{-1.39}\def\mc{-1.56}\def\md{-1.73}

\draw[drop] (-0.629,\B) -- (-0.629,\ma); \draw[drop] (0.629,\B) -- (0.629,\ma);
\draw[cPWs,bar] (-0.629,\ma) -- (0.629,\ma);
\draw[cPWs,tick] (-0.629,\ma-0.04) -- (-0.629,\ma+0.04);
\draw[cPWs,tick] ( 0.629,\ma-0.04) -- ( 0.629,\ma+0.04);

\draw[drop] (-0.2997,\B) -- (-0.2997,\mb); \draw[drop] (0.2997,\B) -- (0.2997,\mb);
\draw[cMah,bar] (-0.2997,\mb) -- (0.2997,\mb);
\draw[cMah,tick] (-0.2997,\mb-0.04) -- (-0.2997,\mb+0.04);
\draw[cMah,tick] ( 0.2997,\mb-0.04) -- ( 0.2997,\mb+0.04);

\draw[drop] (-0.240,\B) -- (-0.240,\mc); \draw[drop] (0.240,\B) -- (0.240,\mc);
\draw[cPWm,bar] (-0.240,\mc) -- (0.240,\mc);
\draw[cPWm,tick] (-0.240,\mc-0.04) -- (-0.240,\mc+0.04);
\draw[cPWm,tick] ( 0.240,\mc-0.04) -- ( 0.240,\mc+0.04);

\draw[cPB,barA] (-0.240,\md) -- (0.240,\md);
\draw[cPB,tick] (-0.240,\md-0.04) -- (-0.240,\md+0.04);
\draw[cPB,tick] ( 0.240,\md-0.04) -- ( 0.240,\md+0.04);

\draw[frame,-{Stealth[length=1.5mm]}] (\L,\md-0.16) -- (\R+0.10,\md-0.16)
      node[right,lbl]{$\theta_1$};
\node[tit] at (0,\md-0.35) {interval width for $\theta_1$};

\def\sa{-1.22}\def\sb{-1.39}\def\sc{-1.56}\def\sd{-1.73}

\draw[drop] (\L,-0.787) -- (\sa,-0.787); \draw[drop] (\L,0.787) -- (\sa,0.787);
\draw[cPWm,bar] (\sa,-0.787) -- (\sa,0.787);
\draw[cPWm,tick] (\sa-0.04,-0.787) -- (\sa+0.04,-0.787);
\draw[cPWm,tick] (\sa-0.04, 0.787) -- (\sa+0.04, 0.787);

\draw[drop] (\L,-0.3747) -- (\sb,-0.3747); \draw[drop] (\L,0.3747) -- (\sb,0.3747);
\draw[cMah,bar] (\sb,-0.3747) -- (\sb,0.3747);
\draw[cMah,tick] (\sb-0.04,-0.3747) -- (\sb+0.04,-0.3747);
\draw[cMah,tick] (\sb-0.04, 0.3747) -- (\sb+0.04, 0.3747);

\draw[drop] (\L,-0.300) -- (\sc,-0.300); \draw[drop] (\L,0.300) -- (\sc,0.300);
\draw[cPWs,bar] (\sc,-0.300) -- (\sc,0.300);
\draw[cPWs,tick] (\sc-0.04,-0.300) -- (\sc+0.04,-0.300);
\draw[cPWs,tick] (\sc-0.04, 0.300) -- (\sc+0.04, 0.300);

\draw[cPB,barA] (\sd,-0.300) -- (\sd,0.300);
\draw[cPB,tick] (\sd-0.04,-0.300) -- (\sd+0.04,-0.300);
\draw[cPB,tick] (\sd-0.04, 0.300) -- (\sd+0.04, 0.300);

\draw[frame,-{Stealth[length=1.5mm]}] (\sd-0.16,\B) -- (\sd-0.16,\T+0.10)
      node[above,lbl]{$\theta_2$};
\node[tit,rotate=90] at (\sd-0.35,0) {interval width for $\theta_2$};

\def\AX{1.24}
\node[tit,anchor=west] at (\AX,0.78) {area of the accepted region};

\node[cPWm,sml,anchor=west] at (\AX,0.50) {Penalized Wald, target $\theta_1$};
\draw[cPWm,abar] (\AX,0.37) -- (\AX+1.300,0.37);

\node[cPWs,sml,anchor=west] at (\AX,0.16) {Penalized Wald, target $\theta_2$};
\draw[cPWs,abar] (\AX,0.03) -- (\AX+1.300,0.03);

\node[cMah,sml,anchor=west] at (\AX,-0.18) {Mahalanobis};
\draw[cMah,abar] (\AX,-0.31) -- (\AX+0.724,-0.31);

\node[cPB,sml,anchor=west] at (\AX,-0.52) {PB--ADI};
\draw[cPB,abarA] (\AX,-0.65) -- (\AX+0.511,-0.65);

\draw[frame] (\AX,-0.79) -- (\AX+1.36,-0.79);
\node[sml,anchor=west,gray!75,align=left] at (\AX,-0.97)
      {solid: covers at least $1-\alpha$\\for every $n$ and $R$};
\node[sml,anchor=west,gray!75,align=left] at (\AX,-1.33)
      {dashed: covers $1-\alpha$\\only in the limit};

\end{tikzpicture}}
\caption{An illustration of the three procedures for a two-dimensional parameter \(\theta=(\theta_1,\theta_2)\); nothing is drawn to scale.
\emph{Center:} the accepted parameter regions of Mahalanobis depth, of the Penalized Wald statistics for \(\theta_1\) and for \(\theta_2\), and of PB--ADI, with solid and dashed rims, and faint vertical lines at the endpoints of the Penalized Wald interval for \(\theta_1\).
\emph{Bottom and left:} the intervals for \(\theta_1\) and \(\theta_2\) returned by each procedure, with gray drop lines from the regions.
\emph{Right:} the area of each region.}
\label{fig:geometry}
\end{figure}

We compare test statistics by the size of the confidence sets they produce.
Every \textsc{SimBaRepro} procedure covers the truth with probability at least \(1-\alpha\), so smaller sets are more informative.
For our statistics the rescaled set \(\sqrt n(\Gamma_{n,\alpha}-\theta^\ast)\) converges to a set in the limit experiment, and we compare the limits of \(n^{d/2}\) times the \(d\)-dimensional volume, with \(d=m\) for joint inference and \(d=p\) for a target.
For a scalar target this is the width of the interval, and the same radii also determine local power (Corollary~\ref{cor:power-comparison}).

Some restriction of the competing procedures is unavoidable.
Under a normal limit with \(m\ge3\), the Mahalanobis ellipsoid is even inadmissible \citep{stein1962confidence,joshi1967inadmissibility}, and for \(m\ge4\) a ball of the same radius centered at a positive-part James--Stein-type estimate with a sufficiently small shrinkage constant covers at least as often for every parameter value \citep{hwang1982minimax}.
These pathological examples require shrinking toward a fixed point, so  one point of the parameter space is treated differently compared to the others (Remark~\ref{rem:app-stein}).

We therefore compare procedures within two classes, one small and one large.
The smaller classes use fixed acceptance shapes in the informative component for joint inference, or in a nuisance-orthogonal linear projection for target inference, subject to the regularity requirements of Definitions~\ref{def:MH-cylindrical-class} and~\ref{def:PW-linear-class}.
We call the joint class \emph{cylindrical}, because the set of releases that accept a given local parameter is unrestricted in the uninformative directions.
We call the target class \emph{nuisance-orthogonal linear}, because each of its procedures is built on a single linear combination of the release that, to first order, moves one-for-one with the target \(\beta\) and does not move at all with the nuisance parameter \(\eta\); that is, the combination is orthogonal to the directions in which a change of \(\eta\) moves the mean of the release.
A target value is accepted when the difference between this combination and the target value falls in a fixed set.
These classes are natural because they contain the procedures that, like ours, accept through a fixed shape: in large samples our statistics accept through a fixed ellipsoid.
The large class contains all equivariant procedures, whose sets shift with the parameter in the limit experiment (Definitions~\ref{def:equivariant-joint} and~\ref{def:equivariant-target}); it contains the smaller classes and allows any use of the uninformative part of the release.
Within the smaller classes, our statistics are optimal for every elliptical limit.
Within the large class, our statistics are optimal when \(k=m\) or the limit is normal.
When \(k>m\) and the limit is not normal, Theorems~\ref{thm:MH-dominated} and~\ref{thm:PW-dominated} in the Supplement give a condition that is both necessary and sufficient for this optimality in the limit experiment: our statistics are optimal if and only if the density of the informative part of the limit, conditional on its uninformative part, takes almost surely the same positive value on the boundary of their limiting ellipsoid.
This condition fails for multivariate \(t\) limits and holds for some two-point scale mixtures of normal distributions at particular levels.

We describe a procedure by the sets that its rescaled regions approach.
Random sets \(H_n\) approach sets \(G_n\) from inside and outside if, for every \(\varepsilon>0\), with probability tending to one, \(H_n\) contains every point of \(G_n\) at distance more than \(\varepsilon\) from the complement of \(G_n\), and is contained in the set of points within distance \(\varepsilon\) of \(G_n\).
For the fixed acceptance shapes and their translates used in Sections~\ref{sec:joint} and~\ref{sec:nuisance}, this gives convergence of volumes when the shapes have boundaries of volume zero (Lemma~\ref{lem:app-sandwich-volume}).

Figure~\ref{fig:geometry} illustrates these comparisons for a two-dimensional parameter \(\theta=(\theta_1,\theta_2)\).
A solid rim marks a region whose coverage holds for every sample size and number of simulations, and a dashed rim one whose coverage holds only in the limit; gray drop lines mark intervals obtained by projecting a joint region, and the faint vertical lines mark the interval for \(\theta_1\) to which the Penalized Wald ranking is calibrated.
Mahalanobis depth gives one joint region whose projections onto the two coordinates are too wide.
The Penalized Wald statistic gives a short interval for each coordinate, and PB--ADI is also short but valid only in large samples.
Area is the criterion for a joint region, and interval length for a single coordinate: calibrating to one coordinate has the price of a region elongated along the other coordinate, so each Penalized Wald region has a large area although its interval for the targeted coordinate is asymptotically as short as that of PB--ADI.

\section{Optimal Joint Inference}
\label{sec:joint}
\label{subsec:mh-opt}

This section studies confidence regions for the whole parameter and contains three results.
Lemma~\ref{thm:MH-hausdorff} shows that the region of the projected Mahalanobis statistic approaches the ellipsoid centered at the GLS estimate, while maintaining finite-sample coverage.
Theorem~\ref{thm:MH-optimal-cyl} shows that no procedure in the regular cylindrical class has a smaller first-order volume than the projected Mahalanobis region, and Theorem~\ref{thm:MH-optimal} gives the corresponding expected-volume bound for all equivariant procedures in the limit experiment when \(k=m\) or the limit is normal.

\subsection{The shape of the Mahalanobis region}
\label{subsec:joint-shape}

The projected Mahalanobis statistic is the squared Mahalanobis distance restricted to the informative directions of the release.
When \(k>m\), the uninformative directions do not move with the parameter, so including them in a distance only adds noise to the ranking.
The \emph{auxiliary cloud} at a candidate \(\theta\) consists of the releases \(G(\theta,U'_j)\), \(j=1,\ldots,R_{\mathrm{aux}}\), computed from auxiliary seeds \(U'_1,\ldots,U'_{R_{\mathrm{aux}}}\) that are drawn once, independently of the data and of the inference seeds, and reused at every candidate value.
Let \(\widehat J_n(\theta)\) be the estimate of \(J(\theta)\) from the auxiliary cloud and \(\widehat W_{n,\theta}=(n\widehat\Sigma_{n,\theta})^{-1}\).
The \emph{projected Mahalanobis} statistic is
\begin{equation}
\label{eq:sec3-Q-MH}
Q_{n,\theta}^{\mathrm{MH}}(z)
=
n\{z-\widehat\mu_{n,\theta}\}^{\!\top}
\widehat{\mathcal M}_{n,\theta}^{\mathrm{MH}}
\{z-\widehat\mu_{n,\theta}\},
\quad
\widehat{\mathcal M}_{n,\theta}^{\mathrm{MH}}
=
\widehat W\widehat J
(\widehat J^\top\widehat W\widehat J)^{-1}
\widehat J^\top\widehat W,
\end{equation}
with \(\widehat W=\widehat W_{n,\theta}\) and \(\widehat J=\widehat J_n(\theta)\), used in the rank rule \eqref{eq:acceptance-Q}.
When \(k=m\) it is the ordinary squared Mahalanobis distance.
Algorithm~\ref{alg:MH-statistic} computes the acceptance decision at one candidate.

\begin{algorithm}[!t]
\caption{Projected Mahalanobis test at a candidate \(\theta\)}
\label{alg:MH-statistic}
\begin{algorithmic}[1]
\Require release \(S_n\); candidate \(\theta\); inference seeds \(U_1,\ldots,U_R\) and auxiliary seeds \(U'_1,\ldots,U'_{R_{\mathrm{aux}}}\), drawn once and reused at every candidate; generating map \(G\); level \(\alpha\).
\State Form the augmented cloud: \(Z_0\gets S_n\) and \(Z_r\gets G(\theta,U_r)\) for \(r=1,\ldots,R\).
\State Compute the mean \(\widehat\mu\) and the covariance \(\widehat\Sigma\), with divisor \(R+1\), of \(Z_0,\ldots,Z_R\).
\If{\(k=m\)}
  \State \(\widehat M\gets\widehat\Sigma^{-1}\) \Comment{ordinary squared Mahalanobis distance}
\Else
  \State Estimate \(\widehat J\) by central differences in \(\theta\) of the mean of \(G(\cdot,U'_j)\), \(j\le R_{\mathrm{aux}}\), reusing the auxiliary seeds at every evaluation.
  \State \(\widehat M\gets\widehat\Sigma^{-1}\widehat J(\widehat J^\top\widehat\Sigma^{-1}\widehat J)^{-1}\widehat J^\top\widehat\Sigma^{-1}\)
\EndIf
\State Compute the discrepancies \(Q_r\gets(Z_r-\widehat\mu)^\top\widehat M(Z_r-\widehat\mu)\) for \(r=0,\ldots,R\).
\State Set \(a\gets\lfloor\alpha(R+1)\rfloor+1\) and let \(\widehat c\) be the \((R+2-a)\)th smallest of \(Q_0,\ldots,Q_R\).
\State \Return accept if \(Q_0\le\widehat c\), and reject otherwise.
\end{algorithmic}
\end{algorithm}

When \(k>m\) the projection uses the estimated Jacobian, and the next assumption requires this estimate to be locally uniformly consistent.

\begin{assumption}[Auxiliary Jacobian for the joint statistic]
\label{ass:MH-jacobian}
If \(k=m\), no condition is imposed: \eqref{eq:sec3-Q-MH} does not depend on \(\widehat J_n\) (Remark~\ref{rem:MH-just-identified}).
If \(k>m\), the estimate \(\widehat J_n\) is computed from an auxiliary cloud drawn independently of \(S_n\) and of the inference cloud, is uniformly consistent on the local neighborhood,
\[
\sup_{\theta\in\Theta_n^L}\norm{\widehat J_n(\theta)-J(\theta)}_{\mathrm{op}}=o_P(1),
\]
and has full column rank \(m\) on \(\Theta_n^L\) with probability tending to one.
\end{assumption}

\begin{remark}[Just-identified case]
\label{rem:MH-just-identified}
Suppose \(k=m\) with \(J_\ast\) nonsingular.
Then
\[
    J_\ast(J_\ast^\top\Sigma_\ast^{-1}J_\ast)^{-1}J_\ast^\top
    =
    J_\ast J_\ast^{-1}\Sigma_\ast J_\ast^{-\top}J_\ast^\top
    =
    \Sigma_\ast,
\]
hence \(P_\ast=I_k\) and \(M_\ast=\Sigma_\ast^{-1}\).
The same cancellation holds for the sample quantities in \eqref{eq:sec3-Q-MH} whenever \(\widehat J_n(\theta)\) is nonsingular, so the projected statistic equals the ordinary Mahalanobis quadratic identically, at every \(n\) and every \(R\), and Assumption~\ref{ass:MH-jacobian} is vacuous.
Thus in the just-identified case the default Mahalanobis depth of \citet{awan2024simulation} is \emph{equivalent} to the projected statistic \eqref{eq:sec3-Q-MH}: the depth is the invertible monotone transformation \eqref{eq:Q-to-T} of the statistic, so the two give the same acceptance decisions, and no auxiliary estimation enters the joint procedure.
All three experiments of Section~\ref{sec:simulations} have \(k=m\).
\end{remark}

The projected Mahalanobis region covers the true parameter with probability at least \(1-\alpha\) for every \(n\) and every \(R\) (Supplement~\ref{app:finite-validity}); the probability is over both the sampling variability of the release, including any privacy noise, and the simulation variability of the seeds.
In large samples the region is an ellipsoid.
The ellipsoid is centered at the GLS estimate \(\widehat h_n\), its shape is given by the GLS precision \(K_\ast\), and its squared radius is \(c_{m,\alpha}\).
To state this precisely we need two technical conditions: the empirical distribution of the simulated discrepancies must converge to its limit uniformly over the neighborhood, and candidates far from the truth must be rejected.
Supplement~\ref{app:technical-conditions} states them as Assumptions~\ref{ass:MH-cutoff} and~\ref{ass:MH-localization}, and when \(k=m\) they follow from Assumption~\ref{ass:simulator} and condition (M1) of Assumption~\ref{ass:tuning}, by Theorem~\ref{thm:app-primitive}.

\begin{lemma}[Local shape of the projected Mahalanobis region]
\label{thm:MH-hausdorff}
Suppose Assumptions~\ref{ass:local-elliptical}, \ref{ass:local-linearization}, \ref{ass:cloud-approximation} and \ref{ass:MH-jacobian} hold, together with the cutoff and localization conditions of Supplement~\ref{app:technical-conditions} (Assumptions~\ref{ass:MH-cutoff} and~\ref{ass:MH-localization}).
Then, with probability tending to one, \(\Gamma_{n,\alpha}^{\mathrm{MH}}\) is nonempty and there exists \(\varepsilon_n=o_P(1)\) with
\begin{equation}
\label{eq:sec3-MH-sandwich}
\begin{split}
\{h:(h-\widehat h_n)^\top K_\ast(h-\widehat h_n)\le c_{m,\alpha}-\varepsilon_n\}
&\subseteq
\sqrt n\{\Gamma_{n,\alpha}^{\mathrm{MH}}-\theta^\ast\}\\
&\subseteq
\{h:(h-\widehat h_n)^\top K_\ast(h-\widehat h_n)\le c_{m,\alpha}+\varepsilon_n\},
\end{split}
\end{equation}
and consequently
\begin{equation}
\label{eq:sec3-MH-ellipsoid}
d_H\!\left(
\sqrt n\{\Gamma_{n,\alpha}^{\mathrm{MH}}-\theta^\ast\},
\mathcal E_{n,\alpha}^{\mathrm{MH}}
\right)\pto0,
\qquad
\mathcal E_{n,\alpha}^{\mathrm{MH}}
=
\{h:(h-\widehat h_n)^\top K_\ast(h-\widehat h_n)\le c_{m,\alpha}\},
\end{equation}
and
\begin{equation}
\label{eq:sec3-MH-volume}
n^{m/2}\Leb_m\!\left(\Gamma_{n,\alpha}^{\mathrm{MH}}\right)
\pto
\omega_mc_{m,\alpha}^{m/2}\det(K_\ast)^{-1/2},
\qquad
\omega_m=\frac{\pi^{m/2}}{\Gamma(m/2+1)}.
\end{equation}
\end{lemma}

Lemma \ref{thm:MH-hausdorff} says that the rescaled region lies between two ellipsoids that differ only by a vanishing change of radius.
Under a normal limit the limiting ellipsoid is the confidence ellipsoid of the efficient estimator based on the release, so the repro region has the efficient center, shape and size, while its coverage holds in finite samples.
Because the two ellipsoids have volumes with the same limit, the volume of the region converges too. 
The proof is in Supplement~\ref{app:proof-MH}.

\subsection{Optimality among cylindrical procedures}
\label{subsec:joint-cyl}

The first comparison class uses a fixed acceptance shape in the informative part of the release, as does the projected Mahalanobis statistic; the shape may be any bounded Borel set whose boundary has volume zero, not necessarily an ellipsoid.
A change of the local parameter moves the limiting release only along \(V_\ast\).
A procedure in this class accepts a local parameter \(h\) when the informative part of the release, minus \(J_\ast h\), falls in a fixed set \(B_Q\subseteq V_\ast\).
We call such procedures cylindrical, because the set of releases that accept a given \(h\) is a cylinder in the sense that it is unrestricted in the uninformative directions.

Below, \(\Leb_{V_\ast}\) is \(m\)-dimensional volume on the subspace \(V_\ast\).

\begin{definition}[Regular cylindrical class]
\label{def:MH-cylindrical-class}
Let \(\mathcal T_{\mathrm{cyl}}\) be the class of comparison statistics \(Q\) for which there is a bounded Borel set \(B_Q\subseteq V_\ast\) with \(\Leb_{V_\ast}(\partial B_Q)=0\) and \(\Prob(P_\ast B\in B_Q)\ge1-\alpha\) such that the scaled regions \(\sqrt n\{\Gamma_{n,\alpha}^{Q}-\theta^\ast\}\) approach, from inside and outside, the sets
\begin{equation}
\label{eq:sec3-cylinder-parameter-limit}
H_{B_Q}(B_n)=\{h\in\R^m:P_\ast B_n-J_\ast h\in B_Q\}.
\end{equation}
\end{definition}

The projected Mahalanobis procedure is cylindrical, with an ellipsoid as \(B_Q\) (Lemmas~\ref{thm:MH-hausdorff} and~\ref{lem:app-population-MH}).
The next theorem says that, whatever the elliptical limit, no cylindrical procedure has a smaller first-order volume than the projected Mahalanobis region, which attains the bound.

\begin{theorem}[Joint minimum volume over the cylindrical class]
\label{thm:MH-optimal-cyl}
Suppose the assumptions of Lemma~\ref{thm:MH-hausdorff} hold, and let \(H_{B_Q}(0)=\{d\in\R^m:-J_\ast d\in B_Q\}\) be the set \eqref{eq:sec3-cylinder-parameter-limit} at \(B_n=0\).
For every \(Q\in\mathcal T_{\mathrm{cyl}}\),
\begin{equation}
\label{eq:sec3-MH-optimal-volume-cyl}
n^{m/2}\Leb_m\!\left(\Gamma^{Q}_{n,\alpha}\right)\pto\Leb_m\{H_{B_Q}(0)\}\ge\omega_mc_{m,\alpha}^{m/2}\det(K_\ast)^{-1/2},
\end{equation}
with equality in the last step only if \(H_{B_Q}(0)\) agrees with the ellipsoid \(\{d:d^\top K_\ast d\le c_{m,\alpha}\}\) up to a \(\Leb_m\)-null set.
The projected Mahalanobis procedure belongs to \(\mathcal T_{\mathrm{cyl}}\) and attains the lower bound.
No additional restriction on the elliptical generator beyond Assumption~\ref{ass:local-elliptical}, and no relation between \(k\) and \(m\) beyond \(k\ge m\), is required.
\end{theorem}

The proof, in Supplement~\ref{app:MH-optimality-cyl}, reduces the problem to a fixed \(m\)-dimensional elliptical vector, for which the ellipsoid of highest density is the smallest set with the required probability.
The class is natural, but it excludes procedures that also use the uninformative part of the release; the next subsection allows them, but with some restrictions on either the size of \(k\) or the elliptical limit distribution.

\subsection{Optimality among equivariant procedures}
\label{subsec:joint-eq}

The second comparison class consists of the equivariant procedures, whose regions translate in a fixed manner when the parameter is perturbed.
More formally, in the limit experiment \eqref{eq:limit-experiment}, adding \(J_\ast a\) to the observation has the same effect as moving the parameter by \(a\).
A procedure is equivariant if its confidence region moves by \(a\) whenever the observation moves by \(J_\ast a\).
Equivariance is required only in the limit experiment, that is, for local parameters \(h\in\R^m\) around \(\theta^\ast\), and not over the whole parameter space \(\Theta\).
The class excludes procedures that shrink toward a fixed point, such as the James--Stein ball, but it allows any use of the uninformative part of the release.
For an equivariant procedure, coverage and expected volume do not depend on the parameter, which makes a comparison of volumes meaningful.

\begin{definition}[Asymptotically equivariant joint class]
\label{def:equivariant-joint}
Let \(\mathcal T_{\mathrm{eq}}\) be the class of comparison statistics \(Q\) for which there is a map \(C\) from \(\R^k\) to subsets of \(\R^m\), whose graph \(\{(z,h):h\in C(z)\}\) is a Borel subset of \(\R^{k+m}\), with the following properties: the scaled regions \(\sqrt n\{\Gamma_{n,\alpha}^{Q}-\theta^\ast\}\) approach \(C(B_n)\) from inside and outside; \(n^{m/2}\Leb_m(\Gamma_{n,\alpha}^{Q})\) converges in distribution to \(\Leb_m\{C(B)\}\); and \(C\) is \emph{equivariant} in the limit experiment \eqref{eq:limit-experiment},
\begin{equation}
\label{eq:sec3-equivariance}
C(z+J_\ast a)=C(z)+a
\qquad\text{for every }z\in\R^k\text{ and }a\in\R^m ,
\end{equation}
with coverage \(\Prob_h\{h\in C(Z)\}\ge1-\alpha\) in that experiment.
We call the members of \(\mathcal T_{\mathrm{eq}}\) asymptotically equivariant.
The target class \(\mathcal T_{\mathrm{eq}}^\beta\) is defined in Definition~\ref{def:equivariant-target}.
\end{definition}

Equivariant procedures have a simple form.
By Lemma~\ref{lem:app-equivariant-representation}, the limiting region \(C(z)\) of an equivariant procedure is the GLS estimate plus a set that depends only on the uninformative part \(W(z)=(I_k-P_\ast)z\) of the observation, and cylindrical procedures are those for which this set is fixed (Lemma~\ref{lem:app-class-inclusion}).
The next theorem says that when \(k=m\), or when the limit is normal, no equivariant procedure has a smaller expected volume than the Mahalanobis ellipsoid.

\begin{theorem}[Joint minimum volume among equivariant procedures]
\label{thm:MH-optimal}
Suppose the assumptions of Lemma~\ref{thm:MH-hausdorff} hold and suppose either that a) \(k=m\), with \(g\) an arbitrary elliptical generator, or that b) the limit is normally distributed, with \(k\ge m\) arbitrary.
In the limit experiment \eqref{eq:limit-experiment}, every equivariant procedure \(C\) with Borel graph, as in Definition~\ref{def:equivariant-joint}, and with coverage at least \(1-\alpha\) satisfies
\begin{equation}
\label{eq:sec3-MH-optimal-volume}
\Exp_h\bigl[\Leb_m\{C(Z)\}\bigr]\ge\omega_mc_{m,\alpha}^{m/2}\det(K_\ast)^{-1/2},
\end{equation}
with equality only if \(C(z)\) agrees with \(\widehat h(z)+\{u:u^\top K_\ast u\le c_{m,\alpha}\}\) up to a \(\Leb_m\)-null set for almost every \(z\).
Consequently every \(Q\in\mathcal T_{\mathrm{eq}}\) satisfies
\[
\liminf_n\Exp\bigl\{n^{m/2}\Leb_m(\Gamma_{n,\alpha}^{Q})\bigr\}\ge\omega_mc_{m,\alpha}^{m/2}\det(K_\ast)^{-1/2}.
\]
The projected Mahalanobis procedure belongs to \(\mathcal T_{\mathrm{eq}}\), its limiting procedure attains \eqref{eq:sec3-MH-optimal-volume}, and its scaled volume converges in probability to the lower bound.
\end{theorem}

The two hypotheses are sufficient for the informative and uninformative parts of the release to be independent, and Lemma~\ref{lem:app-conditional-free} shows that they are also necessary for independence: when \(k>m\), independence holds only under a normal limit.
With independence, the uninformative part says nothing about the parameter or about the spread of the GLS estimate, so the best region does not use it.
The finite-sample statement is a lower bound, obtained by truncating the rescaled volumes; the proof is in Supplement~\ref{app:MH-optimality}.
Supplement~\ref{app:expected-volume} shows that the projected Mahalanobis region also attains the bound in expected volume when its rescaled volumes are uniformly integrable, which follows, when \(k=m\), from Assumption~\ref{ass:simulator} and condition (M1) of Assumption~\ref{ass:tuning}.

\begin{remark}[Overidentified releases]
\label{rem:MH-overid-main}
When \(k>m\), the uninformative part of the release can potentially reveal the spread of the informative part, so a radius that depends on it can reduce expected volume.
Theorem~\ref{thm:MH-dominated} gives the exact criterion: a strict improvement is available if and only if the conditional density on the boundary of the constant-radius ellipsoid is not almost surely a positive constant; non-normality of the limit alone does not imply that such an improvement exists.
The optimal conditional regions still have shape \(K_\ast\), up to null boundaries, and may be empty.
For example, under a multivariate \(t\) limit the conditional spread of the informative part increases with the distance of the release from \(V_\ast\).
The optimal rule nevertheless does not simply enlarge its region as this distance grows: it uses one common density level for every value of the uninformative part, so its radius need not increase, and its region is empty when the uninformative part is sufficiently large (Proposition~\ref{prop:app-dominating-t}).
For \(k>m\), the ordinary squared Mahalanobis distance is strictly worse than the projected statistic under a normal limit (Remark~\ref{rem:project-overidentified}).

\end{remark}

\section{Optimality with Nuisance Parameters}
\label{sec:nuisance}
\label{subsec:target-geometry}

This section treats a target parameter \(\beta\in\R^p\) in the presence of a nuisance parameter \(\eta\in\R^q\), with \(m=p+q\), $p\geq 1$, and $q\geq 0$.
Projecting the joint region onto \(\beta\) ``spends'' coverage on the nuisance coordinates, so we build a statistic calibrated for \(\beta\) alone.
Section~\ref{subsec:penalized} constructs it in three steps: it finds the coordinate of the release that is most informative about \(\beta\) and insensitive to \(\eta\) (Lemma~\ref{thm:target-GM}), builds the Penalized Wald statistic from this coordinate (Algorithms~\ref{alg:PW-statistic} and~\ref{alg:PW-set}), and shows that the accepted values converge to the truth (Theorem~\ref{thm:PW-localization}) and that the target set is asymptotically an efficient ellipsoid (Lemma~\ref{thm:PW-target-Hausdorff}).
Sections~\ref{subsec:target-lin} and~\ref{subsec:target-eq} establish, under their stated assumptions, first-order volume optimality in a linear class and, when \(k=m\) or the limit is normal, minimum expected volume in an equivariant limit experiment. These classes are the target analogs of those of Section~\ref{sec:joint}, with one difference: a linear procedure may use the uninformative part of the release, whereas a cylindrical procedure ignores it (Section~\ref{subsec:target-lin}).
\subsection{The Penalized Wald statistic}
\label{subsec:penalized}
\label{subsec:target-orth}

The Penalized Wald statistic is built so that its acceptance decision depends strongly on the target and only weakly on the nuisance parameter.
Its main part is a simulation-based Wald statistic along the direction of the release that moves with \(\beta\) but only minimally with \(\eta\).
On its own this part cannot rule out nuisance values far from the truth, because the scale of the coordinate it uses can depend on \(\eta\), even asymptotically.
For example, if the data are \(N(\beta,\eta^2)\), with target mean \(\beta\) and nuisance standard deviation \(\eta\), and the release is the sample mean and the sample variance, the Wald part is a studentized mean whose standard error at a candidate grows with \(\eta\); a candidate with a large \(\eta\) therefore accepts target values far from \(\beta^\ast\), and the projection onto \(\beta\) can be very wide.
We therefore add a small multiple of the projected Mahalanobis statistic, which penalizes departures in every direction and so ensures consistent estimation of all parameters, the nuisance parameter included.
Because the weight of this penalty tends to zero, the penalty does not affect the limiting shape of the target set; its role is to rule out candidates whose nuisance value is far from the truth.

The first step is to find the best coordinate of the release for \(\beta\).
Partition the Jacobian as \(J_\ast=(J_\beta,J_\eta)\).
The part of \(J_\beta\) that no change of \(\eta\) can imitate is its residual after a weighted projection onto the columns of \(J_\eta\),
\begin{equation}
\label{eq:sec3-Peta}
P_\eta
=
J_\eta(J_\eta^\top\Sigma_\ast^{-1}J_\eta)^{-1}J_\eta^\top\Sigma_\ast^{-1},
\qquad
\overline J_\beta=(I_k-P_\eta)J_\beta,
\end{equation}
with \(P_\eta=0\) when \(q=0\).
This residual gives the information about \(\beta\) that remains after accounting for \(\eta\), and the direction that carries it,
\begin{equation}
\label{eq:sec3-Ieff}
\Ieff=\overline J_\beta^\top\Sigma_\ast^{-1}\overline J_\beta,
\qquad
C_\ast=\Sigma_\ast^{-1}\overline J_\beta ,
\end{equation}
and we write \(I_{\eta\eta}=J_\eta^\top\Sigma_\ast^{-1}J_\eta\); when \(q=0\), \(\Ieff=K_\ast\).

\begin{lemma}[Identification of the target block]
\label{lem:identification}
Under Assumption~\ref{ass:local-elliptical}, \(K_\ast\succ0\); if \(q>0\) then \(I_{\eta\eta}\succ0\); and in all cases \(\Ieff\succ0\), so \(\overline J_\beta\) has full column rank \(p\).
Moreover, with \(K_\ast\) partitioned into blocks \(K_{\beta\beta}\), \(K_{\beta\eta}\), \(K_{\eta\beta}\) and \(K_{\eta\eta}\) conformably with \(\theta=(\beta,\eta)\), \(\Ieff\) is the Schur complement of the nuisance block \(K_{\eta\eta}\) in \(K_\ast\); that is,
\begin{equation}
\label{eq:sec3-Ieff-Schur}
\Ieff
=
K_{\beta\beta}-K_{\beta\eta}K_{\eta\eta}^{-1}K_{\eta\beta}.
\end{equation}
\end{lemma}

The direction \(C_\ast\) has two properties.
First, it is insensitive to the nuisance parameter to first order.
Second, it carries all the information about \(\beta\) that remains after accounting for \(\eta\): its slope in \(\beta\) is \(\Ieff\), which also equals the asymptotic covariance of the coordinate $C_\ast^\top B_n$.
By Lemma~\ref{lem:app-C-identities},
\begin{equation}
\label{eq:sec3-C-identities}
C_\ast^\top J_\eta=0,
\qquad
C_\ast^\top J_\beta=\Ieff,
\qquad
C_\ast^\top\Sigma_\ast C_\ast=\Ieff.
\end{equation}
Under the local alternative \(\theta_n(h)\), \(h=(b,e)\), the release satisfies \(B_n\dto J_\ast h+B\) (Section~\ref{subsec:local-model}), so these identities give the coordinate \(C_\ast^\top B_n\) the asymptotic mean \(C_\ast^\top J_\ast h=\Ieff b\): to first order it does not move with the nuisance part \(e\), and it moves with the target part \(b\) with slope \(\Ieff\).
Rescaled, it gives the efficient target coordinate
\begin{equation}
\label{eq:sec3-Xn}
X_n=\Ieff^{-1}C_\ast^\top B_n,
\end{equation}
which equals the \(\beta\)-part of the GLS estimate \(\widehat h_n\) (Lemma~\ref{lem:app-FWL}).
The next lemma shows that \(X_n\) in \eqref{eq:sec3-Xn} uses the best such coordinate: among the linear coordinates \(A^\top B_n\) whose asymptotic mean moves one-for-one with \(b\) and does not move with \(e\), the coordinate \(\Aeff^\top B_n=X_n\) has the smallest asymptotic covariance, \(\Ieff^{-1}\).

\begin{lemma}[Optimal nuisance-orthogonal linear direction]
\label{thm:target-GM}
Suppose Assumption~\ref{ass:local-elliptical} holds.
For every \(A\in\R^{k\times p}\) with
\begin{equation}
\label{eq:sec3-A-constraints}
A^\top J_\beta=I_p,
\qquad
A^\top J_\eta=0,
\end{equation}
we have \(A^\top\Sigma_\ast A\succeq\Ieff^{-1}\), with equality if and only if
\begin{equation}
\label{eq:sec3-Aeff}
A=\Aeff:=C_\ast\Ieff^{-1}.
\end{equation}
\end{lemma}

The second step builds the statistic from this coordinate.
At a candidate \(\theta\), the corresponding direction is \(C(\theta)=\Sigma(\theta)^{-1}\overline J_\beta(\theta)\), where \(\overline J_\beta(\theta)\) is the residual \eqref{eq:sec3-Peta} computed at \(\theta\) instead of \(\theta^\ast\).
This direction is unknown, so we estimate it at each candidate from the auxiliary cloud defined in Section~\ref{subsec:joint-shape}, giving \(\widehat C_n(\theta)\).
The Wald component is
\begin{equation}
\label{eq:sec3-QW}
Q_{n,\theta}^{\mathrm W}(z)
=
n\bigl[\widehat C_n^\top\{z-\widehat\mu_{n,\theta}\}\bigr]^{\!\top}
\bigl[\widehat C_n^\top\{n\widehat\Sigma_{n,\theta}\}\widehat C_n\bigr]^{-1}
\widehat C_n^\top\{z-\widehat\mu_{n,\theta}\},
\end{equation}
with \(\widehat C_n=\widehat C_n(\theta)\), and the \emph{Penalized Wald} statistic adds a multiple \(\lambda_n\) of the Mahalanobis statistic,
\begin{equation}
\label{eq:sec3-QPW}
Q_{n,\theta}^{\mathrm{PW}}(z)
=
Q_{n,\theta}^{\mathrm W}(z)+\lambda_nQ_{n,\theta}^{\mathrm{MH}}(z),
\qquad
\lambda_n>0 .
\end{equation}
We write \(\Gamma_{n,\alpha}^{\mathrm{PW}}\) for the region it produces and \(\CI_{\beta,n}^{\mathrm{PW}}\) for the projection of this region onto \(\beta\), which is the set of target values for which some nuisance value is accepted.
Algorithm~\ref{alg:PW-statistic} computes the acceptance decision at one candidate, and Algorithm~\ref{alg:PW-set} turns it into a confidence set for \(\beta\).

\begin{algorithm}[!t]
\caption{Penalized Wald test at a candidate \(\theta=(\beta,\eta)\)}
\label{alg:PW-statistic}
\begin{algorithmic}[1]
\Require the inputs of Algorithm~\ref{alg:MH-statistic}; penalty \(\lambda_n>0\).
\State Form \(Z_0,\ldots,Z_R\), \(\widehat\mu\), \(\widehat\Sigma\) and the Mahalanobis discrepancies \(Q^{\mathrm{MH}}_0,\ldots,Q^{\mathrm{MH}}_R\) as in Algorithm~\ref{alg:MH-statistic}.
\State From the auxiliary releases \(G(\theta,U'_j)\), estimate \(\widehat J=(\widehat J_\beta,\widehat J_\eta)\) by finite differences in \(\theta\), reusing the auxiliary seeds, and compute their covariance \(\widehat\Sigma_{\mathrm{aux}}\); set \(\widehat S\gets n\widehat\Sigma_{\mathrm{aux}}\).
\State Estimate the efficient direction: \(\widehat P_\eta\gets\widehat J_\eta(\widehat J_\eta^\top\widehat S^{-1}\widehat J_\eta)^{-1}\widehat J_\eta^\top\widehat S^{-1}\), with \(\widehat P_\eta=0\) if \(q=0\), and \(\widehat C\gets\widehat S^{-1}(I_k-\widehat P_\eta)\widehat J_\beta\).
\State Compute the discrepancies \(Q_r\gets\{\widehat C^\top(Z_r-\widehat\mu)\}^\top(\widehat C^\top\widehat\Sigma\widehat C)^{-1}\{\widehat C^\top(Z_r-\widehat\mu)\}+\lambda_nQ^{\mathrm{MH}}_r\) for \(r=0,\ldots,R\).
\State Set \(a\gets\lfloor\alpha(R+1)\rfloor+1\) and let \(\widehat c\) be the \((R+2-a)\)th smallest of \(Q_0,\ldots,Q_R\).
\State \Return accept if \(Q_0\le\widehat c\), and reject otherwise.
\end{algorithmic}
\end{algorithm}

\begin{algorithm}[!t]
\caption{Penalized Wald confidence set for a target \(\beta\)}
\label{alg:PW-set}
\begin{algorithmic}[1]
\Require release \(S_n\); a finite grid \(\mathcal B_0\) of candidate target values and the nuisance space \(\mathcal H\); generating map \(G\); level \(\alpha\); penalty \(\lambda_n\).
\State Draw the inference seeds \(U_1,\ldots,U_R\) and the auxiliary seeds \(U'_1,\ldots,U'_{R_{\mathrm{aux}}}\) once, independently of \(S_n\).
\State \(\mathcal A\gets\varnothing\) \Comment{accepted grid values}
\For{each candidate \(\beta\in\mathcal B_0\)}
  \State Search \(\mathcal H\) for a nuisance value \(\eta\) at which Algorithm~\ref{alg:PW-statistic} accepts \((\beta,\eta)\), starting from data-based points and stopping at the first accepted value.
  \If{such an \(\eta\) is found}
    \State \(\mathcal A\gets\mathcal A\cup\{\beta\}\)
  \EndIf
\EndFor
\State \Return the accepted grid values \(\mathcal A\), which approximate \(\CI_{\beta,n}^{\mathrm{PW}}\) on the grid. For a scalar target, the endpoints of the interval can instead be found by bisection between accepted and rejected values (Algorithm~\ref{alg:confidence_interval}).
\end{algorithmic}
\end{algorithm}

\begin{remark}[Finite-sample coverage of the Penalized Wald procedure]
\label{rem:PW-finite-validity}
The Penalized Wald set covers \(\beta^\ast\) with probability at least \(1-\alpha\) for every \(n\), every finite \(R_n\) and every deterministic \(\lambda_n\ge0\); the probability is over both the sampling variability of the release, including any privacy noise, and the simulation variability of the inference and auxiliary seeds.
Conditionally on the auxiliary cloud, the scores are a symmetric function of the observed and simulated releases, so \eqref{eq:repro_finite_validity} holds, and projecting onto \(\beta\) preserves the bound by Lemma~\ref{lem:abstract_cs} (Supplement~\ref{app:finite-validity}).
This finite-sample validity requires only the assumptions of Section~\ref{subsec:repro}: a parametric model that can be simulated through the generating equation \eqref{eq:generating_equation}, seeds drawn independently of the data, and a permutation-invariant comparison statistic (Definition~\ref{def:comparison-statistic}); as there, the guarantee applies to the exact set.
\end{remark}

The two parts of the Penalized Wald statistic \eqref{eq:sec3-QPW} act on different scales, and this determines how far accepted values can lie from the truth.
In local coordinates \(h=(b,e)\), with target part \(b\) and nuisance part \(e\), the Wald part penalizes the distance of \(b\) from the efficient coordinate \(X_n\) at full strength and approximately ignores \(e\), while the penalty penalizes every direction with the small weight \(\lambda_n\).
Accepted target values therefore stay within a bounded distance of \(X_n\), while accepted nuisance values can spread over a distance of order \(\lambda_n^{-1/2}\).
The analysis needs a neighborhood large enough to contain this spread: let \(M_n\to\infty\) and \(\Theta_n^{\mathrm{PW}}=\{\theta_n(h):\norm h\le M_n\}\).

\begin{assumption}[Penalized Wald rates]
\label{ass:PW-rates}
In addition to Assumptions~\ref{ass:local-elliptical}, \ref{ass:local-linearization}, \ref{ass:cloud-approximation} and \ref{ass:MH-jacobian}: \(M_n\le L_n\),
\begin{equation}
\label{eq:sec3-lambda-rates}
\lambda_n\to0,
\qquad
\sqrt n\,\lambda_n\to\infty,
\qquad
\lambda_nM_n^2\to\infty;
\end{equation}
\(\mu\) is twice continuously differentiable with \(\sup_{\mathcal N}\norm{D^2_\theta\mu}_{\mathrm{op}}<\infty\) on a fixed neighborhood \(\mathcal N\) of \(\theta^\ast\); \(C(\cdot)\) is locally Lipschitz at \(\theta^\ast\); and
\begin{equation}
\label{eq:sec3-C-rate}
\sup_{\theta\in\Theta_n^{\mathrm{PW}}}
\norm{\widehat C_n(\theta)-C(\theta)}_{\mathrm{op}}
=
o_P(\lambda_n^{1/2}).
\end{equation}
\end{assumption}

Each condition has a simple role.
The condition \(\lambda_n\to0\) makes the penalty vanish, \(\lambda_nM_n^2\to\infty\) makes \(\Theta_n^{\mathrm{PW}}\) wider than the spread of the nuisance values, and \(\sqrt n\lambda_n\to\infty\) makes the curvature of the binding function negligible over that spread.
We impose the normalized-direction rate \(o_P(\lambda_n^{1/2})\) because, in the expansion of the Wald part, the direction error \(\widehat C_n-C\) is multiplied by nuisance deviations of order \(\lambda_n^{-1/2}\), so the product is negligible when the error is \(o_P(\lambda_n^{1/2})\).
This rate cannot be weakened in general: a direction error of exact order \(\lambda_n^{1/2}\) for which \((\widehat C_n-C)^\top J_\eta\) does not vanish can shift the Wald argument by an amount that does not vanish at such nuisance deviations.
It is not necessary in every case, because the Wald quadratic is unchanged when \(\widehat C_n\) is multiplied on the right by a nonsingular matrix, so errors along such rescalings do not matter (Remark~\ref{rem:PW-rates}).
The choice \(\lambda_n=1/\log n\) used in our simulations satisfies the first three conditions whenever \(M_n^2/\log n\to\infty\). When \(k=m\), Theorem~\ref{thm:app-primitive} derives the direction rate under both the simulator conditions of Assumption~\ref{ass:simulator} and the simulation-size and tuning conditions of Assumption~\ref{ass:tuning}.

Under these conditions every accepted value converges to the truth: the target at rate \(n^{-1/2}\), and the nuisance parameter at the slower rate \((n\lambda_n)^{-1/2}\).
The next theorem states this, together with the local form of the statistic that the later results use; like Lemma~\ref{thm:MH-hausdorff}, it also uses cutoff and localization conditions stated in Supplement~\ref{app:technical-conditions}.

\begin{theorem}[Localization and local expansion]
\label{thm:PW-localization}
Suppose Assumption~\ref{ass:PW-rates} holds, together with Assumptions~\ref{ass:PW-technical} and \ref{ass:PW-localization}.
Then, with probability tending to one, \(\Gamma_{n,\alpha}^{\mathrm{PW}}\) is nonempty and
\begin{equation}
\label{eq:sec3-PW-localization}
\sup_{\theta\in\Gamma_{n,\alpha}^{\mathrm{PW}}}
\sqrt{n\lambda_n}\,\norm{\theta-\theta^\ast}=O_P(1),
\end{equation}
and, writing \(h=(b,e)\), for all fixed \(C_0,C_1<\infty\), uniformly over \(\norm h\le C_0\lambda_n^{-1/2}\) and \(\norm b\le C_1\),
\begin{equation}
\label{eq:sec3-PW-expansion}
Q_{n,\theta_n(h)}^{\mathrm{PW}}(S_n)
=
(X_n-b)^\top\Ieff(X_n-b)
+
\lambda_n(h-\widehat h_n)^\top K_\ast(h-\widehat h_n)
+
o_P(1).
\end{equation}
\end{theorem}

The proof is in Supplement~\ref{app:proof-PW}.
The penalty is small in the limit but not in moderate samples.
In a finite cloud it accounts for the fraction \(m\lambda_n/(p+m\lambda_n)\) of the average discrepancy (Lemma~\ref{lem:app-Wald-average}), which is between \(0.30\) and \(0.52\) at \(n=100\) in our designs; this is one reason why the gains in Section~\ref{sec:simulations} fall short of the first-order predictions at small \(n\).

Because the penalty vanishes, the target set converges to an ellipsoid centered at the efficient coordinate,
\begin{equation}
\label{eq:sec3-target-ellipsoid}
\mathcal E_{\beta,n}
=
\{b\in\R^p:(b-X_n)^\top\Ieff(b-X_n)\le c_{p,\alpha}\}.
\end{equation}

\begin{lemma}[Local shape of the Penalized Wald target set]
\label{thm:PW-target-Hausdorff}
Under the assumptions of Theorem~\ref{thm:PW-localization}, with probability tending to one \(\CI_{\beta,n}^{\mathrm{PW}}\) is nonempty and there exists \(\delta_n=o_P(1)\) with
\begin{equation}
\label{eq:sec3-PW-target-sandwich}
\begin{split}
\{b:(b-X_n)^\top\Ieff(b-X_n)\le c_{p,\alpha}-\delta_n\}
&\subseteq
\sqrt n\{\CI_{\beta,n}^{\mathrm{PW}}-\beta^\ast\}\\
&\subseteq
\{b:(b-X_n)^\top\Ieff(b-X_n)\le c_{p,\alpha}+\delta_n\},
\end{split}
\end{equation}
and consequently \(d_H(\sqrt n\{\CI_{\beta,n}^{\mathrm{PW}}-\beta^\ast\}, \mathcal E_{\beta,n})\pto0\) and
\begin{equation}
\label{eq:sec3-PW-target-volume}
n^{p/2}\Leb_p\!\left(\CI_{\beta,n}^{\mathrm{PW}}\right)
\pto
\omega_pc_{p,\alpha}^{p/2}\det(\Ieff)^{-1/2}.
\end{equation}
\end{lemma}

The proof is in Supplement~\ref{app:PW-target}.
Under the limiting distribution of the release, the limiting ellipsoid covers the true target with probability exactly \(1-\alpha\), so the Penalized Wald set has asymptotically exact coverage (Corollary~\ref{cor:PW-exact}), in addition to its finite-sample guarantee.

\begin{remark}[The cost of projecting the joint region]
\label{rem:PW-projection-cost}
Projecting the joint Mahalanobis region onto \(\beta\) gives a set with the same center and shape but a larger radius.
The projection is the ellipsoid \eqref{eq:sec3-target-ellipsoid} with \(c_{p,\alpha}\) replaced by \(c_{m,\alpha}\) (Theorem~\ref{thm:projection-cost}), so its volume is larger by the factor \((c_{m,\alpha}/c_{p,\alpha})^{p/2}\).
For a scalar target under a normal limit the factor is \(1.25\) when \(m=2\) and \(1.70\) when \(m=5\), the two dimensions of Sections~\ref{sec:sim-exp1} and~\ref{sec:sim-exp2}, and it grows like \(m^{1/2}\).
The projection also over-covers, which is why Mahalanobis depth is conservative for targets in the presence of nuisance parameters.
\end{remark}

\subsection{Optimality among nuisance-orthogonal linear procedures}
\label{subsec:target-lin}

The first target class contains the procedures built on a single linear coordinate of the release that is unbiased for \(\beta\) and insensitive to \(\eta\).
Such a procedure fixes a matrix \(A\) whose coordinate \(A^\top B_n\) moves one-for-one with \(\beta\) and not at all with \(\eta\), and accepts the target values \(b\) for which \(A^\top B_n-b\) falls in a fixed set \(D_Q\).

\begin{definition}[Regular nuisance-orthogonal linear class]
\label{def:PW-linear-class}
Let \(\mathcal T_{\mathrm{lin}}\) be the class of comparison statistics \(Q\) with the following property.
There are a matrix \(A\in\R^{k\times p}\) of rank \(p\) satisfying \eqref{eq:sec3-A-constraints}, and a bounded Borel set \(D_Q\subseteq\R^p\) whose boundary has volume zero and which satisfies \(\Prob(A^\top B\in D_Q)\ge1-\alpha\), such that the scaled target sets
\[
\sqrt n\{\CI_{\beta,n}^{Q}-\beta^\ast\}
\]
approach, from inside and outside in the sense of Section~\ref{subsec:goals} (Definition~\ref{def:sandwich}), the sets
\begin{equation}
\label{eq:sec3-PW-class-limit}
\{b\in\R^p:A^\top B_n-b\in D_Q\}=A^\top B_n-D_Q .
\end{equation}
The conditions on \(A\) are local unbiasedness for \(\beta\) and first-order insensitivity to \(\eta\), and those on \(D_Q\) make it a \(p\)-dimensional acceptance region of asymptotic level at least \(1-\alpha\).
\end{definition}

The linear class is the target analog of the cylindrical class of Definition~\ref{def:MH-cylindrical-class}, with one difference: a linear procedure may use the uninformative part of the release, whereas a cylindrical procedure ignores it.
To see this, write \(A=\Aeff+D_A\).
Since \(A\) and \(\Aeff\) both satisfy \eqref{eq:sec3-A-constraints}, \(D_A^\top J_\ast=0\), so \(D_A^\top\) removes the informative part of \(B_n\); and \(\Aeff^\top B_n=X_n\) by Lemma~\ref{lem:app-FWL}.
Hence
\[
A^\top B_n=X_n+D_A^\top W(B_n),
\]
where \(W(B_n)=(I_k-P_\ast)B_n\) is the uninformative part of the release (Lemma~\ref{lem:app-class-inclusion-target}).
The acceptance set $A^\top B_n-D_Q$ is therefore the set $X_n-D_Q$, shifted by the linear function $D_A^\top W(B_n)$ of the uninformative part.
This shift only adds variance, since \(A^\top\Sigma_\ast A=\Ieff^{-1}+D_A^\top\Sigma_\ast D_A\) (Lemma~\ref{lem:app-GM}), which is why the choice \(A=\Aeff\) is optimal in Theorem~\ref{thm:PW-optimal-lin} below.
When \(k=m\), the constraints determine \(A\) uniquely, so \(A=\Aeff\), \(W\equiv0\), and the two classes coincide in this respect.

The next theorem says that, within this class, the Penalized Wald set has the smallest first-order volume, for every elliptical limit.

\begin{theorem}[Target minimum volume over the linear class]
\label{thm:PW-optimal-lin}
Suppose the assumptions of Lemma~\ref{thm:PW-target-Hausdorff} hold.
For every \(Q\in\mathcal T_{\mathrm{lin}}\), \(n^{p/2}\Leb_p(\CI^Q_{\beta,n})\pto\Leb_p(D_Q)\), and
\begin{equation}
\label{eq:sec3-PW-optimal-volume-lin}
\Leb_p(D_Q)\ge\omega_pc_{p,\alpha}^{p/2}\det(\Ieff)^{-1/2},
\end{equation}
with equality if and only if \(A=\Aeff\) and \(D_Q\) equals the ellipsoid \(\{u\in\R^p:u^\top\Ieff u\le c_{p,\alpha}\}\) up to a \(\Leb_p\)-null set.
The Penalized Wald procedure belongs to \(\mathcal T_{\mathrm{lin}}\) and attains the lower bound, for every elliptical generator and every \(k\ge m\).
\end{theorem}

The proof, in Supplement~\ref{app:PW-optimality-lin}, has two steps.
For a fixed coordinate, the smallest acceptance region is the ellipsoid of highest density of \(A^\top B\) (Lemma~\ref{lem:app-HDR}).
Among coordinates, the covariance \(A^\top\Sigma_\ast A\) is smallest at \(\Aeff\) in the Loewner order, that is, \(A^\top\Sigma_\ast A-\Aeff^\top\Sigma_\ast\Aeff\) is positive semidefinite for every admissible \(A\) (Lemma~\ref{thm:target-GM}), and hence so is its determinant (Lemma~\ref{lem:app-det}).

\subsection{Optimality among equivariant target procedures}
\label{subsec:target-eq}

The second target class contains the procedures whose target sets move with the target and do not move with the nuisance parameter.
In the limit experiment, moving the parameter by \(a=(a_\beta,a_\eta)\) shifts the observation by \(J_\ast a\), and a target procedure is equivariant if its set then moves by the target part \(a_\beta\) of \(a\); in particular, moving only the nuisance parameter leaves the set unchanged.

\begin{definition}[Equivariant target class]
\label{def:equivariant-target}
Let \(\mathcal T_{\mathrm{eq}}^\beta\) be the class of comparison statistics \(Q\) for which there is a map \(C_\beta\) from \(\R^k\) to subsets of \(\R^p\), whose graph \(\{(z,b):b\in C_\beta(z)\}\) is a Borel subset of \(\R^{k+p}\), with the following properties: the scaled target sets \(\sqrt n\{\CI_{\beta,n}^{Q}-\beta^\ast\}\) approach \(C_\beta(B_n)\) from inside and outside, in the sense of Section~\ref{subsec:goals} (Definition~\ref{def:sandwich}); \(n^{p/2}\Leb_p(\CI_{\beta,n}^{Q})\) converges in distribution to \(\Leb_p\{C_\beta(B)\}\); and \(C_\beta\) is equivariant in the limit experiment \eqref{eq:limit-experiment},
\begin{equation}
\label{eq:sec3-target-equivariance}
C_\beta(z+J_\ast a)=C_\beta(z)+a_\beta
\qquad\text{for every }z\in\R^k\text{ and }a=(a_\beta,a_\eta)\in\R^m ,
\end{equation}
with coverage at least \(1-\alpha\) in that experiment.
\end{definition}

Every equivariant target procedure is the efficient coordinate \(\Aeff^\top z\) plus a set that depends only on the uninformative part of the observation (Lemma~\ref{lem:app-equivariant-representation}).
Its coverage is therefore the same for every value of the nuisance parameter, and the linear class of Section~\ref{subsec:target-lin} is contained in it (Lemma~\ref{lem:app-class-inclusion-target}).
The next theorem says that when \(k=m\), or when the limit is normal, no equivariant target procedure has a smaller expected volume than the Penalized Wald ellipsoid.

\begin{theorem}[Target minimum volume among equivariant procedures]
\label{thm:PW-optimal}
Suppose the assumptions of Lemma~\ref{thm:PW-target-Hausdorff} hold and suppose either that \(k=m\), with \(g\) arbitrary, or that \(g\) is Gaussian.
In the limit experiment, every equivariant target procedure \(C_\beta\) with Borel graph, as in Definition~\ref{def:equivariant-target}, and with coverage at least \(1-\alpha\) satisfies
\begin{equation}
\label{eq:sec3-PW-optimal-volume}
\Exp_h\bigl[\Leb_p\{C_\beta(Z)\}\bigr]\ge\omega_pc_{p,\alpha}^{p/2}\det(\Ieff)^{-1/2},
\end{equation}
with equality only if, for every \(h\), \(C_\beta(Z)\) agrees with \(\Aeff^\top Z+\{x:x^\top\Ieff x\le c_{p,\alpha}\}\) up to a \(\Leb_p\)-null set \(P_h\)-almost surely.
Consequently, for every \(Q\in\mathcal T_{\mathrm{eq}}^\beta\),
\[
\liminf_n\Exp\{n^{p/2}\Leb_p(\CI_{\beta,n}^{Q})\}
\ge\omega_pc_{p,\alpha}^{p/2}\det(\Ieff)^{-1/2}.
\]
The Penalized Wald procedure belongs to \(\mathcal T_{\mathrm{eq}}^\beta\), its limiting procedure attains \eqref{eq:sec3-PW-optimal-volume}, and its scaled volume converges in probability to the lower bound.
\end{theorem}

The proof, in Supplement~\ref{app:PW-optimality-eq}, uses a conditional form of the Neyman--Pearson lemma (Lemma~\ref{lem:app-conditional-NP}).
For a given coverage, expected volume is smallest for the region where the conditional density of the efficient coordinate, given the uninformative part, exceeds a common level, and under either hypothesis this density does not depend on the uninformative part.
When \(k>m\), a rule whose radius depends on the uninformative part has strictly smaller expected volume exactly when the conditional density on the boundary of the constant-radius target ellipsoid is not almost surely a positive constant (Theorem~\ref{thm:PW-dominated}).
The conditions \(k=m\) or \(g\) Gaussian are therefore sufficient conditions for Theorem~\ref{thm:PW-optimal}, but they are not necessary: by Theorem~\ref{thm:PW-dominated}, the constant-radius set remains optimal under some non-Gaussian limits with \(k>m\).
Theorem~\ref{thm:PW-optimal} bounds the limit inferior of the expected volumes; Supplement~\ref{app:expected-volume} gives conditions under which the Penalized Wald set attains this bound in expected volume, and not only in probability.

\begin{remark}[Verifying the assumptions]
\label{rem:verify-assumptions}
When \(k=m\), Theorem~\ref{thm:app-primitive} derives the technical conditions of Supplement~\ref{app:technical-conditions} and Assumptions~\ref{ass:local-elliptical}, \ref{ass:local-linearization} and~\ref{ass:cloud-approximation} from the five conditions of Assumption~\ref{ass:simulator}, together with the simulation-size and tuning conditions of Assumption~\ref{ass:tuning}.
The simulator conditions concern Lipschitz dependence on the parameter under common seeds, moments, a local central limit theorem, a smooth binding function, and identifiability.
Proposition~\ref{prop:app-primitive-ls} verifies this model side in the location--scale design of Section~\ref{sec:sim-exp1}.
\end{remark}

\section{Simulation Studies}
\label{sec:simulations}

This section compares the Penalized Wald statistic with Mahalanobis depth and with PB--ADI in three differential privacy examples.
In theory, every \textsc{SimBaRepro} procedure has finite-sample validity (Section~\ref{subsec:repro}).
An implementation inherits this validity when the set it returns contains the exact confidence set \(\Gamma_\alpha\); this can fail when a numerical search stops at a suboptimal value and misses candidates that the exact rule accepts.

The comparators are the main alternatives in the literature.

Mahalanobis depth is the default statistic proposed in \citet{awan2024simulation}; when \(k=m\), as in all three designs, it is equivalent to the projected Mahalanobis statistic, whose joint regions have the smallest first-order volume within the classes of Section~\ref{subsec:goals} (Section~\ref{sec:joint}).
PB--ADI is the debiased parametric bootstrap of \citet{wang2025optimal}.
Its adaptive indirect estimator has the smallest asymptotic covariance among smooth consistent estimators based on the release, so under a normal limit its scalar intervals have the same first-order width as the Penalized Wald intervals (Corollary~\ref{cor:PW-benchmark}); its coverage, however, holds only in large samples.

At every evaluated candidate the repro procedures use the pointwise rank rule \eqref{eq:acceptance-Q}; Penalized Wald uses \(\lambda_n=1/\log n\).
With \(N\) replications, the Monte Carlo standard error of an estimated coverage \(\widehat p\) is \(\{p(1-p)/N\}^{1/2}\); for \(p=0.95\) and \(N=1000\) it is \((0.95\times0.05/1000)^{1/2}\approx0.0069\).
Supplement~\ref{app:implementation} documents the mechanisms, the numerical searches and the treatment of failed searches.

\subsection{Private location--scale model}
\label{sec:sim-exp1}

The first design is the private location--scale model of \citet{awan2024simulation}.
The data are \(X_i\overset{\mathrm{iid}}{\sim}N(\mu^\ast,\sigma^{\ast2})\) with \((\mu^\ast,\sigma^\ast)=(1,1)\) and \(n=100\), clamped to \([0,3]\), and the release is the private mean and the private sample variance of the clamped data, each with Gaussian noise at \(\epsilon=1\), so the pair is \(\sqrt2\)-GDP.
We use \(R=200\), \(R_{\mathrm{aux}}=400\), \(\alpha=0.05\) and \(1000\) replications, and treat \(\mu\) and \(\sigma\) in turn as the target; see Supplement~\ref{app:impl-exp1} for additional details.

\begin{table}[!htbp]
\centering
\caption{Experiment 1, clamped location--scale model: coverage and mean width of nominal \(95\%\) intervals, mean joint-region area, and reduction of the targeted width relative to Mahalanobis depth, over \(1000\) replications at \(n=100\), with Monte Carlo standard errors in parentheses. Repro joint coverage evaluates the statistic at the true parameter, and all methods have nominal coverage \(0.95\). The two Penalized Wald rows use different target-specific statistics, and their off-target entries describe the projections of their regions.}
\label{tab:exp1-main}
\footnotesize
\begingroup
\setlength{\tabcolsep}{2.5pt}
\begin{tabular}{llccccc}
\toprule
& & \multicolumn{2}{c}{Marginal} & & & \\
\cmidrule(lr){3-4}
Method & & $\mu$ & $\sigma$ & Joint & Area & Reduction \\
\midrule
\multirow{2}{*}{Mahalanobis} & Coverage & 0.991\,(0.003) & 0.985\,(0.004) & 0.963\,(0.006) & & \\
 & Width & 0.600\,(0.003) & 0.758\,(0.004) & & 0.341\,(0.004) &  \\[2pt]
\multirow{2}{*}{Penalized Wald ($\mu$)} & Coverage & 0.966\,(0.006) & 1.000\,(0.000) & 0.956\,(0.006) & & \\
 & Width & 0.504\,(0.003) & 1.730\,(0.009) & & 0.657\,(0.007) & $15.9\,\%$ \\[2pt]
\multirow{2}{*}{Penalized Wald ($\sigma$)} & Coverage & 1.000\,(0.000) & 0.964\,(0.006) & 0.956\,(0.006) & & \\
 & Width & 1.076\,(0.005) & 0.614\,(0.003) & & 0.503\,(0.005) & $19.0\,\%$ \\[2pt]
\multirow{2}{*}{PB--ADI} & Coverage & 0.959\,(0.006) & 0.960\,(0.006) & 0.967\,(0.006) & & \\
 & Width & 0.463\,(0.003) & 0.576\,(0.003) & & 0.338\,(0.004) &  \\
\bottomrule
\end{tabular}
\endgroup
\end{table}

Table~\ref{tab:exp1-main} follows the first-order predictions of Sections~\ref{sec:joint} and~\ref{sec:nuisance}: to first order, Mahalanobis depth has marginal coverage \(0.986\) for each coordinate, the Penalized Wald intervals have coverage \(0.95\), and the Penalized Wald interval is shorter than the Mahalanobis interval by \(19.9\%\) (Corollary~\ref{cor:PW-exact} and Theorem~\ref{thm:projection-cost}).
Mahalanobis depth over-covers by about the amount Corollary~\ref{cor:PW-exact} predicts for projecting a two-dimensional region onto one coordinate, and its coverages agree with those published by \citet{awan2024simulation}.
The Penalized Wald intervals are shorter for both targets, by \(16\%\) for \(\mu\) and \(19\%\) for \(\sigma\), against the first-order reduction of \(19.9\%\), and their coverage is close to the nominal level.
Each Penalized Wald region has a large joint area because it is calibrated to one coordinate; for a scalar target the relevant criterion is the interval width, not the area (Section~\ref{subsec:goals}).
PB--ADI, implemented as in \citet{wang2025optimal}, is slightly shorter still but valid only in large samples.
Under a normal limit the two procedures have the same first-order width (Corollary~\ref{cor:PW-benchmark}), so the first-order theory predicts that the gap closes as \(n\) grows.
At \(n=100\) the gap is consistent with the size of the penalty: averaged over the augmented sample, the penalty term \(\lambda_nQ^{\mathrm{MH}}_{n,\theta}\) contributes about \(30\%\) of the Penalized Wald discrepancy (Corollary~\ref{cor:app-penalty-share}), so the Penalized Wald ranking still depends partly on the nuisance coordinate, which can widen its intervals.
This contribution decreases as \(n\) grows, but only logarithmically, because \(\lambda_n=1/\log n\): in this design it would still be about \(22\%\) at \(n=1000\) (Table~\ref{tab:app-penalty-share}).
In the joint-target study of Section~\ref{sec:sim-exp2}, where the share falls from \(35\%\) at \(n=100\) to \(27\%\) at \(n=1000\), the ratio of the Penalized Wald area to the PB--ADI area falls from \(1.31\) to \(1.08\).

\subsection{Private linear regression}
\label{sec:sim-exp2}

\begin{figure}[!t]
\centering
\includegraphics[width=1\linewidth]{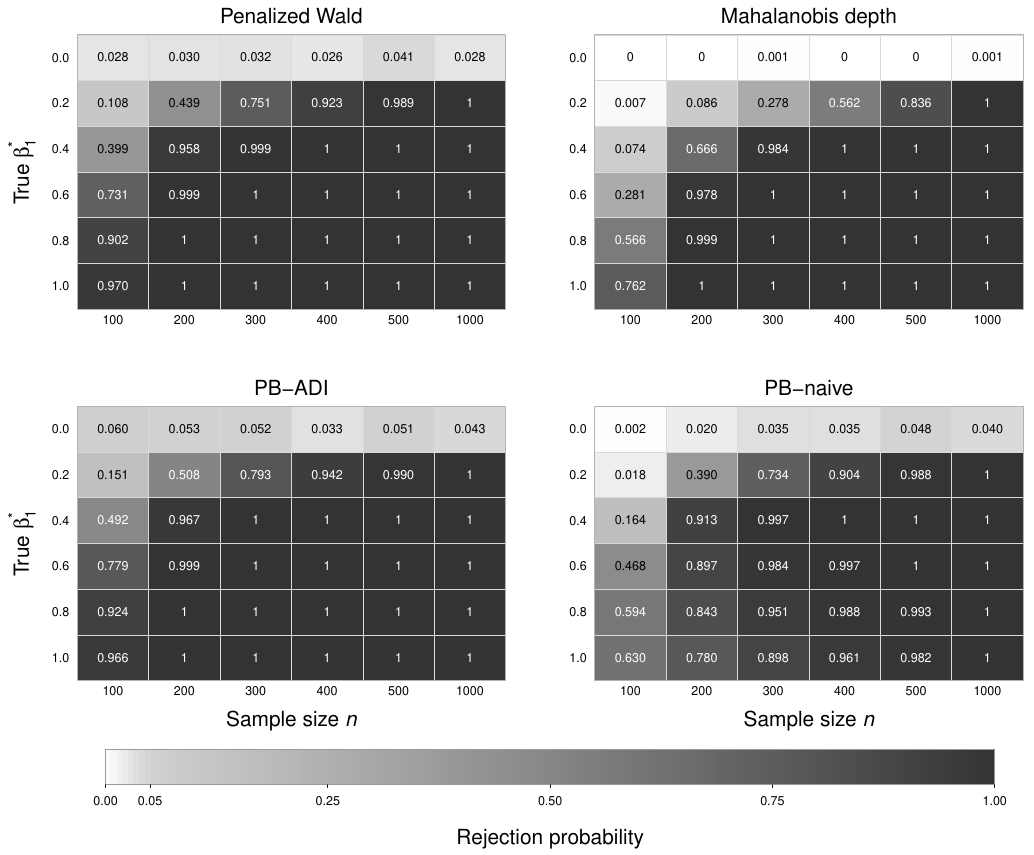}
\caption{Experiment 2. Rejection probability of \(H_0:\beta_1=0\) at nominal level \(0.05\), over \(1000\) replications per cell; rows are true slopes, columns are sample sizes, and the top row of each panel is the empirical size. The gray scale breaks at \(0.05\); the finite-\(R\) size bound \(0.04975\) applies to the rank procedures only. Mahalanobis depth is the procedure of \citet[Fig.~5]{awan2024simulation}; PB-naive is the parametric bootstrap test of \citet{alabi2022hypothesis}, which uses a plug-in estimator; PB--ADI combines adaptive indirect estimation with the studentized approximate-pivot statistic and unrestricted fitted-model calibration of \citet{wang2025optimal}. Comparator values are the archived results of \citet[Fig.~5]{wang2025optimal} (commit \texttt{232ec0b}); unresolved Penalized Wald tests were counted as non-rejections to err toward conservativeness.}
\label{fig:exp2-comparison}
\end{figure}

Testing the slope of a regression from privatized sufficient statistics is a benchmark problem, introduced by \citet{alabi2022hypothesis} and used by \citet{awan2024simulation} and \citet{wang2025optimal}.
Let \(X_i=\mu^\ast+\tau^\ast U_{xi}\) and \(Y_i=\beta_0^\ast+\beta_1^\ast X_i+\sigma^\ast U_{yi}\) with independent standard normal \(U_{xi},U_{yi}\).
The target is the slope \(\beta_1\), and \((\beta_0,\mu,\tau,\sigma)\) is the nuisance parameter, so \(m=5\).
Given a clamping bound \(\Delta>0\), the release consists of five noisy empirical moments,
\begin{equation}
\label{eq:sec4-exp2-release}
\begin{aligned}
S_n={}&\Bigl(\overline{[X]},\ \overline{[Y]},\ \overline{[X]^2},\ \overline{[Y]^2},\ \overline{[XY]}\Bigr)\\
&+\frac{1}{n\epsilon_{\mathrm{coord}}}\bigl(2\Delta,\,2\Delta,\,\Delta^2,\,\Delta^2,\,2\Delta^2\bigr)\odot Z,
\qquad
Z\sim N_5(0,I_5),
\end{aligned}
\end{equation}
where a bar denotes a sample mean, \(\odot\) is coordinatewise multiplication, and the brackets denote clamping with the operator of Section~\ref{sec:background}: \([X]=[X]_{-\Delta}^{\Delta}\) and \([Y]=[Y]_{-\Delta}^{\Delta}\) are the data clamped to \([-\Delta,\Delta]\), applied before averaging and squaring, and \([XY]=[XY]_{-\Delta^2}^{\Delta^2}\) is the product of the unclamped variables clamped to \([-\Delta^2,\Delta^2]\).
The noise scale is \(\epsilon_{\mathrm{coord}}=1/\sqrt5\), so the release is \(1\)-GDP.
Following \citet{awan2024simulation}, we set \(\mu^\ast=0.5\), \(\tau^\ast=1\), \(\sigma^\ast=0.5\), \(\beta_0^\ast=-0.5\) and \(\Delta=2\), and test \(H_0:\beta_1=0\) for six true slopes and six sample sizes, with \(R=200\), \(R_{\mathrm{aux}}=400\) and \(1000\) replications per cell; see Supplement~\ref{app:impl-exp2} for additional details.
Under the null hypothesis the slope is fixed at zero, but the statistic is evaluated at candidates \((0,\eta)\) in the full five-dimensional parameter space, so \(k=m=5\) in this design and Mahalanobis depth coincides with the projected Mahalanobis statistic (Remark~\ref{rem:MH-just-identified}).

Figure~\ref{fig:exp2-comparison} shows four patterns.
First, the naive bootstrap of \citet{alabi2022hypothesis} is erratic: at intermediate sample sizes its power is not monotone in the slope.
Second, Mahalanobis depth is valid but very conservative, with null rejection rates close to zero, as Corollary~\ref{cor:power-comparison} predicts for projecting a five-dimensional region onto one coordinate.
Third, PB--ADI generally has the highest power, but its validity is only asymptotic.
Finally, the Penalized Wald test keeps the finite-sample guarantee, with null rejection rates below the bound at every sample size, and is much more powerful than Mahalanobis depth, especially at small sample sizes; its power approaches that of PB--ADI as the slope or the sample size increases.

With the same privacy example, we also consider a two-dimensional target, the pair \((\beta_1,\beta_0)\), with \((\mu,\tau,\sigma)\) as nuisance.
We fix \(\beta_1^\ast=1\) and now construct confidence regions for \((\beta_1,\beta_0)\), rather than tests, comparing three nominal \(95\%\) confidence regions at four sample sizes: the projection of the five-dimensional Mahalanobis region, the two-dimensional Penalized Wald region, and the PB--ADI ellipse.

\begin{table}[!t]
\caption{Joint inference on \((\beta_1,\beta_0)\) in private linear regression: coverage and mean area of nominal \(95\%\) regions over \(1000\) attempted replications per cell, with \(R=200\) and \(R_{\mathrm{aux}}=400\). MH is the projection of the five-dimensional Mahalanobis region, PW the two-dimensional Penalized Wald region, and PB--ADI the bootstrap-calibrated ellipse. The theory row gives first-order limits under a Gaussian local limit; the bound \(0.95025\) applies to the exact rank rules. Summaries retain replications with finite coverage and area; retained counts are not reported in the table. Supplement~\ref{app:impl-exp2} gives the implementation.}
\label{tab:exp2-joint}
\centering
\small
\begin{tabular}{@{}l@{\hspace{1.5em}}ccc@{\hspace{2em}}ccc@{}}
\toprule
& \multicolumn{3}{c}{Joint coverage} & \multicolumn{3}{c}{Mean area} \\
\cmidrule(lr){2-4}\cmidrule(lr){5-7}
\(n\) & MH & PW & PB--ADI & MH & PW & PB--ADI \\
\midrule
100  & 0.994 & 0.966 & 0.971 & 0.9612  & 0.8588  & 0.6539  \\
200  & 0.991 & 0.956 & 0.956 & 0.3025  & 0.2241  & 0.1851  \\
500  & 0.997 & 0.967 & 0.934 & 0.06651 & 0.04420 & 0.04044 \\
1000 & 0.987 & 0.953 & 0.938 & 0.02228 & 0.01476 & 0.01370 \\
\midrule
Limit in Theory & \(\to0.996\) & \(\to0.950\) & \(\to0.950\)
      & \multicolumn{3}{c}{MH/PW \(\to1.848\);\quad PW/PB--ADI \(\to1\)} \\
\bottomrule
\end{tabular}
\end{table}

Table~\ref{tab:exp2-joint} shows the same ordering for the joint target.
The reported Penalized Wald coverage estimates exceed the finite-\(R\) bound at every sample size, and its mean area is much smaller than that of the projected Mahalanobis region, whose empirical coverage is conservative.
Its area approaches that of the PB--ADI ellipse as \(n\) grows, while PB--ADI falls below the nominal coverage at the two largest sample sizes.
The ratio of the Mahalanobis area to the Penalized Wald area increases with \(n\) toward its first-order limit but is still below it at \(n=1000\) (Supplement~\ref{app:add-joint}).
Supplements~\ref{app:add-clamping} and~\ref{app:add-sigma} vary the clamping bound and target \(\sigma\), respectively.

\subsection{Private logistic regression via objective perturbation}
\label{sec:sim-exp3}

\begin{figure}[!t]
\centering
\includegraphics[width=0.98\linewidth]{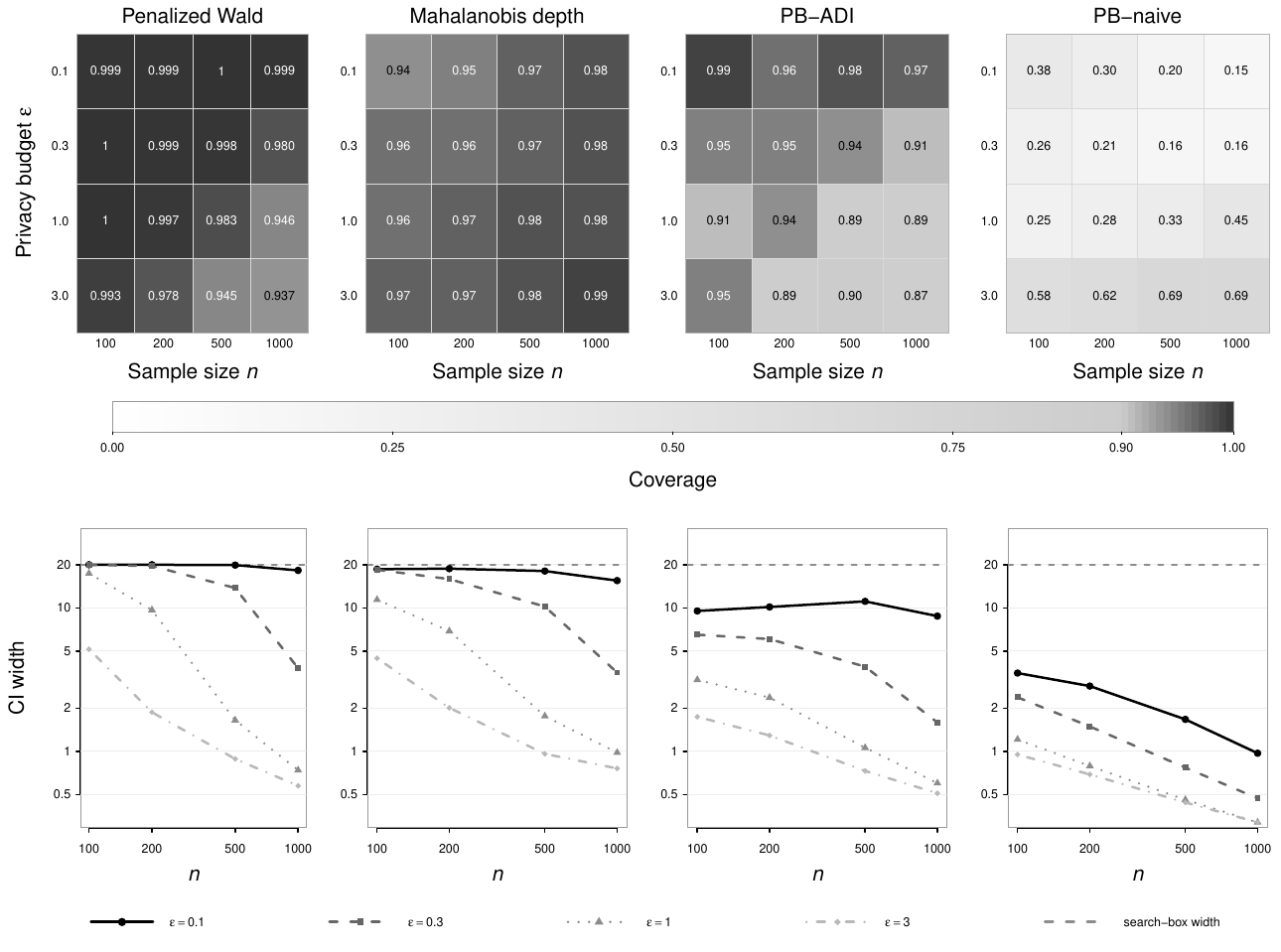}
\caption{Experiment 3. Coverage of nominal \(90\%\) intervals for \(\beta_1\) (first row) and mean width on a logarithmic scale (second row), over \(1000\) attempted replications per cell; rows are pure-DP budgets \(\epsilon\) and columns are sample sizes. The gray scale breaks at \(0.90\); the finite-\(R\) bound \(0.90050\) concerns the exact rank rules. The dashed line marks the full width \(20\) of the search range, near which widths are not informative. Comparator values are archived summaries of \citet[Fig.~6]{wang2025optimal} (commit \texttt{232ec0b}). Penalized Wald coverage is computed over the resolved intervals; Table~\ref{tab:app-exp3-status} reports the status of every replication.}
\label{fig:exp3-comparison}
\end{figure}

The third design is a private logistic regression in which the privacy mechanism perturbs the estimating equation rather than the data, via the objective perturbation mechanism.
Let \(Z_i\sim\operatorname{Beta}(a^\ast,b^\ast)\), \(X_i=2Z_i-1\) and \(Y_i\mid X_i\sim\operatorname{Bern}\{\operatorname{expit}(\beta_0^\ast+\beta_1^\ast X_i)\}\), with target \(\beta_1\) and nuisance \((\beta_0,\log a,\log b)\), so \(m=4\).
The release combines objective-perturbed logistic coefficients \citep{awan2021structure} with private first and second moments of \(Z\), with privacy budgets \(0.9\epsilon\) and \(0.1\epsilon\), so it is \(\epsilon\)-DP; Supplement~\ref{app:impl-exp3} gives the mechanism and shows that the local limit is Gaussian.
We set \(a^\ast=b^\ast=1\), \(\beta_0^\ast=0.5\) and \(\beta_1^\ast=2\), and vary \(n\in\{100,200,500,1000\}\) and \(\epsilon\in\{0.1,0.3,1,3\}\), with \(R=200\), \(R_{\mathrm{aux}}=100\), \(\alpha=0.10\) and \(1000\) replications per cell.

Figure~\ref{fig:exp3-comparison} compares the Penalized Wald intervals with the Mahalanobis-depth intervals computed with the publicly released code of \citet{wang2025optimal}, whose archived results we report.
When \(\epsilon\) or \(n\) is small, the Penalized Wald intervals are wider than the Mahalanobis-depth intervals; for \(\epsilon\ge1\) and \(n\ge500\) they are shorter, and the gain grows with \(n\), in line with the asymptotic theory of Section~\ref{sec:nuisance}.
At these sample sizes the gain is still below the first-order prediction of \(41\%\); Supplement~\ref{app:further-sims} discusses possible reasons.

Supplement~\ref{app:additional} includes additional simulation results, which vary the penalty weight \(\lambda_n\) (Supplement~\ref{app:add-lambda}), the Monte Carlo sizes \(R\) and \(R_{\mathrm{aux}}\) (Supplement~\ref{app:add-clouds}) and the clamping bound (Supplement~\ref{app:add-clamping}), target the scale \(\sigma\) and the pair \((\beta_1,\beta_0)\) in the linear regression (Supplements~\ref{app:add-sigma} and~\ref{app:add-joint}), and study the behavior near the clamping boundary (Supplement~\ref{app:add-boundary}).

\section{Discussion}
\label{sec:discussion}

In this paper, we derived test statistics that, within the \textsc{SimBaRepro} framework, preserve finite-sample validity while achieving asymptotic optimality.
First, for joint inference on the whole parameter, the projected Mahalanobis statistic, which is equivalent to Mahalanobis depth when \(k=m\), gives the smallest first-order volume within the cylindrical class, and the smallest expected volume among equivariant procedures when \(k=m\) or the limit is normal (Section~\ref{sec:joint}).
Second, for a target in the presence of nuisance parameters, the Penalized Wald statistic is optimal in the corresponding classes (Section~\ref{sec:nuisance}); it has asymptotically exact coverage and, for a scalar target under a normal limit, attains the width of the efficient debiased parametric bootstrap.
Third, both statistics keep the finite-sample validity of \textsc{SimBaRepro}, because the rank construction is valid for any permutation-invariant comparison statistic.
In the simulations, the implemented Penalized Wald procedure generally gives shorter intervals and more powerful tests than Mahalanobis depth, while PB--ADI is often more efficient but its validity is only asymptotic.

The first limitation concerns efficiency in moderate samples.
The gains in the simulations are smaller than the first-order predictions, most visibly in the logistic regression experiment, and part of the shortfall comes from the penalty, which at \(n=100\) accounts for between \(0.30\) and \(0.52\) of the average discrepancy in our designs.
A data-driven choice of \(\lambda_n\), or a penalty that acts only on the nuisance directions, could reduce this loss while keeping the localization of Theorem~\ref{thm:PW-localization}, and higher-order expansions of the statistic could guide that choice.

The second limitation is computational.
A numerical search proves that a target value is accepted when it finds an accepted nuisance value, but failing to find one does not prove rejection, so a search that stops at a suboptimal value can miss accepted candidates and lose the finite-sample guarantee of the exact procedure.
Methods that prove rejection over a whole nuisance region would make target inference more reliable; one route is a branch-and-bound search over the nuisance space that uses Lipschitz bounds on the statistic under common seeds.

The third limitation concerns behavior near a clamping boundary, where our implementation of Penalized Wald procedure can lose coverage while Mahalanobis depth is more stable (Supplement~\ref{app:add-boundary}).
Determining whether this loss comes from the estimated direction or from the numerical search, and designing a boundary-robust version, for example one that falls back to Mahalanobis depth when the estimated direction is unstable, is left for future work.

The fourth limitation is theoretical: the efficiency theory assumes a local elliptical limit, and it does not cover non-elliptical limits, weak identification, or global localization when \(k>m\) (Remark~\ref{rem:app-no-global}).
Extending the optimality results to non-elliptical limits would require acceptance shapes other than ellipsoids, such as highest-density regions of the limit law; weak identification would require a local theory in which \(J_\ast\) is nearly singular; and global localization when \(k>m\) would require identification conditions on the whole binding function rather than only on its local linearization.

\begin{funding}
This work was supported in part by NSF grant number SES-2610910.
\end{funding}

\section*{Data and Code Availability}

The numerical experiments are simulation-based and use no external empirical datasets.
The Mahalanobis and PB--ADI results of Section~\ref{sec:sim-exp1} and Supplement~\ref{app:add-boundary}, the joint-target study of Section~\ref{sec:sim-exp2}, and all Penalized Wald results were computed with our own implementation.
The scalar-slope comparator values in Section~\ref{sec:sim-exp2} and the comparator values in Section~\ref{sec:sim-exp3} are the archived results of the public implementation of \citet{wang2025optimal}, \url{https://github.com/JordanAwan/debiased_dp_parametric_bootstrap}, at commit \texttt{232ec0b}, and the parametric-bootstrap values in Supplement~\ref{app:add-clamping} are the values published by \citet{awan2024simulation} for the test of \citet{alabi2022hypothesis}; Supplement~\ref{app:reproducibility} lists the files.
The code generating all results and figures is available at \url{https://github.com/BehroozMoosavi/weighted_repro}; the results reported here correspond to release \texttt{v1.0} (commit \texttt{35ebbebd}) of that repository.

\begin{acks}[Use of AI tools]
The authors used Claude (Anthropic) Opus 5, a large language model, as an assistant under their direction.
It was used to find grammatical and stylistic errors; to assist with literature searches and suggest relevant papers, each of which the authors read and verified before citing it; and to check the consistency of notation throughout this paper and its supplement.
It was also used to set up the public GitHub repository, to edit the code, and to write the README files, so that readers can easily follow the computational parts of the paper.
All output was reviewed and checked by the authors, who take full responsibility for the content of the paper, including its results, proofs, code and references.
\end{acks}
\bibliographystyle{imsart-nameyear}
\bibliography{references}

@article{awan2024simulation,
  author  = {Awan, Jordan and Wang, Zhanyu},
  title   = {Simulation-Based, Finite-Sample Inference for Privatized Data},
  journal = {Journal of the American Statistical Association},
  volume  = {120},
  number  = {551},
  pages   = {1669--1682},
  year    = {2025},
  doi     = {10.1080/01621459.2024.2427436}
}

@article{xie2022repro,
  author  = {Xie, Min-ge and Wang, Peng},
  title   = {Repro Samples Method for Finite- and Large-Sample Inferences},
  journal = {arXiv preprint arXiv:2206.06421},
  year    = {2022},
  doi     = {10.48550/arXiv.2206.06421}
}

@article{wang2025optimal,
  title   = {Optimal Debiased Inference on Privatized Data via Indirect
             Estimation and Parametric Bootstrap},
  author  = {Wang, Zhanyu and Chang, Arin and Awan, Jordan},
  journal = {arXiv preprint arXiv:2507.10746},
  year    = {2025},
  doi     = {10.48550/arXiv.2507.10746}
}

@inproceedings{dwork2006calibrating,
  author    = {Dwork, Cynthia and McSherry, Frank and Nissim, Kobbi and
               Smith, Adam},
  title     = {Calibrating Noise to Sensitivity in Private Data Analysis},
  booktitle = {Theory of Cryptography},
  series    = {Lecture Notes in Computer Science},
  volume    = {3876},
  pages     = {265--284},
  publisher = {Springer},
  address   = {Berlin, Heidelberg},
  year      = {2006},
  doi       = {10.1007/11681878_14}
}

@article{dwork2014algorithmic,
  author  = {Dwork, Cynthia and Roth, Aaron},
  title   = {The Algorithmic Foundations of Differential Privacy},
  journal = {Foundations and Trends in Theoretical Computer Science},
  volume  = {9},
  number  = {3--4},
  pages   = {211--407},
  year    = {2014},
  doi     = {10.1561/0400000042}
}

@article{dong2022gaussian,
  author  = {Dong, Jinshuo and Roth, Aaron and Su, Weijie J.},
  title   = {{G}aussian Differential Privacy},
  journal = {Journal of the Royal Statistical Society: Series B
             (Statistical Methodology)},
  volume  = {84},
  number  = {1},
  pages   = {3--37},
  year    = {2022},
  doi     = {10.1111/rssb.12454}
}

@inproceedings{williams2010probabilistic,
  author    = {Williams, Oliver and McSherry, Frank},
  title     = {Probabilistic Inference and Differential Privacy},
  booktitle = {Advances in Neural Information Processing Systems},
  volume    = {23},
  pages     = {2451--2459},
  year      = {2010},
  url       = {https://papers.nips.cc/paper/3897-probabilistic-inference-and-differential-privacy}
}

@article{wang2018statistical,
  author  = {Wang, Yue and Kifer, Daniel and Lee, Jaewoo and Karwa, Vishesh},
  title   = {Statistical Approximating Distributions under Differential
             Privacy},
  journal = {Journal of Privacy and Confidentiality},
  volume  = {8},
  number  = {1},
  year    = {2018},
  doi     = {10.29012/jpc.666}
}

@article{gourieroux1993indirect,
  title   = {Indirect Inference},
  author  = {Gourieroux, Christian and Monfort, Alain and Renault, Eric},
  journal = {Journal of Applied Econometrics},
  volume  = {8},
  number  = {S1},
  pages   = {S85--S118},
  year    = {1993},
  doi     = {10.1002/jae.3950080507}
}

@article{genton2003robust,
  title   = {Robust Indirect Inference},
  author  = {Genton, Marc G. and Ronchetti, Elvezio},
  journal = {Journal of the American Statistical Association},
  volume  = {98},
  number  = {461},
  pages   = {67--76},
  year    = {2003},
  doi     = {10.1198/016214503388619102}
}

@article{heggland2004estimating,
  title   = {Estimating Functions in Indirect Inference},
  author  = {Heggland, Knut and Frigessi, Arnoldo},
  journal = {Journal of the Royal Statistical Society: Series B
             (Statistical Methodology)},
  volume  = {66},
  number  = {2},
  pages   = {447--462},
  year    = {2004},
  doi     = {10.1111/j.1369-7412.2003.05341.x}
}

@article{guerrier2018properties,
  title   = {On the Properties of Simulation-based Estimators in High
             Dimensions},
  author  = {Guerrier, St{\'e}phane and Karemera, Mucyo and Orso, Samuel
             and Victoria-Feser, Maria-Pia},
  journal = {arXiv preprint arXiv:1810.04443},
  year    = {2018},
  doi     = {10.48550/arXiv.1810.04443}
}

@article{guerrier2019simulation,
  title   = {Simulation-based Bias Correction Methods for Complex Models},
  author  = {Guerrier, St{\'e}phane and Dupuis-Lozeron, Elise and Ma, Yanyuan
             and Victoria-Feser, Maria-Pia},
  journal = {Journal of the American Statistical Association},
  volume  = {114},
  number  = {525},
  pages   = {146--157},
  year    = {2019},
  doi     = {10.1080/01621459.2017.1380031}
}

@article{guerrier2020asymptotically,
  title   = {Asymptotically Optimal Bias Reduction for Parametric Models},
  author  = {Guerrier, St{\'e}phane and Karemera, Mucyo and Orso, Samuel
             and Victoria-Feser, Maria-Pia},
  journal = {arXiv preprint arXiv:2002.08757},
  year    = {2020},
  doi     = {10.48550/arXiv.2002.08757}
}

@article{frazier2018asymptotic,
  title   = {Asymptotic Properties of Approximate {Bayesian} Computation},
  author  = {Frazier, David T. and Martin, Gael M. and Robert, Christian P.
             and Rousseau, Judith},
  journal = {Biometrika},
  volume  = {105},
  number  = {3},
  pages   = {593--607},
  year    = {2018},
  doi     = {10.1093/biomet/asy027}
}

@article{du2020differentially,
  title   = {Differentially Private Confidence Intervals},
  author  = {Du, Wenxin and Foot, Canyon and Moniot, Monica and Bray, Andrew
             and Groce, Adam},
  journal = {arXiv preprint arXiv:2001.02285},
  year    = {2020},
  doi     = {10.48550/arXiv.2001.02285}
}

@inproceedings{ferrando2022parametric,
  author    = {Ferrando, Cecilia and Wang, Shufan and Sheldon, Daniel},
  title     = {Parametric Bootstrap for Differentially Private Confidence
               Intervals},
  booktitle = {Proceedings of the 25th International Conference on
               Artificial Intelligence and Statistics},
  series    = {Proceedings of Machine Learning Research},
  volume    = {151},
  pages     = {1598--1618},
  publisher = {PMLR},
  year      = {2022},
  url       = {https://proceedings.mlr.press/v151/ferrando22a.html}
}

@inproceedings{karwa2018finite,
  title        = {Finite Sample Differentially Private Confidence Intervals},
  author       = {Karwa, Vishesh and Vadhan, Salil},
  booktitle    = {9th Innovations in Theoretical Computer Science
                  Conference (ITCS 2018)},
  organization = {Schloss Dagstuhl-Leibniz-Zentrum fuer Informatik},
  series       = {Leibniz International Proceedings in Informatics (LIPIcs)},
  volume       = {94},
  pages        = {44:1--44:9},
  year         = {2018},
  doi          = {10.4230/LIPIcs.ITCS.2018.44}
}

@inproceedings{awan2018differentially,
  title     = {Differentially Private Uniformly Most Powerful Tests for
               Binomial Data},
  author    = {Awan, Jordan and Slavkovi{\'c}, Aleksandra},
  booktitle = {Advances in Neural Information Processing Systems},
  volume    = {31},
  pages     = {4208--4218},
  year      = {2018},
  url       = {https://papers.neurips.cc/paper_files/paper/2018/hash/296472c9542ad4d4788d543508116cbc-Abstract.html}
}

@article{awan2020differentially,
  title   = {Differentially Private Inference for Binomial Data},
  author  = {Awan, Jordan and Slavkovi{\'c}, Aleksandra},
  journal = {Journal of Privacy and Confidentiality},
  volume  = {10},
  number  = {1},
  pages   = {1--40},
  year    = {2020},
  doi     = {10.29012/jpc.725}
}

@inproceedings{alabi2022hypothesis,
  title     = {Hypothesis Testing for Differentially Private Linear
               Regression},
  author    = {Alabi, Daniel and Vadhan, Salil},
  booktitle = {Advances in Neural Information Processing Systems},
  volume    = {35},
  pages     = {14196--14209},
  year      = {2022},
  url       = {https://proceedings.neurips.cc/paper_files/paper/2022/hash/5bc3356e0fa1753fff7e8d6628e71b22-Abstract.html}
}

@inproceedings{bernstein2018differentially,
  author    = {Bernstein, Garrett and Sheldon, Daniel R.},
  title     = {Differentially Private {Bayesian} Inference for Exponential
               Families},
  booktitle = {Advances in Neural Information Processing Systems},
  volume    = {31},
  pages     = {2919--2929},
  year      = {2018},
  url       = {https://papers.neurips.cc/paper_files/paper/2018/hash/08040837089cdf46631a10aca5258e16-Abstract.html}
}

@inproceedings{bernstein2019differentially,
  author    = {Bernstein, Garrett and Sheldon, Daniel R.},
  title     = {Differentially Private {Bayesian} Linear Regression},
  booktitle = {Advances in Neural Information Processing Systems},
  volume    = {32},
  year      = {2019},
  url       = {https://papers.neurips.cc/paper_files/paper/2019/hash/f90f2aca5c640289d0a29417bcb63a37-Abstract.html}
}

@inproceedings{ju2022data,
  author    = {Ju, Nianqiao and Awan, Jordan A. and Gong, Ruobin and
               Rao, Vinayak A.},
  title     = {Data Augmentation {MCMC} for {Bayesian} Inference from
               Privatized Data},
  booktitle = {Advances in Neural Information Processing Systems},
  volume    = {35},
  pages     = {12732--12743},
  year      = {2022},
  url       = {https://neurips.cc/virtual/2022/poster/54525}
}

@inproceedings{kulkarni2021differentially,
  title     = {Differentially Private {Bayesian} Inference for
               Generalized Linear Models},
  author    = {Kulkarni, Tejas and J{\"a}lk{\"o}, Joonas and Koskela,
               Antti and Kaski, Samuel and Honkela, Antti},
  booktitle = {Proceedings of the 38th International Conference on
               Machine Learning},
  series    = {Proceedings of Machine Learning Research},
  volume    = {139},
  pages     = {5838--5849},
  publisher = {PMLR},
  year      = {2021},
  url       = {https://proceedings.mlr.press/v139/kulkarni21a.html}
}

@article{chen2025particle,
  title   = {Particle Filter for {Bayesian} Inference on Privatized Data},
  author  = {Chen, Yu-Wei and Sanghi, Pranav and Awan, Jordan},
  journal = {Journal of Machine Learning Research},
  volume  = {27},
  number  = {170},
  pages   = {1--44},
  year    = {2026},
  url     = {https://jmlr.org/papers/v27/25-0955.html}
}

@article{wang2026finite,
  title   = {Finite- and Large-Sample Inference for Model and Coefficients
             in High-Dimensional Linear Regression with Repro Samples},
  author  = {Wang, Peng and Xie, Min-ge and Zhang, Linjun},
  journal = {The Annals of Statistics},
  volume  = {54},
  number  = {2},
  pages   = {834--860},
  year    = {2026}
}

@article{hou2024repro,
  title   = {Repro Samples Method for High-Dimensional Logistic Model},
  author  = {Hou, Xiaotian and Zhang, Linjun and Wang, Peng and Xie, Min-ge},
  journal = {arXiv preprint arXiv:2403.09984},
  year    = {2024},
  doi     = {10.48550/arXiv.2403.09984}
}

@article{hou2025modelfree,
  title   = {Model-Free Machine Learning and Inference in High-Dimensional
             Binary Classification via Repro Samples},
  author  = {Hou, Xiaotian and Wang, Peng and Xie, Min-ge and Zhang, Linjun},
  journal = {arXiv preprint arXiv:2510.01468},
  year    = {2025},
  doi     = {10.48550/arXiv.2510.01468}
}

@article{chen2024exact,
  title   = {Exact Inference for Common Odds Ratio in Meta-Analysis with
             Zero-Total-Event Studies},
  author  = {Chen, Xiaolin and Cheng, Jerry Q. and Tian, Lu and Xie, Min-ge},
  journal = {Statistics in Biosciences},
  year    = {2024},
  doi     = {10.1007/s12561-024-09443-8}
}

@book{vandervaart1998asymptotic,
  author    = {van der Vaart, A. W.},
  title     = {Asymptotic Statistics},
  series    = {Cambridge Series in Statistical and Probabilistic Mathematics},
  publisher = {Cambridge University Press},
  address   = {Cambridge},
  year      = {1998},
  doi       = {10.1017/CBO9780511802256}
}

@article{stein1962confidence,
  author  = {Stein, Charles},
  title   = {Confidence Sets for the Mean of a Multivariate Normal
             Distribution},
  journal = {Journal of the Royal Statistical Society, Series B},
  volume  = {24},
  number  = {2},
  pages   = {265--296},
  year    = {1962},
  doi     = {10.1111/j.2517-6161.1962.tb00458.x}
}

@article{joshi1967inadmissibility,
  author  = {Joshi, V. M.},
  title   = {Inadmissibility of the Usual Confidence Sets for the Mean of a
             Multivariate Normal Population},
  journal = {The Annals of Mathematical Statistics},
  volume  = {38},
  number  = {6},
  pages   = {1868--1875},
  year    = {1967},
  doi     = {10.1214/aoms/1177698619}
}

@article{hwang1982minimax,
  author  = {Hwang, Jiunn Tzon and Casella, George},
  title   = {Minimax Confidence Sets for the Mean of a Multivariate Normal
             Distribution},
  journal = {The Annals of Statistics},
  volume  = {10},
  number  = {3},
  pages   = {868--881},
  year    = {1982},
  doi     = {10.1214/aos/1176345877}
}

@article{kelker1970distribution,
  author  = {Kelker, Douglas},
  title   = {Distribution Theory of Spherical Distributions and a
             Location-Scale Parameter Generalization},
  journal = {Sankhy\=a: The Indian Journal of Statistics, Series A},
  volume  = {32},
  number  = {4},
  pages   = {419--430},
  year    = {1970}
}

@book{lehmann2005testing,
  author    = {Lehmann, Erich L. and Romano, Joseph P.},
  title     = {Testing Statistical Hypotheses},
  edition   = {4},
  series    = {Springer Texts in Statistics},
  publisher = {Springer},
  address   = {Cham},
  year      = {2022},
  doi       = {10.1007/978-3-030-70578-7}
}

@article{awan2021structure,
  author  = {Awan, Jordan and Slavkovi{\'c}, Aleksandra},
  title   = {Structure and Sensitivity in Differential Privacy:
             Comparing {K}-Norm Mechanisms},
  journal = {Journal of the American Statistical Association},
  volume  = {116},
  number  = {534},
  pages   = {935--954},
  year    = {2021},
  doi     = {10.1080/01621459.2020.1773831}
}

@article{massart1990tight,
  author  = {Massart, Pascal},
  title   = {The Tight Constant in the {D}voretzky--{K}iefer--{W}olfowitz
             Inequality},
  journal = {The Annals of Probability},
  volume  = {18},
  number  = {3},
  pages   = {1269--1283},
  year    = {1990},
  doi     = {10.1214/aop/1176990746}
}

@article{hoeffding1963probability,
  author  = {Hoeffding, Wassily},
  title   = {Probability Inequalities for Sums of Bounded Random Variables},
  journal = {Journal of the American Statistical Association},
  volume  = {58},
  number  = {301},
  pages   = {13--30},
  year    = {1963},
  doi     = {10.1080/01621459.1963.10500830}
}

@book{vandervaart1996weak,
  author    = {van der Vaart, Aad W. and Wellner, Jon A.},
  title     = {Weak Convergence and Empirical Processes: With Applications
               to Statistics},
  series    = {Springer Series in Statistics},
  publisher = {Springer},
  address   = {New York},
  year      = {1996},
  doi       = {10.1007/978-1-4757-2545-2}
}

@book{gut2013probability,
  author    = {Gut, Allan},
  title     = {Probability: A Graduate Course},
  edition   = {Second},
  series    = {Springer Texts in Statistics},
  publisher = {Springer},
  address   = {New York},
  year      = {2013},
  doi       = {10.1007/978-1-4614-4708-5}
}

@article{beran1997diagnosing,
  title   = {Diagnosing Bootstrap Success},
  author  = {Beran, Rudolf},
  journal = {Annals of the Institute of Statistical Mathematics},
  volume  = {49},
  number  = {1},
  pages   = {1--24},
  year    = {1997},
  doi     = {10.1023/A:1003114420352}
}

@manual{du2025simbarepro,
  author = {Du, Xinlong and Wang, Zhanyu and Awan, Jordan},
  title  = {{SimBaRepro}: Simulation-Based, Finite-Sample Inference via
            Repro Samples},
  year   = {2025},
  note   = {R package version 0.1.0},
  doi    = {10.32614/CRAN.package.SimBaRepro},
  url    = {https://CRAN.R-project.org/package=SimBaRepro}
}

@article{awan2023canonical,
  author  = {Awan, Jordan and Vadhan, Salil},
  title   = {Canonical Noise Distributions and Private Hypothesis Tests},
  journal = {The Annals of Statistics},
  volume  = {51},
  number  = {2},
  pages   = {547--572},
  year    = {2023},
  doi     = {10.1214/23-AOS2259}
}

@article{gong2022exact,
  author  = {Gong, Ruobin},
  title   = {Exact Inference with Approximate Computation for
             Differentially Private Data via Perturbations},
  journal = {Journal of Privacy and Confidentiality},
  volume  = {12},
  number  = {2},
  year    = {2022},
  doi     = {10.29012/jpc.797}
}

\newpage
\setcounter{section}{0}
\renewcommand{\thesection}{\Alph{section}}
\renewcommand{\theHsection}{supp.\Alph{section}}
\begin{center}
{\large\bfseries SUPPLEMENT TO ``FINITE-SAMPLE VALID AND ASYMPTOTICALLY EFFICIENT SIMULATION-BASED INFERENCE''}\\[6pt]
{\normalsize\scshape Behrooz Moosavi Ramezanzadeh and Jordan Awan}
\end{center}

\noindent This supplement is organized as follows.
Section~\ref{app:notation} lists the notation, and Section~\ref{app:repro} gives background on the simulation-based method of \citet{awan2024simulation}.
Section~\ref{app:consequences} derives the consequences of the theory for coverage, width, and power, and Section~\ref{app:additional-theory} states the technical conditions and proves the main results.
Section~\ref{app:primitive} derives these technical conditions from primitive assumptions on the simulator and the tuning parameters, Section~\ref{app:verification} verifies the model conditions in an example, and Section~\ref{app:extensions} presents extensions.
Finally, Sections~\ref{app:implementation} and~\ref{app:additional} describe the implementation and report additional simulations, and Section~\ref{app:further} collects further discussion.

\numberwithin{equation}{section}
\numberwithin{table}{section}
\numberwithin{figure}{section}
\numberwithin{algorithm}{section}

\section{Notation and Basic Operators}
\label{app:notation}

This supplement summarizes the notation used throughout.
Every symbol is also defined in the text where it first appears; the tables are for reference only.
The dimensions are
\[
    \theta=(\beta^\top,\eta^\top)^\top\in\R^m,
    \quad
    \beta\in\R^p,
    \quad
    \eta\in\R^q,
    \quad
    m=p+q,
    \quad
    S_n\in\R^k,
    \quad
    k\ge m,
\]
and in the rank-deficient setting \(r=\rank(J_\ast)\).

\begin{table}[htbp]
\centering
\small
\renewcommand{\arraystretch}{1.2}
\begin{tabularx}{\textwidth}{
    @{}>{\raggedright\arraybackslash}p{0.17\textwidth}X@{}}
\toprule
\textbf{Notation} & \textbf{Description} \\
\midrule

$\theta=(\beta^\top,\eta^\top)^\top$
    & Full parameter, with target $\beta$ and nuisance parameter $\eta$. \\

$\theta^\ast$
    & True parameter value. In the local-power result of
      Supplement~\ref{app:proof-comparison}, $\theta_0$ denotes the null value
      and the data are generated at $\theta_n(h)$. \\

$m,p,q,k$
    & Dimensions of $\theta$, $\beta$, $\eta$ and the release; $m=p+q$. \\

$r$
    & First-order identified dimension, $r=\rank(J_\ast)$. \\

$R$, $R_{\mathrm{aux}}$
    & Sizes of the inference cloud and of the independent auxiliary cloud. \\

$a_{R,\alpha}$
    & Inclusive rank cutoff $\lfloor\alpha(R+1)\rfloor+1$. \\

$\mu_n(\theta),\mu(\theta)$
    & Finite-$n$ and limiting binding function, related by
      \eqref{eq:sec3-binding-limit}. \\

$\Sigma(\theta)$
    & Limiting rescaled covariance of the release;
      $\Sigma_\ast=\Sigma(\theta^\ast)$. \\

$J_\ast$
    & Jacobian of $\mu$ at $\theta^\ast$, \eqref{eq:sec3-Jstar};
      $\widehat J_n(\theta)$ is its auxiliary-cloud estimator. \\

$J_\beta,J_\eta$
    & Target and nuisance blocks of $J_\ast$. \\

$K_\ast$
    & Local information matrix, \eqref{eq:sec3-Kstar}. \\

$I_{\eta\eta}$
    & Nuisance block of the local information,
      $I_{\eta\eta}=J_\eta^\top\Sigma_\ast^{-1}J_\eta=K_{\eta\eta}$. \\

$\Ieff$
    & Efficient target information, \eqref{eq:sec3-Ieff}; the Schur
      complement \eqref{eq:sec3-Ieff-Schur}. \\

$C_\ast$
    & Efficient nuisance-orthogonal direction, \eqref{eq:sec3-Ieff}. \\

$\Aeff$
    & Efficient nuisance-orthogonal linear coordinate,
      \eqref{eq:sec3-Aeff}. \\

\bottomrule
\end{tabularx}
\caption{Parameter, simulation and local-information notation.}
\label{tab:notation-basic}
\end{table}

\begin{table}[htbp]
\centering
\small
\renewcommand{\arraystretch}{1.2}
\begin{tabularx}{\textwidth}{
    @{}>{\raggedright\arraybackslash}p{0.17\textwidth}X@{}}
\toprule
\textbf{Notation} & \textbf{Description} \\
\midrule

$Q^{\mathrm{MH}},Q^{\mathrm W},Q^{\mathrm{PW}}$
    & Projected Mahalanobis \eqref{eq:sec3-Q-MH}, nuisance-orthogonal Wald
      \eqref{eq:sec3-QW} and Penalized Wald \eqref{eq:sec3-QPW}
      discrepancies. \\

$T_{n,\theta}$
    & Depth score $(1+Q_{n,\theta})^{-1}$ corresponding to a discrepancy,
      \eqref{eq:Q-to-T}; used in the algorithms of Supplement~\ref{app:repro}. \\

$\widehat c_{n,\theta}$
    & Empirical repro critical value \eqref{eq:empirical-cutoff}; acceptance
      is \eqref{eq:acceptance-Q}. \\

$\lambda_n$
    & Vanishing Mahalanobis penalty, with rates
      \eqref{eq:sec3-lambda-rates}. \\

$\theta_n(h)$, $h=(b^\top,e^\top)^\top$
    & Local parameter sequence \eqref{eq:sec3-local-param} and its target and
      nuisance coordinates. \\

$B_n$, $B$
    & centered release $\sqrt n(S_n-\mu_\ast)$ and its elliptical limit. \\

$\widehat h_n$, $X_n$
    & Generalized least-squares local center \eqref{eq:sec3-hhat} and
      efficient target coordinate \eqref{eq:sec3-Xn}. \\

$V_\ast$, $\Vperp$
    & Informative directions and the uninformative directions, which are $\Sigma_\ast^{-1}$-orthogonal to them, \eqref{eq:sec3-Vperp}. A
      plain $\perp$ always denotes Euclidean orthogonality. \\

$\Leb_{V_\ast}$
    & Lebesgue measure of dimension $\dim(V_\ast)$ on the subspace
      $V_\ast$. \\

$P_\ast$, $M_\ast$
    & Weighted tangent projection and projected Mahalanobis matrix,
      \eqref{eq:sec3-Pstar}. \\

$P_\eta$, $\overline J_\beta$
    & Nuisance projection and residualized target Jacobian,
      \eqref{eq:sec3-Peta}. \\

$\mathcal N_\ast$, $\mathcal I_\ast$
    & First-order unidentified space $\ker(J_\ast)$ and identified space
      $\mathcal N_\ast^\perp$ (Supplement~\ref{app:MH-rank-deficient}). \\

$\Jid$, $K_{\ast,I}$
    & Rank-restricted Jacobian $J_\ast U_\ast$ and the associated information
      matrix \eqref{eq:app-rank-KI}. \\

$c_{j,\alpha}$
    & Radial critical value of the $j$-dimensional projected law,
      $c_{j,\alpha}=\rho_{j,\alpha}(g_{k\to j})$; equal to
      $\chi^2_{j,1-\alpha}$ under a Gaussian limit. \\

$\omega_j$
    & Volume of the unit ball in $\R^j$. \\

$\Gamma_{n,\alpha}$, $\CI_{\beta,n}$
    & Repro region in parameter space and its projection onto the target. \\

$\mathcal T_{\mathrm{cyl}},\mathcal T_{\mathrm{lin}}$;
$\mathcal T_{\mathrm{eq}},\mathcal T_{\mathrm{eq}}^\beta$
    & Cylindrical and nuisance-orthogonal linear classes
      (Definitions~\ref{def:MH-cylindrical-class}
      and~\ref{def:PW-linear-class}); equivariant joint and target classes
      (Definitions~\ref{def:equivariant-joint}
      and~\ref{def:equivariant-target}). The first two are contained in the last two, by Lemmas~\ref{lem:app-class-inclusion} and~\ref{lem:app-class-inclusion-target}. \\

\bottomrule
\end{tabularx}
\caption{Comparison statistics and geometric notation.}
\label{tab:notation-geometry}
\end{table}

\begin{table}[htbp]
\centering
\small
\renewcommand{\arraystretch}{1.2}
\begin{tabularx}{\textwidth}{
    @{}>{\raggedright\arraybackslash}p{0.17\textwidth}X@{}}
\toprule
\textbf{Operator} & \textbf{Description} \\
\midrule

$\range(A)$, $\ker(A)$, $\rank(A)$
    & Column space, null space and rank. \\

$A^+$, $\pdet(A)$
    & Moore--Penrose pseudoinverse; product of the nonzero eigenvalues. \\

$\Pi_V$
    & Euclidean orthogonal projection onto the subspace $V$. \\

$\lambda_{\min}(A)$,\newline
$\lambda_{\max}(A)$
    & Extreme eigenvalues of a symmetric matrix. \\

$\norm{\cdot},\norm{\cdot}_{\mathrm{op}}$
    & Euclidean and operator norms. \\

$d_H(A,B)$
    & Hausdorff distance between nonempty compact sets; sets are identified
      with their closures. \\

$\Leb_j(A)$
    & $j$-dimensional Lebesgue volume. \\

$A\oplus B$, $A\symdiff B$
    & Direct or Minkowski sum, as specified in context; symmetric
      difference. \\

$\operatorname{int}(A),\partial A$
    & Interior and boundary. \\

$[x]_a^b$
    & Clamping operator $\min\{\max\{x,a\},b\}$. \\

$o_P(1),O_P(1)$
    & Convergence to zero and boundedness in probability. \\

$\dto,\pto$
    & Convergence in distribution and in probability. \\

\bottomrule
\end{tabularx}
\caption{Operators and asymptotic conventions.}
\label{tab:notation-operators}
\end{table}

\section{Repro Inference: Finite-Sample Theory and Algorithms}
\label{app:repro}

This supplement collects the privacy background, the formal finite-sample results, the Mahalanobis-depth construction and the inversion algorithms underlying Section~\ref{subsec:repro}.
The material is drawn from \citet{awan2024simulation} and the repro-sample principle of \citet{xie2022repro}; the conditional-validity verification in Supplement~\ref{app:finite-validity} is what allows the use of an auxiliary cloud in Sections~\ref{sec:joint} and~\ref{sec:nuisance}.

Everything here requires only exchangeability of the augmented sample and permutation invariance of the comparison rule.
None of the elliptical, differentiability, identification or rate conditions of Sections~\ref{sec:setup}--\ref{sec:nuisance} is used.

\subsection{Privacy background}
\label{app:dp-background}

Two structural properties of differential privacy are used repeatedly.
Under \emph{post-processing}, if \(M\) is \(\epsilon\)-DP and \(f:\mathcal Y\to\mathcal Z\) is any, possibly randomized, map that does not access the confidential data, then \(f\circ M\) is \(\epsilon\)-DP, and the same holds under GDP; hence an inferential procedure computed from the release alone is free.
Under \emph{composition}, if \(M_1,\ldots,M_k\) use independent randomness and are \(\epsilon_j\)-DP, their joint release is \((\sum_j\epsilon_j)\)-DP, and if they are \(\epsilon_j\)-GDP it is \((\sum_j\epsilon_j^2)^{1/2}\)-GDP; for adaptive composition each mechanism must be private given the earlier releases \citep{dwork2014algorithmic,dong2022gaussian}.
Without such a condition the statement fails: if \(b\) is a private bit and \(R\) an independent fair bit, the releases \(R\) and \(b\oplus R\) are each independent of \(b\), but together they reveal it.
Composition is what makes the distinction between per-coordinate and total budgets material in Section~\ref{sec:simulations}.

The sensitivity \(\Delta_r(g)\) and the Laplace and Gaussian mechanisms, which calibrate noise to it, are defined in Section~\ref{subsec:dp}.
Unbounded contributions of single records can make the sensitivity infinite; clamping gives a finite bound in our designs and is itself a source of distortion.

\begin{example}[Clamping and induced bias]
\label{ex:clamping}
Let \(g(D)=n^{-1}\sum_{i\le n}t(X_i)\).
If \(t(X_i)\) is unbounded then \(\Delta_r(g)\) may be infinite, and the standard remedy clamps each contribution, releasing \(n^{-1}\sum_i[t(X_i)]_a^b+Z\).
This makes the sensitivity finite but changes the estimand, since in general \(\Exp_\theta\{[t(X)]_a^b\}\neq\Exp_\theta\{t(X)\}\).
A procedure treating the release as an estimator of \(\Exp_\theta\{t(X)\}\) is therefore biased even though the privacy noise has mean zero, and the bias does not vanish with \(n\) when \(a,b\) are fixed.
\textsc{SimBaRepro} avoids the issue by construction: it compares the observed release with reproductions of the same clamped experiment, so the binding function, not the estimand, is what the comparison uses.
\end{example}

\subsection{Finite-sample confidence sets and tests}
\label{app:repro-finite-sample}

We retain the notation of Section~\ref{subsec:repro}: \(S\overset{d}{=} G(\theta^\ast,U)\), \(S_r(\theta)=G(\theta,U_r)\), and the discrepancies \eqref{eq:T_scores}, and hence their depth scores \(T_r(\theta)=\{1+Q_r(\theta)\}^{-1}\), are exchangeable at \(\theta^\ast\).
The construction rests on a generic inversion principle.

\paragraph*{Measurability convention.}
Throughout the paper, parameter, release and seed spaces are standard Borel spaces, and simulators and comparison scores are jointly Borel measurable in their arguments. Confidence regions and their projections are assumed to have Lebesgue-measurable sections. On the completed joint probability space of the release and all simulation randomness, we assume that every parameter-indexed supremum or infimum, every set-inclusion event, and every random volume or Hausdorff distance used below is measurable. These are standing well-posedness assumptions; they do not impose continuity, convexity or connectedness on an accepted region. Volumes refer to the original sets, whereas Hausdorff distances between bounded sets refer to their closures, as in Table~\ref{tab:notation-operators}. We allow volumes in \([0,\infty]\); convergence in distribution of such quantities is interpreted on this extended half-line. A Hausdorff distance to a nonempty compact comparison set is set to \(+\infty\) when the other set is empty or unbounded; the localization and nonemptiness conclusions make these exceptional events negligible in the asymptotic results.

\begin{lemma}[Abstract confidence set; {\citealp{awan2024simulation}}]
\label{lem:abstract_cs}
Let \(\alpha\in(0,1)\), let \(S\sim P_{\theta^\ast}\) and let \(\omega\sim Q\) be auxiliary randomness independent of \(S\).
Suppose that for every \(\theta\in\Theta\) an event \(B_\alpha(\theta;S,\omega)\) satisfies \(\Prob_{S\sim P_\theta,\omega\sim Q}\{B_\alpha(\theta;S,\omega)\}\ge1-\alpha\).
Then \(\Gamma_\alpha(S,\omega)=\{\theta:B_\alpha(\theta;S,\omega)\ \text{occurs}\}\) satisfies \(\Prob_{\theta^\ast}\{\theta^\ast\in\Gamma_\alpha(S,\omega)\}\ge1-\alpha\).
If \(\theta=(\beta,\eta)\), the projection \(\Gamma_\alpha^\beta=\{\beta:\exists\,\eta,\ (\beta,\eta)\in\Gamma_\alpha\}\) has coverage at least \(1-\alpha\) for \(\beta^\ast\).
\end{lemma}

\begin{proof}
Apply the hypothesis at \(\theta=\theta^\ast\): the event \(B_\alpha(\theta^\ast;S,\omega)\) has probability at least \(1-\alpha\) under \(S\sim P_{\theta^\ast}\), \(\omega\sim Q\), and on that event \(\theta^\ast\in\Gamma_\alpha(S,\omega)\) by definition.
For the projection, \(\theta^\ast\in\Gamma_\alpha\) implies \(\beta^\ast\in\Gamma_\alpha^\beta\), so the latter event has at least the same probability.
\end{proof}

In \textsc{SimBaRepro} the auxiliary randomness is the seed vector \(\omega=(U_1,\ldots,U_R)\) and the acceptance event is built from the rank of \(T_{\mathrm{obs}}(\theta)\) among the \(R+1\) augmented scores.
Let \(T_{(1)}(\theta)\le\cdots\le T_{(R+1)}(\theta)\) be their order statistics.

\begin{theorem}[Finite-sample coverage;
{\citealp{xie2022repro,awan2024simulation}}]
\label{thm:repro_coverage}
Fix \(\alpha\in(0,1)\) and integers \(1\le a\le b\le R+1\) with \(b-a\ge(1-\alpha)(R+1)-1\), and set \(B_\alpha(\theta)=\{T_{\mathrm{obs}}(\theta)\in [T_{(a)}(\theta),T_{(b)}(\theta)]\}\).
Then \(\Prob_{\theta^\ast}\{B_\alpha(\theta^\ast)\}\ge1-\alpha\) for every finite \(R\).
Consequently the set \(\{\theta\in\Theta:B_\alpha(\theta)\text{ occurs}\}\) contains \(\theta^\ast\) with probability at least \(1-\alpha\).
With \(a=a_{R,\alpha}\) and \(b=R+1\) this set is the set \(\Gamma_\alpha\) of \eqref{eq:repro_finite_validity}, as shown after the proof.
\end{theorem}

\begin{proof}
Fix \(\theta\in\Theta\), let \(S\sim P_\theta\), and write \(T_0=T_{\mathrm{obs}}(\theta)\) and \(T_r=T_r(\theta)\) for \(1\le r\le R\).
The augmented sample \((S,S_1(\theta),\ldots,S_R(\theta))\) is i.i.d.\ with law \(P_\theta\), and each score is the same measurable function \(T_\theta\{\cdot\,;\cdot\}\) of one member and of the whole augmented sample, which enters symmetrically.
Hence, for every permutation \(\varsigma\) of \(\{0,\ldots,R\}\), the vector \((T_{\varsigma(0)},\ldots,T_{\varsigma(R)})\) is obtained by applying the same map to the permuted augmented sample, which has the same law as the original; so the scores are exchangeable.

Let \(\xi_0,\ldots,\xi_R\) be i.i.d.\ uniform on \((0,1)\) and independent of the augmented sample; they are an analytical device and do not enter the procedure.
Define \(i\prec j\) if \(T_i<T_j\), or \(T_i=T_j\) and \(\xi_i<\xi_j\).
Almost surely the \(\xi_i\) are distinct, so \(\prec\) is a strict total order on \(\{0,\ldots,R\}\); let \(\pi_j=1+\#\{i\neq j:i\prec j\}\) be the rank of index \(j\).
The pairs \((T_i,\xi_i)\) are exchangeable, because the \(\xi_i\) are i.i.d.\ and independent of the exchangeable scores, and \(\pi_j\) is the same function of the pairs with index \(j\) moved to position zero. Hence \(\Prob(\pi_0=\ell)=\Prob(\pi_j=\ell)\) for every \(j\) and \(\ell\).
Since \((\pi_0,\ldots,\pi_R)\) is almost surely a permutation of \(\{1,\ldots,R+1\}\), \(\sum_{j=0}^R\ind(\pi_j=\ell)=1\) almost surely; taking expectations gives \((R+1)\Prob(\pi_0=\ell)=1\), so \(\pi_0\) is uniform on \(\{1,\ldots,R+1\}\).

The order \(\prec\) sorts the indices by their scores and breaks ties by the \(\xi_i\), so the index of rank \(\ell\) carries the \(\ell\)th order statistic of the scores; in particular \(T_0=T_{(\pi_0)}\).
Monotonicity of order statistics gives \(\{a\le\pi_0\le b\}\subseteq\{T_{(a)}\le T_0\le T_{(b)}\}=B_\alpha(\theta)\), and therefore
\[
\Prob_{\theta}\{B_\alpha(\theta)\}\ge\Prob(a\le\pi_0\le b)=\frac{b-a+1}{R+1}\ge1-\alpha .
\]
The event \(B_\alpha(\theta)\) does not depend on the \(\xi_i\).
As \(\theta\) was arbitrary and \(\omega=(U_1,\ldots,U_R)\) is independent of \(S\), the hypothesis of Lemma~\ref{lem:abstract_cs} holds, and that lemma gives \(\Prob_{\theta^\ast}\{\theta^\ast\in\Gamma_\alpha\}\ge1-\alpha\).
\end{proof}

With smaller values of \(T_\theta\) more atypical, the natural rule is one-sided.
Put
\begin{equation}
\label{eq:aRalpha}
a_{R,\alpha}=\lfloor\alpha(R+1)\rfloor+1
\end{equation}
and accept \(\theta\) when \(T_{\mathrm{obs}}(\theta)\ge T_{(a_{R,\alpha})}(\theta)\); this is \(a=a_{R,\alpha}\), \(b=R+1\) above, since \(R+1-a_{R,\alpha}\ge(1-\alpha)(R+1)-1\).
Equivalently, with the inclusive count
\begin{equation}
\label{eq:NR}
N_R(\theta)=\#\{r\le R:T_r(\theta)\le T_{\mathrm{obs}}(\theta)\},
\end{equation}
the pointwise \(p\)-value is
\begin{equation}
\label{eq:pointwise_pvalue}
p_R(\theta)=\frac{N_R(\theta)+1}{R+1},
\end{equation}
and \(\theta\) is accepted exactly when \(p_R(\theta)>\alpha\).

\begin{theorem}[Finite-sample \(p\)-value; {\citealp{awan2024simulation}}]
\label{thm:repro_pvalue}
Let \(T_\theta\) be permutation invariant in its second argument.
For testing \(H_0:\theta^\ast\in\Theta_0\), define
\begin{equation}
\label{eq:composite_pvalue}
p_R(\Theta_0)=\sup_{\theta\in\Theta_0}p_R(\theta).
\end{equation}
If \(\theta^\ast\in\Theta_0\) then \(\Prob_{\theta^\ast}\{p_R(\Theta_0)\le\alpha\}\le\alpha\) for every \(\alpha\in(0,1)\) and every finite \(R\).
\end{theorem}

\begin{proof}
By Theorem~\ref{thm:repro_coverage} in its one-sided form, \(\Prob_{\theta^\ast}\{p_R(\theta^\ast)\le\alpha\}\le\alpha\): indeed \(p_R(\theta^\ast)\le\alpha\) forces \(N_R(\theta^\ast)+1\le\alpha(R+1)\), hence \(N_R(\theta^\ast)+1\le\lfloor\alpha(R+1)\rfloor=a_{R,\alpha}-1\), which is the complement of the acceptance event.
Since \(\theta^\ast\in\Theta_0\) gives \(p_R(\Theta_0)\ge p_R(\theta^\ast)\), the event \(\{p_R(\Theta_0)\le\alpha\}\) is contained in \(\{p_R(\theta^\ast)\le\alpha\}\).
\end{proof}

\begin{remark}[Ties and exactness]
\label{rem:repro-ties}
The count in \eqref{eq:NR} is inclusive, using \(\le\) rather than \(<\).
No assumption excluding ties is therefore needed: the proof of Theorem~\ref{thm:repro_coverage} breaks ties uniformly and the inclusive count dominates any such tie-broken rank, so ties can only make the rule more conservative.
When the \(R+1\) scores are almost surely distinct the rank is exactly uniform and the finite-\(R\) rejection probability equals \((a_{R,\alpha}-1)/(R+1)\).
A no-ties assumption thus sharpens an exact calculation but is not required for validity.
\end{remark}

\begin{remark}[Role of \(R\)]
\label{rem:finite_sample_validity}
Validity holds for every finite \(R\), so \(R\) is a computational choice rather than an asymptotic device.
Since \(p_R\) takes values in \(\{1/(R+1),\ldots,1\}\), rejection at level \(\alpha\) is possible only if \(\alpha\ge1/(R+1)\), and the attainable size is \((a_{R,\alpha}-1)/(R+1)=\lfloor\alpha(R+1)\rfloor/(R+1)\).
Increasing \(R\) refines this discretization; it is not needed for validity.
The inequalities are one-sided, so realized coverage may exceed \(1-\alpha\), and that over-coverage is what Section~\ref{sec:nuisance} sets out to reduce.
\end{remark}

\begin{remark}[Nuisance parameters and duality]
\label{rem:nuisance}
For \(\theta=(\beta,\eta)\), testing \(H_0:\beta=\beta_0\) corresponds to \(\Theta_0(\beta_0)=\{\beta_0\}\times\mathcal H\), so \eqref{eq:composite_pvalue} becomes the profiled \(p\)-value \eqref{eq:profile_pvalue} and inversion gives \(\CI_{1-\alpha}=\{\beta_0:p_R(\beta_0)>\alpha\}\).
The supremum is what preserves validity: \(p_R(\beta^\ast)\ge p_R(\beta^\ast,\eta^\ast)\), so the composite test cannot reject more often than the valid pointwise test at the true nuisance value.
It is also the main computational burden, and a source of conservativeness.
\end{remark}

\subsection{Validity with an auxiliary cloud}
\label{app:finite-validity}

The statistics of Sections~\ref{sec:joint} and~\ref{sec:nuisance} depend on quantities estimated from a second, independent simulation cloud.
The following observation is what allows this without disturbing finite-sample validity, and it is used for \(Q^{\mathrm{MH}}\) in Section~\ref{subsec:mh-opt} and for \(Q^{\mathrm{PW}}\) in Remark~\ref{rem:PW-finite-validity}.

\begin{proposition}[Conditional validity]
\label{prop:conditional-validity}
Let \(\mathcal A\) denote an auxiliary cloud drawn independently of the observed release and of the inference cloud, and suppose the comparison statistic is a measurable function of \(\mathcal A\) and of the augmented inference cloud, defined for every value of its arguments, including values at which a covariance or Gram matrix is singular, through a deterministic and permutation-equivariant regularization or fallback, and permutation invariant in the augmented cloud.
Then \(\Prob_{\theta^\ast}\{\theta^\ast\in\Gamma_\alpha\}\ge1-\alpha\) for every finite \(R\) and \(R_{\mathrm{aux}}\), and the same bound holds for the projection onto any subvector of \(\theta\).
\end{proposition}

\begin{proof}
For a fixed value \(\mathfrak a\) of the auxiliary cloud, let \(\pi(\mathfrak a)\) be the probability, over \(S\) and the inference seeds, that \(\theta^\ast\) is accepted when the auxiliary cloud is held at \(\mathfrak a\).
With \(\mathfrak a\) fixed, the statistic \(T_\theta(\cdot;\cdot)\) is a fixed permutation-invariant map, and the augmented inference cloud at \(\theta^\ast\) is i.i.d., so Theorem~\ref{thm:repro_coverage} gives \(\pi(\mathfrak a)\ge1-\alpha\).
Because \(\mathcal A\) is independent of the observed release and of the inference seeds, Fubini's theorem gives \(\Prob_{\theta^\ast}\{\theta^\ast\in\Gamma_\alpha\}=\int\pi(\mathfrak a)\,P_{\mathcal A}(d\mathfrak a)\ge1-\alpha\); the function \(\pi\) is measurable by the measurability convention of Supplement~\ref{app:repro-finite-sample}.
The projection statement follows from Lemma~\ref{lem:abstract_cs}.
\end{proof}

Two consequences follow.
First, the auxiliary model used to construct a direction or a Jacobian need not be correctly specified: a misspecified auxiliary object changes power and width but not the rank argument, because conditionally it is simply a different fixed statistic.
Second, the requirement that the statistic be defined everywhere matters when a covariance or Gram matrix can be singular with positive probability; giving every member of the augmented cloud the same score on such outcomes is one conservative fallback, since it accepts the candidate. Discarding an unresolved candidate is a numerical convention and is not covered by Proposition~\ref{prop:conditional-validity}.
See Supplement~\ref{app:failure-rates}.

\subsection{Mahalanobis depth}
\label{app:mahalanobis-background}

Set \(Z_0(\theta)=S\) and \(Z_r(\theta)=S_r(\theta)\) for \(r\le R\), and let
\[
\overline Z_\theta=\frac{1}{R+1}\sum_{r=0}^RZ_r(\theta),
\qquad
\widehat\Sigma_\theta
=
\frac{1}{R+1}\sum_{r=0}^R
\{Z_r(\theta)-\overline Z_\theta\}
\{Z_r(\theta)-\overline Z_\theta\}^{\top}.
\]
When \(\widehat\Sigma_\theta\) is nonsingular, Mahalanobis depth is
\begin{equation}
\label{eq:mahalanobis_depth}
T_\theta^{\mathrm{Mah}}(z)
=
\left[1+(z-\overline Z_\theta)^\top\widehat\Sigma_\theta^{-1}
(z-\overline Z_\theta)\right]^{-1},
\end{equation}
which is \eqref{eq:Q-to-T} applied to the Mahalanobis quadratic.
Both \(\overline Z_\theta\) and \(\widehat\Sigma_\theta\) are symmetric functions of the augmented sample, so \eqref{eq:mahalanobis_depth} is permutation invariant and inherits Theorems~\ref{thm:repro_coverage} and \ref{thm:repro_pvalue}.
The divisor \(R+1\) is used in this definition and in every Penalized Wald statistic of the paper; the Mahalanobis depth of Experiment~1 and of the boundary study is computed with divisor \(R\), as in the implementation of \citet{awan2024simulation} (Supplement~\ref{app:core}).
Replacing \(R+1\) by \(R\) rescales every augmented-cloud quadratic by the same positive constant and so leaves all ranks, and hence every repro decision, unchanged, although it does alter the exact cloud identities of Lemma~\ref{lem:app-Wald-average}: the covariance is multiplied by \((R+1)/R\), so the quadratic scores and their cloud averages are multiplied by \(R/(R+1)\).

The construction is likelihood-free: it requires only the ability to simulate the experiment correctly, and it adjusts automatically for scale and linear dependence in the release.
Its documented weakness is over-coverage for a component of \(\theta\); Sections~\ref{sec:joint} and~\ref{sec:nuisance} show that within the local elliptical experiment the Mahalanobis geometry is in fact correct for the joint problem (Theorem~\ref{thm:MH-optimal}) and that the whole first-order cost for a target is the radial calibration (Theorem~\ref{thm:projection-cost}).

\subsection{Acceptance routine}
\label{app:acceptance_routine}

The acceptance routine gives a conservative test for whether a subset \(\Theta_0\subseteq\Theta\) contains a pointwise accepted parameter value and is the basic subroutine for the rest; the distinction when a supremum is unattained is explained below.

\begin{algorithm}[H]
\caption{$\texttt{accept}(\Theta_0,\alpha,(U_r)_{r=1}^{R},G,S,T)$ \protect\citep[Algorithm~1]{awan2024simulation}}
\label{alg:accept}
\begin{algorithmic}[1]
\Require \(\Theta_0\subseteq\Theta\); \(\alpha\in[1/(R+1),1)\); seeds
\((U_r)_{r=1}^{R}\); generating equation \(G\); observed statistic \(S\); the
depth score \(T_\theta\) of a comparison statistic, with values in
\((0,1]\), smaller values more unusual.
\State For a given \(\theta\), set \(S_r(\theta)\gets G(\theta,U_r)\),
\(r=1,\ldots,R\).
\State Set \(T_r(\theta)\gets
T_\theta\{S_r(\theta);S,S_1(\theta),\ldots,S_R(\theta)\}\), \(r\le R\), and
\(T_{\mathrm{obs}}(\theta)\gets
T_\theta\{S;S,S_1(\theta),\ldots,S_R(\theta)\}\).
\State Compute
\(\mathcal M\gets\sup_{\theta\in\Theta_0}
\left[\#\{r:T_r(\theta)\le T_{\mathrm{obs}}(\theta)\}+1+
T_{\mathrm{obs}}(\theta)\right]\).
\If{\(\mathcal M\ge a_{R,\alpha}\)}
    \State \Return \True.
\Else
    \State \Return \False.
\EndIf
\end{algorithmic}
\end{algorithm}

The bracketed integer part is the inclusive count \(N_R(\theta)+1\) of \eqref{eq:NR}, and the supremum selects the value in \(\Theta_0\) most favorable to acceptance; for \(\Theta_0=\{\beta_0\}\times\mathcal H\) it profiles over the nuisance parameter.
The additional term \(T_{\mathrm{obs}}(\theta)\in(0,1]\) is a tie-breaker, and at a single parameter value it does not change the decision.
If \(T_{\mathrm{obs}}(\theta)=1\), every simulated score is at most the observed one, so \(N_R(\theta)=R\) and both rules accept; if \(T_{\mathrm{obs}}(\theta)<1\), the integer threshold gives the same answer for both.
For a composite set \(\Theta_0\) whose supremum is not attained, the augmented rule can accept where every pointwise rank rule rejects.
For example, let \(R=9\), \(\alpha=0.1\), \(\Theta_0=(0,1)\), let the release be Bernoulli\((1/2)\) for every \(\theta\), and take scores \(T_\theta(0)=1-\theta\) and \(T_\theta(1)=1\).
If the observation is zero and all nine simulated releases are one, then \(N_R(\theta)=0\) and every pointwise \(p\)-value is \(0.1\), so the exact composite rule rejects, whereas \(\sup_\theta\{N_R(\theta)+1+T_{\mathrm{obs}}(\theta)\}=2=a_{R,\alpha}\) and the augmented rule accepts.
The pointwise acceptance events are nested,
\[
\{N_R+1\ge a_{R,\alpha}\}
\subseteq
\{N_R+1+T_{\mathrm{obs}}\ge a_{R,\alpha}\},
\]
so the augmented rule is a conservative relaxation of the exact composite rule: it accepts whenever the exact rule does, and it inherits Theorem~\ref{thm:repro_coverage}.

Numerical failure of the optimization in Algorithm~\ref{alg:accept} is distinct from a genuine rejection: Theorem~\ref{thm:repro_coverage} concerns the exact supremum defining acceptance, whereas an implementation must approximate it.
Supplement~\ref{app:search} describes the search actually used and Supplement~\ref{app:failure-rates} the conventions applied when it fails.

\subsection{Confidence interval for a scalar parameter}
\label{app:confidence_interval}

For this routine, assume the parameter space is \(\mathcal B\times\mathcal H\), where \(\mathcal B\subseteq\R\) is a closed interval, and write \(\theta=(\beta,\eta)\).
Abbreviate \(\mathsf A(C)=\texttt{accept}(C,\alpha,(U_r)_{r=1}^{R},G,S,T)\).
The displayed bisection assumes finite endpoints; for an unbounded interval it requires certified finite outer bounds in \(\mathcal B\), as described below.

\begin{algorithm}[H]
\caption{$\texttt{confidenceInterval} (\alpha,\mathcal B\times\mathcal H,(U_r)_{r=1}^{R},G,S,T,\texttt{tol})$, adapted from \protect\citet[Algorithm~2]{awan2024simulation}}
\label{alg:confidence_interval}
\small
\begin{algorithmic}[1]
\Require \(\alpha\in[1/(R+1),1)\); \(\mathcal B\times\mathcal H\); seeds;
\(G\); \(S\); \(T\); tolerance \(\texttt{tol}>0\).
\State Find \(\widehat\beta_{\mathrm{init}}\in\mathcal B\) with
\(\mathsf A(\{\widehat\beta_{\mathrm{init}}\}\times\mathcal H)=\True\);
if none exists, \Return \(\varnothing\).
\State \(\ell_{\mathrm{lo}}\gets\inf\mathcal B\),
\(\ell_{\mathrm{hi}}\gets\widehat\beta_{\mathrm{init}}\).
\If{\(\mathsf A([\inf\mathcal B,\widehat\beta_{\mathrm{init}}]
\times\mathcal H)=\True\)}
  \While{\(\ell_{\mathrm{hi}}-\ell_{\mathrm{lo}}>\texttt{tol}\)}
    \State \(c\gets(\ell_{\mathrm{lo}}+\ell_{\mathrm{hi}})/2\);
    if \(\mathsf A([\ell_{\mathrm{lo}},c]\times\mathcal H)=\True\) then
    \(\ell_{\mathrm{hi}}\gets c\) else \(\ell_{\mathrm{lo}}\gets c\).
  \EndWhile
  \State \(\beta_L\gets\ell_{\mathrm{lo}}\).
\Else
  \State \(\beta_L\gets\inf\mathcal B\).
\EndIf
\State \(u_{\mathrm{lo}}\gets\widehat\beta_{\mathrm{init}}\),
\(u_{\mathrm{hi}}\gets\sup\mathcal B\).
\If{\(\mathsf A([\widehat\beta_{\mathrm{init}},\sup\mathcal B]
\times\mathcal H)=\True\)}
  \While{\(u_{\mathrm{hi}}-u_{\mathrm{lo}}>\texttt{tol}\)}
    \State \(c\gets(u_{\mathrm{lo}}+u_{\mathrm{hi}})/2\);
    if \(\mathsf A([c,u_{\mathrm{hi}}]\times\mathcal H)=\True\) then
    \(u_{\mathrm{lo}}\gets c\) else \(u_{\mathrm{hi}}\gets c\).
  \EndWhile
  \State \(\beta_U\gets u_{\mathrm{hi}}\).
\Else
  \State \(\beta_U\gets\sup\mathcal B\).
\EndIf
\State \Return \([\beta_L,\beta_U]\).
\end{algorithmic}
\end{algorithm}

The routine locates one target value accepted by the profiled routine and then bisects to its left and right.
Every call to \(\mathsf A\) is on a slab \(\mathcal B_0\times\mathcal H\), so the nuisance parameter is profiled inside the acceptance routine.
If \(\mathcal B\) is unbounded, the routine needs finite search bounds or a bracketing rule that is proved to contain every accepted value: a doubling search alone does not show that no accepted value lies beyond the bracket, and when every value is accepted the projection is unbounded and the interval has an infinite endpoint.
Throughout the left bisection, no pointwise accepted value lies below \(\ell_{\mathrm{lo}}\); symmetrically, none lies above the right outer endpoint \(u_{\mathrm{hi}}\). If a slab test is computed exactly and rejects, then no value in that slab is accepted pointwise. If it accepts only through the conservative rule of Algorithm~\ref{alg:accept}, it need not provide a value that is accepted pointwise, because the supremum may not be attained.
Returning the outer endpoints \(\ell_{\mathrm{lo}}\) and \(u_{\mathrm{hi}}\) therefore gives an interval that contains every pointwise accepted value of \(\beta\), including the convex hull of a disconnected accepted set, and the interval inherits the coverage guarantee provided each call to \(\mathsf A\) is evaluated exactly. Such conservative acceptances can widen this interval but cannot remove any pointwise accepted value.
The inner endpoints \(\ell_{\mathrm{hi}}\) and \(u_{\mathrm{lo}}\) do not have this property.
For example, if \(\Theta=[0,1]\), the release is \(S=\theta\) and \(T_\theta(z)=\ind\{z\le\theta\}\), the accepted set is \([S,1]\), which always contains the true value, but with \(S=1/3\) and starting value \(1\) the inner lower endpoint after finitely many bisection steps is a dyadic rational strictly above \(1/3\).
When the supremum over \(\mathcal H\) inside \(\mathsf A\) is approximated by a finite search, an accepted value can be missed and the reported interval can still be too short; Supplement~\ref{app:search} discusses this for each study.

\subsection{Multidimensional confidence grid}
\label{app:confidence_grid}

\begin{algorithm}[H]
\caption{$\texttt{confidenceGrid} (\alpha,\Theta,(U_r)_{r=1}^{R},G,S,T,\kappa)$ \protect\citep[Algorithm~3]{awan2024simulation}}
\label{alg:confidence_grid}
\begin{algorithmic}[1]
\Require \(\alpha\in[1/(R+1),1)\); \(\Theta=\prod_{j=1}^d\mathcal B_j\), where each \(\mathcal B_j\subseteq\R\) is a closed interval; seeds; \(G\);
\(S\); \(T\); integer grid resolution \(\kappa\ge1\), with finite coordinatewise outer bounding intervals.
\For{\(j=1,\ldots,d\)}
  \State Obtain \([\theta_L^{(j)},\theta_U^{(j)}]\) from
  Algorithm~\ref{alg:confidence_interval}, treating the other coordinates as
  nuisance.
\EndFor
\State Set \(b_\kappa^{(j)}\gets
(\theta_U^{(j)}-\theta_L^{(j)})/\kappa\) and
\(\theta_\ell^{(j)}\gets\theta_L^{(j)}+\ell b_\kappa^{(j)}\),
\(\ell=0,\ldots,\kappa\).
\State \Return
\(\bigcup\{C\in\mathcal G_\kappa:
\texttt{accept}(C,\alpha,(U_r),G,S,T)=\True\}\), where
\(\mathcal G_\kappa\) is the collection of the \(\kappa^d\) cells
\(\prod_j[\theta_{\ell_j}^{(j)},\theta_{\ell_j+1}^{(j)}]\).
\end{algorithmic}
\end{algorithm}

Assume that the coordinatewise outer intervals are finite and are obtained with exact slab calls, as required here. Their box contains every pointwise accepted parameter, because, as shown after Algorithm~\ref{alg:confidence_interval}, no pointwise accepted value lies outside the outer endpoints. Each such parameter belongs to at least one grid cell, and the exact composite acceptance routine accepts that cell because its supremum is at least the score at this parameter. Consequently the returned union contains the entire pointwise accepted region and inherits its coverage guarantee. A cell accepted by the conservative rule without containing a pointwise accepted value can only enlarge this union. The resolution \(\kappa\) controls the detail and cost of this outer approximation. This argument does not apply to midpoint tests or finite searches that can miss accepted points, and the finite grid construction is not defined when a required bounding interval is unbounded.

\subsection{Composite-null \texorpdfstring{\(p\)}{p}-value}
\label{app:pvalue_algorithm}

\begin{algorithm}[H]
\caption{$\texttt{pvalue}(\Theta_0,(U_r)_{r=1}^{R},G,S,T)$ \protect\citep[Algorithm~4]{awan2024simulation}}
\label{alg:pvalue}
\begin{algorithmic}[1]
\Require \(\Theta_0\subseteq\Theta\); seeds; \(G\); \(S\); \(T\).
\State Compute \(T_r(\theta)\) and \(T_{\mathrm{obs}}(\theta)\) as in
Algorithm~\ref{alg:accept}.
\State \(\mathcal M\gets\sup_{\theta\in\Theta_0}
\left[\#\{r:T_r(\theta)\le T_{\mathrm{obs}}(\theta)\}
+T_{\mathrm{obs}}(\theta)\right]\).
\State \Return
\(p\gets(R+1)^{-1}\min\{\lfloor\mathcal M\rfloor+1,R+1\}\).
\end{algorithmic}
\end{algorithm}

The supremum selects the null value under which the observed statistic receives its most favorable rank, and the final step converts that rank into a \(p\)-value in \(\{1/(R+1),\ldots,1\}\); at a single parameter value it reproduces \eqref{eq:pointwise_pvalue} exactly. For a composite null whose supremum is not attained it can return a larger value, as in the example after Algorithm~\ref{alg:accept}, so in general it is at least the exact composite \(p\)-value and is conservative.
As in Algorithm~\ref{alg:accept}, reusing the same seeds at every candidate makes the objective a deterministic function of \(\theta\), which avoids injecting fresh Monte Carlo noise at each point visited by an optimizer.

\subsection{Connection with the statistics of Sections~\ref{sec:joint} and~\ref{sec:nuisance}}
\label{app:repro-connection}

The algorithms above are written for depth scores in \((0,1]\), with smaller values more unusual, as in \citet{awan2024simulation}; the map \eqref{eq:Q-to-T} converts the discrepancies of Section~\ref{subsec:repro} into such scores.
The transformation \eqref{eq:Q-to-T} is strictly decreasing and applied identically to every member of the augmented cloud, so it preserves permutation invariance and reverses the ordering.
Consequently the finite-sample theory of Supplement~\ref{app:repro-finite-sample}, extended by Proposition~\ref{prop:conditional-validity} to statistics depending on an independent auxiliary cloud, applies directly to \(Q^{\mathrm{MH}}\) and \(Q^{\mathrm{PW}}\).

The elliptical limit, the Jacobian and direction estimates, the covariance estimate and the penalty rates play no part in that argument.
They determine the efficiency and geometry of the proposed statistics, established in Sections~\ref{sec:joint} and~\ref{sec:nuisance} and Supplement~\ref{app:additional-theory}.
This is the structure of the whole paper: exchangeability and inclusive ranks give finite-sample validity, while the design of the comparison statistic determines first-order geometry, volume and power.

\section{Consequences for Coverage, Width and Power}
\label{app:consequences}

This supplement collects the consequences of Sections~\ref{sec:joint} and~\ref{sec:nuisance} that the simulations of Section~\ref{sec:simulations} test.
Supplement~\ref{subsec:benchmark} shows that the Penalized Wald set has asymptotically exact coverage while the projection of the Mahalanobis region over-covers, computes the width of a scalar Penalized Wald interval, and compares that width with the debiased parametric bootstrap.
Supplement~\ref{subsec:projection-cost} shows that the projected region differs from the Penalized Wald region only in its radius, and translates this difference into volume, width and local power.
The proofs are in Supplement~\ref{app:additional-theory}.

\subsection{Coverage, scalar targets and the efficiency benchmark}
\label{subsec:benchmark}

The large-sample shape of the target set has three practical consequences.
Its coverage tends to the nominal level, whereas the projection of the joint region keeps an excess coverage even in the limit.
For a scalar target its width has a closed form.
And under a normal limit that width equals the width of the efficient debiased parametric bootstrap interval.

\begin{corollary}[Asymptotic exactness]
\label{cor:PW-exact}
Under the assumptions of Lemma~\ref{thm:PW-target-Hausdorff},
\begin{equation}
\label{eq:sec3-PW-exact}
\Prob_{\theta^\ast}
\bigl\{\beta^\ast\in\CI_{\beta,n}^{\mathrm{PW}}\bigr\}
\longrightarrow1-\alpha .
\end{equation}
Under the assumptions of Theorem~\ref{thm:projection-cost}, the projection of the joint region satisfies
\begin{equation}
\label{eq:sec3-MH-overcoverage}
\Prob_{\theta^\ast}
\bigl\{\beta^\ast\in\CI_{\beta,n}^{\mathrm{MH}}\bigr\}
\longrightarrow
1-\Prob\bigl\{X^\top\Ieff X>c_{m,\alpha}\bigr\}
\;\ge\;1-\alpha,
\end{equation}
where \(X=\Ieff^{-1}C_\ast^\top B\), with strict inequality whenever \(p<m\), and with the right-hand side equal to \(1-\Prob\{\chi^2_p>\chi^2_{m,1-\alpha}\}\) under a Gaussian limit.
\end{corollary}

\begin{corollary}[Scalar target]
\label{cor:PW-scalar}
Under the assumptions of Lemma~\ref{thm:PW-target-Hausdorff}, if \(p=1\) then
\begin{equation}
\label{eq:sec3-PW-scalar-width}
\sqrt n\,\Leb_1\!\left(\CI_{\beta,n}^{\mathrm{PW}}\right)
\pto
2\left(\frac{c_{1,\alpha}}{\Ieff}\right)^{1/2},
\end{equation}
which under a Gaussian limit equals \(2z_{1-\alpha/2}\Ieff^{-1/2}\), the usual efficient-score width.
\end{corollary}

\begin{corollary}[Agreement with the efficient benchmark]
\label{cor:PW-benchmark}
Let \(V^\ast=(J_\ast^\top\Sigma_\ast^{-1}J_\ast)^{-1}\) be the asymptotic covariance of the adaptive indirect estimator of \citet{wang2025optimal}, which they show to be optimal among well-behaved consistent estimators based on the release.
Then \(V^\ast=K_\ast^{-1}\) and
\begin{equation}
\label{eq:sec3-benchmark}
(V^\ast)_{\beta\beta}=\Ieff^{-1}.
\end{equation}
Consequently, under the assumptions of Corollary~\ref{cor:PW-scalar}, a Gaussian limit and \(p=1\),
\begin{equation}
\label{eq:sec3-PW-PB-width}
\sqrt n\,\Leb_1\!\left(\CI_{\beta,n}^{\mathrm{PW}}\right)
\pto
2z_{1-\alpha/2}\bigl\{(V^\ast)_{\beta\beta}\bigr\}^{1/2}.
\end{equation}
\end{corollary}

The proofs are in Supplement~\ref{app:PW-optimality}.
The identity \eqref{eq:sec3-benchmark} holds for every \(p\) and every elliptical generator, because it is the block-inverse formula of Lemma~\ref{lem:app-FWL} applied to \(K_\ast^{-1}\).
Equation~\eqref{eq:sec3-PW-PB-width} uses the Gaussian identity \(c_{1,\alpha}=z_{1-\alpha/2}^2\). More generally, in the same released elliptical experiment, the scalar PB--ADI and Penalized Wald intervals have the common limiting scaled width \(2(c_{1,\alpha}/\Ieff)^{1/2}\) under their respective asymptotic assumptions and the bootstrap conditions; the proof of Corollary~\ref{cor:PW-benchmark} gives the quantile argument.

Under a normal limit, keeping the finite-sample guarantee of \textsc{SimBaRepro} therefore costs nothing in first-order width relative to the efficient benchmark \(2z_{1-\alpha/2}\{(V^\ast)_{\beta\beta}\}^{1/2}\). The \textsc{SimBaRepro} guarantee applies for every finite \(R_n\).
The comparison with an actual scalar PB--ADI interval requires the conditions under which \citet{wang2025optimal} establish its validity, together with covariance identification, a positive limiting scalar studentizer, and both the ADI simulation size and the number of bootstrap draws tending to infinity.
For a general continuous pivot, its CDF need not cross the required probability level strictly, so bootstrap coverage alone does not imply convergence of its numerical critical value. Here the positive squared-radial density near \(c_{1,\alpha}\) supplies that strict crossing without requiring normality.
The fixed simulation budgets of our numerical studies are not covered by this comparison.

The contrast with \eqref{eq:sec3-MH-overcoverage} is the practical content of these results.
Both procedures cover with probability at least \(1-\alpha\) at every \(n\), but the Penalized Wald set gives up no coverage asymptotically, whereas the projection of a joint region keeps an excess coverage that grows with the dimension of the joint problem.

\subsection{Why direct target inference beats projection}
\label{subsec:projection-cost}

A natural alternative to the Penalized Wald statistic is to build the joint region and project it onto \(\beta\).
The projection is valid, and in large samples it has the same center and shape as the Penalized Wald set, but it keeps the \(m\)-dimensional cutoff \(c_{m,\alpha}\) instead of the \(p\)-dimensional cutoff \(c_{p,\alpha}\).
Its volume is therefore larger by the factor \((c_{m,\alpha}/c_{p,\alpha})^{p/2}\), and its width in every direction by the factor \((c_{m,\alpha}/c_{p,\alpha})^{1/2}\); for a scalar target the two factors coincide.

\begin{theorem}[First-order cost of projection]
\label{thm:projection-cost}
Under the assumptions of Lemmas~\ref{thm:MH-hausdorff} and~\ref{thm:PW-target-Hausdorff}, the projection \(\CI_{\beta,n}^{\mathrm{MH}}\) of \(\Gamma_{n,\alpha}^{\mathrm{MH}}\) onto the target coordinates satisfies
\begin{equation}
\label{eq:sec3-MH-projection}
d_H\!\left(
\sqrt n\{\CI_{\beta,n}^{\mathrm{MH}}-\beta^\ast\},
\{b:(b-X_n)^\top\Ieff(b-X_n)\le c_{m,\alpha}\}
\right)\pto0,
\end{equation}
so it has the same center and the same precision matrix as \(\mathcal E_{\beta,n}\) and differs only in the radial cutoff.
Consequently
\begin{equation}
\label{eq:sec3-projection-ratio}
\frac{\Leb_p(\CI_{\beta,n}^{\mathrm{MH}})}
     {\Leb_p(\CI_{\beta,n}^{\mathrm{PW}})}
\pto
\left(\frac{c_{m,\alpha}}{c_{p,\alpha}}\right)^{p/2}>1
\qquad\text{whenever }p<m,
\end{equation}
and for \(p=1\) the limiting width ratio is \((c_{m,\alpha}/c_{1,\alpha})^{1/2}\), equal to \(\{\chi^2_{m,1-\alpha}/\chi^2_{1,1-\alpha}\}^{1/2}\) under a Gaussian limit.
\end{theorem}

\begin{corollary}[Local power comparison]
\label{cor:power-comparison}
Fix an interior point \(\theta_0=(\beta_0,\eta_0)\), and consider testing \(H_0:\beta=\beta_0\) under \(\theta_n(h)=\theta_0+h/\sqrt n\), with \(h=(h_\beta,h_\eta)\) fixed. Assume the hypotheses of Theorem~\ref{thm:projection-cost} at \(\theta_0\). In addition, require every cloud, Jacobian, direction-estimation, empirical-cutoff, conditioning and localization condition used in that theorem to hold under \(P_{\theta_n(h)}\), on the same candidate neighborhoods centered at \(\theta_0\), for each fixed \(h\), as in Supplement~\ref{app:technical-conditions}. Suppose also that \(\sqrt n\{S_n-\mu(\theta_n(h))\}\dto B\) under \(P_{\theta_n(h)}\), with the same centered elliptical law and matrices evaluated at \(\theta_0\). This last distributional condition is additional to any contiguity argument used to transfer the error bounds.
The Penalized Wald test and the test obtained by projecting the joint region have limiting rejection probabilities
\begin{equation}
\label{eq:sec3-power}
\Prob\bigl\{(h_\beta+X)^\top\Ieff(h_\beta+X)>c_{p,\alpha}\bigr\}
\quad\text{and}\quad
\Prob\bigl\{(h_\beta+X)^\top\Ieff(h_\beta+X)>c_{m,\alpha}\bigr\},
\end{equation}
respectively, so the former is weakly larger at every \(h\) and strictly larger whenever the limiting law charges \((c_{p,\alpha},c_{m,\alpha}]\).
At \(h_\beta=0\) the two sizes are \(\alpha\) and \(\Prob\{X^\top\Ieff X>c_{m,\alpha}\}\), the latter equal to \(\Prob\{\chi^2_p>\chi^2_{m,1-\alpha}\}\) under a Gaussian limit; it is smaller than \(\alpha\) when \(p<m\), and both sizes equal \(\alpha\) when \(p=m\).
\end{corollary}

The proofs are in Supplements~\ref{app:projection-cost-results} and~\ref{app:proof-comparison}.
In both limiting rejection probabilities the nuisance displacement \(h_\eta\) cancels, by Lemma~\ref{lem:app-nuisance-cancellation}; this is the local-power counterpart of the identity \(C_\ast^\top J_\eta=0\).
The statement is pointwise in \(h\), and uniformity over a set of nuisance displacements would require the assumptions to hold uniformly over that set.
Supplement~\ref{app:cutoff-values} tabulates the two cutoff ratios and compares them with the rectangular approximation of \citet[Section~6.1]{awan2024simulation}.

\section{Theory, Technical Conditions and Proofs}
\label{app:additional-theory}

This supplement supplies the auxiliary results, the remaining technical conditions and complete proofs for Sections~\ref{sec:setup}--\ref{sec:nuisance} and Supplement~\ref{app:consequences}.
Three logically distinct ingredients are kept separate throughout: the local quadratic approximation of the comparison statistic, convergence of the empirical repro critical value, and localization of the accepted parameter set.
The separation matters, because an approximation established only on a fixed local ball cannot be used to prove that the accepted set lies inside such a ball; localization is therefore imposed separately in Supplement~\ref{app:technical-conditions} and the reason is recorded in Remark~\ref{rem:app-localization}.
Supplement~\ref{app:preliminaries} collects the elliptical and linear-algebraic tools, Supplement~\ref{app:rank-tools} the exact rank and cloud identities, and Supplement~\ref{app:theory-scope} the scope of the conclusions.

Throughout, \(\theta^\ast=(\beta^\ast,\eta^\ast)\in\Theta\subseteq\R^m\) with \(m=p+q\),
\[
B_n=\sqrt n\{S_n-\mu_\ast\},
\qquad
\mu_\ast=\mu(\theta^\ast),
\qquad
J_\ast=D_\theta\mu(\theta^\ast),
\]
and \(K_\ast=J_\ast^\top\Sigma_\ast^{-1}J_\ast\) as in \eqref{eq:sec3-Kstar}.
Under Assumption~\ref{ass:local-elliptical}, \(J_\ast\) has full column rank \(m\) and \(\Sigma_\ast\succ0\), so for every nonzero \(h\), \(h^\top K_\ast h=(J_\ast h)^\top\Sigma_\ast^{-1}(J_\ast h)>0\) and \(K_\ast\succ0\).
We write \(c_{j,\alpha}=\rho_{j,\alpha}(g_{k\to j})\) for the \((1-\alpha)\)-quantile of the squared standardized radius of the \(j\)-dimensional elliptical marginal. Generators are density versions: when a support endpoint \(s_g\) is finite, we set \(g(s_g)=0\), which changes no probability or volume. Statements about conditional densities are made for almost every value of the conditioning variable.

\subsection{Elliptical and linear-algebraic preliminaries}
\label{app:preliminaries}

\begin{definition}[Elliptical family]
\label{def:app-elliptical}
A random vector \(B\in\R^k\) is \emph{elliptically contoured} with center \(0\), scatter \(\Sigma\succ0\) and generator \(g\), written \(B\sim\Ell_k(0,\Sigma,g)\), if it has a density of the form
\begin{equation}
\label{eq:app-elliptical-density}
f_B(b)=c_{k,g}\det(\Sigma)^{-1/2}\,g\!\left(b^\top\Sigma^{-1}b\right),
\qquad
c_{k,g}^{-1}
=
\frac{\pi^{k/2}}{\Gamma(k/2)}
\int_0^\infty s^{k/2-1}g(s)\,ds,
\end{equation}
with \(g:[0,\infty)\to[0,\infty)\) measurable and the integral finite and positive.
\end{definition}

\begin{lemma}[Radial representation]
\label{lem:app-radial-representation}
Let \(B\sim\Ell_k(0,\Sigma,g)\).
Then
\begin{equation}
\label{eq:app-radial-rep}
B\overset{d}{=}R\,\Sigma^{1/2}\mathcal U,
\end{equation}
where \(\mathcal U\) is uniform on the unit sphere \(S^{k-1}\), \(R\ge0\) is independent of \(\mathcal U\), and \(R^2\) has density proportional to \(s^{k/2-1}g(s)\) on \((0,\infty)\).
Consequently \(R^2=B^\top\Sigma^{-1}B\) almost surely, and
\begin{equation}
\label{eq:app-radial-moments}
\Exp(B)=0,
\qquad
\Cov(B)=\frac{\Exp(R^2)}{k}\,\Sigma,
\end{equation}
whenever \(\Exp(R^2)<\infty\).
The normalization \(\Exp(R^2)=k\) is therefore equivalent to \(\Cov(B)=\Sigma\), and we adopt it for the unconditional limit \(B\), so that \(\Sigma_\ast\) is simultaneously its scatter and covariance. Conditional laws below may instead retain a fixed quadratic shape matrix and absorb their scale into the conditional generator; that shape matrix need not equal the conditional covariance.
\end{lemma}

\begin{proof}
Put \(Y=\Sigma^{-1/2}B\). By the change-of-variables formula \(Y\) has density \(c_{k,g}\,g(\norm y^2)\) on \(\R^k\).
Let \(\sigma_{k-1}\) be surface measure on \(S^{k-1}\), of total mass \(\abs{S^{k-1}}=2\pi^{k/2}/\Gamma(k/2)\); the polar-coordinates formula
\[
\int_{\R^k}f(y)\,dy=\int_0^\infty\!\!\int_{S^{k-1}}f(ru)\,r^{k-1}\,\sigma_{k-1}(du)\,dr
\]
holds for every nonnegative Borel \(f\).
Since \(\Prob(Y=0)=0\), the variables \(R=\norm Y\) and \(\mathcal U=Y/\norm Y\) are almost surely defined.
For Borel sets \(A\subseteq(0,\infty)\) and \(E\subseteq S^{k-1}\), the formula applied to \(f(y)=c_{k,g}\,g(\norm y^2)\ind\{\norm y\in A,\ y/\norm y\in E\}\) gives
\[
\Prob(R\in A,\ \mathcal U\in E)
=c_{k,g}\int_Ag(r^2)\,r^{k-1}\,dr\;\sigma_{k-1}(E)
=\Prob(R\in A)\,\frac{\sigma_{k-1}(E)}{\abs{S^{k-1}}},
\]
the second equality following from the first with \(E=S^{k-1}\).
Hence \(R\) and \(\mathcal U\) are independent, \(\mathcal U\) is uniform on \(S^{k-1}\), and \(R\) has density \(c_{k,g}\abs{S^{k-1}}\,g(r^2)\,r^{k-1}\) on \((0,\infty)\).
The substitution \(s=r^2\) shows that \(R^2\) has density \(\tfrac12c_{k,g}\abs{S^{k-1}}\,s^{k/2-1}g(s)\), which is the stated law; the normalizing constant in \eqref{eq:app-elliptical-density} is exactly the statement that this density integrates to one.
Moreover \(B=\Sigma^{1/2}Y=R\,\Sigma^{1/2}\mathcal U\) and \(B^\top\Sigma^{-1}B=\norm Y^2=R^2\).

For the moments, coordinate sign changes and coordinate permutations are orthogonal maps that preserve \(\sigma_{k-1}\), so \(\mathcal U\) has the same law as each such image of itself.
Hence \(\Exp\,\mathcal U_i=0\), \(\Exp\,\mathcal U_i\mathcal U_j=0\) for \(i\ne j\), and \(\Exp\,\mathcal U_i^2\) does not depend on \(i\); since \(\sum_i\mathcal U_i^2=1\), \(\Exp(\mathcal U\mathcal U^\top)=k^{-1}I_k\).
If \(\Exp(R^2)<\infty\), then \(\Exp R<\infty\), and independence gives \(\Exp B=\Exp(R)\,\Sigma^{1/2}\Exp\,\mathcal U=0\) and \(\Cov(B)=\Exp(R^2)\,\Sigma^{1/2}\Exp(\mathcal U\mathcal U^\top)\Sigma^{1/2}=k^{-1}\Exp(R^2)\Sigma\).
\end{proof}

\begin{lemma}[Weighted orthogonal projection]
\label{lem:app-weighted-projection}
Let \(J\in\R^{k\times d}\) have full column rank and \(\Sigma\succ0\).
With \(K=J^\top\Sigma^{-1}J\) and \(P=JK^{-1}J^\top\Sigma^{-1}\), we have \(P^2=P\), \(\range(P)=\range(J)\),
\begin{equation}
\label{eq:app-weighted-orthogonality}
J^\top\Sigma^{-1}(I_k-P)=0,
\qquad
P^\top\Sigma^{-1}=\Sigma^{-1}P,
\end{equation}
so \(P\) is the orthogonal projection onto \(\range(J)\) under \(\langle x,y\rangle_{\Sigma^{-1}}=x^\top\Sigma^{-1}y\); and \(M=\Sigma^{-1}P\) is symmetric, nonnegative definite, of rank \(d\).
\end{lemma}

\begin{proof}
\(K\succ0\) is invertible because \(J\) has full column rank and \(\Sigma^{-1}\succ0\).
Then \(P^2=JK^{-1}(J^\top\Sigma^{-1}J)K^{-1}J^\top\Sigma^{-1} =JK^{-1}KK^{-1}J^\top\Sigma^{-1}=P\).
Since \(P=J(K^{-1}J^\top\Sigma^{-1})\) we get \(\range(P)\subseteq\range(J)\), and \(PJ=JK^{-1}K=J\) gives the reverse inclusion.
Next \(J^\top\Sigma^{-1}P=KK^{-1}J^\top\Sigma^{-1}=J^\top\Sigma^{-1}\), which is the first identity in \eqref{eq:app-weighted-orthogonality}, and \(P^\top\Sigma^{-1}=\Sigma^{-1}JK^{-1}J^\top\Sigma^{-1}=\Sigma^{-1}P\), the second.
Finally \(M=\Sigma^{-1}JK^{-1}J^\top\Sigma^{-1}\) is symmetric, and
\[
x^\top Mx
=(J^\top\Sigma^{-1}x)^\top K^{-1}(J^\top\Sigma^{-1}x)\ge0
\]
since \(K^{-1}\succ0\); its rank equals \(\rank(J)=d\).
\end{proof}

\begin{lemma}[Projected Mahalanobis identity]
\label{lem:app-MH-identity}
In the notation of Lemma~\ref{lem:app-weighted-projection}, for every \(z\in\R^k\),
\begin{equation}
\label{eq:app-MH-identity}
z^\top Mz
=
(Pz)^\top\Sigma^{-1}(Pz)
=
\norm{K^{-1/2}J^\top\Sigma^{-1}z}^2 .
\end{equation}
\end{lemma}

\begin{proof}
By \eqref{eq:app-weighted-orthogonality}, \((Pz)^\top\Sigma^{-1}(Pz)=z^\top P^\top\Sigma^{-1}Pz =z^\top\Sigma^{-1}P^2z=z^\top Mz\).
Expanding \(M\) gives \(z^\top Mz=(J^\top\Sigma^{-1}z)^\top K^{-1}(J^\top\Sigma^{-1}z)\), which is the stated squared Euclidean norm.
\end{proof}

\begin{lemma}[Marginal generator]
\label{lem:app-marginal-generator}
Let \(Y\sim\Ell_k(0,I_k,g)\) and let \(\Pi_j\) be a Euclidean orthogonal projection of rank \(1\le j\le k\).
Then \(\Pi_jY\), viewed on \(\range(\Pi_j)\), is elliptical, and for \(j<k\) its generator has the following almost-everywhere representation:
\begin{equation}
\label{eq:app-marginal-generator}
g_{k\to j}(t)
=
\frac{\pi^{(k-j)/2}}{\Gamma\{(k-j)/2\}}
\int_0^\infty v^{(k-j)/2-1}g(t+v)\,dv,
\qquad t\ge0,
\end{equation}
with \(g_{k\to k}=g\).
In particular the law of \(\Pi_jY\) does not depend on which \(j\)-dimensional subspace is used.
\end{lemma}

\begin{proof}
We first show that the law of \(\Pi_jY\), expressed in orthonormal coordinates of its range, depends only on \(j\).
If \(\Pi\) and \(\Pi'\) are Euclidean orthogonal projections of rank \(j\), choose an orthogonal \(O\) that maps an orthonormal basis of \(\range(\Pi)\) onto one of \(\range(\Pi')\); then \(\Pi'=O\Pi O^\top\).
The density of \(Y\) depends on \(y\) only through \(\norm y\), so \(O^\top Y\overset{d}{=}Y\), and therefore \(\Pi'Y=O\Pi O^\top Y\overset{d}{=}O\Pi Y\), which is the image of \(\Pi Y\) under the isometry \(O\) from \(\range(\Pi)\) onto \(\range(\Pi')\).
It thus suffices to take \(Y=(Y_1,Y_2)\in\R^j\times\R^{k-j}\) and \(\Pi_jY=Y_1\).
The marginal density at \(x\) is proportional to \(\int_{\R^{k-j}}g(\norm x^2+\norm y^2)\,dy\).
Passing to polar coordinates in \(\R^{k-j}\), whose unit sphere has surface area \(2\pi^{(k-j)/2}/\Gamma\{(k-j)/2\}\), this is proportional to \(\int_0^\infty r^{k-j-1}g(\norm x^2+r^2)\,dr\), and substituting \(v=r^2\), so that \(r^{k-j-1}dr=\tfrac12v^{(k-j)/2-1}dv\), gives \eqref{eq:app-marginal-generator}.
The result depends on \(x\) only through \(\norm x^2\), which is ellipticity.
\end{proof}

\begin{lemma}[Monotonicity of marginal generators]
\label{lem:app-marginal-monotonicity}
Under Assumption~\ref{ass:local-elliptical} every \(g_{k\to j}\) is continuous and strictly decreasing on the interior of its support, and that support coincides with the support of \(g\).
\end{lemma}

\begin{proof}
For \(j=k\) the conclusion is part of Assumption~\ref{ass:local-elliptical}. Let \(j<k\), put \(a=(k-j)/2>0\), and write \(s_g\) for the endpoint of the support. If \(s_g<\infty\), changing \(g\) at the single point \(s_g\) does not change the distribution, so we set \(g(s_g)=0\).

We first verify finiteness without assuming the conclusion. Since \(g(0)<\infty\) and \(g\) is nonincreasing,
\[
\int_0^1 v^{a-1}g(t+v)\,dv\le \frac{g(0)}a
\qquad(t\ge0).
\]
For \(v\ge1\), \(v^{a-1}g(t+v)\le v^{a-1}g(v)\le v^{k/2-1}g(v)\), whose integral is finite by \eqref{eq:app-elliptical-density}. Thus \eqref{eq:app-marginal-generator} is finite for every \(t\ge0\).

For \(0\le t_1<t_2<s_g\), the difference of the two integrands is nonnegative. It is strictly positive for every \(0<v<s_g-t_2\), because both arguments lie in the interval where \(g\) is strictly decreasing. Integration therefore gives \(g_{k\to j}(t_1)>g_{k\to j}(t_2)\). The integral is positive for \(t<s_g\) and zero for \(t\ge s_g\), so the supports agree, except possibly at the single endpoint \(s_g\), which carries no probability.

Finally, if \(t_n\to t\) with \(t_n,t\ge0\), then \(g(t_n+v)\to g(t+v)\) for almost every \(v>0\): the possible exception \(t+v=s_g\) is a singleton. The integrable dominating function
\[
g(0)v^{a-1}\ind\{0<v<1\}
+v^{k/2-1}g(v)\ind\{v\ge1\}
\]
works for every \(n\). Dominated convergence proves continuity, in particular on the interior of the support.
\end{proof}

\begin{lemma}[Linear images of an elliptical vector]
\label{lem:app-elliptical-image}
Let \(B\sim\Ell_k(0,\Sigma_\ast,g)\) and let \(A\in\R^{k\times d}\) have rank \(d\).
Then \(A^\top B\) is elliptical on \(\R^d\) with scatter \(A^\top\Sigma_\ast A\succ0\) and generator \(g_{k\to d}\), so \((A^\top\Sigma_\ast A)^{-1/2}A^\top B\) is the standardized \(d\)-dimensional elliptical marginal.
\end{lemma}

\begin{proof}
Write \(B=\Sigma_\ast^{1/2}Y\) with \(Y\sim\Ell_k(0,I_k,g)\), so \(A^\top B=A^\top\Sigma_\ast^{1/2}Y\).
The matrix \(A^\top\Sigma_\ast^{1/2}\in\R^{d\times k}\) has rank \(d\); factor it as \(T\Pi\), where \(\Pi\) has orthonormal rows spanning the same row space and \(T\in\R^{d\times d}\) is nonsingular.
Then \(\Pi Y\) is the projection of \(Y\) onto a \(d\)-dimensional subspace, elliptical with identity scatter and generator \(g_{k\to d}\) by Lemma~\ref{lem:app-marginal-generator}, and \(A^\top B=T(\Pi Y)\) is its image under a nonsingular linear map, which changes only the scatter.
Computing that scatter, \(TT^\top=A^\top\Sigma_\ast^{1/2}\Pi^\top\Pi\Sigma_\ast^{1/2}A =A^\top\Sigma_\ast A\), since \(\Pi^\top\Pi\) acts as the identity on the row space of \(A^\top\Sigma_\ast^{1/2}\).
Positive definiteness follows from \(\Sigma_\ast\succ0\) and \(\rank(A)=d\).
\end{proof}

\begin{lemma}[Radial law of the projected Mahalanobis statistic]
\label{lem:app-MH-radial}
With \(P_\ast\) and \(M_\ast\) as in \eqref{eq:sec3-Pstar}, the variable \(B^\top M_\ast B\) has the squared radial law of the standardized \(m\)-dimensional elliptical marginal, whose \((1-\alpha)\)-quantile is \(c_{m,\alpha}\).
Consequently \(\Prob(B^\top M_\ast B\le c_{m,\alpha})=1-\alpha\).
\end{lemma}

\begin{proof}
By Lemma~\ref{lem:app-MH-identity}, \(B^\top M_\ast B=\norm U^2\) with \(U=K_\ast^{-1/2}J_\ast^\top\Sigma_\ast^{-1}B\).
Its scatter is
\[
K_\ast^{-1/2}J_\ast^\top\Sigma_\ast^{-1}
\Sigma_\ast
\Sigma_\ast^{-1}J_\ast K_\ast^{-1/2}
=
K_\ast^{-1/2}K_\ast K_\ast^{-1/2}
=I_m,
\]
so \(U\) is the standardized \(m\)-dimensional marginal by Lemma~\ref{lem:app-elliptical-image} with \(A=\Sigma_\ast^{-1}J_\ast K_\ast^{-1/2}\), which has rank \(m\).
The quantile statement is the definition of \(c_{m,\alpha}\), and the probability is exactly \(1-\alpha\) because Assumption~\ref{ass:local-elliptical} makes the radial distribution function continuous at that quantile.
\end{proof}

\begin{lemma}[Minimum-volume radial region]
\label{lem:app-HDR}
Let \(Y\in\R^d\) have density \(f_Y(y)=C\abs{\Omega}^{-1/2}\varphi(y^\top\Omega^{-1}y)\) with \(\Omega\succ0\) and \(\varphi\) positive, continuous and strictly decreasing on \([0,s_\varphi)\) and zero on \((s_\varphi,\infty)\) for some \(s_\varphi\in(0,\infty]\), and let \(0<\alpha<1\) and \(c\) satisfy \(\Prob(Y^\top\Omega^{-1}Y\le c)=1-\alpha\).
Then \(\varphi(c)>0\), and among all Borel \(D\subseteq\R^d\) with \(\Prob(Y\in D)\ge1-\alpha\) the ellipsoid \(D_\alpha=\{y:y^\top\Omega^{-1}y\le c\}\) has minimum Lebesgue volume,
\begin{equation}
\label{eq:app-HDR-volume}
\Leb_d(D_\alpha)=\omega_dc^{d/2}\det(\Omega)^{1/2},
\end{equation}
and any minimizer agrees with \(D_\alpha\) up to a \(\Leb_d\)-null set.
\end{lemma}

\begin{proof}
First \(\varphi(c)>0\).
Indeed \(\Prob(Y^\top\Omega^{-1}Y>c)=\alpha>0\) forces \(c<\sup\{t:\varphi(t)>0\}\), and \(c>0\) because the law is nondegenerate, so \(c\) is interior to the support of \(\varphi\), where \(\varphi>0\).

Substitute \(u=\Omega^{-1/2}y\), so that \(U=\Omega^{-1/2}Y\) has density proportional to \(\varphi(\norm u^2)\) and \(D_\alpha\) becomes \(C_\alpha=\{u:\norm u^2\le c\}\).
Set \(t_\alpha=C\varphi(c)>0\).
Monotonicity gives \(f_U\ge t_\alpha\) on \(C_\alpha\) and \(f_U\le t_\alpha\) off it, with strict inequalities away from the boundary \(\{\norm u^2=c\}\), which is \(\Leb_d\)-null.

Let \(A\) be Borel with \(\Prob(U\in A)\ge\Prob(U\in C_\alpha)\).
Canceling the integral over \(A\cap C_\alpha\) gives \(\int_{A\setminus C_\alpha}f_U\ge\int_{C_\alpha\setminus A}f_U\), whence
\[
t_\alpha\Leb_d(A\setminus C_\alpha)
\ge
\int_{A\setminus C_\alpha}f_U
\ge
\int_{C_\alpha\setminus A}f_U
\ge
t_\alpha\Leb_d(C_\alpha\setminus A),
\]
and dividing by \(t_\alpha>0\) yields \(\Leb_d(A)\ge\Leb_d(C_\alpha)\).
If equality holds then \(\Leb_d(A\setminus C_\alpha)=\Leb_d(C_\alpha\setminus A)\) and every inequality above is an equality; were \(\Leb_d(A\setminus C_\alpha)>0\), strictness of \(f_U<t_\alpha\) almost everywhere on \(A\setminus C_\alpha\) would make the first inequality strict.
Hence both symmetric differences are null.

Finally \(D_\alpha=\Omega^{1/2}C_\alpha\), the map \(y=\Omega^{1/2}u\) has Jacobian \(\det(\Omega)^{1/2}\), and \(\Leb_d(C_\alpha)=\omega_dc^{d/2}\), giving \eqref{eq:app-HDR-volume}.
Since every competing set transforms by the same Jacobian, the minimum-volume property transfers back.
\end{proof}

\begin{lemma}[Strict ordering of projected radial cutoffs]
\label{lem:app-radial-monotonicity}
Under Assumption~\ref{ass:local-elliptical}, if \(1\le j<\ell\le k\) then
\begin{equation}
\label{eq:app-radial-monotonicity}
c_{j,\alpha}<c_{\ell,\alpha}.
\end{equation}
\end{lemma}

\begin{proof}
Let \(Y\sim\Ell_k(0,I_k,g)\) and choose nested subspaces \(V_j\subset V_\ell\subseteq\R^k\) of dimensions \(j<\ell\), with Euclidean projections \(\Pi_j,\Pi_\ell\) satisfying \(\Pi_j\Pi_\ell=\Pi_j\).
By Lemma~\ref{lem:app-marginal-generator} and the definition of the cutoffs, \(X_j=\norm{\Pi_jY}^2\) and \(X_\ell=\norm{\Pi_\ell Y}^2\) have \((1-\alpha)\)-quantiles \(c_{j,\alpha}\) and \(c_{\ell,\alpha}\); write \(F_j\) and \(F_\ell\) for their distribution functions, which are continuous by Assumption~\ref{ass:local-elliptical}.

By Lemma~\ref{lem:app-radial-representation}, \(Y=R\,\mathcal U\) with \(R>0\) almost surely, \(\mathcal U\) uniform on \(S^{k-1}\), and \(R\) independent of \(\mathcal U\).
Put \(A=\norm{\Pi_j\mathcal U}^2\) and \(D=\norm{\Pi_\ell\mathcal U}^2\), so that \(X_j=R^2A\), \(X_\ell=R^2D\) and \(0\le A\le D\le1\).
The sets \(\{u\in S^{k-1}:\Pi_\ell u\in V_j\}\) and \(\{u\in S^{k-1}:\Pi_\ell u=0\}\) are the intersections of \(S^{k-1}\) with the proper linear subspaces \(V_j\oplus V_\ell^\perp\) and \(V_\ell^\perp\), and therefore have surface measure zero.
Since \(D-A=\norm{(\Pi_\ell-\Pi_j)\mathcal U}^2\) vanishes exactly when \(\Pi_\ell\mathcal U\in V_j\), it follows that \(D>0\) and \(A<D\) almost surely.

Fix \(c=c_{\ell,\alpha}>0\).
Because \(X_j\le X_\ell\), we have \(\{X_\ell\le c\}\subseteq\{X_j\le c\}\), so \(F_j(c)-F_\ell(c)=\Prob(X_j\le c<X_\ell)\); by the independence of \(R\) and \(\mathcal U\) and Fubini's theorem,
\begin{equation}
\label{eq:app-radial-gap}
F_j(c)-F_\ell(c)=\Exp\bigl[G(c/D,\,c/A)\bigr],
\qquad
G(x,y)=\Prob(x<R^2\le y),
\end{equation}
with the convention \(c/0=+\infty\).
Let \(s_g=\sup\{s:g(s)>0\}\in(0,\infty]\).
By Lemma~\ref{lem:app-radial-representation}, \(R^2\) has density proportional to \(s^{k/2-1}g(s)\), which is positive on \((0,s_g)\) by Assumption~\ref{ass:local-elliptical} and zero beyond; hence \(R^2\le s_g\) almost surely, and \(G(x,y)>0\) whenever \(0<x<y\) and \(x<s_g\).
Moreover \(\alpha=\Prob(X_\ell>c)=\Exp\{\Prob(R^2>c/D\mid\mathcal U)\}>0\), and the conditional probability vanishes on \(\{c/D\ge s_g\}\); therefore \(\Prob(c/D<s_g)>0\).
On that event \(c/D<c/A\) almost surely, so the integrand in \eqref{eq:app-radial-gap} is strictly positive on an event of positive probability, and
\[
F_j(c_{\ell,\alpha})>F_\ell(c_{\ell,\alpha})=1-\alpha .
\]
If \(c_{\ell,\alpha}\le c_{j,\alpha}\), monotonicity would give \(F_j(c_{\ell,\alpha})\le F_j(c_{j,\alpha})=1-\alpha\), a contradiction; hence \(c_{j,\alpha}<c_{\ell,\alpha}\).
\end{proof}

\begin{lemma}[Determinant monotonicity]
\label{lem:app-det}
If \(A,B\in\R^{p\times p}\) are symmetric with \(B\succ0\) and \(A\succeq B\), then \(\det A\ge\det B\), with equality if and only if \(A=B\).
\end{lemma}

\begin{proof}
Put \(C=B^{-1/2}AB^{-1/2}\), symmetric with \(C\succeq I_p\), so every eigenvalue of \(C\) is at least one and \(\det A/\det B=\det C=\prod_j\lambda_j(C)\ge1\).
Equality forces all eigenvalues to equal one, hence \(C=I_p\) because \(C\) is symmetric, hence \(A=B\).
The converse is immediate.
\end{proof}

\begin{lemma}[Volume transfer]
\label{lem:app-volume-transfer}
Let \(B_0\subseteq V_\ast\) be bounded and Borel and, for \(v\in\R^k\), set \(H_{B_0}(v)=\{h\in\R^m:P_\ast v-J_\ast h\in B_0\}\).
Then
\begin{equation}
\label{eq:app-volume-transfer}
\Leb_m\{H_{B_0}(v)\}
=
\det(K_\ast)^{-1/2}\,
\Leb_{V_\ast}^{(\Sigma_\ast^{-1})}(B_0),
\end{equation}
where the tangent-space volume is measured after whitening by \(\Sigma_\ast^{-1/2}\).
In particular, when \(\Leb_{V_\ast}^{(\Sigma_\ast^{-1})}(B_0)>0\), the ratio \(\Leb_m\{H_{B_0}(v)\}/\Leb_{V_\ast}^{(\Sigma_\ast^{-1})}(B_0)\) depends neither on \(B_0\) nor on \(v\).
\end{lemma}

\begin{proof}
Consider \(T(h)=\Sigma_\ast^{-1/2}J_\ast h\), a linear bijection from \(\R^m\) onto the \(m\)-dimensional whitened tangent space \(\Sigma_\ast^{-1/2}V_\ast\).
Its Gram matrix is \(T^\top T=J_\ast^\top\Sigma_\ast^{-1}J_\ast=K_\ast\), so its \(m\)-dimensional Jacobian is \(\det(K_\ast)^{1/2}\).
The condition \(P_\ast v-J_\ast h\in B_0\) is, after whitening, \(T(h)\in\Sigma_\ast^{-1/2}(P_\ast v-B_0)\); translation and reflection preserve volume, so the linear change-of-variables formula gives \eqref{eq:app-volume-transfer}.
\end{proof}

\subsection{Perturbation and Hausdorff preliminaries}
\label{app:perturbation}

The local expansions of Supplements~\ref{app:proof-MH} and~\ref{app:proof-PW} all have the same shape: a quadratic form is evaluated at an argument and with a matrix that are each known only up to an error, and the error in the resulting scalar must be controlled.
Rather than repeat the estimate, we isolate it once as a deterministic inequality.
The same is done for the two facts about Hausdorff distance that the sandwich arguments use.

\begin{lemma}[Quadratic-form perturbation]
\label{lem:app-quadratic-perturbation}
Let \(u,v\in\R^k\) and let \(A,A_0\in\R^{k\times k}\) be symmetric.
Put \(\Delta=u-v\).
Then
\begin{equation}
\label{eq:app-quad-identity}
u^\top Au-v^\top A_0v
=
\Delta^\top A\Delta
+2v^\top A\Delta
+v^\top(A-A_0)v,
\end{equation}
and consequently
\begin{equation}
\label{eq:app-quad-bound}
\bigl|u^\top Au-v^\top A_0v\bigr|
\le
\norm{A}_{\mathrm{op}}\norm\Delta^2
+2\norm{A}_{\mathrm{op}}\norm v\,\norm\Delta
+\norm{A-A_0}_{\mathrm{op}}\norm v^2 .
\end{equation}
In particular, if \(\{u_n\},\{v_n\},\{A_n\}\) are random with \(\norm{u_n-v_n}=o_P(\delta_n)\), \(\norm{A_n-A_0}_{\mathrm{op}}=o_P(\eta_n)\) and \(\norm{v_n}=O_P(r_n)\) for deterministic positive sequences \(\delta_n,\eta_n,r_n\) with \(\eta_n=O(1)\), and if \(A_0\) is fixed, then
\begin{equation}
\label{eq:app-quad-rate}
\bigl|u_n^\top A_nu_n-v_n^\top A_0v_n\bigr|
=
o_P\bigl(\delta_n^2+\delta_nr_n+\eta_nr_n^2\bigr).
\end{equation}
All three statements hold uniformly over an index set whenever the hypotheses do, since \eqref{eq:app-quad-bound} is pointwise in the index.
\end{lemma}

\begin{proof}
Substituting \(u=v+\Delta\) and expanding, \(u^\top Au=v^\top Av+2v^\top A\Delta+\Delta^\top A\Delta\); subtracting \(v^\top A_0v\) and writing \(v^\top Av-v^\top A_0v=v^\top(A-A_0)v\) gives \eqref{eq:app-quad-identity}.
The bound \eqref{eq:app-quad-bound} follows from \(\abs{x^\top My}\le\norm M_{\mathrm{op}}\norm x\norm y\) applied to each of the three terms, using symmetry of \(A\) for the middle one.

For \eqref{eq:app-quad-rate}, note that \(\norm{A_n}_{\mathrm{op}}\le\norm{A_0}_{\mathrm{op}}+\norm{A_n-A_0}_{\mathrm{op}}=O_P(1)\) because \(\eta_n=O(1)\).
Then \eqref{eq:app-quad-bound} gives the three terms \(O_P(1)o_P(\delta_n^2)\), \(O_P(1)O_P(r_n)o_P(\delta_n)\) and \(o_P(\eta_n)O_P(r_n^2)\), whose sum is \(o_P(\delta_n^2+\delta_nr_n+\eta_nr_n^2)\).
Uniformity holds because the argument uses only the pointwise inequality \eqref{eq:app-quad-bound} and the stated uniform rates.

The condition \(\eta_n=O(1)\) cannot be dropped.
Take \(k=1\), \(A_0=1\), \(A_n=n+1\), \(u_n=n^{-1/2}\), \(v_n=0\), \(\delta_n=1\), \(\eta_n=n^2\) and \(r_n=n^{-1}\).
Then \(\abs{u_n-v_n}=n^{-1/2}=o(\delta_n)\), \(\abs{A_n-A_0}=n=o(\eta_n)\) and \(v_n=O(r_n)\), but \(u_n^\top A_nu_n-v_n^\top A_0v_n=1+1/n\) and \(\delta_n^2+\delta_nr_n+\eta_nr_n^2=2+1/n\); the ratio tends to \(1/2\), so \eqref{eq:app-quad-rate} fails.
\end{proof}

Two instances are used repeatedly, and they explain where the rate conditions of Assumption~\ref{ass:PW-rates} come from.
On a fixed ball, \(r_n=1\), \(\delta_n=\eta_n=1\), and \eqref{eq:app-quad-rate} is simply \(o_P(1)\): that is Lemma~\ref{lem:app-MH-local}.
On the penalized scale, \(r_n=\lambda_n^{-1/2}\), so the last term of \eqref{eq:app-quad-rate} is \(o_P(\eta_n\lambda_n^{-1})\) and multiplying by the penalty weight \(\lambda_n\) leaves \(o_P(\eta_n)\); with \(\eta_n=1\) this is the content of Lemma~\ref{lem:app-PW-MH-expansion}.
The middle term is \(o_P(\delta_n\lambda_n^{-1/2})\), which is \(o_P(1)\) when \(\delta_n=O(\lambda_n^{1/2})\).
In the Wald expansion, the assumed direction error \(o_P(\lambda_n^{1/2})\) of \eqref{eq:sec3-C-rate}, multiplied by nuisance deviations of order \(O_P(\lambda_n^{-1/2})\), therefore gives an \(o_P(1)\) perturbation of the projected argument.
The bound shows that this rate suffices; it does not show that the rate is necessary.

\begin{lemma}[Hausdorff distance under affine maps and nesting]
\label{lem:app-hausdorff-tools}
Let \(S,S_1,S_2,E\subseteq\R^d\) be nonempty and compact.
\begin{enumerate}[label=\upshape(\roman*),leftmargin=*]
\item \emph{Translation invariance and linear maps.}
For \(x\in\R^d\), \(d_H(x+S_1,x+S_2)=d_H(S_1,S_2)\); and for \(T\in\R^{d\times d}\), \(d_H(TS_1,TS_2)\le\norm T_{\mathrm{op}}\,d_H(S_1,S_2)\).
\item \emph{Balls.}
For \(r_1,r_2\ge0\), \(d_H\{\overline B(0,r_1),\overline B(0,r_2)\}=\abs{r_1-r_2}\).
\item \emph{Nesting.}
If \(S_1\subseteq S\subseteq S_2\) then
\begin{equation}
\label{eq:app-hausdorff-nesting}
d_H(S,E)\le\max\bigl\{d_H(S_1,E),\,d_H(S_2,E)\bigr\}.
\end{equation}
\end{enumerate}
\end{lemma}

\begin{proof}
(i) Translation invariance is immediate from \(\norm{(x+s_1)-(x+s_2)}=\norm{s_1-s_2}\).
For the linear map, fix \(s_1\in S_1\) and choose \(s_2\in S_2\) with \(\norm{s_1-s_2}=d(s_1,S_2)\), possible by compactness; then \(d(Ts_1,TS_2)\le\norm{Ts_1-Ts_2}\le\norm T_{\mathrm{op}}d(s_1,S_2)\).
Taking suprema over \(s_1\) bounds the directed distance from \(TS_1\) to \(TS_2\) by \(\norm T_{\mathrm{op}}\) times that from \(S_1\) to \(S_2\), and symmetrically; the maximum of the two gives the claim.

(ii) Assume \(r_1\le r_2\).
Every point of \(\overline B(0,r_1)\) lies in \(\overline B(0,r_2)\), so the directed distance from the first to the second is zero.
For the reverse, a point \(y\) with \(\norm y=r_2\) has \(d(y,\overline B(0,r_1))=r_2-r_1\), attained at \(r_1y/r_2\), and no point of \(\overline B(0,r_2)\) is farther; hence \(d_H=r_2-r_1=\abs{r_1-r_2}\).

(iii) Since \(S\subseteq S_2\), every \(s\in S\) lies in \(S_2\), so \(\sup_{s\in S}d(s,E)\le\sup_{s\in S_2}d(s,E)\le d_H(S_2,E)\).
Since \(S_1\subseteq S\), for every \(e\in E\) we have \(d(e,S)\le d(e,S_1)\), so \(\sup_{e\in E}d(e,S)\le\sup_{e\in E}d(e,S_1)\le d_H(S_1,E)\).
The Hausdorff distance is the maximum of the two directed distances, which gives \eqref{eq:app-hausdorff-nesting}.
\end{proof}

Part (iii) is what makes every sandwich argument in this paper legitimate, and it requires no regularity of the middle set \(S\): the accepted repro region is a sublevel set of a discontinuous rank statistic and need be neither convex nor connected, so any argument that implicitly assumed otherwise would be unsound.
The next lemma is the specialization to concentric ellipsoids that the local-shape lemmas use, and it now follows from (i)--(iii) rather than from a direct computation.

\begin{lemma}[Hausdorff and volume convergence from a quadratic sandwich]
\label{lem:app-sandwich}
Let \(A\succ0\), let \(x_n\in\R^d\) be random, let \(c>0\) and suppose random sets \(H_n\) satisfy, with probability tending to one,
\begin{equation}
\label{eq:app-general-sandwich}
\{h:(h-x_n)^\top A(h-x_n)\le c-\varepsilon_n\}
\subseteq H_n\subseteq
\{h:(h-x_n)^\top A(h-x_n)\le c+\varepsilon_n\},
\end{equation}
with \(\varepsilon_n\ge0\) and \(\varepsilon_n=o_P(1)\).
Then \(H_n\) is nonempty with probability tending to one, \(d_H(H_n,\{h:(h-x_n)^\top A(h-x_n)\le c\})\pto0\), and \(\Leb_d(H_n)\pto\omega_dc^{d/2}\det(A)^{-1/2}\).
\end{lemma}

\begin{proof}
Write \(E(\varrho)=x_n+A^{-1/2}\overline B(0,\sqrt\varrho)\), so that \(\{h:(h-x_n)^\top A(h-x_n)\le\varrho\}=E(\varrho)\): indeed \(h\in E(\varrho)\) iff \(h=x_n+A^{-1/2}y\) with \(\norm y\le\sqrt\varrho\), and then \((h-x_n)^\top A(h-x_n)=\norm y^2\le\varrho\).

On the event \(0\le\varepsilon_n<c\), whose probability tends to one because \(\varepsilon_n=o_P(1)\) and \(c>0\), the inner set \(E(c-\varepsilon_n)\) is a nondegenerate ellipsoid, so \(H_n\supseteq E(c-\varepsilon_n)\neq\varnothing\).

By Lemma~\ref{lem:app-hausdorff-tools}(i)--(ii), for \(\varrho_1,\varrho_2>0\),
\[
d_H\{E(\varrho_1),E(\varrho_2)\}
\le
\norm{A^{-1/2}}_{\mathrm{op}}
\,d_H\bigl\{\overline B(0,\sqrt{\varrho_1}),
\overline B(0,\sqrt{\varrho_2})\bigr\}
=
\norm{A^{-1/2}}_{\mathrm{op}}\bigl|\sqrt{\varrho_1}-\sqrt{\varrho_2}\bigr| .
\]
Applying this with \(\varrho_1=c\pm\varepsilon_n\) and \(\varrho_2=c\), and using \(\abs{\sqrt{c\pm\varepsilon_n}-\sqrt c} \le\varepsilon_n/\sqrt{c-\varepsilon_n}\to0\) on that event, gives \(d_H\{E(c\pm\varepsilon_n),E(c)\}=o_P(1)\).
Since \(E(c-\varepsilon_n)\subseteq H_n\subseteq E(c+\varepsilon_n)\), Lemma~\ref{lem:app-hausdorff-tools}(iii) with \(E=E(c)\) yields
\[
d_H\{H_n,E(c)\}
\le
\max\bigl[d_H\{E(c-\varepsilon_n),E(c)\},
d_H\{E(c+\varepsilon_n),E(c)\}\bigr]
=o_P(1),
\]
which is the Hausdorff conclusion; no regularity of \(H_n\) was used.

For the volume, the change of variables \(y=A^{1/2}(h-x_n)\) has Jacobian \(\det(A)^{1/2}\), so \(\Leb_d\{E(\varrho)\}=\omega_d\varrho^{d/2}\det(A)^{-1/2}\).
Monotonicity of Lebesgue measure and the sandwich give
\[
\omega_d(c-\varepsilon_n)^{d/2}\det(A)^{-1/2}
\le
\Leb_d(H_n)
\le
\omega_d(c+\varepsilon_n)^{d/2}\det(A)^{-1/2},
\]
and both bounds converge in probability to \(\omega_dc^{d/2}\det(A)^{-1/2}\) by the continuous mapping theorem, so the squeeze theorem for convergence in probability applies.
\end{proof}

The comparison classes of Definitions~\ref{def:MH-cylindrical-class}, \ref{def:equivariant-joint}, \ref{def:PW-linear-class} and~\ref{def:equivariant-target} are described through the sets that the scaled regions approach, and the following mode of convergence is used for this.

\begin{definition}[Approximation from inside and outside]
\label{def:sandwich}
For \(G\subseteq\R^d\) and \(\varepsilon>0\), let \(G^{+\varepsilon}=\{x:\operatorname{dist}(x,G)\le\varepsilon\}\) and \(G^{-\varepsilon}=\{x:\operatorname{dist}(x,\R^d\setminus G)>\varepsilon\}\).
Random sets \(H_n\subseteq\R^d\) approach random sets \(G_n\subseteq\R^d\) from inside and outside if \(\Prob(G_n^{-\varepsilon}\subseteq H_n\subseteq G_n^{+\varepsilon})\to1\) for every \(\varepsilon>0\).
In the proofs we also say that \(H_n\) is \emph{sandwiched} by \(G_n\).
\end{definition}

Unlike convergence in Hausdorff distance, sandwich convergence controls volume when the limiting set has a Lebesgue-null boundary (Lemma~\ref{lem:app-sandwich-volume}).
Hausdorff convergence alone would not suffice: the grid \(\{j/n:\abs j\le n\}\) converges to \([-1,1]\) in Hausdorff distance but has length zero.

\begin{lemma}[Volume convergence under sandwich convergence]
\label{lem:app-sandwich-volume}
Let \(G\subseteq\R^d\) be bounded and Borel with \(\Leb_d(\partial G)=0\), let \(x_n\) be random vectors, and suppose that random sets \(H_n\) are sandwiched by \(x_n+G\) in the sense of Definition~\ref{def:sandwich}.
Then \(\Leb_d(H_n)\pto\Leb_d(G)\).
Moreover, if \(H_n\) satisfies the quadratic sandwich \eqref{eq:app-general-sandwich}, then \(H_n\) is sandwiched by the ellipsoid \(\{h:(h-x_n)^\top A(h-x_n)\le c\}\).
\end{lemma}

\begin{proof}
Translation does not change Lebesgue measure, and \((x+G)^{\pm\varepsilon}=x+G^{\pm\varepsilon}\).
As \(\varepsilon\downarrow0\), the sets \(G^{+\varepsilon}\) decrease to the closure of \(G\) and the sets \(G^{-\varepsilon}\) increase to the interior of \(G\).
Since \(G\) is bounded and \(\Leb_d(\partial G)=0\), monotone convergence gives \(\Leb_d(G^{+\varepsilon})\downarrow\Leb_d(G)\) and \(\Leb_d(G^{-\varepsilon})\uparrow\Leb_d(G)\).
Given \(\delta>0\), choose \(\varepsilon\) with \(\Leb_d(G^{+\varepsilon})-\Leb_d(G^{-\varepsilon})<\delta\).
On the event \(x_n+G^{-\varepsilon}\subseteq H_n\subseteq x_n+G^{+\varepsilon}\), whose probability tends to one, \(\abs{\Leb_d(H_n)-\Leb_d(G)}<\delta\).

For the second statement write \(E(\varrho)=\{h:(h-x_n)^\top A(h-x_n)\le\varrho\}\) and fix \(\varepsilon>0\).
A point of \(E(c+\eta)\) lies within distance \(\norm{A^{-1/2}}_{\mathrm{op}}(\sqrt{c+\eta}-\sqrt c)\) of \(E(c)\), and a point outside \(E(c-\eta)\) lies within distance \(\norm{A^{-1/2}}_{\mathrm{op}}(\sqrt c-\sqrt{c-\eta})\) of the complement of \(E(c)\).
Choose \(\eta\in(0,c)\) so small that both distances are below \(\varepsilon\).
Then \(E(c)^{-\varepsilon}\subseteq E(c-\eta)\) and \(E(c+\eta)\subseteq E(c)^{+\varepsilon}\), and since \(\varepsilon_n<\eta\) with probability tending to one, \eqref{eq:app-general-sandwich} gives \(E(c)^{-\varepsilon}\subseteq H_n\subseteq E(c)^{+\varepsilon}\) with probability tending to one.
\end{proof}

\begin{lemma}[Projections are nonexpansive]
\label{lem:app-projection-Hausdorff}
Let \(\pi_\beta:\R^m\to\R^p\) be coordinate projection onto the target block.
For nonempty compact \(A,B\subseteq\R^m\), \(d_H\{\pi_\beta(A),\pi_\beta(B)\}\le d_H(A,B)\).
\end{lemma}

\begin{proof}
\(\pi_\beta\) is \(1\)-Lipschitz, and Hausdorff distance is nonexpansive under a \(1\)-Lipschitz map: if every point of \(A\) is within \(\delta\) of \(B\) then every point of \(\pi_\beta(A)\) is within \(\delta\) of \(\pi_\beta(B)\), and symmetrically.
\end{proof}

\subsection{Target--nuisance geometry}
\label{app:target-geometry}

Recall \(P_\eta\), \(\overline J_\beta\), \(\Ieff\) and \(C_\ast\) from \eqref{eq:sec3-Peta}--\eqref{eq:sec3-Ieff}, and write \(K_\ast\) in blocks conformably with \(J_\ast=(J_\beta,J_\eta)\).

\begin{lemma}[Nuisance-orthogonal identities]
\label{lem:app-C-identities}
Under Assumption~\ref{ass:local-elliptical} the identities \eqref{eq:sec3-C-identities} hold, and \(\Ieff\) satisfies \eqref{eq:sec3-Ieff-Schur}.
\end{lemma}

\begin{proof}
By Lemma~\ref{lem:app-weighted-projection} applied with \(J=J_\eta\), the matrix \(P_\eta\) is the \(\Sigma_\ast^{-1}\)-orthogonal projection onto \(\range(J_\eta)\), so \(J_\eta^\top\Sigma_\ast^{-1}(I_k-P_\eta)=0\) and hence \(C_\ast^\top J_\eta=\overline J_\beta^\top\Sigma_\ast^{-1}J_\eta=0\).
Next, \(J_\beta=P_\eta J_\beta+\overline J_\beta\) and the two terms are \(\Sigma_\ast^{-1}\)-orthogonal, so \(C_\ast^\top J_\beta =\overline J_\beta^\top\Sigma_\ast^{-1}J_\beta =\overline J_\beta^\top\Sigma_\ast^{-1}\overline J_\beta=\Ieff\), and similarly \(C_\ast^\top\Sigma_\ast C_\ast =\overline J_\beta^\top\Sigma_\ast^{-1}\overline J_\beta=\Ieff\).
Finally \(P_\eta J_\beta=J_\eta K_{\eta\eta}^{-1}K_{\eta\beta}\), so \(\overline J_\beta=J_\beta-J_\eta K_{\eta\eta}^{-1}K_{\eta\beta}\); substituting into the definition of \(\Ieff\) and expanding gives \(\Ieff=K_{\beta\beta}-2K_{\beta\eta}K_{\eta\eta}^{-1}K_{\eta\beta} +K_{\beta\eta}K_{\eta\eta}^{-1}K_{\eta\eta}K_{\eta\eta}^{-1}K_{\eta\beta} =K_{\beta\beta}-K_{\beta\eta}K_{\eta\eta}^{-1}K_{\eta\beta}\).
When \(q=0\) all statements hold trivially with \(P_\eta=0\) and \(\Ieff=K_\ast\).
\end{proof}

\begin{proof}[Proof of Lemma~\ref{lem:identification}]
Assumption~\ref{ass:local-elliptical} gives \(J_\ast\) of full column rank and \(\Sigma_\ast\succ0\), so for \(x\neq0\) we have \(J_\ast x\neq0\) and \(x^\top K_\ast x=(J_\ast x)^\top\Sigma_\ast^{-1}(J_\ast x)>0\); hence \(K_\ast\succ0\).
Any principal submatrix of a positive definite matrix is positive definite, so \(K_{\eta\eta}=I_{\eta\eta}\succ0\) when \(q>0\).
The Schur complement of a positive definite principal block of a positive definite matrix is positive definite, so \eqref{eq:sec3-Ieff-Schur} together with Lemma~\ref{lem:app-C-identities} gives \(\Ieff\succ0\); when \(q=0\), \(\Ieff=K_\ast\succ0\).
Finally \(\Ieff=\overline J_\beta^\top\Sigma_\ast^{-1}\overline J_\beta\succ0\) forces \(\overline J_\beta x\neq0\) for \(x\neq0\), so \(\overline J_\beta\) has full column rank \(p\).
\end{proof}

\begin{lemma}[Target component of the local center]
\label{lem:app-FWL}
With \(\widehat h_n=(\widehat h_{n,\beta},\widehat h_{n,\eta})\) as in \eqref{eq:sec3-hhat},
\begin{equation}
\label{eq:app-block-inverse}
(K_\ast^{-1})_{\beta\beta}=\Ieff^{-1},
\qquad
(K_\ast^{-1})_{\beta\eta}
=
-\Ieff^{-1}K_{\beta\eta}K_{\eta\eta}^{-1},
\end{equation}
and
\begin{equation}
\label{eq:app-FWL}
\widehat h_{n,\beta}=\Ieff^{-1}C_\ast^\top B_n=X_n .
\end{equation}
\end{lemma}

\begin{proof}
Equation \eqref{eq:app-block-inverse} is the block-inverse formula combined with \eqref{eq:sec3-Ieff-Schur}.
For \eqref{eq:app-FWL}, the normal equations \(K_\ast\widehat h_n=J_\ast^\top\Sigma_\ast^{-1}B_n\) give in the \(\eta\)-block \(K_{\eta\beta}\widehat h_{n,\beta}+K_{\eta\eta}\widehat h_{n,\eta} =J_\eta^\top\Sigma_\ast^{-1}B_n\), so \(\widehat h_{n,\eta} =K_{\eta\eta}^{-1}J_\eta^\top\Sigma_\ast^{-1}B_n -K_{\eta\eta}^{-1}K_{\eta\beta}\widehat h_{n,\beta}\).
Substituting this into the \(\beta\)-block equation \(K_{\beta\beta}\widehat h_{n,\beta}+K_{\beta\eta}\widehat h_{n,\eta} =J_\beta^\top\Sigma_\ast^{-1}B_n\) yields
\[
\Ieff\widehat h_{n,\beta}
=
\bigl\{J_\beta^\top-K_{\beta\eta}K_{\eta\eta}^{-1}J_\eta^\top\bigr\}
\Sigma_\ast^{-1}B_n
=
\overline J_\beta^\top\Sigma_\ast^{-1}B_n
=
C_\ast^\top B_n,
\]
where the middle equality uses \(\overline J_\beta=J_\beta-J_\eta K_{\eta\eta}^{-1}K_{\eta\beta}\) and symmetry of \(K_\ast\).
Multiplying by \(\Ieff^{-1}\) gives \eqref{eq:app-FWL}.
\end{proof}

\begin{lemma}[Profiling the full quadratic]
\label{lem:app-profile}
For \(h=(b,e)\) and \(\widetilde e_n(b)=\widehat h_{n,\eta} -K_{\eta\eta}^{-1}K_{\eta\beta}(b-X_n)\),
\begin{equation}
\label{eq:app-profile}
(h-\widehat h_n)^\top K_\ast(h-\widehat h_n)
=
\{e-\widetilde e_n(b)\}^\top K_{\eta\eta}\{e-\widetilde e_n(b)\}
+
(b-X_n)^\top\Ieff(b-X_n),
\end{equation}
so that \(\inf_{e\in\R^q}(h-\widehat h_n)^\top K_\ast(h-\widehat h_n) =(b-X_n)^\top\Ieff(b-X_n)\), attained uniquely at \(e=\widetilde e_n(b)\).
\end{lemma}

\begin{proof}
Put \(u=b-X_n\) and \(v=e-\widehat h_{n,\eta}\), so that by \eqref{eq:app-FWL} the quadratic equals \(u^\top K_{\beta\beta}u+2u^\top K_{\beta\eta}v+v^\top K_{\eta\eta}v\).
Completing the square in \(v\) gives
\[
(v+K_{\eta\eta}^{-1}K_{\eta\beta}u)^\top
K_{\eta\eta}
(v+K_{\eta\eta}^{-1}K_{\eta\beta}u)
+
u^\top(K_{\beta\beta}-K_{\beta\eta}K_{\eta\eta}^{-1}K_{\eta\beta})u,
\]
and the second matrix is \(\Ieff\) by \eqref{eq:sec3-Ieff-Schur}.
Since \(v+K_{\eta\eta}^{-1}K_{\eta\beta}u=e-\widetilde e_n(b)\), this is \eqref{eq:app-profile}.
As \(K_{\eta\eta}\succ0\), the first term is minimized uniquely at \(e=\widetilde e_n(b)\), where it vanishes.
\end{proof}

\begin{lemma}[Generalized Gauss--Markov decomposition]
\label{lem:app-GM}
Let \(A\in\R^{k\times p}\) satisfy \eqref{eq:sec3-A-constraints} and let \(\Aeff=C_\ast\Ieff^{-1}\).
Then
\begin{equation}
\label{eq:app-GM}
A^\top\Sigma_\ast A-\Ieff^{-1}
=
(A-\Aeff)^\top\Sigma_\ast(A-\Aeff)\succeq0,
\end{equation}
with equality if and only if \(A=\Aeff\).
\end{lemma}

\begin{proof}
Lemma~\ref{lem:app-C-identities} gives \(\Aeff^\top J_\beta=\Ieff^{-1}\Ieff=I_p\), \(\Aeff^\top J_\eta=0\) and \(\Aeff^\top\Sigma_\ast\Aeff=\Ieff^{-1}C_\ast^\top\Sigma_\ast C_\ast\Ieff^{-1}=\Ieff^{-1}\).
Put \(D=A-\Aeff\).
The constraints \eqref{eq:sec3-A-constraints}, satisfied by both \(A\) and \(\Aeff\), give \(D^\top J_\beta=0\) and \(D^\top J_\eta=0\), hence \(D^\top J_\ast=0\).
Moreover \(\Sigma_\ast\Aeff=\overline J_\beta\Ieff^{-1}\), and \(\overline J_\beta=J_\beta-J_\eta K_{\eta\eta}^{-1}K_{\eta\beta}\) lies in \(\range(J_\ast)\), so \(D^\top\Sigma_\ast\Aeff=0\).
Therefore \(A^\top\Sigma_\ast A =\Aeff^\top\Sigma_\ast\Aeff+D^\top\Sigma_\ast D =\Ieff^{-1}+D^\top\Sigma_\ast D\), which is \eqref{eq:app-GM}.
Equality in the Loewner order forces \(D^\top\Sigma_\ast D=0\), and \(\Sigma_\ast\succ0\) then gives \(D=0\).
\end{proof}

\begin{proof}[Proof of Lemma~\ref{thm:target-GM}]
Immediate from Lemma~\ref{lem:app-GM}: the displayed identity gives \(A^\top\Sigma_\ast A\succeq\Ieff^{-1}\), and equality holds exactly at \(A=\Aeff\).
Note that the normalization \(A^\top J_\beta=I_p\) is what makes the equality case literal matrix equality: a rescaled coordinate \(AM^\top\) with \(M\in\R^{p\times p}\) invertible satisfies \((AM^\top)^\top J_\beta=MA^\top J_\beta=M\), so it fails the constraint unless \(M=I_p\).
\end{proof}

\subsection{Remaining technical conditions}
\label{app:technical-conditions}

The assumptions of Sections~\ref{sec:setup}--\ref{sec:nuisance} describe the local experiment, the binding-function approximation, the cloud approximation and the penalty rates.
Converting those local approximations into confidence-set convergence requires two further ingredients, empirical-cutoff convergence and localization, stated here.

Statements in probability hold under \(P_{\theta^\ast}\) and, for each fixed \(h\in\R^m\), also under the local sequence \(P_{\theta_n(h)}\).
The strengthening is used only in Supplement~\ref{app:proof-comparison}, where rejection probabilities are computed under local alternatives. An alternative sufficient condition is contiguity for the entire augmented experiment, including all simulation randomness. Contiguity of the release laws alone also suffices when the release is augmented by the same parameter-independent simulation kernel under both laws, as with independent seeds of a fixed distribution. Under this condition the required \(o_P(1)\) and \(O_P(1)\) statements transfer; the centered weak convergence along local alternatives is a separate assumption in Corollary~\ref{cor:power-comparison}.

\begin{assumption}[Projected-Mahalanobis empirical cutoff]
\label{ass:MH-cutoff}
Let \(F_m\) be the distribution function of \(B^\top M_\ast B\) and
\[
\widehat F_{n,\theta}^{\mathrm{MH}}(x)
=
\frac1{R_n}\sum_{r=1}^{R_n}
\ind\bigl\{Q_{n,\theta}^{\mathrm{MH}}(S_{n,r}(\theta))\le x\bigr\}
\]
the empirical distribution function of the realized simulated scores, computed with the augmented-cloud center and covariance and with \(\widehat J_n(\theta)\).
Then
\begin{equation}
\label{eq:app-MH-EDF}
\sup_{\theta\in\Theta_n^L}\sup_{x\in\R}
\bigl|\widehat F_{n,\theta}^{\mathrm{MH}}(x)-F_m(x)\bigr|\pto0 .
\end{equation}
\end{assumption}

The condition is stated for the realized scores, which is what the procedure uses.
It would be more natural to start from the population-standardized scores \(\xi_{n,r}(\theta)=Y_{n,r}(\theta)^\top M_\theta Y_{n,r}(\theta)\) with \(Y_{n,r}(\theta)=\sqrt n\{S_{n,r}(\theta)-\mu(\theta)\}\), which are independent across \(r\) at each fixed \(\theta\), and then control the effect of replacing the population center and quadratic form by their augmented-cloud estimates.
Carrying that out uniformly in \(\theta\) requires additional empirical-process and tail conditions, and the realized scores share the same center and covariance and so are exchangeable rather than independent.
Rather than impose those conditions indirectly we assume \eqref{eq:app-MH-EDF} directly; in a given model it may be verified by a uniform empirical-process result for the \(\xi_{n,r}\) together with Assumption~\ref{ass:cloud-approximation} and suitable anti-concentration.

\begin{assumption}[Projected-Mahalanobis localization]
\label{ass:MH-localization}
Write \(\widehat c_{n,\theta}^{\mathrm{MH}}\) for the empirical critical value of \(Q^{\mathrm{MH}}_{n,\theta}\).
For every \(\varepsilon>0\) there exists \(M<\infty\) with
\begin{equation}
\label{eq:app-MH-annulus}
\liminf_{n\to\infty}
\Prob\Bigl[
\inf_{\substack{M\le\norm h\le L_n\\ \theta_n(h)\in\Theta}}
\bigl\{Q_{n,\theta_n(h)}^{\mathrm{MH}}(S_n)
-\widehat c_{n,\theta_n(h)}^{\mathrm{MH}}\bigr\}>0
\Bigr]\ge1-\varepsilon,
\end{equation}
and moreover
\begin{equation}
\label{eq:app-MH-global}
\Prob\Bigl[
\inf_{\theta\in\Theta\setminus\Theta_n^L}
\bigl\{Q_{n,\theta}^{\mathrm{MH}}(S_n)
-\widehat c_{n,\theta}^{\mathrm{MH}}\bigr\}>0
\Bigr]\to1 .
\end{equation}
\end{assumption}

\begin{assumption}[Technical conditions for the Penalized Wald statistic]
\label{ass:PW-technical}
There exist constants \(0<\underline c<\overline c<\infty\) such that, with probability tending to one,
\begin{equation}
\label{eq:app-PW-conditioning}
\underline c\le
\inf_{\theta\in\Theta_n^{\mathrm{PW}}}
\lambda_{\min}(n\widehat\Sigma_{n,\theta}),
\qquad
\sup_{\theta\in\Theta_n^{\mathrm{PW}}}
\lambda_{\max}(n\widehat\Sigma_{n,\theta})\le\overline c,
\end{equation}
\begin{equation}
\label{eq:app-PW-Gram}
\inf_{\theta\in\Theta_n^{\mathrm{PW}}}
\lambda_{\min}\bigl[
\widehat C_n(\theta)^\top\{n\widehat\Sigma_{n,\theta}\}\widehat C_n(\theta)
\bigr]\ge\underline c .
\end{equation}
With \(\widehat c_{n,\theta}^{\mathrm{PW}}\) the empirical critical value of \(Q^{\mathrm{PW}}_{n,\theta}\),
\begin{equation}
\label{eq:app-PW-global}
\Prob\Bigl[
\inf_{\theta\in\Theta\setminus\Theta_n^{\mathrm{PW}}}
\bigl\{Q_{n,\theta}^{\mathrm{PW}}(S_n)
-\widehat c_{n,\theta}^{\mathrm{PW}}\bigr\}>0
\Bigr]\to1 .
\end{equation}
Finally, with \(U=\Ieff^{-1/2}C_\ast^\top B\), \(F_p\) the distribution function of \(U^\top U\) and \(\widehat F^{\mathrm W}_{n,\theta}\) the empirical distribution function of the simulated Wald quadratics,
\begin{equation}
\label{eq:app-Wald-EDF}
\sup_{\theta\in\Theta_n^{\mathrm{PW}}}\sup_{x\in\R}
\bigl|\widehat F^{\mathrm W}_{n,\theta}(x)-F_p(x)\bigr|\pto0 .
\end{equation}
\end{assumption}

\begin{assumption}[Penalized Wald localization]
\label{ass:PW-localization}
For every \(\varepsilon>0\) there exists \(C_0<\infty\) with
\begin{equation}
\label{eq:app-PW-annulus}
\liminf_{n\to\infty}
\Prob\Bigl[
\inf_{\substack{C_0\lambda_n^{-1/2}\le\norm h\le M_n\\
\theta_n(h)\in\Theta}}
\bigl\{Q_{n,\theta_n(h)}^{\mathrm{PW}}(S_n)
-\widehat c_{n,\theta_n(h)}^{\mathrm{PW}}\bigr\}>0
\Bigr]\ge1-\varepsilon .
\end{equation}
\end{assumption}

\begin{remark}[Why the Monte Carlo rate is what it is]
\label{rem:app-cloud-rate}
The augmented cloud contains the observed release as well as \(R_n\) candidate-generated releases, and at a local candidate the observed member is centered at the truth rather than at the candidate.
Writing
\[
\sqrt n\{\widehat\mu_{n,\theta}-\mu(\theta)\}
=
\frac{1}{R_n+1}\sum_{r=1}^{R_n}\sqrt n\{S_{n,r}(\theta)-\mu(\theta)\}
+
\frac{\sqrt n\{S_n-\mu(\theta)\}}{R_n+1},
\]
the first term, at each fixed local candidate with bounded scaled variance, is
\[
\frac{R_n}{R_n+1}\sqrt n\{\mu_n(\theta)-\mu(\theta)\}
+O_P(R_n^{-1/2}).
\]
The binding-function bias is \(o(1)\) under \eqref{eq:sec3-binding-limit}, but need not be \(O(R_n^{-1/2})\). The contribution of the observed member is of order \(L_n/R_n\) for \(\norm h\le L_n\); the corresponding second-moment calculation contributes a term of order \(L_n^2/R_n\).
Hence \(L_n^2/R_n\to0\) is the natural rate ensuring that including the observed release does not distort the local population moments.
The calculation is pointwise in \(\theta\) and therefore identifies the rate rather than establishing the uniform statements in Assumption~\ref{ass:cloud-approximation}, which hold over a neighborhood of diverging radius; in a given model those follow from the same order calculations together with a stochastic-equicontinuity or bracketing condition on \(\theta\mapsto\sqrt n\{S_{n,r}(\theta)-\mu(\theta)\}\) over \(\Theta_n^L\).
Proposition~\ref{prop:app-cloud-derived} derives them from Assumption~\ref{ass:simulator} and condition (M1) of Assumption~\ref{ass:tuning}, through maximal inequalities over nets of the local parameter space.
\end{remark}

\begin{remark}[Localization and the fixed-ball expansion]
\label{rem:app-localization}
Lemma~\ref{lem:app-MH-local} establishes the Mahalanobis approximation on every fixed ball \(\norm h\le M\), not on the expanding annulus \(M<\norm h\le L_n\), so it cannot by itself show that the accepted set lies in a fixed ball.
The annulus condition \eqref{eq:app-MH-annulus} closes this gap.
It does not need a full expansion on the annulus: Proposition~\ref{prop:app-derived-localization} derives it from Assumptions~\ref{ass:cloud-approximation}, \ref{ass:MH-jacobian} and~\ref{ass:MH-cutoff}, which hold uniformly on \(\Theta_n^L\), through a lower bound on \(Q^{\mathrm{MH}}\).
The global condition \eqref{eq:app-MH-global} does not follow from the local conditions; when \(k=m\), Proposition~\ref{prop:app-localization-derived} derives it from identifiability of the binding function and a moment bound on the simulator, while Remark~\ref{rem:app-no-global} shows that, when \(k>m\), separation of the binding function is not enough.
The same remarks apply to Assumption~\ref{ass:PW-localization}, with Lemma~\ref{lem:app-PW-expansion} in place of Lemma~\ref{lem:app-MH-local}.
\end{remark}

\subsection{Ranks, empirical quantiles and exact cloud identities}
\label{app:rank-tools}

\begin{lemma}[Inclusive rank as an order-statistic condition]
\label{lem:app-inclusive-rank}
Let \(q_0,\ldots,q_R\in\R\) with order statistics \(q_{(1)}\le\cdots\le q_{(R+1)}\) and let \(a=\lfloor\alpha(R+1)\rfloor+1\).
Then
\begin{equation}
\label{eq:app-rank-order}
\#\{j:q_j\ge q_0\}\ge a
\quad\Longleftrightarrow\quad
q_0\le q_{(R+2-a)},
\end{equation}
regardless of ties.
\end{lemma}

\begin{proof}
Let \(c=\#\{j:q_j<q_0\}\), so \(\#\{j:q_j\ge q_0\}=R+1-c\) and the left side of \eqref{eq:app-rank-order} is \(c\le R+1-a\).
By construction \(q_{(i)}<q_0\) for \(i\le c\) and \(q_{(i)}\ge q_0\) for \(i>c\); since \(q_0\) is itself among the values, \(q_{(c+1)}=q_0\).
If \(c\le R+1-a\) then \(c+1\le R+2-a\) and monotonicity gives \(q_0=q_{(c+1)}\le q_{(R+2-a)}\).
Conversely if \(c\ge R+2-a\) then at least \(R+2-a\) values are strictly below \(q_0\), so \(q_{(R+2-a)}<q_0\), contradicting \(q_0\le q_{(R+2-a)}\).
Only the strict count \(\#\{j:q_j<q_0\}\) was used, so ties at \(q_0\) cause no difficulty.
\end{proof}

Applying Lemma~\ref{lem:app-inclusive-rank} to \(-T\) recovers the depth-scale statement \(\#\{j:T_j\le T_{\mathrm{obs}}\}\ge a\iff T_{\mathrm{obs}}\ge T_{(a)}\), which is the equivalence used to pass between \eqref{eq:pointwise_pvalue} and \eqref{eq:acceptance-Q}.

\begin{lemma}[One-point contamination]
\label{lem:app-one-point}
With \(F_R(x)=R^{-1}\sum_{r=1}^R\ind\{q_r\le x\}\) and \(\widetilde F_{R+1}(x)=(R+1)^{-1}\sum_{r=0}^R\ind\{q_r\le x\}\), \(\sup_x|\widetilde F_{R+1}(x)-F_R(x)|\le(R+1)^{-1}\).
\end{lemma}

\begin{proof}
For every \(x\), \(\widetilde F_{R+1}(x)-F_R(x)=\{\ind(q_0\le x)-F_R(x)\}/(R+1)\), and both terms in the numerator lie in \([0,1]\).
\end{proof}

\begin{lemma}[Uniform empirical-quantile convergence]
\label{lem:app-quantile}
Let \(\mathcal T_n\) be parameter sets with \(\sup_{\theta\in\mathcal T_n}\sup_x|\widehat F_{n,\theta}(x)-F(x)|\pto0\), where \(F\) is continuous and strictly increasing at \(c_\alpha=F^{-1}(1-\alpha)\).
If \(R_n\to\infty\) and \(\widehat c_{n,\theta}\) is the augmented-cloud order statistic \eqref{eq:empirical-cutoff}, then \(\sup_{\theta\in\mathcal T_n}|\widehat c_{n,\theta}-c_\alpha|\pto0\).
\end{lemma}

\begin{proof}
Let \(\widetilde F_{n,\theta}\) be the empirical distribution function of the \(R_n+1\) augmented scores. Lemma~\ref{lem:app-one-point} gives
\[
\sup_{\theta,x}|\widetilde F_{n,\theta}(x)-F(x)|
\le \sup_{\theta,x}|\widehat F_{n,\theta}(x)-F(x)|
+\frac1{R_n+1}\pto0.
\]
The order statistic in \eqref{eq:empirical-cutoff} is the generalized inverse of \(\widetilde F_{n,\theta}\) at
\[
u_n=\frac{R_n+2-a_{R_n,\alpha}}{R_n+1}
=1-\frac{\lfloor\alpha(R_n+1)\rfloor}{R_n+1}
\longrightarrow1-\alpha .
\]
Fix \(\varepsilon>0\). Continuity and strict increase at \(c_\alpha\) give a \(\delta>0\) such that
\(F(c_\alpha-\varepsilon)\le1-\alpha-\delta\) and
\(F(c_\alpha+\varepsilon)\ge1-\alpha+\delta\).
For all sufficiently large \(n\), \(|u_n-(1-\alpha)|<\delta/3\).
On the event \(\sup_{\theta,x}|\widetilde F_{n,\theta}(x)-F(x)|<\delta/3\), therefore,
\[
\widetilde F_{n,\theta}(c_\alpha-\varepsilon)<u_n
<\widetilde F_{n,\theta}(c_\alpha+\varepsilon)
\qquad\text{for every }\theta\in\mathcal T_n.
\]
The definition of the generalized inverse yields
\(c_\alpha-\varepsilon<\widehat c_{n,\theta}\le c_\alpha+\varepsilon\).
The event has probability tending to one; applying the bound with any smaller positive tolerance proves the asserted uniform convergence.
\end{proof}

\begin{lemma}[Exact cloud averages]
\label{lem:app-Wald-average}
Whenever the defining matrices are nonsingular, \(\widehat J_n(\theta)\) has rank \(m\) and \(\widehat C_n(\theta)\) rank \(p\),
\begin{equation}
\label{eq:app-cloud-averages}
\frac1{R_n+1}\sum_{r=0}^{R_n}Q_{n,\theta}^{\mathrm{MH}}(Z_{n,r}(\theta))=m,
\qquad
\frac1{R_n+1}\sum_{r=0}^{R_n}Q_{n,\theta}^{\mathrm W}(Z_{n,r}(\theta))=p,
\end{equation}
and consequently \(\frac1{R_n+1}\sum_{r=0}^{R_n}Q_{n,\theta}^{\mathrm{PW}}(Z_{n,r}(\theta)) =p+m\lambda_n\).
\end{lemma}

\begin{proof}
Let \(x_r=\sqrt n\{Z_{n,r}(\theta)-\widehat\mu_{n,\theta}\}\), so that by definition of the augmented-cloud covariance with divisor \(R_n+1\), \((R_n+1)^{-1}\sum_rx_rx_r^\top=n\widehat\Sigma_{n,\theta}=:S\).
Write \(W=S^{-1}\) and \(\widehat J=\widehat J_n(\theta)\).
Then
\[
\frac1{R_n+1}\sum_rQ^{\mathrm{MH}}_{n,\theta}(Z_{n,r})
=
\tr\bigl\{W\widehat J(\widehat J^\top W\widehat J)^{-1}
\widehat J^\top WS\bigr\}
=
\tr\bigl\{(\widehat J^\top W\widehat J)^{-1}\widehat J^\top W\widehat J\bigr\}
=
\tr(I_m)=m,
\]
using \(WS=I_k\) and cyclicity of the trace.
With \(C=\widehat C_n(\theta)\) and \(V=C^\top SC\) the same computation gives \((R_n+1)^{-1}\sum_rQ^{\mathrm W}_{n,\theta}(Z_{n,r}) =\tr\{V^{-1}C^\top SC\}=\tr(I_p)=p\).
Adding \(\lambda_n\) times the first identity to the second gives the last claim.
These are exact identities for every \(n\) and \(R_n\), not expectation identities.
If the covariance is computed with divisor \(R_n\) instead of \(R_n+1\), it is multiplied by \((R_n+1)/R_n\), so every score, and each right-hand side, is multiplied by \(R_n/(R_n+1)\).
The identities also fail when a ridge is added: with \(S_\delta=S+\delta I_k\) in place of \(S\) in the statistic, the Wald average becomes \(\tr\{(C^\top S_\delta C)^{-1}C^\top SC\}\), which is in general not \(p\).
\end{proof}

\begin{corollary}[Exact penalty share]
\label{cor:app-penalty-share}
Under the conditions of Lemma~\ref{lem:app-Wald-average}, the projected Mahalanobis component contributes the fraction
\begin{equation}
\label{eq:app-penalty-share}
\frac{m\lambda_n}{p+m\lambda_n}
\end{equation}
of the augmented-cloud average Penalized Wald discrepancy.
\end{corollary}

\begin{proof}
Divide \(\lambda_n\) times the first identity in \eqref{eq:app-cloud-averages} by \(p+m\lambda_n\).
\end{proof}

The share \eqref{eq:app-penalty-share} is exact for the unregularized statistic only; with a ridge it is perturbed, as noted at the end of the proof of Lemma~\ref{lem:app-Wald-average}.

\begin{lemma}[Vanishing empirical contribution of the penalty]
\label{lem:app-penalty-vanish}
If \(\lambda_n\to0\) and the statistic is unregularized, with the matrices of Lemma~\ref{lem:app-Wald-average} nonsingular, then for every \(\varepsilon>0\),
\begin{equation}
\label{eq:app-penalty-vanish}
\frac1{R_n+1}\sum_{r=0}^{R_n}
\ind\bigl\{\lambda_nQ_{n,\theta}^{\mathrm{MH}}(Z_{n,r}(\theta))
>\varepsilon\bigr\}
\le
\frac{m\lambda_n}{\varepsilon}\longrightarrow0,
\end{equation}
the bound holding deterministically whenever the quadratics are defined.
\end{lemma}

\begin{proof}
The Mahalanobis quadratics are nonnegative, so Markov's inequality applied to their empirical distribution bounds the left side by \((\lambda_n/\varepsilon)(R_n+1)^{-1}\sum_r Q^{\mathrm{MH}}_{n,\theta}(Z_{n,r})\), which equals \(m\lambda_n/\varepsilon\) by Lemma~\ref{lem:app-Wald-average}.
\end{proof}

\subsection{Projected Mahalanobis: local shape and volume}
\label{app:proof-MH}

\begin{lemma}[Population local Mahalanobis quadratic]
\label{lem:app-population-MH}
For every \(h\in\R^m\),
\begin{equation}
\label{eq:app-population-MH}
(B_n-J_\ast h)^\top M_\ast(B_n-J_\ast h)
=
(h-\widehat h_n)^\top K_\ast(h-\widehat h_n).
\end{equation}
In particular the left side, as a function of \(h\), has ellipsoidal sublevel sets centered at \(\widehat h_n\) and attains the value zero there.
\end{lemma}

\begin{proof}
By \eqref{eq:sec3-Pstar} and \eqref{eq:sec3-hhat}, \(P_\ast B_n=J_\ast K_\ast^{-1}J_\ast^\top\Sigma_\ast^{-1}B_n =J_\ast\widehat h_n\), while \(P_\ast J_\ast h=J_\ast h\) since \(\range(P_\ast)=V_\ast\) and \(P_\ast\) fixes it.
Hence, using \(M_\ast=\Sigma_\ast^{-1}P_\ast\) and Lemma~\ref{lem:app-MH-identity} with \(P=P_\ast\),
\begin{align*}
(B_n-J_\ast h)^\top M_\ast(B_n-J_\ast h)
&=
\{P_\ast(B_n-J_\ast h)\}^\top\Sigma_\ast^{-1}
\{P_\ast(B_n-J_\ast h)\}\\
&=
\{J_\ast(\widehat h_n-h)\}^\top\Sigma_\ast^{-1}
\{J_\ast(\widehat h_n-h)\},
\end{align*}
which equals \((h-\widehat h_n)^\top K_\ast(h-\widehat h_n)\) by \eqref{eq:sec3-Kstar}.
\end{proof}

\begin{lemma}[Uniform local approximation on fixed balls]
\label{lem:app-MH-local}
Under Assumptions~\ref{ass:local-elliptical}, \ref{ass:local-linearization}, \ref{ass:cloud-approximation} and \ref{ass:MH-jacobian}, for every fixed \(M<\infty\),
\begin{equation}
\label{eq:app-MH-local}
\sup_{\norm h\le M}
\bigl|Q_{n,\theta_n(h)}^{\mathrm{MH}}(S_n)
-(h-\widehat h_n)^\top K_\ast(h-\widehat h_n)\bigr|
\pto0 .
\end{equation}
\end{lemma}

\begin{proof}
Fix \(M<\infty\).
Since \(L_n\to\infty\) and \(\theta^\ast\) is interior, for all sufficiently large \(n\) every \(\theta_n(h)\) with \(\norm h\le M\) lies in \(\Theta\cap\Theta_n^L\); only such \(n\) are considered.
For \(\theta=\theta_n(h)\), the exact identity
\[
\sqrt n\{S_n-\widehat\mu_{n,\theta}\}
=
B_n-\sqrt n\{\mu(\theta)-\mu_\ast\}
-\sqrt n\{\widehat\mu_{n,\theta}-\mu(\theta)\}
\]
holds because \(B_n=\sqrt n(S_n-\mu_\ast)\).
By Assumption~\ref{ass:local-linearization},
\[
\sup_{\norm h\le M}\norm{\sqrt n\{\mu(\theta_n(h))-\mu_\ast\}-J_\ast h}\to0,
\]
and by Assumption~\ref{ass:cloud-approximation} the last term is \(o_P(1)\) uniformly over \(\Theta_n^L\).
Hence
\begin{equation}
\label{eq:app-MH-centered}
\sup_{\norm h\le M}
\norm{\sqrt n\{S_n-\widehat\mu_{n,\theta_n(h)}\}-(B_n-J_\ast h)}=o_P(1),
\end{equation}
and \(\sup_{\norm h\le M}\norm{B_n-J_\ast h}\le\norm{B_n}+\norm{J_\ast}_{\mathrm{op}}M=O_P(1)\), because \(B_n\) converges in distribution by Assumption~\ref{ass:local-elliptical}.

For the matrix, \(\norm{n\widehat\Sigma_{n,\theta}-\Sigma_\ast}_{\mathrm{op}}\le\norm{n\widehat\Sigma_{n,\theta}-\Sigma(\theta)}_{\mathrm{op}}+\norm{\Sigma(\theta)-\Sigma_\ast}_{\mathrm{op}}\); the first term is \(o_P(1)\) uniformly by Assumption~\ref{ass:cloud-approximation}, and the second tends to zero uniformly over \(\norm h\le M\) by continuity of \(\Sigma(\cdot)\) at \(\theta^\ast\).
If \(k=m\), the defining convention gives \(\widehat{\mathcal M}^{\mathrm{MH}}_{n,\theta}=(n\widehat\Sigma_{n,\theta})^{-1}\) whenever the covariance is nonsingular, and \(M_\ast=\Sigma_\ast^{-1}\) because \(J_\ast\) is invertible.
Let \(a=\lambda_{\min}(\Sigma_\ast)>0\).
With probability tending to one, the preceding uniform covariance error is less than \(a/2\), so every covariance on the local ball has minimum eigenvalue at least \(a/2\).
The identity \(S^{-1}-\Sigma_\ast^{-1}=S^{-1}(\Sigma_\ast-S)\Sigma_\ast^{-1}\) then yields
\[
\sup_{\norm h\le M}\norm{(n\widehat\Sigma_{n,\theta_n(h)})^{-1}-\Sigma_\ast^{-1}}_{\mathrm{op}}
\le \frac{2}{a^2}\sup_{\norm h\le M}\norm{n\widehat\Sigma_{n,\theta_n(h)}-\Sigma_\ast}_{\mathrm{op}}
=o_P(1).
\]
No auxiliary Jacobian assumption is needed in this case.
If \(k>m\), Assumptions~\ref{ass:MH-jacobian} and~\ref{ass:local-linearization} give \(\sup_{\norm h\le M}\norm{\widehat J_n(\theta_n(h))-J_\ast}_{\mathrm{op}}=o_P(1)\).
The map \(F(S,J)=S^{-1}J(J^\top S^{-1}J)^{-1}J^\top S^{-1}\) is continuous on the set where \(S\succ0\) and \(J\) has full column rank, and \(F(\Sigma_\ast,J_\ast)=M_\ast\).
With probability tending to one, all pairs \((n\widehat\Sigma_{n,\theta_n(h)},\widehat J_n(\theta_n(h)))\), \(\norm h\le M\), lie in this domain and converge uniformly to \((\Sigma_\ast,J_\ast)\); continuity therefore gives uniform convergence of \(\widehat{\mathcal M}^{\mathrm{MH}}_{n,\theta_n(h)}=F(n\widehat\Sigma_{n,\theta_n(h)},\widehat J_n(\theta_n(h)))\) to \(M_\ast\).
Thus, in either case,
\begin{equation}
\label{eq:app-MH-matrix}
\sup_{\norm h\le M}
\norm{\widehat{\mathcal M}_{n,\theta_n(h)}^{\mathrm{MH}}-M_\ast}
_{\mathrm{op}}=o_P(1).
\end{equation}

Now apply Lemma~\ref{lem:app-quadratic-perturbation}, uniformly over \(\norm h\le M\), with \(u_n=\sqrt n\{S_n-\widehat\mu_{n,\theta_n(h)}\}\), \(v_n=B_n-J_\ast h\), \(A_n=\widehat{\mathcal M}^{\mathrm{MH}}_{n,\theta_n(h)}\), \(A_0=M_\ast\) and \(\delta_n=\eta_n=r_n=1\).
By \eqref{eq:app-MH-centered}, \eqref{eq:app-MH-matrix} and the bound on \(v_n\), \eqref{eq:app-quad-rate} gives
\[
\sup_{\norm h\le M}
\bigl|Q_{n,\theta_n(h)}^{\mathrm{MH}}(S_n)
-(B_n-J_\ast h)^\top M_\ast(B_n-J_\ast h)\bigr|=o_P(1),
\]
and Lemma~\ref{lem:app-population-MH} converts the population quadratic into the displacement form.
\end{proof}

\begin{lemma}[Uniform Mahalanobis cutoff]
\label{lem:app-MH-cutoff}
Under Assumptions~\ref{ass:local-elliptical}, \ref{ass:cloud-approximation} and \ref{ass:MH-cutoff},
\begin{equation}
\label{eq:app-MH-cutoff}
\sup_{\theta\in\Theta_n^L}
\bigl|\widehat c_{n,\theta}^{\mathrm{MH}}-c_{m,\alpha}\bigr|\pto0 .
\end{equation}
\end{lemma}

\begin{proof}
Lemma~\ref{lem:app-MH-radial} identifies \(F_m\), the law of \(B^\top M_\ast B\), as the squared radial law of the \(m\)-dimensional marginal with generator \(g_{k\to m}\).
By Assumption~\ref{ass:local-elliptical} its density is continuous and strictly positive at \(c_{m,\alpha}\), so \(F_m\) is continuous and strictly increasing there.
Assumption~\ref{ass:MH-cutoff} supplies the uniform convergence required by Lemma~\ref{lem:app-quantile} with \(\mathcal T_n=\Theta_n^L\), and \(R_n\to\infty\) by Assumption~\ref{ass:cloud-approximation}.
\end{proof}

\begin{lemma}[Tightness of the local Mahalanobis region]
\label{lem:app-MH-tight}
Under Assumption~\ref{ass:MH-localization}, for every \(\varepsilon>0\) there is \(M<\infty\) with
\begin{equation}
\label{eq:app-MH-tight}
\liminf_{n\to\infty}
\Prob\bigl[
\sqrt n\{\Gamma_{n,\alpha}^{\mathrm{MH}}-\theta^\ast\}
\subseteq\{h:\norm h<M\}\bigr]\ge1-\varepsilon .
\end{equation}
\end{lemma}

\begin{proof}
Take \(M\) from \eqref{eq:app-MH-annulus}.
By \eqref{eq:app-MH-global}, with probability tending to one every \(\theta\notin\Theta_n^L\) satisfies \(Q^{\mathrm{MH}}_{n,\theta}(S_n)>\widehat c^{\mathrm{MH}}_{n,\theta}\) and is therefore rejected by \eqref{eq:acceptance-Q}.
By \eqref{eq:app-MH-annulus}, with probability at least \(1-\varepsilon+o(1)\) the same strict inequality holds for every local candidate with \(M\le\norm h\le L_n\).
On the intersection of the two events every accepted candidate has \(\norm h<M\).
Note that Lemma~\ref{lem:app-MH-local} is not used: its approximation is valid only after a fixed radius has been chosen, so invoking it here would be circular, as explained in Remark~\ref{rem:app-localization}.
\end{proof}

\begin{proof}[Proof of Lemma~\ref{thm:MH-hausdorff}]
Fix \(\varepsilon>0\) and choose \(M\) from Lemma~\ref{lem:app-MH-tight}, so that with probability at least \(1-\varepsilon+o(1)\) the scaled accepted set lies in \(\{\norm h<M\}\).
Enlarging \(M\) if necessary, we may also assume \(M>\norm{\widehat h_n} +\norm{K_\ast^{-1/2}}_{\mathrm{op}}\sqrt{c_{m,\alpha}+1}\) with probability at least \(1-\varepsilon+o(1)\), which is possible because \(\widehat h_n=K_\ast^{-1}J_\ast^\top\Sigma_\ast^{-1}B_n=O_P(1)\); then every ellipsoid with center \(\widehat h_n\) and squared radial cutoff at most \(c_{m,\alpha}+1\) lies in \(\{\norm h\le M\}\). Since \(\theta^\ast\) is interior and \(M\) is fixed, all \(\theta_n(h)\) with \(\norm h\le M\) belong to \(\Theta_n^L\) for all sufficiently large \(n\).

Set
\[
a_n=\sup_{\norm h\le M}
\bigl|Q_{n,\theta_n(h)}^{\mathrm{MH}}(S_n)
-(h-\widehat h_n)^\top K_\ast(h-\widehat h_n)\bigr|,
\qquad
b_n=\sup_{\theta\in\Theta_n^L}
\bigl|\widehat c_{n,\theta}^{\mathrm{MH}}-c_{m,\alpha}\bigr|,
\]
which are \(o_P(1)\) by Lemmas~\ref{lem:app-MH-local} and \ref{lem:app-MH-cutoff}, and put \(\varepsilon_n=2(a_n+b_n)=o_P(1)\). Intersect the two preceding high-probability events with \(\{\varepsilon_n<\min(1,c_{m,\alpha}/2)\}\), which has probability tending to one. All inclusions below are established on that intersection.

If \((h-\widehat h_n)^\top K_\ast(h-\widehat h_n)\le c_{m,\alpha}-\varepsilon_n\), then \(\norm h\le M\) by the choice of \(M\), so
\[
Q_{n,\theta_n(h)}^{\mathrm{MH}}(S_n)
\le
c_{m,\alpha}-\varepsilon_n+a_n
=
c_{m,\alpha}-a_n-2b_n
\le
c_{m,\alpha}-b_n
\le
\widehat c_{n,\theta_n(h)}^{\mathrm{MH}},
\]
and the candidate is accepted by \eqref{eq:acceptance-Q}.
Conversely, if \((h-\widehat h_n)^\top K_\ast(h-\widehat h_n)>c_{m,\alpha}+\varepsilon_n\) and \(\norm h\le M\), then
\[
Q_{n,\theta_n(h)}^{\mathrm{MH}}(S_n)
>
c_{m,\alpha}+\varepsilon_n-a_n
=
c_{m,\alpha}+a_n+2b_n
\ge
c_{m,\alpha}+b_n
\ge
\widehat c_{n,\theta_n(h)}^{\mathrm{MH}},
\]
so it is rejected; and candidates with \(\norm h\ge M\) are rejected by Lemma~\ref{lem:app-MH-tight}.
This establishes \eqref{eq:sec3-MH-sandwich}, with an error sequence that depends on \(\varepsilon\), on an event of probability at least \(1-2\varepsilon+o(1)\).
A diagonal argument removes the dependence on \(\varepsilon\).
For \(\varepsilon_j=2^{-j}\), let \(\delta^{(j)}_n=o_P(1)\) be the corresponding error sequence, and choose \(N_1<N_2<\cdots\) such that, for \(n\ge N_j\), the sandwich with \(\delta^{(j)}_n\) fails with probability at most \(3\varepsilon_j\) and \(\Prob(\delta^{(j)}_n>\varepsilon_j)\le\varepsilon_j\).
Setting \(\delta_n=\delta^{(j)}_n\) for \(N_j\le n<N_{j+1}\) gives a single sequence \(\delta_n=o_P(1)\) for which \eqref{eq:sec3-MH-sandwich} holds with probability tending to one.

Nonemptiness and \eqref{eq:sec3-MH-ellipsoid} now follow from Lemma~\ref{lem:app-sandwich} applied with \(A=K_\ast\succ0\), \(x_n=\widehat h_n\), \(c=c_{m,\alpha}>0\) and \(d=m\).
\end{proof}

\begin{proof}[Proof of \eqref{eq:sec3-MH-volume} in Lemma~\ref{thm:MH-hausdorff}]
The scaling \(h=\sqrt n(\theta-\theta^\ast)\) multiplies \(m\)-dimensional volume by \(n^{m/2}\), so \(\Leb_m[\sqrt n\{\Gamma^{\mathrm{MH}}_{n,\alpha}-\theta^\ast\}] =n^{m/2}\Leb_m(\Gamma^{\mathrm{MH}}_{n,\alpha})\).
Apply the volume conclusion of Lemma~\ref{lem:app-sandwich} with \(A=K_\ast\), \(c=c_{m,\alpha}\) and \(d=m\), using the sandwich \eqref{eq:sec3-MH-sandwich}.
\end{proof}

\subsection{The limit experiment and its invariance structure}
\label{app:equivariance}

The optimality statements of Section~\ref{subsec:mh-opt} and Section~\ref{subsec:target-geometry} are statements about the local limit experiment
\begin{equation}
\label{eq:app-limit-experiment}
Z=J_\ast h+B,
\qquad
B\sim\Ell_k(0,\Sigma_\ast,g),
\qquad
h\in\R^m,
\end{equation}
in which \(h\) is the unknown local parameter.
This subsection records its group structure, which is what the optimality arguments use, and Remark~\ref{rem:app-stein} explains why some such restriction is unavoidable.

The translation group \(\mathcal G=\R^m\) acts on \eqref{eq:app-limit-experiment} by
\begin{equation}
\label{eq:app-group-action}
\mathfrak g_a:Z\mapsto Z+J_\ast a,
\qquad
h\mapsto h+a,
\qquad
a\in\R^m,
\end{equation}
and this action leaves the model invariant, since the law of \(Z-J_\ast h\) does not depend on \(h\).

\begin{lemma}[Orbit decomposition and maximal invariant]
\label{lem:app-maximal-invariant}
Let \(\widehat h(Z)=K_\ast^{-1}J_\ast^\top\Sigma_\ast^{-1}Z\) and \(W=(I_k-P_\ast)Z\).
Then \(\widehat h\) is equivariant and \(W\) is invariant,
\begin{equation}
\label{eq:app-equivariance-basic}
\widehat h(Z+J_\ast a)=\widehat h(Z)+a,
\qquad
(I_k-P_\ast)(Z+J_\ast a)=W,
\end{equation}
the map \(Z\mapsto(\widehat h(Z),W)\) is a linear bijection of \(\R^k\) onto \(\R^m\times\Vperp\) with inverse \(Z=J_\ast\widehat h(Z)+W\), and \(W\) is a maximal invariant.
Under \(P_h\),
\begin{equation}
\label{eq:app-equivariance-law}
\widehat h(Z)=h+U,
\qquad
W=(I_k-P_\ast)B,
\qquad
U:=\widehat h(B),
\end{equation}
so the joint law of \((\widehat h(Z)-h,W)=(U,W)\) is free of \(h\).
Moreover \(\Cov(U,W)=0\), \(U\) has scatter \(K_\ast^{-1}\), and for \(k=m\) the invariant is degenerate, \(W\equiv0\).
\end{lemma}

\begin{proof}
Equivariance is \(K_\ast^{-1}J_\ast^\top\Sigma_\ast^{-1}J_\ast=I_m\), and invariance is \((I_k-P_\ast)J_\ast=0\), which holds because \(P_\ast J_\ast=J_\ast K_\ast^{-1}J_\ast^\top\Sigma_\ast^{-1}J_\ast=J_\ast\).
Since \(P_\ast Z=J_\ast\widehat h(Z)\) by \eqref{eq:sec3-Pstar}, and \(\range(I_k-P_\ast)=\Vperp\) by Lemma~\ref{lem:app-weighted-projection}, the decomposition \(Z=P_\ast Z+(I_k-P_\ast)Z=J_\ast\widehat h(Z)+W\) is the stated bijection; it is injective because \(J_\ast\) has full column rank.

For maximality, suppose \(f(Z)\) is invariant.
If \(W(Z_1)=W(Z_2)\) then \(Z_2=Z_1+J_\ast\{\widehat h(Z_2)-\widehat h(Z_1)\}\) by the decomposition, so \(Z_1\) and \(Z_2\) lie in one orbit and \(f(Z_1)=f(Z_2)\); hence \(f\) is a function of \(W\).

Equation \eqref{eq:app-equivariance-law} follows by substituting \(Z=J_\ast h+B\) and using \eqref{eq:app-equivariance-basic}.
For the covariance, \(\Exp[UW^\top] =K_\ast^{-1}J_\ast^\top\Sigma_\ast^{-1}\Sigma_\ast(I_k-P_\ast)^\top =K_\ast^{-1}\{(I_k-P_\ast)J_\ast\}^\top=0\), and \(\Exp[UU^\top] =K_\ast^{-1}J_\ast^\top\Sigma_\ast^{-1}J_\ast K_\ast^{-1}=K_\ast^{-1}\).
Finally if \(k=m\) then \(J_\ast\) is nonsingular, \(P_\ast=I_k\) by Remark~\ref{rem:MH-just-identified}, and \(W\equiv0\).
\end{proof}

The optimality arguments condition on the invariant, and they use two facts about the resulting conditional laws: they can be chosen symmetric about the origin, and they can be chosen measurably in the conditioning variable.
The next lemma establishes both.

\begin{lemma}[Reflection symmetry and conditional laws]
\label{lem:app-reflection}
Let \(U\) and \(W\) be as in Lemma~\ref{lem:app-maximal-invariant}.
Then \((U,W)\overset{d}{=}(-U,W)\).
Consequently there is a probability kernel \(w\mapsto Q_w\) from \(\Vperp\) to \(\R^m\) such that \(Q_W\) is a regular conditional distribution of \(U\) given \(W\) and \(Q_w(E)=Q_w(-E)\) for every \(w\in\Vperp\) and every Borel \(E\subseteq\R^m\).
For every Borel set \(G\subseteq\Vperp\times\R^m\), with sections \(G_w=\{u:(w,u)\in G\}\), the map \(w\mapsto Q_w(G_w)\) is Borel and
\begin{equation}
\label{eq:app-reflection}
\Exp\bigl[Q_W(G_W)\bigr]=\Prob\{(W,U)\in G\}=\Prob\{(W,-U)\in G\}.
\end{equation}
The same statements hold with \(U\) replaced by \(X=\widehat h_\beta(B)\) and \(\R^m\) by \(\R^p\); we write \(Q^\beta_w\) for the corresponding kernel.
If \(k=m\), then \(W\equiv0\) and \(Q_0\) is the law of \(U\), elliptical with scatter \(K_\ast^{-1}\) and generator \(g\); if \(k>m\), Lemmas~\ref{lem:app-conditional-elliptical} and~\ref{lem:app-conditional-target} give jointly Borel versions \((w,u)\mapsto q_w(u)\) of the conditional densities, which are even in \(u\).
\end{lemma}

\begin{proof}
Let \(\varsigma=I_k-2P_\ast\).
By Lemma~\ref{lem:app-weighted-projection}, \(P_\ast^2=P_\ast\) and \(P_\ast^\top\Sigma_\ast^{-1}=\Sigma_\ast^{-1}P_\ast\), so
\[
\varsigma^\top\Sigma_\ast^{-1}\varsigma
=\Sigma_\ast^{-1}-2\Sigma_\ast^{-1}P_\ast-2P_\ast^\top\Sigma_\ast^{-1}+4P_\ast^\top\Sigma_\ast^{-1}P_\ast
=\Sigma_\ast^{-1}-4\Sigma_\ast^{-1}P_\ast+4\Sigma_\ast^{-1}P_\ast^2
=\Sigma_\ast^{-1},
\]
and \(\varsigma^2=I_k-4P_\ast+4P_\ast^2=I_k\).
The density of \(B\) is a function of \(b^\top\Sigma_\ast^{-1}b\); since \(\varsigma\) is an involution that preserves this quadratic form, \(\abs{\det\varsigma}=1\) and the change-of-variables formula gives \(\varsigma B\overset{d}{=}B\).
Moreover \(J_\ast^\top\Sigma_\ast^{-1}P_\ast=J_\ast^\top\Sigma_\ast^{-1}\) by \eqref{eq:app-weighted-orthogonality}, so \(\widehat h(\varsigma b)=\widehat h(b)-2\widehat h(b)=-\widehat h(b)\), and \((I_k-P_\ast)\varsigma=I_k-P_\ast\) because \((I_k-P_\ast)P_\ast=0\).
Hence
\[
(U,W)=\bigl(\widehat h(B),(I_k-P_\ast)B\bigr)
\overset{d}{=}\bigl(\widehat h(\varsigma B),(I_k-P_\ast)\varsigma B\bigr)
=(-U,W).
\]
The statement for \(X\) follows because \(X=\widehat h_\beta(B)\) is the target block of \(U\) by Lemma~\ref{lem:app-FWL}.

Since \(\R^m\) is a Polish space, a regular conditional distribution \(Q'_w\) of \(U\) given \(W\) exists.
Define \(Q_w(E)=\tfrac12\{Q'_w(E)+Q'_w(-E)\}\), a probability kernel that is symmetric by construction.
For Borel \(A\subseteq\Vperp\) and \(E\subseteq\R^m\),
\[
\Exp\{\ind_A(W)\,Q_W(E)\}
=\tfrac12\Prob(W\in A,\,U\in E)+\tfrac12\Prob(W\in A,\,-U\in E)
=\Prob(W\in A,\,U\in E),
\]
by the distributional identity just proved, so \(Q\) is again a version of the conditional distribution.
Let \(\mathcal C\) be the class of Borel sets \(G\subseteq\Vperp\times\R^m\) for which \(w\mapsto Q_w(G_w)\) is Borel and \(\Exp Q_W(G_W)=\Prob\{(W,U)\in G\}\).
It contains the measurable rectangles \(A\times E\), which form a \(\pi\)-system generating the product \(\sigma\)-field, and it is closed under complements and countable disjoint unions by the additivity of each \(Q_w\) and monotone convergence; by Dynkin's \(\pi\)--\(\lambda\) theorem \(\mathcal C\) contains every Borel set.
The second equality in \eqref{eq:app-reflection} is the distributional identity \((U,W)\overset{d}{=}(-U,W)\).
The same argument applies without change to \(X\).
The last sentence restates Lemma~\ref{lem:app-maximal-invariant} for \(k=m\) and the explicit densities of Lemmas~\ref{lem:app-conditional-elliptical} and~\ref{lem:app-conditional-target} for \(k>m\).
\end{proof}

\begin{lemma}[Representation of equivariant procedures]
\label{lem:app-equivariant-representation}
Let \(C\) assign to each \(z\in\R^k\) a set \(C(z)\subseteq\R^m\) such that \(\{(z,h):h\in C(z)\}\) is a Borel subset of \(\R^k\times\R^m\).
Then \(C\) is equivariant, meaning \(C(z+J_\ast a)=C(z)+a\) for all \(z\) and \(a\), if and only if
\begin{equation}
\label{eq:app-equivariant-form}
C(z)=\widehat h(z)+D(W(z))
\end{equation}
for some \(D\) assigning a subset of \(\R^m\) to each \(w\in\Vperp\), with \(\{(w,d):d\in D(w)\}\) a Borel set.
In that case the coverage and volume of \(C\) are
\begin{equation}
\label{eq:app-equivariant-coverage}
\Prob_h\{h\in C(Z)\}=\Exp\bigl[Q_W\{D(W)\}\bigr],
\qquad
\Exp_h\bigl[\Leb_m\{C(Z)\}\bigr]=\Exp\bigl[\Leb_m\{D(W)\}\bigr],
\end{equation}
both free of \(h\).
The identical statement holds for a target procedure \(C_\beta(z)\subseteq\R^p\) satisfying \(C_\beta(z+J_\ast a)=C_\beta(z)+a_\beta\), with \(\widehat h\) replaced by \(\widehat h_\beta\), \(U\) by \(X:=\widehat h_\beta(B)=\Ieff^{-1}C_\ast^\top B\) of scatter \(\Ieff^{-1}\), \(Q_W\) by \(Q^\beta_W\), and \(\Leb_m\) by \(\Leb_p\); the coverage is then free of \(h\) in both blocks, in particular uniform in the nuisance coordinate.
\end{lemma}

\begin{proof}
If \eqref{eq:app-equivariant-form} holds then \(C(z+J_\ast a)=\widehat h(z)+a+D(W(z))=C(z)+a\) by \eqref{eq:app-equivariance-basic}.
Conversely, given equivariance, define \(D(w)=C(w)\) for \(w\in\Vperp\), noting \(\widehat h(w)=0\) there because \(J_\ast^\top\Sigma_\ast^{-1}w=0\); the graph of \(D\) is the intersection of the Borel graph of \(C\) with \(\Vperp\times\R^m\), hence Borel.
For arbitrary \(z\), write \(z=J_\ast\widehat h(z)+W(z)\) and apply equivariance with \(a=\widehat h(z)\) to get \(C(z)=C(W(z))+\widehat h(z)=\widehat h(z)+D(W(z))\).

For \eqref{eq:app-equivariant-coverage}, let \(G=\{(w,d):d\in D(w)\}\).
By \eqref{eq:app-equivariance-law} the event \(\{h\in C(Z)\}\) is \(\{h-\widehat h(Z)\in D(W)\}=\{(W,-U)\in G\}\), so Lemma~\ref{lem:app-reflection} gives \(\Prob_h\{h\in C(Z)\}=\Prob\{(W,-U)\in G\}=\Exp[Q_W\{D(W)\}]\).
By Tonelli's theorem applied to \(\ind_G\), the map \(w\mapsto\Leb_m\{D(w)\}\) is Borel, and \(\Leb_m\{C(Z)\}=\Leb_m\{D(W)\}\) because translation preserves Lebesgue measure.
Both quantities depend on \(h\) only through the law of \((U,W)\), which is free of \(h\).

For the target statement, if \(C_\beta\) and \(\widehat h_\beta\) are both equivariant with shift \(a_\beta\) then \(z\mapsto C_\beta(z)-\widehat h_\beta(z)\) is invariant under the full group and hence a function of \(W\) by Lemma~\ref{lem:app-maximal-invariant}; the rest is identical, using the target part of Lemma~\ref{lem:app-reflection}, with \(\widehat h_\beta(B)=\Ieff^{-1}C_\ast^\top B=X\) by Lemma~\ref{lem:app-FWL} and scatter \((K_\ast^{-1})_{\beta\beta}=\Ieff^{-1}\) by \eqref{eq:app-block-inverse}.
\end{proof}

Note that \(\widehat h_\beta(z)=\Ieff^{-1}C_\ast^\top z=\Aeff^\top z\) by Lemma~\ref{lem:app-FWL} and \eqref{eq:sec3-Aeff}.
Every equivariant target procedure can therefore be written as the efficient coordinate of Lemma~\ref{thm:target-GM} plus a set that depends on the data only through the invariant.
The representation does not force the center of the region, because that set may shift with \(W\); it shows only that the efficient coordinate is a valid reference point.

\begin{lemma}[Conditional Neyman--Pearson bound]
\label{lem:app-conditional-NP}
Let \(d\ge1\), let \(\{Q_w\}\) be a regular conditional distribution of a random vector in \(\R^d\) given \(W\), with a jointly Borel density \((w,u)\mapsto q_w(u)\), as in Lemma~\ref{lem:app-reflection}, and for \(t>0\) put
\begin{equation}
\label{eq:app-common-level-HDR}
D_t^\ast(w)=\{u\in\R^d:q_w(u)\ge t\}.
\end{equation}
Suppose \(t\) is such that \(\Exp[Q_W\{D_t^\ast(W)\}]=1-\alpha\).
Then for every \(D\) with Borel graph and \(\Exp[Q_W\{D(W)\}]\ge1-\alpha\),
\begin{equation}
\label{eq:app-conditional-NP}
\Exp\bigl[\Leb_d\{D(W)\}\bigr]
\ge
\Exp\bigl[\Leb_d\{D_t^\ast(W)\}\bigr],
\end{equation}
and if, for almost every \(w\), the level set \(\{u:q_w(u)=t\}\) is \(\Leb_d\)-null, then equality in \eqref{eq:app-conditional-NP} for such a \(D\) forces \(\Leb_d\{D(w)\symdiff D_t^\ast(w)\}=0\) for almost every \(w\).
\end{lemma}

\begin{proof}
If \(\Exp[\Leb_d\{D(W)\}]=\infty\) there is nothing to prove; note also that \(\Leb_d\{D_t^\ast(w)\}\le1/t\), because \(q_w\ge t\) on \(D_t^\ast(w)\) and \(q_w\) integrates to one.
Fix \(w\) and abbreviate \(D=D(w)\), \(D^\ast=D_t^\ast(w)\), \(q=q_w\).
Canceling the common part \(D\cap D^\ast\),
\[
Q_w(D^\ast)-Q_w(D)
=
\int_{D^\ast\setminus D}q
-\int_{D\setminus D^\ast}q .
\]
Now bound each integral by the level \(t\), taking care over the direction of each inequality.
The set \(D^\ast\setminus D\) is contained in \(D^\ast\), where \(q\ge t\), so \(\int_{D^\ast\setminus D}q\ge t\,\Leb_d(D^\ast\setminus D)\); the set \(D\setminus D^\ast\) is contained in the complement of \(D^\ast\), where \(q\le t\), so \(\int_{D\setminus D^\ast}q\le t\,\Leb_d(D\setminus D^\ast)\).
Subtracting,
\[
Q_w(D^\ast)-Q_w(D)
\ge
t\bigl\{\Leb_d(D^\ast\setminus D)-\Leb_d(D\setminus D^\ast)\bigr\}
=
t\bigl\{\Leb_d(D^\ast)-\Leb_d(D)\bigr\},
\]
the last equality because \(\Leb_d(D^\ast)-\Leb_d(D) =\Leb_d(D^\ast\setminus D)-\Leb_d(D\setminus D^\ast)\) after canceling \(D\cap D^\ast\).
Dividing by \(t>0\) and rearranging,
\begin{equation}
\label{eq:app-NP-pointwise}
\Leb_d(D)-\Leb_d(D^\ast)
\ge
t^{-1}\bigl\{Q_w(D)-Q_w(D^\ast)\bigr\}.
\end{equation}
Taking expectations over \(W\) in \eqref{eq:app-NP-pointwise} and using the calibration \(\Exp[Q_W\{D_t^\ast(W)\}]=1-\alpha\),
\[
\Exp[\Leb_d\{D(W)\}]-\Exp[\Leb_d\{D_t^\ast(W)\}]
\ge
t^{-1}\bigl(\Exp[Q_W\{D(W)\}]-(1-\alpha)\bigr)
\ge0,
\]
the final inequality being the feasibility hypothesis \(\Exp[Q_W\{D(W)\}]\ge1-\alpha\).
This is \eqref{eq:app-conditional-NP}.
Note that the orientation of \eqref{eq:app-NP-pointwise} is what makes the last step work: the gain in volume is bounded below by the \emph{excess} coverage of the competitor, which is nonnegative, and not by its deficit.
If equality holds in \eqref{eq:app-conditional-NP}, the nonnegative quantity \(\Leb_d\{D(w)\}-\Leb_d\{D_t^\ast(w)\}-t^{-1}[Q_w\{D(w)\}-Q_w\{D_t^\ast(w)\}]\) has expectation at most zero, so it vanishes for almost every \(w\).
It equals \(t^{-1}\int_{D(w)\setminus D_t^\ast(w)}(t-q_w)+t^{-1}\int_{D_t^\ast(w)\setminus D(w)}(q_w-t)\), a sum of two nonnegative terms, so \(q_w=t\) almost everywhere on \(D(w)\symdiff D_t^\ast(w)\).
Since \(\{u:q_w(u)=t\}\) is null, so is the symmetric difference.
\end{proof}

The optimal rule \eqref{eq:app-common-level-HDR} is the \emph{common-level conditional} highest-density region: the level \(t\) is shared across \(w\), while the set itself is a level set of the conditional density and so may vary with \(w\).
A common density level, rather than a common conditional coverage, is what minimizes expected volume.
The two coincide when the conditional laws do not depend on \(w\), which happens in the two cases of the next lemma.

\begin{lemma}[When the conditional law is free of the invariant]
\label{lem:app-conditional-free}
In the experiment \eqref{eq:app-limit-experiment}, \(Q_w\) does not depend on \(w\) if and only if \(U\) and \(W\) are independent, and this holds in each of the following cases: \(k=m\), in which \(W\) is degenerate and every elliptical generator is permitted; and \(g\) Gaussian, for every \(k\ge m\).
Conversely, if \(k>m\) and \(U\) and \(W\) are independent, then \(g\) is Gaussian.
\end{lemma}

\begin{proof}
A conditional law is free of the conditioning variable almost surely exactly when the two variables are independent. If \(k=m\), \(W\equiv0\); if \(g\) is Gaussian, the complementary blocks are jointly Gaussian and their zero cross-covariance gives independence.

For the converse, put \(Y=\Sigma_\ast^{-1/2}B\), which is spherical, and \(\Pi=\Sigma_\ast^{-1/2}P_\ast\Sigma_\ast^{1/2}\).
By Lemma~\ref{lem:app-weighted-projection}, \(\Pi\) is symmetric and idempotent, so it is the Euclidean orthogonal projection onto the \(m\)-dimensional subspace \(\Sigma_\ast^{-1/2}V_\ast\), and \(I_k-\Pi\) projects onto its orthogonal complement, of dimension \(k-m\ge1\).
Since \(J_\ast^\top\Sigma_\ast^{-1}P_\ast=J_\ast^\top\Sigma_\ast^{-1}\), we have \(U=K_\ast^{-1}J_\ast^\top\Sigma_\ast^{-1/2}\,\Pi Y\) and \(W=\Sigma_\ast^{1/2}(I_k-\Pi)Y\); both maps are one-to-one on the corresponding subspaces, because \(P_\ast B=J_\ast U\).
Hence \(U\) and \(W\) are independent exactly when \(\Pi Y\) and \((I_k-\Pi)Y\) are.
In orthonormal coordinates adapted to the two subspaces, write \(Y=(Y_1,Y_2)\) with \(Y_1\in\R^m\) and \(Y_2\in\R^{k-m}\).
The characteristic function of the spherical vector \(Y\) has the form \(t\mapsto\psi(\norm t^2)\), with \(\psi\) real and continuous, \(\psi(0)=1\) and \(|\psi|\le1\); the joint characteristic function at \((t_1,t_2)\) is therefore \(\psi(\norm{t_1}^2+\norm{t_2}^2)\), while the marginal ones are \(\psi(\norm{t_1}^2)\) and \(\psi(\norm{t_2}^2)\). Independence of \(Y_1\) and \(Y_2\) gives
\[
\psi(s+t)=\psi(s)\psi(t)\qquad(s,t\ge0),
\]
because squared norms of vectors in either block range over \([0,\infty)\). In particular \(\psi(s)=\psi(s/2)^2\ge0\). It cannot vanish: a zero at \(s>0\) would force zeros at \(s/2^j\) for every \(j\), contradicting continuity at zero. Thus \(\log\psi\) is continuous and additive on \([0,\infty)\), and hence \(\psi(s)=e^{-as}\) for some \(a\ge0\). The value \(a=0\) would make the vector degenerate and is excluded by its density and positive definite covariance. Therefore the law is Gaussian; the covariance normalization fixes \(a=1/2\). This proves the usual Gaussian characterization directly \citep{kelker1970distribution}.
\end{proof}

\subsection{Joint minimum volume among equivariant procedures}
\label{app:MH-optimality}

\begin{proof}[Proof of Theorem~\ref{thm:MH-optimal}]
Let \(C\) be an equivariant procedure in the limit experiment with coverage at least \(1-\alpha\). By Lemma~\ref{lem:app-equivariant-representation} we may write \(C(Z)=\widehat h(Z)+D(W)\), with coverage \(\Exp[Q_W\{D(W)\}]\ge1-\alpha\) and expected volume \(\Exp[\Leb_m\{D(W)\}]\), both free of \(h\).

By Lemma~\ref{lem:app-conditional-free} the conditional law \(Q_w\) is free of \(w\) in either of the two stated cases, so write \(Q\) for it and \(q\) for its density.
Then \(Q\) is the law of \(U\), elliptical with scatter \(K_\ast^{-1}\) by Lemma~\ref{lem:app-maximal-invariant} and generator \(g_{k\to m}\) by Lemma~\ref{lem:app-elliptical-image}, and by Lemma~\ref{lem:app-marginal-monotonicity} its density is a strictly decreasing function of \(u^\top K_\ast u\).
Its positive superlevel sets agree, up to Lebesgue-null boundaries, with centered \(K_\ast\)-ellipsoids (possibly empty), and its positive level surfaces are Lebesgue-null, so Lemma~\ref{lem:app-conditional-NP} applies with \(d=m\) and \(D_t^\ast(w)=D^\ast\) independent of \(w\).

Calibrating \(t\) so that \(Q(D^\ast)=1-\alpha\) identifies
\begin{equation}
\label{eq:app-MH-equivariant-opt}
D^\ast=\{u\in\R^m:u^\top K_\ast u\le c_{m,\alpha}\},
\end{equation}
by the definition of \(c_{m,\alpha}\) in \eqref{eq:sec3-hhat} together with Lemma~\ref{lem:app-MH-radial}.
Its volume is \(\omega_mc_{m,\alpha}^{m/2}\det(K_\ast)^{-1/2}\) by \eqref{eq:app-HDR-volume} with \(\Omega=K_\ast^{-1}\), which is the asserted bound \eqref{eq:sec3-MH-optimal-volume}; and \eqref{eq:app-conditional-NP} shows that no equivariant procedure does better, with equality only if \(D(w)\) agrees with \(D^\ast\) up to a null set for almost every \(w\).

\emph{Finite samples.}
Let \(Q\in\mathcal T_{\mathrm{eq}}\) with limiting procedure \(C=\widehat h+D(W)\).
By Definition~\ref{def:equivariant-joint}, \(n^{m/2}\Leb_m(\Gamma^Q_{n,\alpha})\) converges in distribution to \(\Leb_m\{C(B)\}=\Leb_m\{D(W)\}\).
Write these volumes as \(V_n\dto V\), allowing the value \(+\infty\). For every \(M<\infty\), the function \(v\mapsto v\wedge M\) is bounded and continuous on \([0,\infty]\), so
\[
\Exp(V\wedge M)=\lim_n\Exp(V_n\wedge M)
\le\liminf_n\Exp V_n .
\]
Letting \(M\uparrow\infty\) and using monotone convergence gives
\(\Exp V\le\liminf_n\Exp V_n\).
Consequently the finite-sample lower bound follows from the first part of the proof, without a uniform-integrability assumption.

\emph{Attainment.}
By Lemma~\ref{lem:app-population-MH}, the limiting region of the projected Mahalanobis procedure is \(\{h:(h-\widehat h_n)^\top K_\ast(h-\widehat h_n)\le c_{m,\alpha}\}=\widehat h_n+D^\ast\), which is of the form \eqref{eq:app-equivariant-form} with \(D\equiv D^\ast\).
Lemma~\ref{thm:MH-hausdorff} and the second part of Lemma~\ref{lem:app-sandwich-volume} show that the scaled region is sandwiched by this ellipsoid, and by \eqref{eq:sec3-MH-volume} of Lemma~\ref{thm:MH-hausdorff} its scaled volume converges in probability, and hence in distribution, to the constant \(\omega_mc_{m,\alpha}^{m/2}\det(K_\ast)^{-1/2}\).
The procedure therefore belongs to \(\mathcal T_{\mathrm{eq}}\), and its limiting procedure attains the bound.
Convergence of the expectation \(\Exp\{n^{m/2}\Leb_m(\Gamma^{\mathrm{MH}}_{n,\alpha})\}\) to the bound requires uniform integrability of the scaled volumes; Corollary~\ref{cor:MH-expected} proves it under Assumption~\ref{ass:tail}.
\end{proof}

The next theorem, described informally in Section~\ref{subsec:mh-opt}, settles when the constant Mahalanobis rule is optimal among equivariant procedures if \(k>m\) and the limit is not Gaussian.

\begin{theorem}[When the Mahalanobis rule is optimal among equivariant procedures]
\label{thm:MH-dominated}
Under Assumption~\ref{ass:local-elliptical}, let \(k>m\), let \(U=\widehat h(B)\) and \(W=(I_k-P_\ast)B\), write \(q_w\) for the conditional density of \(U\) given \(W=w\), \(\varrho(w)=w^\top\Sigma_\ast^{-1}w\) for the invariant coordinate and \(\Lambda\) for the law of \(\varrho(W)\), and let \(D_c=\{u\in\R^m:u^\top K_\ast u\le c\}\) with \(c=c_{m,\alpha}\).
Define the \emph{boundary level function}
\begin{equation}
\label{eq:sec3-boundary-level}
\ell_c(\varrho)
=
\gamma(\varrho)\,g(c+\varrho),
\qquad
\gamma(\varrho)^{-1}
=
\int_{\R^m}g\bigl(u^\top K_\ast u+\varrho\bigr)\,du,
\end{equation}
so that \(\ell_c(\varrho(w))\) is the value of \(q_w\) on the boundary of \(D_c\).
In the limit experiment, the procedure \(\widehat h(Z)+D_c\) has the smallest expected volume among equivariant procedures with coverage at least \(1-\alpha\) if and only if \(\ell_c\) equals a positive constant \(\Lambda\)-almost everywhere.
Otherwise it is strictly dominated, and the minimum is attained by the common-level conditional rule
\begin{equation}
\label{eq:sec3-dominating-rule}
C^\ast(Z)=\widehat h(Z)+\bigl\{u\in\R^m:q_W(u)\ge t\bigr\},
\end{equation}
with \(t>0\) chosen so that the coverage of \(C^\ast\) is \(1-\alpha\), which it then is at every \(h\).
The theorem concerns the limit experiment only; we do not construct a comparison statistic whose regions converge to \(C^\ast\).
\end{theorem}

The proof follows, and Proposition~\ref{prop:app-mixture-characterization} below turns the condition on \(\ell_c\) into a statement about the generator: within the Gaussian scale-mixture subfamily, \(\ell_c\) is constant if and only if the mixing measure is carried by the set \(\{u>0:u^{m/2}e^{-cu}=\lambda\}\) for some \(\lambda>0\), which because \(u\mapsto u^{m/2}e^{-cu}\) is strictly unimodal contains at most two points.
The Gaussian generator is the one-point case.
Within this subfamily, a generator whose mixing measure is supported on more than two points fails the condition and is strictly dominated; this includes the multivariate \(t_\nu\) with \(2<\nu<\infty\), whose mixing distribution is continuous.
Two-point mixtures balanced at \(c\) satisfy the condition.
For \(k>m\), optimality among equivariant procedures is therefore decided by the boundary-level condition: Gaussian limits satisfy it at every level, multivariate \(t\) limits fail it, and certain two-point mixtures satisfy it at individual confidence levels.

When the Mahalanobis rule fails to be optimal, the failure concerns its radius and not its shape.
For almost every value of \(W\), the conditional density of \(U\) is a decreasing function of \(u^\top K_\ast u\), so every positive conditional superlevel set agrees, up to a Lebesgue-null boundary, with a \(K_\ast\)-ellipsoid, possibly empty.
For a non-Gaussian generator, the conditional law of the tangential component can depend on the orthogonal component.
For the multivariate \(t\) its scale increases with \(\varrho(W)\) (Proposition~\ref{prop:app-dominating-t}), but the direction of the dependence is not the same for every elliptical generator.
By Lemma~\ref{lem:app-conditional-NP}, a rule of minimum expected volume uses one density level on the boundaries of all its conditional regions, and \(D_c\) has this property only under the condition of Theorem~\ref{thm:MH-dominated}.
All three designs in Section~\ref{sec:simulations} have \(k=m\), where by Lemma~\ref{lem:app-conditional-free} no such improvement is available, so Theorem~\ref{thm:MH-dominated} concerns only the overidentified case.

\begin{proof}[Proof of Theorem~\ref{thm:MH-dominated}]
By Lemma~\ref{lem:app-equivariant-representation}, an equivariant procedure is \(C(Z)=\widehat h(Z)+D(W)\), with coverage \(\Exp[Q_W\{D(W)\}]\) and expected volume \(\Exp[\Leb_m\{D(W)\}]\), both free of \(h\).
By Lemma~\ref{lem:app-conditional-elliptical},
\begin{equation}
\label{eq:app-dom-qw}
q_w(u)=\gamma(\varrho(w))\,g\bigl(u^\top K_\ast u+\varrho(w)\bigr),
\end{equation}
which depends on \(w\) only through \(\varrho(w)\), so we write \(q_\varrho\).
Let \(s_g=\sup\{s:g(s)>0\}\le\infty\).
Because \(k>m\), \(W\) has a density on \(\Vperp\), so \(\Lambda\) has no atoms.

\emph{Step 1: the calibrated common level.}
For \(t>0\) let \(\psi(t)=\Prob\{q_W(U)\ge t\}\), the coverage of the rule \(D_t^\ast\) of \eqref{eq:app-common-level-HDR}.
For each \(\varrho\), the set \(\{u:q_\varrho(u)=t\}\) lies in the boundary of a \(K_\ast\)-ellipsoid, because \(g\) is continuous and strictly decreasing on the interior of its support, so it is Lebesgue-null.
Hence \(\Prob\{q_W(U)=t\}=0\) for every \(t>0\), and \(\psi\) is continuous on \((0,\infty)\).
Since \(q_W(U)\) is positive and finite almost surely, \(\psi(t)\to1\) as \(t\downarrow0\) and \(\psi(t)\to0\) as \(t\to\infty\), so some \(t>0\) satisfies \(\psi(t)=1-\alpha\).
By Lemma~\ref{lem:app-conditional-NP}, \(D_t^\ast\) has the smallest expected volume among procedures with coverage at least \(1-\alpha\), and any such procedure with the same expected volume agrees with \(D_t^\ast\) up to null sets for almost every \(w\).

\emph{Step 2: comparison of level sets.}
Fix \(\varrho\) and write \(v=u^\top K_\ast u\).
Suppose first that \(c+\varrho<s_g\).
Then \(q_\varrho\) is a continuous and strictly decreasing function of \(v\) on \([0,s_g-\varrho)\), its value at \(v=c\) is \(\ell_c(\varrho)\), and \(D_t^\ast(\varrho)\) is either empty or agrees, up to a Lebesgue-null boundary, with a set of the form \(\{v\le v_t\}\).
Hence \(D_c\) and \(D_t^\ast(\varrho)\) differ by a null set if and only if \(\ell_c(\varrho)=t\).
Suppose next that \(c+\varrho>s_g\).
Then \(\ell_c(\varrho)=0\), and \(q_\varrho\) vanishes for \(v\ge s_g-\varrho\), so \(D_t^\ast(\varrho)\subseteq\{v<s_g-\varrho\}\) while \(D_c\) also contains the set \(\{s_g-\varrho\le v\le c\}\) of positive volume; the two sets differ by a set of positive volume.
The remaining case \(c+\varrho=s_g\) has \(\Lambda\)-probability zero.
Thus, for \(\Lambda\)-almost every \(\varrho\), \(D_c\) and \(D_t^\ast(\varrho)\) agree up to a null set if and only if \(\ell_c(\varrho)=t\).

\emph{Step 3: conclusion.}
The constant rule has coverage \(\Prob(U^\top K_\ast U\le c)=1-\alpha\), by the definition of \(c=c_{m,\alpha}\) and Lemma~\ref{lem:app-MH-radial}, so it is feasible.
If \(\ell_c=t_0>0\) \(\Lambda\)-almost everywhere, Step~2 shows that \(D_c\) agrees with \(D_{t_0}^\ast\) up to null sets; hence \(\psi(t_0)=1-\alpha\), and the constant rule is optimal by Step~1.
Conversely, if the constant rule is optimal, its expected volume equals that of \(D_t^\ast\), so by Step~1 it agrees with \(D_t^\ast\) for almost every \(w\), and Step~2 gives \(\ell_c=t\) \(\Lambda\)-almost everywhere.
If \(\ell_c\) is not \(\Lambda\)-almost everywhere equal to a positive constant, the constant rule therefore differs from \(D_t^\ast\) on an event of positive probability, and its expected volume is strictly larger.
The coverage of \(C^\ast\) is \(1-\alpha\) at every \(h\) by \eqref{eq:app-equivariant-coverage}.
\end{proof}

The condition on \(\ell_c\) is a condition on the generator, and the following proposition makes it explicit within the Gaussian scale-mixture subfamily, which contains many commonly used generators, including the Gaussian and the multivariate \(t\).

\begin{proposition}[When the boundary level is constant]
\label{prop:app-mixture-characterization}
Suppose \(g\) is completely monotone, so that
\begin{equation}
\label{eq:app-mixture-rep}
g(t)=\int_{(0,\infty)}e^{-ut}\,d\pi(u)
\end{equation}
for a unique finite Borel measure \(\pi\) on \((0,\infty)\), equivalently \(B\) is a Gaussian scale mixture.
By Bernstein's theorem a completely monotone \(g\) has this form with \(\pi\) on \([0,\infty)\); an atom at \(u=0\) is excluded because it would make \(g\) bounded below by a positive constant, contradicting \(\int_0^\infty s^{k/2-1}g(s)\,ds<\infty\).
Suppose the support of \(\Lambda\), the law of \(\varrho(W)\), contains a nondegenerate interval, which holds whenever \(k>m\).
Then \(\ell_c\) is \(\Lambda\)-almost everywhere constant if and only if there is \(\lambda>0\) with
\begin{equation}
\label{eq:app-mixture-condition}
\pi\bigl(\{u>0:u^{m/2}e^{-cu}\neq\lambda\}\bigr)=0 .
\end{equation}
The map \(u\mapsto u^{m/2}e^{-cu}\) is strictly increasing on \((0,m/(2c))\) and strictly decreasing on \((m/(2c),\infty)\), so the level set \(\{u>0:u^{m/2}e^{-cu}=\lambda\}\) has at most two elements, and \eqref{eq:app-mixture-condition} says that \(\pi\) is concentrated on it.
Consequently \(\ell_c\) is constant if and only if \(\pi\) is carried by at most two atoms, balanced in the sense of \eqref{eq:app-mixture-condition}.
In particular:
\begin{enumerate}[label=\upshape(\roman*),leftmargin=*]
\item if \(\pi\) is a single atom, \(g(t)\propto e^{-u_0t}\) and the limit is Gaussian, and \(\ell_c\) is constant;
\item if the support of \(\pi\) contains more than two points, as it does when \(\pi\) is absolutely continuous, then \(\ell_c\) is not constant and Theorem~\ref{thm:MH-dominated} gives strict domination.
This covers every multivariate \(t_\nu\) with \(2<\nu<\infty\), whose mixing measure is absolutely continuous.
\end{enumerate}
\end{proposition}

\begin{proof}
Insert \eqref{eq:app-mixture-rep} into the two ingredients of \eqref{eq:sec3-boundary-level}.
First,
\[
g(c+\varrho)=\int e^{-u\varrho}e^{-uc}\,d\pi(u).
\]
Second, substituting \(y=K_\ast^{1/2}u\) and then passing to polar coordinates,
\[
\gamma(\varrho)^{-1}
=
\int_{\R^m}g\bigl(u^\top K_\ast u+\varrho\bigr)du
=
\frac{\det(K_\ast)^{-1/2}\pi^{m/2}}{\Gamma(m/2)}
\int_0^\infty s^{m/2-1}g(s+\varrho)\,ds ,
\]
and by \eqref{eq:app-mixture-rep} and Tonelli's theorem, all integrands being nonnegative,
\[
\int_0^\infty s^{m/2-1}g(s+\varrho)\,ds
=
\int\!\!\int_0^\infty s^{m/2-1}e^{-u(s+\varrho)}ds\,d\pi(u)
=
\Gamma(m/2)\int e^{-u\varrho}u^{-m/2}\,d\pi(u).
\]
Writing \(c_1=\det(K_\ast)^{-1/2}\pi^{m/2}>0\), we obtain
\begin{equation}
\label{eq:app-mixture-level}
\ell_c(\varrho)
=
\frac{1}{c_1}\cdot
\frac{\displaystyle\int e^{-u\varrho}e^{-uc}\,d\pi(u)}
     {\displaystyle\int e^{-u\varrho}u^{-m/2}\,d\pi(u)} .
\end{equation}

The normalization of the \(k\)-dimensional density and Tonelli's theorem give \(\int u^{-k/2}\,d\pi(u)<\infty\). Since \(m<k\), splitting at \(u=1\) shows
\[
\int u^{-m/2}\,d\pi(u)
\le \int_{(0,1]}u^{-k/2}\,d\pi(u)+\pi((1,\infty))<\infty .
\]
Thus both integrals in \eqref{eq:app-mixture-level} are continuous in \(\varrho\ge0\) by dominated convergence, and the denominator is strictly positive. If \(\ell_c=t\) \(\Lambda\)-almost everywhere, continuity makes the equality hold throughout the support of \(\Lambda\): otherwise a neighborhood of a support point where equality fails would have positive \(\Lambda\)-mass. In particular it holds on a nondegenerate interval \(I\) in that support. Equation~\eqref{eq:app-mixture-level} then says that the Laplace transforms of the two finite measures
\[
d\mu_1(u)=e^{-uc}\,d\pi(u),
\qquad
d\mu_2(u)=tc_1u^{-m/2}\,d\pi(u)
\]
agree at every \(\varrho\in I\).
Both transforms are finite on \([0,\infty)\) and extend to analytic functions on the right half plane, so agreeing on an interval of positive length forces them to agree identically, and uniqueness of the Laplace transform gives \(\mu_1=\mu_2\).
Hence \(e^{-uc}=tc_1u^{-m/2}\) for \(\pi\)-almost every \(u\), that is \(u^{m/2}e^{-cu}=tc_1=:\lambda\) \(\pi\)-almost everywhere, which is \eqref{eq:app-mixture-condition}.
Conversely, if \eqref{eq:app-mixture-condition} holds then \(e^{-uc}=\lambda u^{-m/2}\) \(\pi\)-almost everywhere. The numerator in \eqref{eq:app-mixture-level} is therefore \(\lambda\) times its denominator for every \(\varrho\ge0\), and \(\ell_c(\varrho)=\lambda/c_1\).

For the unimodality claim, differentiate: \(\frac{d}{du}\{u^{m/2}e^{-cu}\} =u^{m/2-1}e^{-cu}\{m/2-cu\}\), which is positive for \(u<m/(2c)\), zero at \(u=m/(2c)\) and negative thereafter.
A strictly unimodal function attains each value at most twice, so the level set \(\{u>0:u^{m/2}e^{-cu}=\lambda\}\) has at most two elements.

Claim (i): if \(\pi=a\delta_{u_0}\) then \(g(t)=ae^{-u_0t}\), which after the normalization of Lemma~\ref{lem:app-radial-representation} is the Gaussian generator, and \eqref{eq:app-mixture-condition} holds trivially with \(\lambda=u_0^{m/2}e^{-cu_0}\).
Claim (ii): a measure satisfying \eqref{eq:app-mixture-condition} is carried by a set of at most two points, hence is purely atomic with at most two atoms; so any \(\pi\) that is absolutely continuous, or has three or more atoms in its support, violates the condition.
For the multivariate \(t_\nu\) one has \(B=V^{1/2}G\) with \(G\sim N_k(0,\Sigma_\ast)\) and, under the covariance normalization, \(V=(\nu-2)/\chi^2_\nu\), which is absolutely continuous, so \(u=1/(2V)\) is absolutely continuous and \(\pi\), which is \(u^{k/2}\) times the law of \(u\) up to a constant, is absolutely continuous as well.
\end{proof}

\begin{remark}[The two-atom case occurs at conventional levels]
\label{rem:app-two-atom}
Condition \eqref{eq:app-mixture-condition} is satisfiable by a non-Gaussian generator, so Theorem~\ref{thm:MH-dominated} cannot be strengthened to ``non-Gaussian implies dominated''.
We give this family explicitly, because one might hope that it occurs only at levels \(\alpha\) of no practical interest.
It does not.

Take \(\pi\) with two atoms \(u_1\neq u_2\), which in the Gaussian scale-mixture parametrization \(B=V^{1/2}G\) corresponds to \(V\in\{v_1,v_2\}=\{1/(2u_1),1/(2u_2)\}\) with probabilities \(p\) and \(1-p\).
The balance requirement \(u_1^{m/2}e^{-cu_1}=u_2^{m/2}e^{-cu_2}\) of \eqref{eq:app-mixture-condition} determines the radius uniquely:
\begin{equation}
\label{eq:app-two-atom-c}
c=\frac{m}{2}\cdot\frac{\log(u_1/u_2)}{u_1-u_2},
\end{equation}
which is positive for every \(u_1\neq u_2\), since numerator and denominator have the same sign.

The level implied by that radius has a closed form.
By Lemma~\ref{lem:app-marginal-generator} the density of \(U^\top K_\ast U\) is proportional to \(s^{m/2-1}\sum_i\pi_i u_i^{-(k-m)/2}e^{-u_is}\), and integrating \(\int_0^\infty s^{m/2-1}e^{-us}ds=\Gamma(m/2)u^{-m/2}\) shows that the mixture weights normalize to \(\pi_iu_i^{-k/2}\), which in the above parametrization are proportional to the mixing probabilities \(p_i\) themselves, the powers of \(u_i\) canceling.
Hence
\begin{equation}
\label{eq:app-two-atom-alpha}
1-\alpha
=
\Prob\bigl(U^\top K_\ast U\le c\bigr)
=
p\,P\!\left(\tfrac m2,u_1c\right)
+
(1-p)\,P\!\left(\tfrac m2,u_2c\right),
\end{equation}
where \(P(a,x)\) is the regularized lower incomplete gamma function.
Two consequences follow.

First, the family is effectively two dimensional, not three.
Rescaling \(u_i\mapsto su_i\) sends \(c\mapsto c/s\) by \eqref{eq:app-two-atom-c}, leaves each product \(u_ic\) unchanged, and so leaves \eqref{eq:app-two-atom-alpha} unchanged.
The level therefore depends only on the atom ratio \(r=u_2/u_1\) and on \(p\).

Second, and this is the main point, \(\alpha\) can be tuned to any prescribed value.
Choosing the common scale so that \(u_1=1\), before covariance normalization, and letting \(r\to\infty\) in \eqref{eq:app-two-atom-c} gives \(c\to0\) and \(u_2c=\tfrac m2r\log r/(r-1)\to\infty\), so \eqref{eq:app-two-atom-alpha} gives \(1-\alpha\to1-p\), that is \(\alpha\to p\).
Exact attainment at finite \(r\) follows as well. Put \(a=m/2\), \(c_r=a\log r/(r-1)\), \(A_1(r)=1-P(a,c_r)\) and \(A_2(r)=1-P(a,rc_r)\). Then \(A_1(r)\to1\) and \(A_2(r)\to0\). For any prescribed \(\alpha\in(0,1)\), choose a finite \(r>1\) with \(A_2(r)<\alpha<A_1(r)\) and set
\[
p=\frac{\alpha-A_2(r)}{A_1(r)-A_2(r)}\in(0,1).
\]
The identity \(\alpha=pA_1(r)+(1-p)A_2(r)\) then gives exactly the requested level, with two distinct atoms.
For \(k=3\), \(m=2\) and \(\alpha=0.05\) one may take the unnormalized rates
\[
u_1=1,
\qquad
u_2=9805.1,
\qquad
p=0.04995,
\]
for which \eqref{eq:app-two-atom-c} gives \(c=9.3743\times10^{-4}\), the two sides of the balance condition agree to ten decimal places, and \eqref{eq:app-two-atom-alpha} returns \(\alpha=0.05000\).
At \(\alpha=0.10\) the choice \(u_2=1600.97\), \(p=0.0999\) serves.
To impose the covariance convention \(\Exp(V)=1\), set \(s=p/(2u_1)+(1-p)/(2u_2)\) and replace \((u_1,u_2,c)\) by \((su_1,su_2,c/s)\). The products \(u_ic\), the balance condition and the level are unchanged, while the rescaled mixing variable has mean one. For the \(0.05\) example, \(s\approx0.02502345\), giving rates approximately \((0.02502345,245.3574)\) and covariance-normalized radius \(c\approx0.0374621\); the displayed radius \(9.3743\times10^{-4}\) is on the unnormalized scale.

This case therefore occurs at conventional levels: for every conventional \(\alpha\) there is a non-Gaussian elliptical limit, overidentified with \(k>m\), for which the projected Mahalanobis rule is exactly equivariance-optimal.
What distinguishes the Gaussian generator is therefore not that it is the only one making \(\ell_c\) constant at a given \(c\), but that it is the only one making \(\ell_c\) constant for \emph{every} \(c\) simultaneously, hence at every level at once: a single atom satisfies \eqref{eq:app-mixture-condition} for all \(c\), whereas a balanced pair satisfies it only at the one radius \eqref{eq:app-two-atom-c}.
This is the sense in which Theorem~\ref{thm:MH-dominated} locates the boundary, and it is why the characterization is stated in terms of \(\ell_c\) rather than in terms of Gaussianity.
\end{remark}

Domination requires the informative and uninformative components of the release to be dependent, which for \(k>m\) happens exactly outside the Gaussian case; the optimal acceptance region then uses the uninformative component to set its radius.
The quadratic form itself is not at fault: every positive conditional superlevel set agrees, up to a Lebesgue-null boundary, with a \(K_\ast\)-ellipsoid, possibly empty.
The dominating rule is specified by \(g\) through its conditional density and the common-level calibration; we have not implemented it, and Section~\ref{sec:simulations} has \(k=m\) throughout, where by Lemma~\ref{lem:app-conditional-free} no such improvement exists.

\subsection{Target minimum volume among equivariant procedures}
\label{app:PW-optimality-eq}

\begin{proof}[Proof of Theorem~\ref{thm:PW-optimal}]
By Lemma~\ref{lem:app-equivariant-representation}, an equivariant target procedure has the form
\(C_\beta(Z)=\Aeff^\top Z+D(W)\), with coverage \(\Exp[Q_W^\beta\{D(W)\}]\) and expected volume \(\Exp[\Leb_p\{D(W)\}]\), both independent of the local parameter \(h\). Conditional symmetry is used in the coverage formula because the inclusion event is initially \(\{-X\in D(W)\}\), where \(X=\Aeff^\top B\).

If \(k=m\), \(W\) is constant; if the limit is Gaussian, \(X\) and \(W\) are independent by Lemma~\ref{lem:app-conditional-free}. In either case \(Q_w^\beta\) is, for \(P_W\)-almost every \(w\), the marginal law of \(X\). This law has density \(f_X\), scatter \(\Ieff^{-1}\), and generator \(g_{k\to p}\), by Lemma~\ref{lem:app-elliptical-image}. The density is strictly decreasing in \(x^\top\Ieff x\) on the interior of its support. Hence
\begin{equation}
\label{eq:app-PW-equivariant-opt}
D^{\beta\ast}=\{x:x^\top\Ieff x\le c_{p,\alpha}\}
\end{equation}
has probability \(1-\alpha\), volume
\(v_\ast=\omega_pc_{p,\alpha}^{p/2}\det(\Ieff)^{-1/2}\), and a strictly positive boundary density \(t_\ast\). The set \(\{x:f_X(x)=t_\ast\}\) is an ellipsoidal surface and therefore is Lebesgue-null.

Apply Lemma~\ref{lem:app-conditional-NP} with the common density \(f_X\) and threshold \(t_\ast\). Explicitly, for every feasible \(D\) with finite expected volume, integrating the nonnegative function
\[
\{\ind_{D^{\beta\ast}}(x)-\ind_{D(w)}(x)\}\{f_X(x)-t_\ast\}
\]
over \(dx\,dP_W(w)\) gives
\[
t_\ast\bigl(\Exp[\Leb_p\{D(W)\}]-v_\ast\bigr)
\ge \Exp[Q_W^\beta\{D(W)\}]-(1-\alpha)\ge0.
\]
An infinite expected volume satisfies the desired bound trivially. Equality in the finite case forces equality in the coverage bound and vanishing of the nonnegative integrand almost everywhere. Since the density level set is null, \(D(w)\) agrees with \(D^{\beta\ast}\) up to a Lebesgue-null set for \(P_W\)-almost every \(w\). The law of \(W\) is independent of \(h\), so this gives the stated \(P_h\)-almost-sure equality characterization for every \(h\).

\emph{Finite-sample lower limit.}
For \(Q\in\mathcal T_{\mathrm{eq}}^\beta\), set \(V_n=n^{p/2}\Leb_p(\CI^Q_{\beta,n})\) and \(V=\Leb_p\{D(W)\}\). By definition \(V_n\dto V\), with both nonnegative. For each \(M<\infty\), weak convergence applied to the bounded continuous function \(v\mapsto\min(v,M)\) gives
\[
\liminf_n\Exp V_n
\ge\lim_n\Exp[\min(V_n,M)]
=\Exp[\min(V,M)].
\]
Letting \(M\to\infty\) and using monotone convergence yields \(\liminf_n\Exp V_n\ge\Exp V\ge v_\ast\). This argument does not require uniform integrability.

\emph{Attainment.}
The ellipsoid \(D^{\beta\ast}\) is symmetric, bounded, and has Lebesgue-null boundary. Since \(X_n=\Aeff^\top B_n\), Lemma~\ref{thm:PW-target-Hausdorff} gives sandwich convergence to \(X_n+D^{\beta\ast}\), and \eqref{eq:sec3-PW-target-volume} of the same lemma gives convergence in probability of the scaled volume to \(v_\ast\). The limiting map \(C_\beta(z)=\Aeff^\top z+D^{\beta\ast}\) has a Borel graph, is equivariant by \(\Aeff^\top J_\ast a=a_\beta\), and has coverage \(1-\alpha\). These facts verify every condition of \(\mathcal T_{\mathrm{eq}}^\beta\) and show that the limiting procedure attains the bound. Convergence of the expected PW volumes to the bound is proved in Corollary~\ref{cor:PW-expected} under Assumption~\ref{ass:tail}.
\end{proof}

Two features of this argument should be contrasted with the corresponding statement for a linear coordinate.
First, no linearity is imposed: the bound in the limit experiment covers every equivariant target procedure, and Lemma~\ref{lem:app-equivariant-representation} shows that each such procedure is \(\Aeff^\top Z\) plus a set that depends only on the invariant. Membership in \(\mathcal T_{\mathrm{eq}}^\beta\) also requires a comparison statistic whose target sets converge to the procedure.
Lemma~\ref{thm:target-GM} is therefore no longer an input to the optimality proof; it remains the statement that among linear coordinates meeting \eqref{eq:sec3-A-constraints} the efficient one has the smallest scatter, which is what makes \(\Aeff\) the natural center in the first place.
Second, coverage is automatically uniform in the nuisance coordinate, since by \eqref{eq:app-equivariant-coverage} it does not depend on \(h\) at all; no separate similarity or unbiasedness requirement is needed.

The target analog of Theorem~\ref{thm:MH-dominated}, mentioned in Section~\ref{subsec:target-geometry}, reads as follows.

\begin{theorem}[Target analog of Theorem~\ref{thm:MH-dominated}]
\label{thm:PW-dominated}
Let \(k>m\), let \(q=m-p\), and let \(\widetilde g=g_{k\to k-q}\) be the marginal generator of Lemma~\ref{lem:app-marginal-generator}, with \(\widetilde g=g\) when \(q=0\).
Define
\[
\ell^\beta(\varrho)=\widetilde\gamma(\varrho)\,\widetilde g(c_{p,\alpha}+\varrho),
\qquad
\widetilde\gamma(\varrho)^{-1}=\int_{\R^p}\widetilde g\bigl(x^\top\Ieff x+\varrho\bigr)\,dx .
\]
In the limit experiment, the target procedure \(\Aeff^\top Z+D_c^\beta\), with \(D_c^\beta=\{x\in\R^p:x^\top\Ieff x\le c_{p,\alpha}\}\), has the smallest expected volume among equivariant target procedures with coverage at least \(1-\alpha\) if and only if \(\ell^\beta\) equals a positive constant \(\Lambda\)-almost everywhere.
Otherwise it is strictly dominated by the corresponding common-level conditional rule.
Proposition~\ref{prop:app-mixture-characterization} applies with \(m\) replaced by \(p\).
\end{theorem}

\begin{proof}[Proof of Theorem~\ref{thm:PW-dominated}]
Write \(X=\Aeff^\top B\), \(c=c_{p,\alpha}\), \(v=x^\top\Ieff x\) and \(s_g=\sup\{s:g(s)>0\}\le\infty\).
By the target part of Lemma~\ref{lem:app-equivariant-representation}, an equivariant target procedure is \(C_\beta(Z)=\Aeff^\top Z+D(W)\) with \(D(w)\subseteq\R^p\), coverage \(\Exp[Q^\beta_W\{D(W)\}]\) and expected volume \(\Exp[\Leb_p\{D(W)\}]\), both free of \(h\).
By Lemma~\ref{lem:app-conditional-target}, for \(P_W\)-almost every \(w\) the kernel \(Q^\beta_w\) has the jointly Borel density
\[
q^\beta_w(x)=\widetilde\gamma(\varrho(w))\,\widetilde g\bigl(x^\top\Ieff x+\varrho(w)\bigr),
\]
which depends on \(w\) only through \(\varrho=\varrho(w)\); we write \(q^\beta_\varrho\).
By Lemma~\ref{lem:app-marginal-monotonicity}, \(\widetilde g\) is continuous and strictly decreasing on \([0,s_g)\) and vanishes on \((s_g,\infty)\), and \(0<\widetilde\gamma(\varrho)<\infty\) for \(\varrho<s_g\).
Because \(k>m\), the law \(\Lambda\) of \(\varrho(W)\) has a Lebesgue density and therefore no atoms.

\emph{Step 1: the calibrated common level.}
For \(t>0\) put \(\psi_\beta(t)=\Prob\{q^\beta_W(X)\ge t\}\), the coverage of the rule \(D^\beta_t(w)=\{x:q^\beta_w(x)\ge t\}\).
For each \(\varrho<s_g\) the set \(\{x:q^\beta_\varrho(x)=t\}\) is contained in a single ellipsoidal surface \(\{x:x^\top\Ieff x=v_0\}\), because \(\widetilde g\) is strictly decreasing where it is positive; it is therefore Lebesgue-null, and Fubini's theorem gives \(\Prob\{q^\beta_W(X)=t\}=0\).
Hence \(\psi_\beta\) is continuous on \((0,\infty)\).
As \(q^\beta_W(X)\) is almost surely positive and finite, \(\psi_\beta(t)\to1\) as \(t\downarrow0\) and \(\psi_\beta(t)\to0\) as \(t\to\infty\), so some \(t_\ast>0\) satisfies \(\psi_\beta(t_\ast)=1-\alpha\).
Lemma~\ref{lem:app-conditional-NP} with \(d=p\) then shows that \(D^\beta_{t_\ast}\) minimizes expected volume among feasible \(D\), and that any feasible \(D\) attaining the minimum agrees with \(D^\beta_{t_\ast}(w)\) up to a null set for \(P_W\)-almost every \(w\).

\emph{Step 2: comparison of level sets.}
Fix \(\varrho\) with \(c+\varrho<s_g\).
Then \(q^\beta_\varrho\) is a continuous and strictly decreasing function of \(v\) on \([0,s_g-\varrho)\), its value on \(\{v=c\}\) is \(\ell^\beta(\varrho)\), and for \(t>0\) the set \(D^\beta_t(\varrho)\) agrees, up to a Lebesgue-null boundary, with either the empty set or an ellipsoid \(\{v\le v_t\}\).
Hence \(D^\beta_c\) and \(D^\beta_t(\varrho)\) agree up to a null set if and only if \(\ell^\beta(\varrho)=t\).
If instead \(c+\varrho>s_g\), then \(\ell^\beta(\varrho)=0\), \(D^\beta_t(\varrho)\subseteq\{v<s_g-\varrho\}\) for every \(t>0\), and \(D^\beta_c\setminus D^\beta_t(\varrho)\) contains \(\{s_g-\varrho\le v\le c\}\), which has positive volume.
The remaining case \(c+\varrho=s_g\) is \(\Lambda\)-null.

\emph{Step 3: conclusion.}
The constant rule is feasible: by Lemma~\ref{lem:app-elliptical-image}, \(X\) is elliptical with scatter \(\Ieff^{-1}\) and generator \(g_{k\to p}\), so \(\Prob(X^\top\Ieff X\le c)=1-\alpha\).
If \(\ell^\beta=t_0>0\) \(\Lambda\)-almost everywhere, then \(c+\varrho(W)<s_g\) almost surely, and Step~2 gives \(D^\beta_c=D^\beta_{t_0}(W)\) up to null sets almost surely; hence \(\psi_\beta(t_0)=1-\alpha\), and by Step~1 the constant rule is optimal.
Conversely, if the constant rule is optimal, Step~1 gives \(D^\beta_c=D^\beta_{t_\ast}(W)\) up to null sets almost surely, and Step~2 gives \(\ell^\beta=t_\ast>0\) \(\Lambda\)-almost everywhere.
If \(\ell^\beta\) is not \(\Lambda\)-almost everywhere equal to a positive constant, the constant rule therefore differs from \(D^\beta_{t_\ast}\) on an event of positive probability, so its expected volume is strictly larger and the common-level rule dominates it; by \eqref{eq:app-equivariant-coverage} the latter has coverage exactly \(1-\alpha\) at every \(h\).
Replacing \(g\) by \(\widetilde g\) matters: the conditional law of \(X\) given \(W\) is obtained by integrating out the nuisance directions, and using \(g\) itself would give the wrong conditional distribution (for the multivariate \(t\) it would give the wrong degrees of freedom, Example~\ref{ex:app-target-t}).

\emph{The mixture characterization.}
Proposition~\ref{prop:app-mixture-characterization} also transfers, but through one extra observation rather than by direct substitution. If \(q=0\) then \(\widetilde g=g\) and \(p=m\), and there is nothing to prove, so assume \(q>0\).
If \(g(t)=\int e^{-ut}d\pi(u)\) then, by Tonelli's theorem and the computation \(\int_0^\infty v^{q/2-1}e^{-uv}dv=\Gamma(q/2)u^{-q/2}\),
\[
g_{k\to k-q}(t)
\;\propto\;
\int_0^\infty v^{q/2-1}\!\int e^{-u(t+v)}d\pi(u)\,dv
\;=\;
\Gamma(q/2)\int e^{-ut}u^{-q/2}\,d\pi(u),
\]
so \(g_{k\to k-q}\) is itself completely monotone with mixing measure \(d\pi^\beta(u)\propto u^{-q/2}d\pi(u)\).
Since \(u^{-q/2}\) is strictly positive and finite on \((0,\infty)\), the measures \(\pi^\beta\) and \(\pi\) are mutually absolutely continuous.
Running the Laplace-uniqueness argument of that proposition with \(\pi^\beta\) in place of \(\pi\) and dimension \(p\) in place of \(m\) yields \(u^{p/2}e^{-c_{p,\alpha}u}=\lambda\) for \(\pi^\beta\)-almost every \(u\), hence for \(\pi\)-almost every \(u\).
The conclusions therefore hold with \(m\) replaced by \(p\), including the bound of two on the number of admissible atoms and the identification of the Gaussian generator as the single-atom case.
\end{proof}

\subsection{Convergence of expected volumes}
\label{app:expected-volume}

Lemmas~\ref{thm:MH-hausdorff} and~\ref{thm:PW-target-Hausdorff} give convergence of the scaled volumes in probability.
This subsection shows that the bounds of Theorems~\ref{thm:MH-optimal} and~\ref{thm:PW-optimal} are also attained in expected volume when the rescaled volumes are uniformly integrable, and gives a tail condition under which they are.

\begin{corollary}[Attainment of the bound in expected volume]
\label{cor:MH-expected}
Suppose that the assumptions of Lemma~\ref{thm:MH-hausdorff} hold and that the scaled volumes \(V_n=n^{m/2}\Leb_m(\Gamma^{\mathrm{MH}}_{n,\alpha})\) are uniformly integrable.
Then
\begin{equation}
\label{eq:MH-expected-volume}
\Exp V_n\longrightarrow\omega_mc_{m,\alpha}^{m/2}\det(K_\ast)^{-1/2}.
\end{equation}
If in addition \(k=m\) or \(g\) is Gaussian, then every \(Q\in\mathcal T_{\mathrm{eq}}\) satisfies
\[
\liminf_n\Exp\bigl\{n^{m/2}\Leb_m(\Gamma^{Q}_{n,\alpha})\bigr\}\ge\lim_n\Exp V_n ,
\]
so no member of \(\mathcal T_{\mathrm{eq}}\) has asymptotically smaller expected volume.
Uniform integrability holds under the tail condition of Assumption~\ref{ass:tail} (Proposition~\ref{prop:app-tail-UI}) and, when \(k=m\), under the simulator and simulation-size conditions of Theorem~\ref{thm:app-primitive}(d), including (M1) of Assumption~\ref{ass:tuning}.
\end{corollary}

\begin{corollary}[Attainment of the target bound in expected volume]
\label{cor:PW-expected}
Suppose that the assumptions of Lemma~\ref{thm:PW-target-Hausdorff} hold and that the scaled volumes \(V_n^\beta=n^{p/2}\Leb_p(\CI^{\mathrm{PW}}_{\beta,n})\) are uniformly integrable.
Then
\begin{equation}
\label{eq:PW-expected-volume}
\Exp V_n^\beta\longrightarrow\omega_pc_{p,\alpha}^{p/2}\det(\Ieff)^{-1/2}.
\end{equation}
If in addition \(k=m\) or \(g\) is Gaussian, then every \(Q\in\mathcal T_{\mathrm{eq}}^\beta\) satisfies
\[
\liminf_n\Exp\bigl\{n^{p/2}\Leb_p(\CI^{Q}_{\beta,n})\bigr\}\ge\lim_n\Exp V_n^\beta .
\]
Uniform integrability holds under Assumption~\ref{ass:tail} for \(\mathcal A_n=\CI^{\mathrm{PW}}_{\beta,n}\) (Proposition~\ref{prop:app-tail-UI}) and, when \(k=m\), under the full conditions of Theorem~\ref{thm:app-primitive}(f), including (M1)--(M2) of Assumption~\ref{ass:tuning}.
\end{corollary}

Convergence in probability does not by itself give convergence of expectations: if \(U\) is uniform on \((0,1)\) and \(V_n=v+n\ind\{U\le1/n\}\), then \(V_n\pto v\) but \(\Exp V_n=v+1\) for every \(n\).

\begin{assumption}[Polynomial tail of the accepted region]
\label{ass:tail}
The parameter space \(\Theta\) is bounded.
For a random region \(\mathcal A_n\subseteq\R^d\) and a point \(t^\ast\in\R^d\), let
\[
\rho_n=\sqrt n\,\sup_{t\in \mathcal A_n}\norm{t-t^\ast},
\qquad\text{with }\sup\varnothing=0,
\]
be the radius of \(\mathcal A_n\) about \(t^\ast\) in local units.
There are constants \(\kappa>d\), \(C<\infty\), \(0<r_0<\infty\), \(c_0>0\) and an integer \(N\) with \(c_0\sqrt N\ge r_0\) such that
\begin{equation}
\label{eq:tail-assumption}
\Prob(\rho_n>r)\le Cr^{-\kappa}
\qquad\text{for all }n\ge N\text{ and all }r_0\le r\le c_0\sqrt n .
\end{equation}
It is applied with \(\mathcal A_n=\Gamma^{\mathrm{MH}}_{n,\alpha}\), \(d=m\) and \(t^\ast=\theta^\ast\), and with \(\mathcal A_n=\CI^{\mathrm{PW}}_{\beta,n}\), \(d=p\) and \(t^\ast=\beta^\ast\).
\end{assumption}

Lemma~\ref{thm:MH-hausdorff} already implies that \(\rho_n\) is bounded in probability for the Mahalanobis region, and Lemma~\ref{lem:app-PW-target-tightness} implies the same for the Penalized Wald target set.
Assumption~\ref{ass:tail} asks for a polynomial rate in this statement, up to a fixed distance \(c_0\) from the truth in the original units; beyond that distance nothing is required, because a bounded parameter space already bounds the volume.
All our numerical studies use bounded search boxes (Supplement~\ref{app:search}).
The argument has two steps: a tail bound on the radius of the region gives a moment bound on the scaled volume that does not depend on \(n\) (Proposition~\ref{prop:app-tail-UI}), and such a moment bound turns convergence in probability into convergence of expectations (Lemma~\ref{lem:app-vitali}).

\begin{lemma}[From convergence in probability to convergence of expectations]
\label{lem:app-vitali}
Let \(V_n\ge0\) be random variables with \(V_n\pto v\) for a constant \(v\ge0\), and suppose that \(\{V_n\}\) is uniformly integrable, that is,
\[
\tau(M):=\sup_n\Exp\bigl[V_n\ind\{V_n>M\}\bigr]\longrightarrow0
\qquad(M\to\infty).
\]
Then \(\Exp V_n\to v\).
A sufficient condition for uniform integrability is \(\sup_n\Exp V_n^{1+\delta}<\infty\) for some \(\delta>0\).
\end{lemma}

\begin{proof}
Fix \(M>v\) and write \(V_n=\min(V_n,M)+(V_n-M)_+\).
The function \(x\mapsto\min(x,M)\) is bounded and continuous on \([0,\infty)\), and \(V_n\pto v\), so \(\Exp\min(V_n,M)\to\min(v,M)=v\).
Moreover \(0\le(V_n-M)_+\le V_n\ind\{V_n>M\}\), so \(0\le\Exp(V_n-M)_+\le\tau(M)\) for every \(n\).
Hence \(\limsup_n\abs{\Exp V_n-v}\le\tau(M)\), and letting \(M\to\infty\) gives \(\Exp V_n\to v\).
For the sufficient condition, \(V_n\ind\{V_n>M\}\le V_n(V_n/M)^{\delta}\), so \(\tau(M)\le M^{-\delta}\sup_n\Exp V_n^{1+\delta}\to0\).
\end{proof}

The example \(V_n=v+n\ind\{U\le1/n\}\) above shows that the lemma fails without uniform integrability.

\begin{proposition}[A tail bound on the radius gives a moment bound on the volume]
\label{prop:app-tail-UI}
Let \(\mathcal A_n\subseteq\R^d\) be random regions contained in a fixed bounded Borel set \(T\), and suppose that they satisfy Assumption~\ref{ass:tail} with constants \(\kappa,C,r_0,c_0,N\).
Put \(V_n=n^{d/2}\Leb_d(\mathcal A_n)\).
Then, for every \(\delta>0\) with \(a:=d(1+\delta)<\kappa\),
\begin{equation}
\label{eq:app-tail-moment}
\sup_{n\ge N}\Exp V_n^{1+\delta}
\le
\omega_d^{1+\delta}\Bigl(r_0^{a}+\frac{aC}{\kappa-a}\,r_0^{a-\kappa}\Bigr)
+Cc_0^{-\kappa}\Leb_d(T)^{1+\delta}
<\infty .
\end{equation}
In particular \(\{V_n\}_{n\ge N}\) is uniformly integrable.
\end{proposition}

\begin{proof}
Fix \(\delta\) as stated, put \(b_n=c_0\sqrt n\), and let \(n\ge N\), so that \(r_0\le b_n\).
Since \(T\) is bounded, \(\rho_n\) is finite.
Two bounds hold for every outcome.
First, every point of \(\mathcal A_n\) lies within distance \(\rho_n/\sqrt n\) of \(t^\ast\), so \(\mathcal A_n\) is contained in a closed ball of that radius and \(V_n\le\omega_d\rho_n^d\).
Second, \(\mathcal A_n\subseteq T\), so \(V_n\le n^{d/2}\Leb_d(T)\).

Split according to the event \(A_n=\{\rho_n\le b_n\}\).
On \(A_n\), the first bound gives \(V_n^{1+\delta}\le\omega_d^{1+\delta}\rho_n^{a}\ind\{\rho_n\le b_n\}\).
For a nonnegative random variable \(X\) and \(b>0\),
\[
X^a\ind\{X\le b\}\le\int_0^b ar^{a-1}\ind\{X>r\}\,dr ,
\]
because if \(X\le b\) the right side equals \(\int_0^X ar^{a-1}\,dr=X^a\), and otherwise the left side is zero.
Taking expectations, using Tonelli's theorem, and then \eqref{eq:tail-assumption} for \(r_0\le r\le b_n\),
\[
\Exp\bigl[\rho_n^{a}\ind\{\rho_n\le b_n\}\bigr]
\le\int_0^{r_0}ar^{a-1}\,dr+\int_{r_0}^{b_n}ar^{a-1}\,Cr^{-\kappa}\,dr
\le r_0^{a}+\frac{aC}{\kappa-a}\,r_0^{a-\kappa};
\]
the second integral is bounded by the integral over \([r_0,\infty)\), which is finite because \(a<\kappa\).
On the complement of \(A_n\), the second bound gives \(V_n^{1+\delta}\le n^{a/2}\Leb_d(T)^{1+\delta}\), and \eqref{eq:tail-assumption} with \(r=b_n\) gives \(\Prob(\rho_n>b_n)\le Cb_n^{-\kappa}=Cc_0^{-\kappa}n^{-\kappa/2}\).
Since \(a<\kappa\),
\[
\Exp\bigl[V_n^{1+\delta}\ind\{\rho_n>b_n\}\bigr]
\le Cc_0^{-\kappa}\Leb_d(T)^{1+\delta}\,n^{(a-\kappa)/2}
\le Cc_0^{-\kappa}\Leb_d(T)^{1+\delta}.
\]
Adding the two parts gives \eqref{eq:app-tail-moment}, and Lemma~\ref{lem:app-vitali} gives uniform integrability.
\end{proof}

\begin{proof}[Proof of Corollary~\ref{cor:MH-expected}]
Put \(V_n=n^{m/2}\Leb_m(\Gamma^{\mathrm{MH}}_{n,\alpha})\) and \(v_\ast=\omega_mc_{m,\alpha}^{m/2}\det(K_\ast)^{-1/2}\).
By Lemma~\ref{thm:MH-hausdorff}, \(V_n\pto v_\ast\).
By hypothesis \(\{V_n\}\) is uniformly integrable, so Lemma~\ref{lem:app-vitali} gives \eqref{eq:MH-expected-volume}.
Under Assumption~\ref{ass:tail}, the region lies in the bounded set \(\Theta\), and Proposition~\ref{prop:app-tail-UI} with \(T=\Theta\) and \(d=m\) gives uniform integrability of \(\{V_n\}_{n\ge N}\); the finitely many terms with \(n<N\) do not affect the limit.
When \(k=m\), Theorem~\ref{thm:app-primitive}(d) gives uniform integrability under its simulator and simulation-size conditions, including (M1).
If \(k=m\) or \(g\) is Gaussian, Theorem~\ref{thm:MH-optimal} gives \(\liminf_n\Exp\{n^{m/2}\Leb_m(\Gamma^{Q}_{n,\alpha})\}\ge v_\ast\) for every \(Q\in\mathcal T_{\mathrm{eq}}\), and \(v_\ast\) is the limit in \eqref{eq:MH-expected-volume}.
\end{proof}

\begin{proof}[Proof of Corollary~\ref{cor:PW-expected}]
The argument is the same, with \(V_n^\beta=n^{p/2}\Leb_p(\CI^{\mathrm{PW}}_{\beta,n})\), uniform integrability from the hypothesis, from Proposition~\ref{prop:app-tail-UI} under Assumption~\ref{ass:tail}, or from Theorem~\ref{thm:app-primitive}(f) when \(k=m\) under its full hypotheses, the limit \(\omega_pc_{p,\alpha}^{p/2}\det(\Ieff)^{-1/2}\) from Lemma~\ref{thm:PW-target-Hausdorff}, and \(T\) a fixed bounded Borel box containing the projection of \(\Theta\) onto the target coordinates; such a box exists because \(\Theta\) is bounded.
The comparison with \(\mathcal T_{\mathrm{eq}}^\beta\) uses Theorem~\ref{thm:PW-optimal} in place of Theorem~\ref{thm:MH-optimal}.
\end{proof}

\begin{remark}[On Assumption~\ref{ass:tail}]
\label{rem:app-tail}
Assumption~\ref{ass:tail} strengthens boundedness in probability of \(\rho_n\), which Lemma~\ref{thm:MH-hausdorff} and Lemma~\ref{lem:app-PW-target-tightness} already give, to a polynomial rate.
Part of it is easy to check.
By Lemma~\ref{thm:MH-hausdorff}, the region is close to an ellipsoid centered at \(\widehat h_n\), a fixed linear function of \(B_n\), and Markov's inequality gives \(\Prob(\norm{\widehat h_n}>r)\le r^{-\kappa}\Exp\norm{\widehat h_n}^{\kappa}\).
The center therefore satisfies the required bound whenever \(B_n\) has a moment of order \(\kappa\) that is bounded in \(n\).
This holds in the location--scale design of Section~\ref{sec:sim-exp1}, where the release is an average of bounded variables plus Gaussian noise, so that \(B_n\) has bounded moments of every order.
The remaining requirement, that the accepted region does not extend far beyond this ellipsoid except on events whose probability decays like a power of the distance, is a quantitative form of the localization conditions.
When \(k=m\), Theorem~\ref{thm:app-primitive}(d) derives it for the Mahalanobis region from the simulator conditions together with (M1), through the exact bounds of Lemmas~\ref{lem:app-cutoff-bound} and~\ref{lem:app-observed-member}; for the Penalized Wald target set, Theorem~\ref{thm:app-primitive}(f) gives uniform integrability directly when (M2) also holds.
\end{remark}

\subsection{Why the comparison must be restricted}
\label{app:stein}

\begin{remark}[Why the comparison must be restricted]
\label{rem:app-stein}
Without a restriction on the competing procedures, the projected Mahalanobis region is not admissible even in the simplest Gaussian case.
Take \(k=m\), \(J_\ast=I_m\), \(\Sigma_\ast=I_m\) and \(g\) Gaussian, so that \(Z\sim N_m(h,I_m)\) and the limiting region is the ball \(\{h:\norm{h-Z}^2\le\chi^2_{m,1-\alpha}\}\).
For \(m\ge3\) this ball is inadmissible as a confidence set with respect to coverage probability and volume; \citet{stein1962confidence} gave heuristic arguments and \citet{joshi1967inadmissibility} a proof.
For \(m\ge4\), \citet{hwang1982minimax} show that the ball of the same radius centered at a positive-part James--Stein-type estimator with a sufficiently small shrinkage constant has coverage probability at least as large as that of the usual ball at every \(h\), and strictly larger at some \(h\). Coverage dominance at unchanged volume shows inadmissibility, but it does not by itself give a region of strictly smaller volume with the same uniform coverage.
The gain is not uniform in \(h\).
As \(\norm h\to\infty\) the James--Stein center approaches \(Z\) in probability, so the coverage of the recentered ball tends to \(1-\alpha\), and a ball with any fixed smaller radius has coverage tending to \(\Prob\{\chi^2_m\le(r')^2\}<1-\alpha\).
The radius therefore cannot be reduced by a fixed amount without losing coverage.
These results are specific to the Gaussian case, and we do not claim an analog for other elliptical generators.
The recentered ball shrinks toward a fixed point and so is not equivariant, which is one reason for working with the classes of Definitions~\ref{def:MH-cylindrical-class} and~\ref{def:equivariant-joint}.
\end{remark}

\begin{remark}[Minimaxity]
\label{rem:app-minimax}
Theorem~\ref{thm:MH-optimal} compares equivariant procedures only.
A minimax statement over all procedures could be obtained from it through the Hunt--Stein theorem \citep[Chapter~8]{lehmann2005testing}, using the loss \(L_\lambda(h,C)=\Leb_m(C)+\lambda\ind\{h\notin C\}\) with \(\lambda=t^{-1}\), where \(t\) is the density level that calibrates the optimal equivariant rule.
The translation group is amenable, and every equivariant procedure has constant risk under this loss, because its coverage and expected volume do not depend on \(h\).
We have not verified the measurability and topological conditions under which the Hunt--Stein theorem holds for this set-valued problem, so we make no minimax claim.
A minimax claim would not contradict Remark~\ref{rem:app-stein}, because an inadmissible procedure can be minimax.
\end{remark}

\begin{remark}[What remains between the limit experiment and the sequence]
\label{rem:app-limit-bridge}
Theorems~\ref{thm:MH-optimal} and \ref{thm:PW-optimal} are statements about \eqref{eq:app-limit-experiment}, and converting them into statements about sequences of finite-sample procedures requires one further ingredient: that a sequence of procedures with asymptotic coverage at least \(1-\alpha\), whose scaled regions converge in the sense of \eqref{eq:sec3-MH-sandwich}, induce a limiting procedure in \(\mathcal T_{\mathrm{eq}}\).
This is a local asymptotic equivariance requirement, and it is the analog for confidence sets of the regularity imposed in the Hájek convolution theorem for estimators \citep[Chapters~8--9]{vandervaart1998asymptotic}.
We impose it, together with convergence in distribution of the scaled volumes, as part of Definitions~\ref{def:equivariant-joint} and \ref{def:equivariant-target} rather than deriving it, and it is the one place where the optimality statements of this paper remain conditional on a regularity condition rather than on a symmetry.
\end{remark}

\subsection{Elliptical examples}
\label{app:elliptical}

This subsection gives the conditional laws used in the proofs of Theorems~\ref{thm:MH-dominated} and~\ref{thm:PW-dominated}, and works out the generators that arise in practice.

\begin{lemma}[Conditional law of the target coordinate]
\label{lem:app-conditional-target}
Let \(k>m\), let \(X=\Aeff^\top B=\widehat h_\beta(B)\) be the efficient target coordinate and let \(W\) be the maximal invariant of Lemma~\ref{lem:app-maximal-invariant}.
Put \(q=m-p\).
For \(P_W\)-almost every \(w\), the conditional law of \(X\) given \(W=w\) is elliptical on \(\R^p\) with center \(0\), quadratic shape matrix \(\Ieff^{-1}\) and generator
\begin{equation}
\label{eq:app-conditional-target-generator}
g^{\beta}_w(t)\;\propto\;g_{k\to k-q}\bigl(t+\varrho(w)\bigr),
\qquad
g_{k\to k-q}(t)\;\propto\;\int_0^\infty v^{q/2-1}g(t+v)\,dv ,
\end{equation}
where \(g_{k\to k-q}\) is the marginal generator of Lemma~\ref{lem:app-marginal-generator}; when \(q=0\) the integral is omitted and \(g_{k\to k}=g\).
For those \(w\), \(g^\beta_w\) is continuous and strictly decreasing on the interior of its conditional support, and every nonempty positive superlevel set of the conditional density agrees, up to a Lebesgue-null boundary, with an ellipsoid \(\{x:x^\top\Ieff x\le v\}\); an excessively high density threshold gives the empty set. The law depends on \(w\) only through \(\varrho(w)=w^\top\Sigma_\ast^{-1}w\). Here \(\Ieff^{-1}\) specifies the quadratic shape. The conditional generator is not covariance-normalized, so the conditional covariance need not equal \(\Ieff^{-1}\).
\end{lemma}

\begin{proof}
If \(q=0\) then \(p=m\) and \(X=U\), and the statement is Lemma~\ref{lem:app-conditional-elliptical}; we assume \(q>0\) below.
One might try to read off the conditional density of \(X\) from Lemma~\ref{lem:app-conditional-elliptical} by substituting \(\Ieff\) for \(K_\ast\) and \(p\) for \(m\), which would give \(\gamma^\beta(\varrho)g(x^\top\Ieff x+\varrho)\) with the \emph{same} generator \(g\).
That is not correct.
The coordinate \(X\) is the target block of \(U\), by Lemma~\ref{lem:app-FWL}, so the \(q\) nuisance directions of \(U\) must be integrated out before the law of \(X\) is obtained, and the integration changes the generator.
The point matters: for a \(t_\nu\) limit the two readings differ in their degrees of freedom, as Example~\ref{ex:app-target-t} records.

Write \(u=(b_u,e_u)\in\R^p\times\R^q\) for the coordinates of \(U\).
By Lemma~\ref{lem:app-conditional-elliptical} the joint conditional density of \(U\) given \(W=w\) is proportional to \(g(u^\top K_\ast u+\varrho(w))\).
Apply Lemma~\ref{lem:app-profile} with \(\widehat h_n\) replaced by the origin, which is legitimate because that lemma is an algebraic identity in the displacement:
\begin{equation}
\label{eq:app-target-split}
u^\top K_\ast u
=
b_u^\top\Ieff b_u
+
\bigl\{e_u-\widetilde e(b_u)\bigr\}^\top
K_{\eta\eta}
\bigl\{e_u-\widetilde e(b_u)\bigr\},
\qquad
\widetilde e(b_u)=-K_{\eta\eta}^{-1}K_{\eta\beta}b_u .
\end{equation}
Integrate over \(e_u\).
Substituting \(y=K_{\eta\eta}^{1/2}\{e_u-\widetilde e(b_u)\}\), whose Jacobian is \(\det(K_{\eta\eta})^{-1/2}\) and is free of \(b_u\), and then passing to polar coordinates in \(\R^q\) with \(v=\norm y^2\),
\begin{align*}
&\int_{\R^q}
g\bigl(b_u^\top\Ieff b_u
+\{e_u-\widetilde e\}^\top K_{\eta\eta}\{e_u-\widetilde e\}
+\varrho\bigr)\,de_u\\
&\quad=
\det(K_{\eta\eta})^{-1/2}
\int_{\R^q}g\bigl(b_u^\top\Ieff b_u+\norm y^2+\varrho\bigr)dy\\
&\quad=
\frac{\pi^{q/2}\det(K_{\eta\eta})^{-1/2}}{\Gamma(q/2)}
\int_0^\infty v^{q/2-1}
g\bigl(b_u^\top\Ieff b_u+\varrho+v\bigr)\,dv,
\end{align*}
the prefactor being free of both \(b_u\) and \(\varrho\).
Comparing the last integral with \eqref{eq:app-marginal-generator} identifies it as a positive constant multiple of \(g_{k\to k-q}(b_u^\top\Ieff b_u+\varrho)\), which is \eqref{eq:app-conditional-target-generator}.
Dividing by the marginal density of \(W\), a function of \(w\) alone, leaves the conditional density of \(X\) proportional to the same expression.

Continuity and strict monotonicity of \(g_{k\to k-q}\) on the interior of its support are Lemma~\ref{lem:app-marginal-monotonicity}, which also gives that its support coincides with that of \(g\).
The dependence on \(w\) enters only through \(\varrho(w)\), since \(\varrho\) is the only appearance of \(w\) above.
Finally the quadratic form in the argument is \(b_u^\top\Ieff b_u\), so the quadratic shape is \(\Ieff^{-1}\). Strict decrease of \(g_{k\to k-q}\) on the interior of its support makes each nonempty positive superlevel set agree with a centered ellipsoid up to its Lebesgue-null boundary.
\end{proof}

\begin{example}[The multivariate \(t\), target block]
\label{ex:app-target-t}
Let the limit be multivariate \(t_\nu\) in dimension \(k\), with \(\nu>2\), normalized so that \(\Cov(B)=\Sigma_\ast\).
Its generator is then \(g(t)\propto\{1+t/(\nu-2)\}^{-(\nu+k)/2}\), and \(\varrho(w)=w^\top\Sigma_\ast^{-1}w\) and \(\Ieff\) are as in the rest of the paper.
By Lemma~\ref{lem:app-marginal-generator}, \(g_{k\to k-q}(t)\propto\{1+t/(\nu-2)\}^{-(\nu+k-q)/2}\).
By \eqref{eq:app-conditional-target-generator} and the factorization \(1+(v+\varrho)/(\nu-2)=\{1+\varrho/(\nu-2)\}\{1+v/(\nu-2+\varrho)\}\),
\[
X\mid W=w
\;\sim\;
t_{\nu+k-m}\!\left(0,\ \frac{\nu-2+\varrho(w)}{\nu+k-m}\,\Ieff^{-1}\right),
\]
where the second argument is the scatter matrix, since matching \((\nu+k-q)/2=(d+p)/2\) gives \(d=\nu+k-q-p=\nu+k-m\).
The degrees of freedom coincide with those of the joint conditional law \eqref{eq:app-t-conditional}.
Substituting \(g\) for \(g_{k\to k-q}\) would instead give \(\nu+k-p\) degrees of freedom and a different conditional law, so the marginalization step of Lemma~\ref{lem:app-conditional-target} cannot be omitted.
\end{example}

Lemma~\ref{lem:app-conditional-elliptical} makes the dichotomy of Lemma~\ref{lem:app-conditional-free} completely explicit.

Lemma~\ref{lem:app-radial-representation} is what makes the marginal computation of Lemma~\ref{lem:app-marginal-generator} possible, and it explains the dependence structure used in Theorem~\ref{thm:MH-dominated}: the tangential and orthogonal components of \(B\) are both scaled by the \emph{same} radial variable \(R\), so they are uncorrelated by the symmetry of \(\mathcal U\). They are independent in the Gaussian case, where \(R^2\sim\chi^2_k\) is not degenerate, and, when \(k>m\), only in that case (Lemma~\ref{lem:app-conditional-free}).

\begin{lemma}[Conditional law given the invariant]
\label{lem:app-conditional-elliptical}
Under Assumption~\ref{ass:local-elliptical}, let \(B\sim\Ell_k(0,\Sigma_\ast,g)\) and let \(U=\widehat h(B)\) and \(W=(I_k-P_\ast)B\) be as in Lemma~\ref{lem:app-maximal-invariant}, with \(k>m\).
For \(P_W\)-almost every \(w\), the conditional law of \(U\) given \(W=w\) is elliptical on \(\R^m\) with center \(0\), quadratic shape matrix \(K_\ast^{-1}\) and generator
\begin{equation}
\label{eq:app-conditional-generator}
g_w(t)\;\propto\;g\!\left(t+\varrho(w)\right),
\qquad
\varrho(w):=w^\top\Sigma_\ast^{-1}w ,
\end{equation}
so that \(Q_w\) depends on \(w\) only through the scalar \(\varrho(w)\), and its density is strictly decreasing in \(u^\top K_\ast u\) on the interior of its conditional support. The fixed shape matrix \(K_\ast^{-1}\) is not asserted to be the conditional covariance; the conditional generator here is not covariance-normalized.
\end{lemma}

\begin{proof}
Choose Euclidean coordinates on \(\Vperp\). By Lemma~\ref{lem:app-maximal-invariant}, \(b\mapsto(u,w)=(\widehat h(b),(I_k-P_\ast)b)\) is an invertible linear map from \(\R^k\) onto \(\R^m\times\Vperp\), with inverse \(b=J_\ast u+w\). Its Jacobian is a positive constant. Weighted orthogonality gives
\[
b^\top\Sigma_\ast^{-1}b=u^\top K_\ast u+\varrho(w).
\]
Thus the joint density with respect to Lebesgue measure in these coordinates is a constant times \(g(u^\top K_\ast u+\varrho(w))\).

Put \(H(\varrho)=\int_{\R^m}g(u^\top K_\ast u+\varrho)\,du\).
For \(0\le\varrho<s_g\), this is positive and finite: after the change of variables \(y=K_\ast^{1/2}u\), finiteness follows from the same bounded-near-zero and integrable-tail bounds used in Lemma~\ref{lem:app-marginal-monotonicity}. The function \(H\) is Borel measurable by integration of a nonnegative Borel function. Consequently
\[
q_w(u)=\frac{g(u^\top K_\ast u+\varrho(w))}{H(\varrho(w))}
\qquad\bigl(\varrho(w)<s_g\bigr)
\]
is a jointly Borel version of the conditional density. The marginal law of \(W\) assigns probability one to this domain; outside it fix a Borel version, for example a standard Gaussian density. This proves \eqref{eq:app-conditional-generator}, conditional symmetry, and strict decrease on \(u^\top K_\ast u<s_g-\varrho(w)\). Since the scale is retained in the shifted generator, no assertion about the conditional covariance follows merely from the displayed shape matrix.
\end{proof}

Lemma~\ref{lem:app-conditional-elliptical} makes Lemma~\ref{lem:app-conditional-free} and Theorem~\ref{thm:MH-dominated} completely explicit.
The conditional law depends on \(w\) only through the shift \(\varrho(w)\) in the argument of \(g\), so it is free of \(w\) if and only if \(g(t+\varrho)\) is proportional to \(g(t)\) for every \(\varrho\) in the support, that is if and only if \(g\) is exponential, \(g(t)\propto e^{-t/2}\) after normalization, which is the Gaussian generator.
The dominating rule \eqref{eq:sec3-dominating-rule} therefore takes the concrete form
\begin{equation}
\label{eq:app-dominating-explicit}
C^\ast(Z)
=
\widehat h(Z)
+
\bigl\{u\in\R^m:
u^\top K_\ast u\le\varkappa(\varrho(W))\bigr\},
\qquad
\varkappa(\varrho)
:=
\sup\bigl\{v\ge0:g(v+\varrho)\ge t/\gamma(\varrho)\bigr\},
\end{equation}
where \(\gamma(\varrho)\) is the normalizing constant of \eqref{eq:app-conditional-generator} and \(t\) is calibrated to give coverage \(1-\alpha\). We use \(\sup\varnothing=-\infty\), so an empty superlevel set gives an empty reported region. At a finite support endpoint the radius representation may add only the boundary of an ellipsoid; the displayed rule is understood up to such Lebesgue-null, and hence conditional-probability-null, boundaries.
It is still an ellipsoid with the \emph{same} orientation \(K_\ast\); only its radius adapts to the uninformative component.
This is the sense in which Theorem~\ref{thm:MH-dominated} is a statement about calibration rather than about geometry.

\subsubsection*{Three generators}

\begin{example}[Gaussian]
\label{ex:app-gaussian}
\(g(t)=e^{-t/2}\) gives \(B\sim N_k(0,\Sigma_\ast)\), with \(R^2\sim\chi^2_k\), so \(\Exp(R^2)=k\) and the normalization of Lemma~\ref{lem:app-radial-representation} holds automatically.
Every marginal generator is again Gaussian, \(g_{k\to j}=g\) up to a constant by Lemma~\ref{lem:app-marginal-generator}, so \(c_{j,\alpha}=\chi^2_{j,1-\alpha}\) for every \(j\).
This is the case in which Remark~\ref{rem:elliptical-scope} places a fixed-budget private release with sensitivity \(O(n^{-1})\), and, by Lemma~\ref{lem:app-conditional-free}, the only elliptical case with \(k>m\) in which the conditional law of \(U\) given \(W\) does not depend on \(W\).
The projected Mahalanobis rule is then equivariance-optimal at every level; by Proposition~\ref{prop:app-mixture-characterization}, some non-Gaussian two-point scale mixtures share this property at particular levels.
\end{example}

\begin{example}[Multivariate \(t\)]
\label{ex:app-t}
For \(\nu>2\), the multivariate \(t_\nu\) law with \(\Cov(B)=\Sigma_\ast\) has generator \(g(t)=\{1+t/(\nu-2)\}^{-(\nu+k)/2}\).
In the usual scatter parametrization it is \(t_\nu\) with scatter \(\Sigma=\{(\nu-2)/\nu\}\Sigma_\ast\), and \(B^\top\Sigma^{-1}B/k\) has the \(F(k,\nu)\) law.
Marginals are again \(t_\nu\) in the reduced dimension, so
\begin{equation}
\label{eq:app-t-cutoff}
c_{j,\alpha}
=
j\,\frac{\nu-2}{\nu}\,F_{j,\nu,1-\alpha},
\end{equation}
which converges to \(\chi^2_{j,1-\alpha}\) as \(\nu\to\infty\).
The cutoff need not exceed the Gaussian one: at \(\alpha=0.05\), \(\nu=3\) and \(j=1\) it is \(3.376\), below \(\chi^2_{1,0.95}=3.841\).
At \(\nu=5\), for instance, \(c_{1,\alpha}=3.965\), \(c_{2,\alpha}=6.943\) and \(c_{5,\alpha}=15.151\), against the Gaussian \(3.841\), \(5.991\) and \(11.070\).
This is the leading example to which Theorem~\ref{thm:MH-dominated} applies.
By \eqref{eq:app-conditional-generator} its conditional generator is \(g_w(t)\propto[1+\{t+\varrho(w)\}/(\nu-2)]^{-(\nu+k)/2}\), again of \(t\) type with a scale that grows with \(\varrho(w)\), so the radius of the dominating rule \eqref{eq:app-dominating-explicit} varies with \(\varrho(W)\); Proposition~\ref{prop:app-dominating-t} gives it explicitly in the scatter parametrization.
\end{example}

\begin{example}[Gaussian scale mixtures and privacy noise]
\label{ex:app-mixture}
If \(B=\sqrt V\,G\) with \(G\sim N_k(0,\Sigma_\ast)\) and \(V>0\) independent, then \(B\) is elliptical with generator \(g(t)=\Exp[V^{-k/2}e^{-t/(2V)}]\). Under the normalization \(\Cov(B)=\Sigma_\ast\) this requires \(\Exp V=1\), and the covariance-normalized \(t_\nu\) family, \(\nu>2\), is the case \(V=(\nu-2)/\chi^2_\nu\).
Such mixtures arise under the second regime of Remark~\ref{rem:elliptical-scope}, when the privacy budget shrinks so that mechanism noise is of order \(n^{-1/2}\) and the limit is a convolution of the Gaussian sampling limit with the limiting mechanism noise: a Gaussian mechanism keeps the limit Gaussian, whereas coordinatewise Laplace noise produces a limit that is a convolution but \emph{not} elliptical, because the Laplace law is not spherically symmetric in more than one dimension.
The elliptical theory therefore covers either scaling whenever the resulting convolution is elliptical, and under the fixed-budget scaling the separation of scales gives a Gaussian limit when the sampling statistic satisfies a central limit theorem; this is why Supplement~\ref{app:impl-exp3} verifies the scale separation rather than the distributional form.
\end{example}

\subsection{How the four classes are related}
\label{app:class-hierarchy}

Sections~\ref{sec:joint} and~\ref{sec:nuisance} state two optimality theorems for joint inference and two for a target, over four classes.
This subsection proves that the classes are nested, which shows how the four theorems are related and why the larger class gives the stronger theorem only under extra hypotheses.

\begin{lemma}[The cylindrical class is contained in the equivariant class]
\label{lem:app-class-inclusion}
Let \(Q\in\mathcal T_{\mathrm{cyl}}\) with limiting tangent-space acceptance set \(B_Q\subseteq V_\ast\).
Then the limiting procedure of \(Q\) is equivariant in the sense of \eqref{eq:sec3-equivariance}, and in the representation \eqref{eq:app-equivariant-form} its set is
\begin{equation}
\label{eq:app-cyl-to-eq}
D=\{d\in\R^m:-J_\ast d\in B_Q\},
\end{equation}
which does not depend on the maximal invariant \(W\).
Consequently
\begin{equation}
\label{eq:app-class-chain}
\mathcal T_{\mathrm{cyl}}
\subseteq
\mathcal T_{\mathrm{eq}}^{0}
\subseteq
\mathcal T_{\mathrm{eq}},
\end{equation}
where \(\mathcal T_{\mathrm{eq}}^{0}\) denotes the members of \(\mathcal T_{\mathrm{eq}}\) whose set \(D\) may be taken free of \(W\).
If \(k=m\) then \(W\equiv0\) and \(\mathcal T_{\mathrm{eq}}^{0}=\mathcal T_{\mathrm{eq}}\).
If \(k>m\), the limit experiment has equivariant procedures with coverage at least \(1-\alpha\) whose set \(D\) depends on \(W\); we do not show that they arise as limits of comparison statistics, so we make no claim that the second inclusion in \eqref{eq:app-class-chain} is strict.
\end{lemma}

\begin{proof}
By \eqref{eq:sec3-cylinder-parameter-limit} the limiting local parameter region of \(Q\) at release \(z\) is \(C(z)=\{h\in\R^m:P_\ast z-J_\ast h\in B_Q\}\).
Equivariance is a direct computation: since \(P_\ast J_\ast=J_\ast\),
\[
C(z+J_\ast a)
=
\{h:P_\ast z+J_\ast a-J_\ast h\in B_Q\}
=
\{h:P_\ast z-J_\ast(h-a)\in B_Q\}
=
C(z)+a .
\]
For the representation, \(P_\ast z=J_\ast\widehat h(z)\) by \eqref{eq:sec3-Pstar}, so \(C(z)=\{h:J_\ast(\widehat h(z)-h)\in B_Q\} =\widehat h(z)+\{d:-J_\ast d\in B_Q\}\), which is \eqref{eq:app-equivariant-form} with the \(W\)-free set \eqref{eq:app-cyl-to-eq}.
Members of \(\mathcal T_{\mathrm{cyl}}\) also satisfy the sandwich, volume and coverage conditions of Definition~\ref{def:equivariant-joint}: the sandwich is part of Definition~\ref{def:MH-cylindrical-class}, the scaled volume converges to a constant by Lemmas~\ref{lem:app-sandwich-volume} and~\ref{lem:app-volume-transfer}, and the limiting coverage is \(\Prob(P_\ast B\in B_Q)\ge1-\alpha\). Hence \(\mathcal T_{\mathrm{cyl}}\subseteq\mathcal T_{\mathrm{eq}}^0\), and the second inclusion in \eqref{eq:app-class-chain} is immediate.

If \(k=m\) then \(W\equiv0\) by Lemma~\ref{lem:app-maximal-invariant} and every \(D\) is trivially \(W\)-free.
If \(k>m\) then \(W\) is nondegenerate, and a limiting procedure whose set depends on \(W\) can be written down directly.
The law \(\Lambda\) of \(\varrho(W)\) is nondegenerate and atomless, so choose a Borel set \(A\) with \(0<\Lambda(A)<1\), fix \(\delta>0\), and put \(\varkappa(\varrho)=c_{m,\alpha}+\delta\ind_A(\varrho)\). This function is not \(\Lambda\)-almost everywhere constant. Its ellipsoid contains \(D_{c_{m,\alpha}}\) for every \(\varrho\), so its marginal coverage is at least \(1-\alpha\).
The procedure \(C(z)=\widehat h(z)+\{u:u^\top K_\ast u\le\varkappa(\varrho(W(z)))\}\) is then equivariant and has coverage at least \(1-\alpha\), and its set is not almost surely equal to a fixed set.
Whether the enlargement is \emph{useful}, as opposed to merely proper, is the separate question answered by Theorem~\ref{thm:MH-dominated}.
\end{proof}

\begin{lemma}[The linear class is contained in the equivariant target class]
\label{lem:app-class-inclusion-target}
Let \(Q\in\mathcal T_{\mathrm{lin}}\) with coordinate \(A\) satisfying \eqref{eq:sec3-A-constraints} and limiting set \(D_Q\), and write \(A=\Aeff+D_A\).
Then \(D_A^\top J_\ast=0\), the limiting target procedure is
\begin{equation}
\label{eq:app-lin-to-eq}
C_\beta(z)=A^\top z-D_Q=\Aeff^\top z+\bigl\{D_A^\top W(z)-D_Q\bigr\},
\end{equation}
and \(C_\beta\) is equivariant in the sense of \eqref{eq:sec3-target-equivariance}.
Hence \(\mathcal T_{\mathrm{lin}}\subseteq\mathcal T_{\mathrm{eq}}^{\beta}\).
The set \(D_A^\top W(z)-D_Q\) depends on the invariant unless \(D_A^\top W=0\) almost surely, so members of \(\mathcal T_{\mathrm{lin}}\) need not be free of the invariant.
\end{lemma}

\begin{proof}
Both \(A\) and \(\Aeff\) satisfy \eqref{eq:sec3-A-constraints}, so \(D_A^\top J_\beta=0\) and \(D_A^\top J_\eta=0\).
Since \(z=J_\ast\widehat h(z)+W(z)\) by Lemma~\ref{lem:app-maximal-invariant}, \(D_A^\top z=D_A^\top W(z)\), which gives \eqref{eq:app-lin-to-eq}.
By \eqref{eq:sec3-A-constraints}, \(A^\top J_\ast a=a_\beta\), so \(C_\beta(z+J_\ast a)=C_\beta(z)+a_\beta\).
The sandwich, volume and coverage conditions of Definition~\ref{def:equivariant-target} follow from Definition~\ref{def:PW-linear-class} and Lemma~\ref{lem:app-sandwich-volume}, the limiting volume being the constant \(\Leb_p(D_Q)\).
For an example in which the offset depends on \(W\), take \(k=3\), \(m=2\), \(p=1\), \(\Sigma_\ast=I_3\), \(J_\ast=(e_1,e_2)\) and \(A=e_1+e_3\).
The constraints hold, \(\Aeff=e_1\), and \(D_A^\top W(z)=z_3\).
\end{proof}

The four classes are related as follows.
The cylindrical class is free of the invariant and is contained in \(\mathcal T_{\mathrm{eq}}\) (Lemma~\ref{lem:app-class-inclusion}).
The linear target class is contained in \(\mathcal T_{\mathrm{eq}}^\beta\), but its members may depend on the invariant through the linear shift \(D_A^\top W\) (Lemma~\ref{lem:app-class-inclusion-target}).
Over \(\mathcal T_{\mathrm{cyl}}\) and \(\mathcal T_{\mathrm{lin}}\), the projected Mahalanobis and Penalized Wald regions have the smallest scaled volume for every elliptical generator and every \(k\ge m\) (Theorems~\ref{thm:MH-optimal-cyl} and~\ref{thm:PW-optimal-lin}).
Over the equivariant classes they have the smallest expected volume in the limit experiment when \(k=m\) or the limit is Gaussian (Theorems~\ref{thm:MH-optimal} and~\ref{thm:PW-optimal}), and Theorems~\ref{thm:MH-dominated} and~\ref{thm:PW-dominated} describe the remaining cases.
Remark~\ref{rem:app-stein} shows that some restriction of this kind is needed.

A reader willing to assume a Gaussian limit can rely on Theorems~\ref{thm:MH-optimal} and~\ref{thm:PW-optimal}. As in Remark~\ref{rem:elliptical-scope}, this includes fixed-budget mechanisms whose perturbation is \(o_P(n^{-1/2})\) when the sampling statistic has a Gaussian limit. Under the general elliptical assumptions, Theorems~\ref{thm:MH-optimal-cyl} and~\ref{thm:PW-optimal-lin} apply.

\subsection{Joint minimum volume over the cylindrical class}
\label{app:MH-optimality-cyl}

\begin{proof}[Proof of Theorem~\ref{thm:MH-optimal-cyl}]
Let \(Q\in\mathcal T_{\mathrm{cyl}}\) with limiting tangent-space acceptance set \(B_Q\subseteq V_\ast\).
Since \(B=P_\ast B+(I_k-P_\ast)B\) with \((I_k-P_\ast)B\in\Vperp\), membership of \(B\) in the cylinder \(B_Q\oplus\Vperp\) is equivalent to \(P_\ast B\in B_Q\), so the level requirement of Definition~\ref{def:MH-cylindrical-class} reads \(\Prob(P_\ast B\in B_Q)\ge1-\alpha\).

Identify \(V_\ast\) with \(\R^m\) after whitening by \(\Sigma_\ast^{-1/2}\), that is, fix an orthonormal basis of \(\Sigma_\ast^{-1/2}V_\ast\) and represent \(v\in V_\ast\) by the coordinate vector of \(\Sigma_\ast^{-1/2}v\).
By Lemmas~\ref{lem:app-MH-identity} and~\ref{lem:app-MH-radial}, the image of \(P_\ast B\) under this map is the standardized \(m\)-dimensional elliptical marginal with generator \(g_{k\to m}\), whose density by Lemma~\ref{lem:app-marginal-monotonicity} is continuous and strictly decreasing in the squared norm.
Lemma~\ref{lem:app-HDR}, applied with \(d=m\), \(\Omega=I_m\), \(\varphi=g_{k\to m}\) and \(c=c_{m,\alpha}\), therefore gives
\begin{equation}
\label{eq:app-MH-tangent-min}
\Leb_{V_\ast}^{(\Sigma_\ast^{-1})}(B_Q)
\ge
\omega_mc_{m,\alpha}^{m/2},
\end{equation}
with equality only if \(B_Q\) agrees with the ellipsoid \(B_{\mathrm{MH}}=\{v\in V_\ast:v^\top\Sigma_\ast^{-1}v\le c_{m,\alpha}\}\) up to a \(\Leb_{V_\ast}\)-null set.

By Definition~\ref{def:MH-cylindrical-class}, the scaled region is sandwiched by \(H_{B_Q}(B_n)\).
Since \(P_\ast B_n=J_\ast\widehat h_n\), \(H_{B_Q}(B_n)=\widehat h_n+H_0\) with \(H_0=\{d:-J_\ast d\in B_Q\}\), the image of \(B_Q\) under a linear bijection from \(V_\ast\) onto \(\R^m\); so \(H_0\) is bounded with a Lebesgue-null boundary.
Lemma~\ref{lem:app-sandwich-volume} gives \(n^{m/2}\Leb_m(\Gamma^Q_{n,\alpha})\pto\Leb_m(H_0)\), and Lemma~\ref{lem:app-volume-transfer} evaluates \(\Leb_m(H_0)=\det(K_\ast)^{-1/2}\Leb_{V_\ast}^{(\Sigma_\ast^{-1})}(B_Q)\).
Combining with \eqref{eq:app-MH-tangent-min} gives \eqref{eq:sec3-MH-optimal-volume-cyl} and the characterization of the equality case.

Attainment.
The projected Mahalanobis procedure belongs to \(\mathcal T_{\mathrm{cyl}}\) with \(B_Q=B_{\mathrm{MH}}\).
The level requirement holds with equality by Lemma~\ref{lem:app-MH-radial}.
By Lemma~\ref{lem:app-population-MH}, \(H_{B_{\mathrm{MH}}}(B_n)=\mathcal E^{\mathrm{MH}}_{n,\alpha}\), and Lemma~\ref{thm:MH-hausdorff} together with the second part of Lemma~\ref{lem:app-sandwich-volume} shows that the scaled region is sandwiched by this ellipsoid.
Its scaled volume converges to the bound by Lemma~\ref{thm:MH-hausdorff}.

No property of \(g\) beyond Assumption~\ref{ass:local-elliptical} was used, and \(k\) entered only through the marginal generator \(g_{k\to m}\), so the conclusion holds for every elliptical limit and every \(k\ge m\).
What the argument does use, and what Lemma~\ref{lem:app-class-inclusion} identifies as the price, is that a member of \(\mathcal T_{\mathrm{cyl}}\) has an acceptance region measurable in \(P_\ast z\) alone.
\end{proof}

\subsection{Target minimum volume over the linear class}
\label{app:PW-optimality-lin}

\begin{lemma}[First-order volume of a linear target region]
\label{lem:app-linear-target-volume}
Let \(A\in\R^{k\times p}\) have rank \(p\) and let \(D\subseteq\R^p\) be bounded and Borel with \(\Leb_p(\partial D)=0\).
For \(v\in\R^k\) put \(G(D,v)=\{b\in\R^p:A^\top v-b\in D\}\).
Then \(\Leb_p\{G(D,v)\}=\Leb_p(D)\).
If moreover \(D\) is a highest-density region of \(A^\top B\) at level \(1-\alpha\), then
\begin{equation}
\label{eq:app-linear-target-HDR-volume}
\Leb_p(D)
=
\omega_pc_{p,\alpha}^{p/2}
\bigl\{\det(A^\top\Sigma_\ast A)\bigr\}^{1/2}.
\end{equation}
\end{lemma}

\begin{proof}
The map \(u\mapsto A^\top v-u\) is an affine bijection of \(\R^p\) with linear part \(-I_p\) and hence Jacobian determinant of modulus one; \(G(D,v)\) is the image of \(D\) under it, so the two volumes agree.
For \eqref{eq:app-linear-target-HDR-volume}, Lemma~\ref{lem:app-elliptical-image} shows \(A^\top B\) is elliptical with scatter \(A^\top\Sigma_\ast A\succ0\) and generator \(g_{k\to p}\), which is continuous and strictly decreasing by Lemma~\ref{lem:app-marginal-monotonicity}; the squared radial quantile of the standardized version is \(c_{p,\alpha}\), so Lemma~\ref{lem:app-HDR} with \(d=p\), \(\Omega=A^\top\Sigma_\ast A\) and \(c=c_{p,\alpha}\) gives the stated volume.
\end{proof}

\begin{proof}[Proof of Theorem~\ref{thm:PW-optimal-lin}]
Let \(Q\in\mathcal T_{\mathrm{lin}}\) with associated \(A\) and \(D_Q\).
The argument has two steps, and neither suffices alone: the first optimizes the shape at a fixed coordinate, the second optimizes the coordinate.

\emph{Step 1: optimal shape at fixed \(A\).}
By Definition~\ref{def:PW-linear-class}, the scaled target set is sandwiched by \(A^\top B_n-D_Q\), a translate of \(-D_Q\), so Lemma~\ref{lem:app-sandwich-volume} gives \(n^{p/2}\Leb_p(\CI^Q_{\beta,n})\pto\Leb_p(D_Q)\), and the level requirement of Definition~\ref{def:PW-linear-class} is \(\Prob(A^\top B\in D_Q)\ge1-\alpha\).
Lemma~\ref{lem:app-HDR} applied to the law of \(A^\top B\) therefore gives
\begin{equation}
\label{eq:app-PW-step1}
\Leb_p(D_Q)
\ge
\omega_pc_{p,\alpha}^{p/2}
\bigl\{\det(A^\top\Sigma_\ast A)\bigr\}^{1/2},
\end{equation}
with equality only if \(D_Q\) coincides, up to a \(\Leb_p\)-null set, with the ellipsoid \(\{u:u^\top(A^\top\Sigma_\ast A)^{-1}u\le c_{p,\alpha}\}\).

\emph{Step 2: optimal coordinate.}
Membership of \(\mathcal T_{\mathrm{lin}}\) requires \eqref{eq:sec3-A-constraints}, so Lemma~\ref{thm:target-GM} gives \(A^\top\Sigma_\ast A\succeq\Ieff^{-1}\succ0\), and Lemma~\ref{lem:app-det} converts the Loewner inequality into \(\det(A^\top\Sigma_\ast A)\ge\det(\Ieff^{-1})=\det(\Ieff)^{-1}\), with equality if and only if \(A^\top\Sigma_\ast A=\Ieff^{-1}\), which by the equality case of Lemma~\ref{thm:target-GM} holds if and only if \(A=\Aeff\).
Substituting into \eqref{eq:app-PW-step1} yields the bound \eqref{eq:sec3-PW-optimal-volume-lin} and identifies the equality case as \(A=\Aeff\) together with \(D_Q=\{u:u^\top\Ieff u\le c_{p,\alpha}\}\) up to a null set, since \((\Aeff^\top\Sigma_\ast\Aeff)^{-1}=\Ieff\) by Lemma~\ref{lem:app-GM}.

\emph{Attainment.}
The Penalized Wald procedure lies in \(\mathcal T_{\mathrm{lin}}\) with \(A=\Aeff\) and \(D_Q=\{u:u^\top\Ieff u\le c_{p,\alpha}\}\): indeed \(\Aeff^\top B_n=\Ieff^{-1}C_\ast^\top B_n=X_n\) by Lemma~\ref{lem:app-FWL}, so the set in \eqref{eq:sec3-PW-class-limit} is \(\mathcal E_{\beta,n}\); Lemma~\ref{thm:PW-target-Hausdorff} and the second part of Lemma~\ref{lem:app-sandwich-volume} show that the scaled target set is sandwiched by it, and its volume attains the bound by Lemma~\ref{thm:PW-target-Hausdorff}.

As in Theorem~\ref{thm:MH-optimal-cyl}, no property of \(g\) beyond Assumption~\ref{ass:local-elliptical} and no relation between \(k\) and \(m\) beyond \(k\ge m\) was used.
The restriction is instead that the target coordinate be linear, which by Lemma~\ref{lem:app-class-inclusion-target} is a special case of equivariance; Theorem~\ref{thm:PW-optimal} removes the linearity at the cost of the hypotheses discussed in Supplement~\ref{app:class-hierarchy}.
\end{proof}

\subsection{Penalized Wald: the expanding nuisance scale}
\label{app:proof-PW}

The essential feature is that the accepted region may extend over the larger nuisance scale \(\lambda_n^{-1/2}\) while the target coordinate stays on the ordinary \(O_P(1)\) local scale.
The four parts of Assumption~\ref{ass:PW-rates} play correspondingly distinct roles: \(\lambda_n\to0\) makes the penalty negligible in the first-order target geometry; \(\lambda_nM_n^2\to\infty\) makes \(\Theta_n^{\mathrm{PW}}\) wider than the nuisance cross-section; \(\sqrt n\lambda_n\to\infty\) controls the second-order binding remainder on that scale; and \eqref{eq:sec3-C-rate} keeps the direction-estimation error negligible after multiplication by a fluctuation of order \(\lambda_n^{-1/2}\).

The next remark records the calculations behind these roles.

\begin{remark}[How the rates fit together]
\label{rem:PW-rates}
The three conditions in \eqref{eq:sec3-lambda-rates} have distinct roles.
\(\lambda_n\to0\) makes the penalty asymptotically negligible in the first-order target problem.
Since the penalty confines the nuisance coordinate to \(\norm e=O_P(\lambda_n^{-1/2})\), the condition \(\lambda_nM_n^2\to\infty\) makes the neighborhood on which the expansion is controlled asymptotically wider than that cross-section.
Finally \(\sqrt n\,\lambda_n\to\infty\) controls the second-order remainder of the binding function on the enlarged scale, since for \(\norm h=O(\lambda_n^{-1/2})\) twice differentiability gives a remainder of order \((\sqrt n\lambda_n)^{-1}\); the same condition makes the Lipschitz part of the direction error, of order \((n\lambda_n)^{-1/2}\), negligible relative to \(\lambda_n^{1/2}\).
Both uses disappear when \(\mu\) is affine and \(\Sigma(\cdot)\) is constant near \(\theta^\ast\); then \(\sqrt n\lambda_n\to\infty\) can be dropped, while the other two conditions remain and imply \(n\lambda_n\to\infty\) (Corollary~\ref{cor:app-affine-binding}).
Theorem~\ref{thm:PW-localization} bounds the parameter-scale diameter of the accepted region by \(O_P\{(n\lambda_n)^{-1/2}\}\), so \(n\lambda_n\to\infty\) is sufficient for the region to shrink; the bound does not show that it is necessary.

Note also that the direction error in \eqref{eq:sec3-C-rate} is multiplied by nuisance deviations of order \(\lambda_n^{-1/2}\), so \(o_P(\lambda_n^{1/2})\) is a sufficient norm rate for the stated normalization, whereas \(o_P(1)\) alone does not generally control this product. Because the Wald quadratic is invariant under nonsingular changes of column basis, this norm rate is not necessary for convergence of the quadratic itself.
If the direction is evaluated on a grid, a mesh of exact order \(\lambda_n^{1/2}\) does not in general guarantee the sufficient little-oh rate; see Remark~\ref{rem:app-tuning}.
\end{remark}

\begin{lemma}[Second-order binding remainder]
\label{lem:app-second-order}
Under Assumption~\ref{ass:PW-rates}, for every fixed \(C_0<\infty\), uniformly over \(\norm h\le C_0\lambda_n^{-1/2}\),
\begin{equation}
\label{eq:app-second-order}
\sqrt n\{\mu(\theta_n(h))-\mu_\ast\}-J_\ast h
=
O\!\left(\frac{\norm h^2}{\sqrt n}\right)
=
O\!\left(\frac{1}{\sqrt n\,\lambda_n}\right)
=
o(1).
\end{equation}
\end{lemma}

\begin{proof}
Taylor's theorem with integral remainder gives \(\mu(\theta^\ast+h/\sqrt n)=\mu_\ast+n^{-1/2}J_\ast h+n^{-1}\int_0^1(1-t)\,D^2_\theta\mu(\theta^\ast+th/\sqrt n)[h,h]\,dt\); a single intermediate point would not serve every coordinate of the vector-valued \(\mu\).
On the stated scale \(\norm h/\sqrt n\le C_0(n\lambda_n)^{-1/2}\to0\), because \(\sqrt n\lambda_n\to\infty\) implies \(n\lambda_n\to\infty\); hence the segment eventually lies in the fixed neighborhood \(\mathcal N\) on which \(\norm{D^2_\theta\mu}_{\mathrm{op}}\) is bounded.
Multiplying the remainder by \(\sqrt n\) and inserting \(\norm h^2=O(\lambda_n^{-1})\) gives \eqref{eq:app-second-order}, and the final bound is \(o(1)\) by \(\sqrt n\lambda_n\to\infty\).
Note that \(C_0\lambda_n^{-1/2}\le M_n\) for large \(n\) by \(\lambda_nM_n^2\to\infty\), so the supremum is over a subset of \(\Theta_n^{\mathrm{PW}}\).
\end{proof}

\begin{lemma}[Uniform approximation of the efficient direction]
\label{lem:app-C-rate}
Under Assumption~\ref{ass:PW-rates}, for every fixed \(C_0<\infty\),
\begin{equation}
\label{eq:app-C-rate}
\sup_{\norm h\le C_0\lambda_n^{-1/2}}
\norm{\widehat C_n(\theta_n(h))-C_\ast}_{\mathrm{op}}
=
o_P(\lambda_n^{1/2}).
\end{equation}
\end{lemma}

\begin{proof}
Bound \(\norm{\widehat C_n(\theta_n(h))-C_\ast} \le\norm{\widehat C_n(\theta_n(h))-C(\theta_n(h))} +\norm{C(\theta_n(h))-C_\ast}\).
The first term is \(o_P(\lambda_n^{1/2})\) uniformly by \eqref{eq:sec3-C-rate}.
For the second, local Lipschitz continuity of \(C(\cdot)\) gives \(\norm{C(\theta_n(h))-C_\ast}\le L_C\norm h/\sqrt n =O\{(n\lambda_n)^{-1/2}\}\) on the stated scale, and \((n\lambda_n)^{-1/2}/\lambda_n^{1/2}=(\sqrt n\lambda_n)^{-1}\to0\) by Assumption~\ref{ass:PW-rates}, so the second term is \(o(\lambda_n^{1/2})\).
\end{proof}

\begin{lemma}[Uniform Wald expansion]
\label{lem:app-Wald-expansion}
Under Assumptions~\ref{ass:PW-rates} and \ref{ass:PW-technical}, write \(h=(b,e)\) and put
\[
\Psi_n(b)=(X_n-b)^\top\Ieff(X_n-b).
\]
For every fixed \(C_0<\infty\) the following statements hold.

\emph{(i) Relative control on the whole penalized scale.}
There exist nonnegative \(\varepsilon_n,\zeta_n=o_P(1)\), independent of \(h\), such that, with probability tending to one,
\begin{equation}
\label{eq:app-Wald-expansion-rel}
\begin{gathered}
\sup_{\norm h\le C_0\lambda_n^{-1/2}}
\frac{\bigl|Q_{n,\theta_n(h)}^{\mathrm W}(S_n)-\Psi_n(b)\bigr|}
     {1+\Psi_n(b)}
\le \varepsilon_n,\\
\bigl|Q^{\mathrm W}_{n,\theta_n(h)}(S_n)-\Psi_n(b)\bigr|
\le \varepsilon_n\Psi_n(b)+\zeta_n
\qquad(\norm h\le C_0\lambda_n^{-1/2});
\end{gathered}
\end{equation}
one may take \(\zeta_n=\varepsilon_n\).

\emph{(ii) Absolute control on bounded target coordinates.}
For every fixed \(C_1<\infty\),
\begin{equation}
\label{eq:app-Wald-expansion}
\sup_{\substack{\norm h\le C_0\lambda_n^{-1/2}\\ \norm b\le C_1}}
\bigl|Q_{n,\theta_n(h)}^{\mathrm W}(S_n)-\Psi_n(b)\bigr|\pto0 .
\end{equation}
\end{lemma}

The assumptions imply a relative approximation on the entire expanding ball, but do not in general imply an absolute one there. On that ball \(\Psi_n(b)\) can be of order \(\lambda_n^{-1}\), and an \(o_P(1)\) matrix error multiplied by \(\Psi_n(b)\) need not be \(o_P(1)\). The absolute approximation is therefore used only after Lemma~\ref{lem:app-PW-target-tightness} has established tightness of the accepted target coordinates. Exact or more accurate special cases can of course admit an absolute approximation on a larger set.

\begin{proof}
Write \(\mathcal H_n=\{h:\norm h\le C_0\lambda_n^{-1/2}\}\).
Since \(\lambda_nM_n^2\to\infty\), this ball is contained in \(\{\norm h\le M_n\}\) for all sufficiently large \(n\). Since \(n\lambda_n\to\infty\) and \(\theta^\ast\) is interior to \(\Theta\), every \(\theta_n(h)\), \(h\in\mathcal H_n\), is an admissible parameter for all sufficiently large \(n\).
Lemma~\ref{lem:app-second-order} and the uniform cloud-mean assumption give
\begin{equation}
\label{eq:app-PW-arg}
\Delta_n(h):=\sqrt n\{S_n-\widehat\mu_{n,\theta_n(h)}\}
=B_n-J_\ast h+r_n(h),
\qquad
\sup_{h\in\mathcal H_n}\norm{r_n(h)}=o_P(1).
\end{equation}
Consequently \(\sup_{h\in\mathcal H_n}\norm{\Delta_n(h)}=O_P(\lambda_n^{-1/2})\), because \(B_n=O_P(1)\).
Lemma~\ref{lem:app-C-rate} therefore implies
\[
\sup_{h\in\mathcal H_n}
\norm{\{\widehat C_n(\theta_n(h))-C_\ast\}^\top\Delta_n(h)}
\le
\sup_{h\in\mathcal H_n}\norm{\widehat C_n(\theta_n(h))-C_\ast}_{\mathrm{op}}
\sup_{h\in\mathcal H_n}\norm{\Delta_n(h)}
=o_P(1).
\]
This product bound explains why the normalized direction rate \(o_P(\lambda_n^{1/2})\) is sufficient. It does not establish necessity, because the Wald statistic is invariant under nonsingular changes of basis in the columns of the direction matrix.
Using \(C_\ast^\top J_\eta=0\) and \(C_\ast^\top J_\beta=\Ieff\), we obtain
\begin{equation}
\label{eq:app-PW-wald-arg}
\Lambda_n(h):=\widehat C_n(\theta_n(h))^\top\Delta_n(h)
=\Ieff(X_n-b)+a_n(h),
\qquad
d_n:=\sup_{h\in\mathcal H_n}\norm{a_n(h)}=o_P(1).
\end{equation}

Let
\[
V_n(h)=\widehat C_n(\theta_n(h))^\top
\{n\widehat\Sigma_{n,\theta_n(h)}\}
\widehat C_n(\theta_n(h)).
\]
Uniform cloud-covariance convergence, continuity of \(\Sigma\), and Lemma~\ref{lem:app-C-rate} give
\[
\sup_{h\in\mathcal H_n}\norm{V_n(h)-\Ieff}_{\mathrm{op}}=o_P(1).
\]
In particular, with probability tending to one, all these matrices have smallest eigenvalue at least \(\lambda_{\min}(\Ieff)/2\). On this event the inverse identity
\[
V_n(h)^{-1}-\Ieff^{-1}
=V_n(h)^{-1}\{\Ieff-V_n(h)\}\Ieff^{-1}
\]
shows that
\[
e_n:=\sup_{h\in\mathcal H_n}\norm{V_n(h)^{-1}-\Ieff^{-1}}_{\mathrm{op}}=o_P(1),
\qquad
A_n:=\sup_{h\in\mathcal H_n}\norm{V_n(h)^{-1}}_{\mathrm{op}}=O_P(1).
\]
Values of these bounds on the complementary event may be set to zero, since all asserted inequalities are used on the uniform nonsingularity event.

Put \(v_n(b)=\Ieff(X_n-b)\). Then
\[
v_n(b)^\top\Ieff^{-1}v_n(b)=\Psi_n(b),
\qquad
\norm{v_n(b)}\le\norm{\Ieff}^{1/2}_{\mathrm{op}}\Psi_n(b)^{1/2}.
\]
Expanding the two quadratic forms gives the deterministic bound, simultaneously for every \(h\in\mathcal H_n\),
\begin{equation}
\label{eq:app-Wald-three-terms}
\begin{split}
\bigl|Q^{\mathrm W}_{n,\theta_n(h)}(S_n)-\Psi_n(b)\bigr|
&\le A_nd_n^2
+2A_nd_n\norm{\Ieff}^{1/2}_{\mathrm{op}}\Psi_n(b)^{1/2}
+e_n\norm{\Ieff}_{\mathrm{op}}\Psi_n(b)\\
&\le u_n^\circ+v_n^\circ\Psi_n(b),
\end{split}
\end{equation}
where
\[
u_n^\circ=A_nd_n^2+A_nd_n\norm{\Ieff}^{1/2}_{\mathrm{op}},
\qquad
v_n^\circ=A_nd_n\norm{\Ieff}^{1/2}_{\mathrm{op}}+e_n\norm{\Ieff}_{\mathrm{op}}.
\]
The second inequality uses \(2\sqrt{x}\le1+x\) for \(x\ge0\). Both \(u_n^\circ\) and \(v_n^\circ\) are nonnegative and \(o_P(1)\), so taking \(\varepsilon_n=\zeta_n=\max(u_n^\circ,v_n^\circ)\) proves part~(i).
Finally, for fixed \(C_1\),
\[
\sup_{\norm b\le C_1}\Psi_n(b)
\le\norm{\Ieff}_{\mathrm{op}}(\norm{X_n}+C_1)^2=O_P(1),
\]
because \(X_n\) is a fixed linear image of the tight vector \(B_n\). Substitution in part~(i) proves part~(ii).
\end{proof}

\begin{lemma}[Uniform Mahalanobis expansion on the penalized scale]
\label{lem:app-PW-MH-expansion}
Under Assumptions~\ref{ass:local-elliptical}, \ref{ass:local-linearization}, \ref{ass:cloud-approximation}, \ref{ass:MH-jacobian} and \ref{ass:PW-rates}, for every fixed \(C_0<\infty\),
\begin{equation}
\label{eq:app-PW-MH-expansion}
\sup_{\norm h\le C_0\lambda_n^{-1/2}}
\lambda_n\bigl|Q_{n,\theta_n(h)}^{\mathrm{MH}}(S_n)
-(h-\widehat h_n)^\top K_\ast(h-\widehat h_n)\bigr|\pto0 .
\end{equation}
\end{lemma}

\begin{proof}
Let \(\mathcal H_n=\{h:\norm h\le C_0\lambda_n^{-1/2}\}\), \(y_n(h)=B_n-J_\ast h\), and \(\Delta_n(h)=y_n(h)+r_n(h)\) as in \eqref{eq:app-PW-arg}. Then
\[
Y_n:=\sup_{h\in\mathcal H_n}\norm{y_n(h)}=O_P(\lambda_n^{-1/2}),
\qquad
D_n:=\sup_{h\in\mathcal H_n}\norm{r_n(h)}=o_P(1).
\]
The cloud approximation and continuity of \(\Sigma\) give uniform convergence of \(n\widehat\Sigma_{n,\theta_n(h)}\) to \(\Sigma_\ast\) on \(\mathcal H_n\). When \(k=m\),
\(\widehat{\mathcal M}^{\mathrm{MH}}_{n,\theta}=(n\widehat\Sigma_{n,\theta})^{-1}\) and \(M_\ast=\Sigma_\ast^{-1}\), so continuity of inversion gives uniform convergence of these matrices. When \(k>m\), combine the same covariance convergence with the uniform Jacobian approximation and the full column rank of \(J_\ast\) in the matrix formula \eqref{eq:app-MH-matrix}; its covariance and Jacobian Gram matrices have positive definite limits, so inversion is again uniformly continuous on a fixed neighborhood of those limits. In both cases,
\[
E_n:=\sup_{h\in\mathcal H_n}
\norm{\widehat{\mathcal M}^{\mathrm{MH}}_{n,\theta_n(h)}-M_\ast}_{\mathrm{op}}=o_P(1).
\]
The relevant assumptions apply uniformly because \(\mathcal H_n\) lies in \(\Theta_n^{\mathrm{PW}}\subseteq\Theta_n^L\) in parameter coordinates, and all population matrices converge uniformly to their values at \(\theta^\ast\).
On the uniform nonsingularity event, expanding the quadratic form gives
\[
\sup_{h\in\mathcal H_n}
\bigl|Q^{\mathrm{MH}}_{n,\theta_n(h)}(S_n)-y_n(h)^\top M_\ast y_n(h)\bigr|
\le E_nY_n^2+2(\norm{M_\ast}_{\mathrm{op}}+E_n)Y_nD_n
+(\norm{M_\ast}_{\mathrm{op}}+E_n)D_n^2.
\]
After multiplication by \(\lambda_n\), the first term is \(o_P(1)\), since \(\lambda_nY_n^2=O_P(1)\); the second is \(o_P(1)\), since \(\lambda_nY_n=O_P(\lambda_n^{1/2})\); and the third is \(o_P(1)\). Lemma~\ref{lem:app-population-MH} identifies \(y_n(h)^\top M_\ast y_n(h)=(h-\widehat h_n)^\top K_\ast(h-\widehat h_n)\), proving \eqref{eq:app-PW-MH-expansion}.
\end{proof}

\begin{lemma}[Uniform Penalized Wald expansion]
\label{lem:app-PW-expansion}
Under Assumptions~\ref{ass:PW-rates} and \ref{ass:PW-technical}, fix \(C_0,C_1<\infty\), write \(h=(b,e)\) and put \(\Pi_n(h)=\Psi_n(b)+\lambda_n(h-\widehat h_n)^\top K_\ast(h-\widehat h_n)\), with \(\Psi_n\) as in Lemma~\ref{lem:app-Wald-expansion}.
Then
\[
\sup_{\norm h\le C_0\lambda_n^{-1/2},\ \norm b\le C_1}\bigl|Q^{\mathrm{PW}}_{n,\theta_n(h)}(S_n)-\Pi_n(h)\bigr|\pto0,
\]
which is \eqref{eq:sec3-PW-expansion}, and there are \(\varepsilon_n,\zeta_n=o_P(1)\) not depending on \(h\) such that
\[
\abs{Q^{\mathrm{PW}}_{n,\theta_n(h)}(S_n)-\Pi_n(h)}
\le\varepsilon_n\Psi_n(b)+\zeta_n
\]
for all \(\norm h\le C_0\lambda_n^{-1/2}\).
The absolute statement need not hold on the whole ball: a covariance error of order \(\lambda_n^{1/2}\), which is \(o_P(1)\), multiplies \(\Psi_n(b)\), which can be of order \(\lambda_n^{-1}\) there.
\end{lemma}

\begin{proof}
Write \(Q^{\mathrm{PW}}=Q^{\mathrm W}+\lambda_nQ^{\mathrm{MH}}\).
Lemma~\ref{lem:app-PW-MH-expansion} controls \(\lambda_nQ^{\mathrm{MH}}\) absolutely on the whole ball.
Adding part~(ii) of Lemma~\ref{lem:app-Wald-expansion} gives the first statement, and adding part~(i) gives the second.
\end{proof}

\begin{lemma}[Uniform Penalized Wald cutoff]
\label{lem:app-PW-cutoff}
Under Assumptions~\ref{ass:local-elliptical}, \ref{ass:PW-rates} and \ref{ass:PW-technical},
\begin{equation}
\label{eq:app-PW-cutoff}
\sup_{\theta\in\Theta_n^{\mathrm{PW}}}
\bigl|\widehat c_{n,\theta}^{\mathrm{PW}}-c_{p,\alpha}\bigr|\pto0 .
\end{equation}
\end{lemma}

\begin{proof}
By Lemma~\ref{lem:app-elliptical-image} and \(C_\ast^\top\Sigma_\ast C_\ast=\Ieff\), the vector \(U=\Ieff^{-1/2}C_\ast^\top B\) has the standardized \(p\)-dimensional elliptical marginal law. Thus \(F_p\) is the distribution function of \(\norm U^2\), is continuous, and is strictly increasing at \(c_{p,\alpha}\).

Use a tilde for an augmented-cloud empirical distribution function:
\[
\widetilde F^{\mathrm W}_{n,\theta}(x)
=\frac1{R_n+1}\sum_{r=0}^{R_n}
\ind\{Q^{\mathrm W}_{n,\theta}(Z_{n,r}(\theta))\le x\},
\]
and define \(\widetilde F^{\mathrm{PW}}_{n,\theta}\) analogously. The assumption \eqref{eq:app-Wald-EDF} is about the simulated-only distribution function. Lemma~\ref{lem:app-one-point} implies
\[
D_n:=\sup_{\theta\in\Theta_n^{\mathrm{PW}}}\sup_x
\bigl|\widetilde F^{\mathrm W}_{n,\theta}(x)-F_p(x)\bigr|\pto0,
\]
since \(R_n\to\infty\).

On an event of probability tending to one, the covariance and the Wald Gram matrix are nonsingular for every \(\theta\in\Theta_n^{\mathrm{PW}}\), by \eqref{eq:app-PW-conditioning}--\eqref{eq:app-PW-Gram}. When \(k>m\), uniform Jacobian convergence to the full-rank \(J_\ast\) also makes the projected-Mahalanobis Jacobian Gram matrix uniformly nonsingular; when \(k=m\), that statistic uses only the covariance inverse. The unregularized cloud identities therefore hold simultaneously on that event. For every \(t>0\), Lemma~\ref{lem:app-penalty-vanish} bounds the fraction of augmented scores whose penalty exceeds \(t\) by \(m\lambda_n/t\). Since both score components are nonnegative, it follows that, for every real \(x\) and every candidate in the neighborhood,
\begin{equation}
\label{eq:app-PW-EDF-bracket}
\widetilde F^{\mathrm W}_{n,\theta}(x-t)-\frac{m\lambda_n}{t}
\le \widetilde F^{\mathrm{PW}}_{n,\theta}(x)
\le \widetilde F^{\mathrm W}_{n,\theta}(x).
\end{equation}
A continuous distribution function is uniformly continuous on \(\R\); hence
\(\omega_p(t):=\sup_x\{F_p(x)-F_p(x-t)\}\to0\) as \(t\downarrow0\).
Taking \(t=\lambda_n^{1/2}\) in the bracket gives
\[
\sup_{\theta\in\Theta_n^{\mathrm{PW}}}\sup_x
\bigl|\widetilde F^{\mathrm{PW}}_{n,\theta}(x)-F_p(x)\bigr|
\le D_n+\omega_p(\lambda_n^{1/2})+m\lambda_n^{1/2}\pto0
\]
on that event, and therefore also in probability without conditioning on it.
The inclusive-rank cutoff is the augmented empirical quantile at level
\[
u_n=1-\frac{\lfloor\alpha(R_n+1)\rfloor}{R_n+1}\longrightarrow1-\alpha.
\]
Lemma~\ref{lem:app-quantile}, or its bracketing proof at \(c_{p,\alpha}\pm\delta\), now yields the uniform cutoff convergence \eqref{eq:app-PW-cutoff}.
\end{proof}

\begin{lemma}[Penalized Wald localization]
\label{lem:app-PW-localization}
Under Assumptions~\ref{ass:PW-technical} and \ref{ass:PW-localization}, for every \(\varepsilon>0\) there is \(C_0<\infty\) with
\begin{equation}
\label{eq:app-PW-localization}
\liminf_{n\to\infty}
\Prob\bigl[
\sqrt n\{\Gamma_{n,\alpha}^{\mathrm{PW}}-\theta^\ast\}
\subseteq\{h:\norm h<C_0\lambda_n^{-1/2}\}\bigr]
\ge1-\varepsilon .
\end{equation}
\end{lemma}

\begin{proof}
By \eqref{eq:app-PW-global} every \(\theta\notin\Theta_n^{\mathrm{PW}}\) is rejected with probability tending to one.
Given \(\varepsilon>0\) take \(C_0\) from \eqref{eq:app-PW-annulus}, so that with probability at least \(1-\varepsilon+o(1)\) every candidate with \(C_0\lambda_n^{-1/2}\le\norm h\le M_n\) is rejected.
On the intersection every accepted candidate satisfies \(\norm h<C_0\lambda_n^{-1/2}\).
As in Lemma~\ref{lem:app-MH-tight}, the local expansion is not used to establish its own region of validity.
\end{proof}

\begin{proof}[Proof of Theorem~\ref{thm:PW-localization}]
Lemma~\ref{lem:app-PW-localization} gives, for every \(\varepsilon>0\), a fixed \(C_0\) such that all accepted parameters have \(\norm h<C_0\lambda_n^{-1/2}\) with limiting probability at least \(1-\varepsilon\). This is exactly \eqref{eq:sec3-PW-localization}. The first statement of Lemma~\ref{lem:app-PW-expansion} proves \eqref{eq:sec3-PW-expansion} for each fixed \(C_0,B\).

For nonemptiness, use the explicit candidate \(h_n^\circ=\widehat h_n\). The vector \(\widehat h_n\) is a fixed linear image of \(B_n\), and hence is \(O_P(1)\); its target block is \(X_n\) by Lemma~\ref{lem:app-FWL}. Interiority of \(\theta^\ast\) and \(M_n\to\infty\) imply
\(\Prob\{\theta_n(h_n^\circ)\in\Theta_n^{\mathrm{PW}}\cap\Theta\}\to1\).
To substitute this random candidate in the expansion, first restrict to \(\norm{\widehat h_n}\le C_1\) for fixed \(C_1\). For all sufficiently large \(n\), that event lies in the expansion domain with, for example, \(C_0=1\); the two leading quadratics both vanish there. Uniformity therefore gives \(Q^{\mathrm{PW}}_{n,\theta_n(h_n^\circ)}(S_n)=o_P(1)\) on each such event. Tightness of \(\widehat h_n\), followed by \(C_1\to\infty\), gives the same conclusion without truncation.
By Lemma~\ref{lem:app-PW-cutoff}, the critical value at this candidate converges in probability to \(c_{p,\alpha}>0\). Consequently the candidate is accepted with probability tending to one. This proves nonemptiness without assuming that a numerical minimizer exists or that the observed sample is accepted at the true parameter.
\end{proof}

\begin{corollary}[Scale separation]
\label{cor:app-scale-separation}
Under the assumptions of Theorem~\ref{thm:PW-localization},
\begin{equation}
\label{eq:app-scale-separation}
\sup_{\theta\in\Gamma_{n,\alpha}^{\mathrm{PW}}}\norm{\beta-\beta^\ast}
=O_P(n^{-1/2}),
\qquad
\sup_{\theta\in\Gamma_{n,\alpha}^{\mathrm{PW}}}\norm{\eta-\eta^\ast}
=O_P\{(n\lambda_n)^{-1/2}\}.
\end{equation}
For \(q>0\), the displayed nuisance upper bound is larger than the target upper bound by the diverging factor \(\lambda_n^{-1/2}\); the statement does not assert a matching lower bound for every model.
Under the assumptions of Lemma~\ref{thm:MH-hausdorff}, both rates for the projected Mahalanobis region are \(O_P(n^{-1/2})\).
\end{corollary}

\begin{proof}
Lemma~\ref{lem:app-PW-target-tightness} below gives
\(\sup_{\theta\in\Gamma_{n,\alpha}^{\mathrm{PW}}}\norm{\sqrt n(\beta-\beta^\ast)}=O_P(1)\), proving the first bound. The second follows directly from Theorem~\ref{thm:PW-localization}, because \(\norm{\eta-\eta^\ast}\le\norm{\theta-\theta^\ast}\); it does not require a second use of the expansion on an unbounded random set. For the Mahalanobis procedure, the ellipsoid sandwich of Lemma~\ref{thm:MH-hausdorff}, its fixed radius, and \(\widehat h_n=O_P(1)\) bound every accepted local coordinate by \(O_P(1)\). Dividing by \(\sqrt n\) gives both Mahalanobis bounds.
\end{proof}

\begin{corollary}[Affine binding function and constant covariance]
\label{cor:app-affine-binding}
Retain Assumptions~\ref{ass:local-elliptical}, \ref{ass:local-linearization}, \ref{ass:cloud-approximation}, \ref{ass:MH-jacobian}, \ref{ass:PW-technical} and \ref{ass:PW-localization}. Suppose that \(M_n\le L_n\), that \eqref{eq:sec3-C-rate} holds, and that
\[
\lambda_n\to0,\qquad \lambda_nM_n^2\to\infty.
\]
If, on a fixed neighborhood of \(\theta^\ast\),
\(\mu(\theta)=\mu_\ast+J_\ast(\theta-\theta^\ast)\) and \(\Sigma(\theta)=\Sigma_\ast\), then the conclusions of Theorem~\ref{thm:PW-localization} and Lemma~\ref{thm:PW-target-Hausdorff} hold without the condition \(\sqrt n\lambda_n\to\infty\).
\end{corollary}

\begin{proof}
Because \(M_n\le L_n\) and \(L_n/\sqrt n\to0\), we have \(M_n^2/n\to0\). Thus
\[
n\lambda_n=\frac{\lambda_nM_n^2}{M_n^2/n}\longrightarrow\infty.
\]
For every fixed \(C_0\), the parameter ball of radius \(C_0/\sqrt{n\lambda_n}\) consequently lies in the fixed affine neighborhood for all sufficiently large \(n\), and \(C_0\lambda_n^{-1/2}\le M_n\) eventually.
On this ball the Taylor remainder in Lemma~\ref{lem:app-second-order} is identically zero. Moreover \(J(\theta)=J_\ast\) and \(\Sigma(\theta)=\Sigma_\ast\) imply \(C(\theta)=C_\ast\), so the deterministic variation term in Lemma~\ref{lem:app-C-rate} is also zero. The uniform direction bound therefore follows from \eqref{eq:sec3-C-rate} alone.
These were the only two uses of \(\sqrt n\lambda_n\to\infty\) in the Wald and penalized-Mahalanobis expansions. The cutoff proof, the separately assumed global and annulus localization conditions, and the target-set argument use the remaining hypotheses, all of which have been retained explicitly. Their proofs therefore apply unchanged. The nuisance bound tends to zero because \(n\lambda_n\to\infty\); this establishes sufficiency for shrinking of the region and makes no necessity assertion.
\end{proof}

\subsection{Profiling and target-set convergence}
\label{app:PW-target}

\begin{lemma}[Locally profiled criterion]
\label{lem:app-PW-profile}
Under the assumptions of Theorem~\ref{thm:PW-localization}, fix \(0<C_0<\infty\) and a bounded \(\mathcal B\subset\R^p\).
With \(\mathcal E_n(b;C_0)=\{e:\norm{(b,e)}\le C_0\lambda_n^{-1/2}\}\),
\begin{equation}
\label{eq:app-PW-profile}
\begin{aligned}
\inf_{e\in\mathcal E_n(b;C_0)}Q_{n,\theta_n(b,e)}^{\mathrm{PW}}(S_n)
&=
(1+\lambda_n)(b-X_n)^\top\Ieff(b-X_n)+o_P(1)\\
&=
(b-X_n)^\top\Ieff(b-X_n)+o_P(1),
\end{aligned}
\end{equation}
with the \(o_P(1)\) terms uniform over \(b\in\mathcal B\).
\end{lemma}

\begin{proof}
Choose \(C_1<\infty\) such that \(\mathcal B\subseteq\{b:\norm b\le C_1\}\). The parameter ball of local radius \(C_0\lambda_n^{-1/2}\) lies in \(\Theta\) for all sufficiently large \(n\), because \(\theta^\ast\) is interior and \(n\lambda_n\to\infty\). By Lemma~\ref{lem:app-PW-expansion}, on this ball with \(b\in\mathcal B\),
\[
Q^{\mathrm{PW}}_{n,\theta_n(b,e)}(S_n)
=\Psi_n(b)+\lambda_n\{(b,e)-\widehat h_n\}^\top K_\ast\{(b,e)-\widehat h_n\}+r_n(b,e),
\qquad
\sup|r_n|=o_P(1).
\]
Lemma~\ref{lem:app-profile} identifies the infimum of the displayed quadratic over \(e\in\R^q\) as \(\Psi_n(b)\), attained at the nuisance value
\(\widetilde e_n(b)=\widehat h_{n,\eta}-K_{\eta\eta}^{-1}K_{\eta\beta}(b-X_n)\).
There is a deterministic constant \(K_0<\infty\), depending only on the fixed matrices, such that
\[
\sup_{b\in\mathcal B}\norm{(b,\widetilde e_n(b))}
\le K_0(1+C_1+\norm{\widehat h_n}+\norm{X_n})=O_P(1).
\]
Since \(\lambda_n^{-1/2}\to\infty\), this nuisance value belongs to \(\mathcal E_n(b;C_0)\) simultaneously for all \(b\in\mathcal B\), with probability tending to one. On that event the constrained infimum of the leading quadratic equals its unconstrained infimum. For any two real functions on the same nonempty set, a uniform difference of at most \(r\) implies that their infima differ by at most \(r\). Applying this elementary inequality gives
\[
\sup_{b\in\mathcal B}
\left|\inf_{e\in\mathcal E_n(b;C_0)}Q^{\mathrm{PW}}_{n,\theta_n(b,e)}(S_n)
-(1+\lambda_n)\Psi_n(b)\right|\pto0.
\]
No attainment of the infimum of the realized score is required. Finally, \(\sup_{b\in\mathcal B}\Psi_n(b)=O_P(1)\) and \(\lambda_n\to0\), giving the second equality in \eqref{eq:app-PW-profile}.
\end{proof}

\begin{lemma}[Tightness of the accepted target coordinates]
\label{lem:app-PW-target-tightness}
Under the assumptions of Theorem~\ref{thm:PW-localization}, with \(H_{\beta,n}=\sqrt n\{\CI_{\beta,n}^{\mathrm{PW}}-\beta^\ast\}\), \(\sup_{b\in H_{\beta,n}}\norm b=O_P(1)\).
\end{lemma}

\begin{proof}
Write \(H_n=\sqrt n\{\Gamma_{n,\alpha}^{\mathrm{PW}}-\theta^\ast\}\) and \(c=c_{p,\alpha}\); a supremum over an empty accepted set is assigned the value zero. Fix \(\varepsilon>0\). Lemma~\ref{lem:app-PW-localization} gives a fixed \(C_0\) for which
\[
\limsup_n\Prob\{H_n\not\subseteq\{h:\norm h\le C_0\lambda_n^{-1/2}\}\}\le\varepsilon.
\]
On this event's complement and on the uniform nonsingularity event, nonnegativity of the penalty and part~(i) of Lemma~\ref{lem:app-Wald-expansion} give, for every accepted \((b,e)\),
\begin{equation}
\label{eq:app-PW-tight-lower}
Q^{\mathrm{PW}}_{n,\theta_n(b,e)}(S_n)
\ge Q^{\mathrm W}_{n,\theta_n(b,e)}(S_n)
\ge(1-\varepsilon_n)\Psi_n(b)-\zeta_n,
\qquad \varepsilon_n,\zeta_n=o_P(1).
\end{equation}
For all sufficiently large \(n\), the local ball is contained in \(\Theta_n^{\mathrm{PW}}\). Lemma~\ref{lem:app-PW-cutoff} and acceptance therefore give, with an additional failure probability tending to zero, \(Q^{\mathrm{PW}}\le c+1\), \(\varepsilon_n\le1/2\), and \(\zeta_n\le1\), simultaneously for all these candidates. Consequently
\[
\Psi_n(b)\le2(c+2)
\quad\text{and}\quad
\norm b\le\norm{X_n}+\{2(c+2)/\lambda_{\min}(\Ieff)\}^{1/2}
\]
for every accepted target coordinate on an event whose limiting probability is at least \(1-\varepsilon\).
The vector \(X_n\) is tight, so choose a deterministic bound on \(\norm{X_n}\) with limiting failure probability at most \(\varepsilon\). The last display then bounds \(\sup_{b\in H_{\beta,n}}\norm b\) by a deterministic constant with limiting failure probability at most \(2\varepsilon\). As \(\varepsilon>0\) was arbitrary, this is the required \(O_P(1)\) bound. The absolute expansion on bounded target coordinates has not been used.
\end{proof}

\begin{proof}[Proof of Lemma~\ref{thm:PW-target-Hausdorff}]
Write \(c=c_{p,\alpha}>0\), \(\Psi_n(b)=(b-X_n)^\top\Ieff(b-X_n)\),
\[
H_n=\sqrt n\{\Gamma_{n,\alpha}^{\mathrm{PW}}-\theta^\ast\},
\qquad H_{\beta,n}=\pi_\beta(H_n),
\qquad E_n(c)=\{b:\Psi_n(b)\le c\}.
\]
We first justify applying the fixed-domain expansions to the random accepted set and to the explicit points \((b,\widetilde e_n(b))\) used for the inner inclusion.

\emph{Error on the accepted set.}
Let \(\Pi_n(b,e)=\Psi_n(b)+\lambda_n\{(b,e)-\widehat h_n\}^\top K_\ast\{(b,e)-\widehat h_n\}\), as in Lemma~\ref{lem:app-PW-expansion}. For any \(\varepsilon>0\), localization and Lemma~\ref{lem:app-PW-target-tightness} give fixed \(C_2,C_1<\infty\) such that
\[
H_n\subseteq\{(b,e):\norm{(b,e)}\le C_2\lambda_n^{-1/2},\ \norm b\le C_1\}
\]
has limiting probability at least \(1-\varepsilon\). On this event the supremum of \(\abs{Q^{\mathrm{PW}}-\Pi_n}\) over \(H_n\) is bounded by the uniform error on that deterministic domain, which tends to zero in probability. For each fixed \(t>0\), its exceedance probability therefore has limsup at most \(\varepsilon\); letting \(\varepsilon\downarrow0\) proves
\[
\sup_{(b,e)\in H_n}
\bigl|Q^{\mathrm{PW}}_{n,\theta_n(b,e)}(S_n)-\Pi_n(b,e)\bigr|\pto0.
\]
Here and below a supremum over an empty set is zero. If this supremum is infinite, we count the outcome as part of the failure event; the preceding probability bounds show that this event has probability tending to zero. The global exclusion assumption also gives \(H_n\subseteq\{\norm h\le M_n\}\) with probability tending to one. Since the penalty in \(\Pi_n\) is nonnegative, acceptance and uniform cutoff convergence imply
\[
\sup_{b\in H_{\beta,n}}\{\Psi_n(b)-c\}_+\pto0.
\]

\emph{Error at the points used for the inner inclusion.}
For \(b\in E_n(c)\), choose \(e=\widetilde e_n(b)\) from Lemma~\ref{lem:app-profile}. Positive definiteness gives
\[
\sup_{b\in E_n(c)}\norm b
\le\norm{X_n}+\sqrt{c/\lambda_{\min}(\Ieff)}=O_P(1).
\]
The point \((b,\widetilde e_n(b))\) is affine in \(b,X_n,\widehat h_n\), so also
\(\sup_{b\in E_n(c)}\norm{(b,\widetilde e_n(b))}=O_P(1)\).
Interiority of \(\theta^\ast\), \(M_n\to\infty\), and \(\lambda_n^{-1/2}\to\infty\) imply that every such point is an admissible parameter in \(\Theta_n^{\mathrm{PW}}\) and lies in \(\{\norm h\le\lambda_n^{-1/2}\}\), with probability tending to one. Truncating the target coordinates at a fixed \(C_1\), using the uniform absolute expansion, and then letting \(C_1\to\infty\), exactly as in the preceding paragraph, yields
\[
\sup_{b\in E_n(c)}
\left|Q^{\mathrm{PW}}_{n,\theta_n(b,\widetilde e_n(b))}(S_n)
-(1+\lambda_n)\Psi_n(b)\right|\pto0.
\]
Since \(\Psi_n\le c\) on this set and \(\lambda_n\to0\), the same display holds with \(\Psi_n(b)\) in place of \((1+\lambda_n)\Psi_n(b)\).

\emph{A single vanishing tolerance.}
The preceding convergences and Lemma~\ref{lem:app-PW-cutoff} permit a deterministic sequence \(t_n\downarrow0\) such that, with probability tending to one, all of the following hold simultaneously: every point \((b,\widetilde e_n(b))\) with \(b\in E_n(c)\) is admissible; \(H_n\) is in the cutoff neighborhood; the score error over accepted parameters is at most \(t_n\); the score error relative to \(\Psi_n\) at all these points is at most \(t_n\); and the uniform cutoff error is at most \(t_n\). To see the selection explicitly, for each integer \(j\) choose \(N_j\) so that the probability of failure of these events with tolerance \(1/j\) is at most \(1/j\) for all \(n\ge N_j\), make \(N_j\) strictly increasing, and put \(t_n=1/j\) for \(N_j\le n<N_{j+1}\).

Set \(\delta_n=3t_n\); this deterministic sequence is in particular \(o_P(1)\). On the stated event, if \(\Psi_n(b)\le c-\delta_n\), then \(b\in E_n(c)\) and the point \((b,\widetilde e_n(b))\) satisfies
\[
Q^{\mathrm{PW}}_{n,\theta_n(b,\widetilde e_n(b))}(S_n)
\le\Psi_n(b)+t_n\le c-2t_n
\le\widehat c^{\mathrm{PW}}_{n,\theta_n(b,\widetilde e_n(b))}.
\]
Thus this point is accepted, which gives the inner inclusion. Conversely, if \(b\in H_{\beta,n}\), choose a nuisance value \(e\) such that \((b,e)\in H_n\). On the same event,
\[
\Psi_n(b)\le\Pi_n(b,e)
\le Q^{\mathrm{PW}}_{n,\theta_n(b,e)}(S_n)+t_n
\le c+2t_n\le c+\delta_n,
\]
which is the outer inclusion. This proves \eqref{eq:sec3-PW-target-sandwich} with one sequence and probability tending to one; no attainment of a profiled infimum is used.
Eventually \(\delta_n<c\), so the inner ellipsoid is nonempty. The radial bounds in Lemma~\ref{lem:app-sandwich}, applied with \(A=\Ieff\), now give the claimed Hausdorff convergence (with the stated closure convention).
\end{proof}

\begin{proof}[Proof of \eqref{eq:sec3-PW-target-volume} in Lemma~\ref{thm:PW-target-Hausdorff}]
Put \(H_{\beta,n}=\sqrt n\{\CI_{\beta,n}^{\mathrm{PW}}-\beta^\ast\}\). On the sandwich event of Lemma~\ref{thm:PW-target-Hausdorff}, with \(\delta_n<c_{p,\alpha}\), monotonicity of Lebesgue measure and the ellipsoid volume formula give
\[
\omega_p(c_{p,\alpha}-\delta_n)^{p/2}\det(\Ieff)^{-1/2}
\le\Leb_p(H_{\beta,n})
\le\omega_p(c_{p,\alpha}+\delta_n)^{p/2}\det(\Ieff)^{-1/2}.
\]
The bounding quantities converge in probability to the same positive constant, and the event has probability tending to one. The linear rescaling defining \(H_{\beta,n}\) has Jacobian determinant \(n^{p/2}\), so \(\Leb_p(H_{\beta,n})=n^{p/2}\Leb_p(\CI_{\beta,n}^{\mathrm{PW}})\), proving the result. The volume conclusion uses both inclusions of the sandwich, not Hausdorff convergence by itself.
\end{proof}

\subsection{Target minimum volume, exactness and the benchmark}
\label{app:PW-optimality}

\begin{proof}[Proof of Corollary~\ref{cor:PW-exact}]
Let \(T_n=X_n^\top\Ieff X_n\). By continuous mapping,
\[
T_n\dto T:=X^\top\Ieff X,
\qquad X=\Ieff^{-1}C_\ast^\top B.
\]
Lemma~\ref{lem:app-elliptical-image} and \(C_\ast^\top\Sigma_\ast C_\ast=\Ieff\) show that \(\Ieff^{1/2}X\) is the standardized \(p\)-dimensional elliptical marginal. Therefore \(T\) has distribution function \(F_p\), which is continuous, and \(F_p(c_{p,\alpha})=1-\alpha\).
Evaluating the target sandwich at \(b=0\), on an event of probability tending to one, gives
\[
\{T_n\le c_{p,\alpha}-\delta_n\}
\subseteq\{\beta^\ast\in\CI_{\beta,n}^{\mathrm{PW}}\}
\subseteq\{T_n\le c_{p,\alpha}+\delta_n\}.
\]
No independence of \(T_n\) and \(\delta_n\) is needed: for every fixed \(t>0\), intersect with \(\{\delta_n\le t\}\), whose probability tends to one, and use thresholds \(c_{p,\alpha}\pm t\). Weak convergence, followed by \(t\downarrow0\), proves that both bounding probabilities tend to \(F_p(c_{p,\alpha})\). This proves \eqref{eq:sec3-PW-exact}.

The projected Mahalanobis sandwich in the proof of Theorem~\ref{thm:projection-cost} has the same center and precision and cutoff \(c_{m,\alpha}\). The identical argument gives the limit \(F_p(c_{m,\alpha})\) in \eqref{eq:sec3-MH-overcoverage}. If \(p<m\), Lemma~\ref{lem:app-radial-monotonicity} gives \(c_{p,\alpha}<c_{m,\alpha}\). Both cutoffs lie inside the radial support; the density of the \(p\)-dimensional marginal is positive there by Assumption~\ref{ass:local-elliptical} and the marginal-generator formula. Hence \(F_p(c_{m,\alpha})>F_p(c_{p,\alpha})=1-\alpha\). For \(p=m\) the cutoffs coincide. Under a Gaussian limit, \(T\sim\chi^2_p\) and \(c_{m,\alpha}=\chi^2_{m,1-\alpha}\), giving the stated specialization.
\end{proof}

\begin{proof}[Proof of Corollary~\ref{cor:PW-scalar}]
Take \(p=1\) in Lemma~\ref{thm:PW-target-Hausdorff}, where \(\omega_1=2\) and \(\det(\Ieff)=\Ieff\), giving limiting scaled length \(2(c_{1,\alpha}/\Ieff)^{1/2}\).
Under a Gaussian limit \(g_{k\to1}\) is the standard normal generator, so \(c_{1,\alpha}=\chi^2_{1,1-\alpha}=z_{1-\alpha/2}^2\).
\end{proof}

\begin{proof}[Proof of Corollary~\ref{cor:PW-benchmark}]
By the definition of \(V^\ast\) in Corollary~\ref{cor:PW-benchmark},
\[
V^\ast=\{J_\ast^\top\Sigma_\ast^{-1}J_\ast\}^{-1}=K_\ast^{-1},
\]
and its target block is \((K_\ast^{-1})_{\beta\beta}=\Ieff^{-1}\) by \eqref{eq:app-block-inverse}, which is \eqref{eq:sec3-benchmark}; this step uses no Gaussianity and holds for every \(p\).
For \(p=1\) under a Gaussian limit, Corollary~\ref{cor:PW-scalar} gives limiting length \(2z_{1-\alpha/2}\Ieff^{-1/2}\), and \(\Ieff^{-1/2}=\{(V^\ast)_{\beta\beta}\}^{1/2}\), which is \eqref{eq:sec3-PW-PB-width}.
The displayed normal formula is the specialization \(c_{1,\alpha}=z_{1-\alpha/2}^2\). The scalar width comparison also holds for the shared elliptical experiment under the following conditions. In addition to the Penalized Wald hypotheses, assume the asymptotic and bootstrap conditions of \citet{wang2025optimal}, including covariance identification and both simulation sizes tending to infinity. Write \(n\widehat V\pto v>0\) for the scalar studentizer, with this convergence holding along local parameter sequences. The asymptotic expansion of the adaptive indirect estimator \citep{wang2025optimal} and Lemma~\ref{lem:app-FWL} give
\[
\sqrt n(\widehat\beta_{\mathrm{ADI}}-\beta^\ast)
\dto X:=\Aeff^\top B,
\qquad \Ieff^{1/2}X\sim\Ell_1(0,1,g_{k\to1}).
\]
Consequently the limiting absolute studentized pivot \(\abs X/\sqrt v\) has CDF \(H(t)=F_1(\Ieff vt^2)\) for \(t\ge0\), and its \((1-\alpha)\)-quantile is
\[
q_\alpha=\left(\frac{c_{1,\alpha}}{\Ieff v}\right)^{1/2}.
\]
The density condition in Assumption~\ref{ass:local-elliptical} gives
\(H(q_\alpha-\varepsilon)<1-\alpha<H(q_\alpha+\varepsilon)\) for every sufficiently small \(\varepsilon>0\). Bootstrap CDF consistency and a growing number of bootstrap draws give uniform convergence in probability of the empirical bootstrap CDF to \(H\). Since the order-statistic rank divided by the number of draws tends to \(1-\alpha\), these two strict inequalities imply that the empirical critical value \(\widehat q_\alpha\) lies between \(q_\alpha-\varepsilon\) and \(q_\alpha+\varepsilon\) with probability tending to one. Hence \(\widehat q_\alpha\pto q_\alpha\), and the actual PB--ADI interval \(\widehat C_{1-\alpha}\), the estimate plus or minus \(\sqrt{\widehat V}\,\widehat q_\alpha\), satisfies
\[
\sqrt n\,\Leb_1(\widehat C_{1-\alpha})
=2\sqrt{n\widehat V}\,\widehat q_\alpha
\pto 2\left(\frac{c_{1,\alpha}}{\Ieff}\right)^{1/2}.
\]
This is the Penalized Wald limit in Corollary~\ref{cor:PW-scalar}; the positive studentizing scale \(v\) cancels.
\end{proof}

\subsection{The cost of projection}
\label{app:projection-cost-results}

\begin{lemma}[Block projection of an ellipsoid]
\label{lem:app-block-projection}
Let \(K\succ0\) on \(\R^m=\R^p\times\R^q\) with blocks \(K_{\beta\beta},K_{\beta\eta},K_{\eta\eta}\), let \(x=(x_\beta,x_\eta)\) and \(c>0\), and let \(\pi_\beta\) be projection onto the first block.
Then
\begin{equation}
\label{eq:app-block-projection}
\pi_\beta\bigl\{h:(h-x)^\top K(h-x)\le c\bigr\}
=
\bigl\{b:(b-x_\beta)^\top
(K_{\beta\beta}-K_{\beta\eta}K_{\eta\eta}^{-1}K_{\eta\beta})
(b-x_\beta)\le c\bigr\}.
\end{equation}
\end{lemma}

\begin{proof}
By Lemma~\ref{lem:app-profile}, applied with \(K_\ast\) replaced by \(K\) and \(\widehat h_n\) by \(x\), for every \(b\),
\[
\inf_{e\in\R^q}\{(b,e)-x\}^\top K\{(b,e)-x\}
=
(b-x_\beta)^\top
(K_{\beta\beta}-K_{\beta\eta}K_{\eta\eta}^{-1}K_{\eta\beta})
(b-x_\beta),
\]
attained at a unique \(e\).
A point \(b\) lies in the projection if and only if some \(e\) satisfies the ellipsoid inequality, which happens if and only if the infimum is at most \(c\).
\end{proof}

\begin{proof}[Proof of Theorem~\ref{thm:projection-cost}]
Let \(H^{\mathrm{MH}}_{\beta,n}=\sqrt n\{\CI^{\mathrm{MH}}_{\beta,n}-\beta^\ast\}\). The joint sandwich of Lemma~\ref{thm:MH-hausdorff} holds with an error \(\varepsilon_n=o_P(1)\). Projection preserves set inclusions. By Lemma~\ref{lem:app-block-projection}, the projection of either bounding ellipsoid has precision
\(K_{\beta\beta}-K_{\beta\eta}K_{\eta\eta}^{-1}K_{\eta\beta}=\Ieff\)
and center \(\widehat h_{n,\beta}=X_n\), by Lemma~\ref{lem:app-FWL}. Thus, with probability tending to one,
\[
\begin{split}
\{b:(b-X_n)^\top\Ieff(b-X_n)\le c_{m,\alpha}-\varepsilon_n\}
&\subseteq H^{\mathrm{MH}}_{\beta,n}\\
&\subseteq
\{b:(b-X_n)^\top\Ieff(b-X_n)\le c_{m,\alpha}+\varepsilon_n\}.
\end{split}
\]
Lemma~\ref{lem:app-sandwich} proves \eqref{eq:sec3-MH-projection}. Applying Lebesgue measure to these inclusions and evaluating the two ellipsoid volumes gives
\[
n^{p/2}\Leb_p(\CI^{\mathrm{MH}}_{\beta,n})
\pto\omega_pc_{m,\alpha}^{p/2}\det(\Ieff)^{-1/2}.
\]
By Lemma~\ref{thm:PW-target-Hausdorff}, the corresponding scaled PW volume converges to \(\omega_pc_{p,\alpha}^{p/2}\det(\Ieff)^{-1/2}>0\). Dividing these two scaled quantities is legitimate with probability tending to one, and continuous mapping gives
\[
\frac{\Leb_p(\CI^{\mathrm{MH}}_{\beta,n})}{\Leb_p(\CI^{\mathrm{PW}}_{\beta,n})}
\pto\left(\frac{c_{m,\alpha}}{c_{p,\alpha}}\right)^{p/2}.
\]
It is the scaled PW volume, not its unscaled volume, that is bounded away from zero in probability. The limit exceeds one for \(p<m\) by Lemma~\ref{lem:app-radial-monotonicity}.

For completeness, the directional-width assertion follows from the same inclusions. For a nonempty bounded set \(G\) and a fixed nonzero \(u\in\R^p\), define
\(w_u(G)=\sup_{b\in G}u^\top b-\inf_{b\in G}u^\top b\).
An ellipsoid with precision \(\Ieff\) and squared radius \(c\) has width \(2\sqrt{c}\,(u^\top\Ieff^{-1}u)^{1/2}\). Applying \(w_u\), which preserves inclusions, to both the MH and PW sandwiches shows that their width ratio tends to \((c_{m,\alpha}/c_{p,\alpha})^{1/2}\). For \(p=1\), the volume is length and has this same ratio; the sandwich also gives the same limit for the length of the interval hull. Under a Gaussian limit, \(c_{j,\alpha}=\chi^2_{j,1-\alpha}\).
\end{proof}

\subsection{Local power comparison}
\label{app:proof-comparison}

Throughout this subsection the data are generated at \(\theta_n(h)=\theta_0+h/\sqrt n\), where \(\theta_0=(\beta_0,\eta_0)\) is fixed and interior and \(h=(h_\beta,h_\eta)\) is fixed. All population matrices in this subsection are evaluated at \(\theta_0\). The stochastic assumptions are imposed along these sequences as specified in Corollary~\ref{cor:power-comparison}; no uniformity over \(h\) is assumed.

\begin{lemma}[Nuisance shift cancels in the limiting target coordinate]
\label{lem:app-nuisance-cancellation}
Let \(B_n^{(0)}=\sqrt n\{S_n-\mu(\theta_0)\}\) and \(X_n^{(0)}=\Ieff^{-1}C_\ast^\top B_n^{(0)}\). Under Assumptions~\ref{ass:local-elliptical} and \ref{ass:local-linearization} at \(\theta_0\), suppose also that, under \(P_{\theta_n(h)}\), \(\sqrt n\{S_n-\mu(\theta_n(h))\}\dto B\) for the fixed \(h\). Then
\begin{equation}
\label{eq:app-nuisance-cancellation}
X_n^{(0)}\dto h_\beta+X,
\qquad
X=\Ieff^{-1}C_\ast^\top B,
\end{equation}
so the limit depends on \(h\) only through \(h_\beta\).
\end{lemma}

\begin{proof}
The exact decomposition
\[
B_n^{(0)}
=\sqrt n\{S_n-\mu(\theta_n(h))\}
+\sqrt n\{\mu(\theta_n(h))-\mu(\theta_0)\}
\]
and the two stated assumptions imply \(B_n^{(0)}\dto B+J_\ast h\). In particular \(B_n^{(0)}=O_P(1)\) along this sequence. Multiplication by the fixed matrix \(\Ieff^{-1}C_\ast^\top\), together with the exact identities \(C_\ast^\top J_\beta=\Ieff\) and \(C_\ast^\top J_\eta=0\), yields
\[
\Ieff^{-1}C_\ast^\top J_\ast h
=\Ieff^{-1}\{\Ieff h_\beta+0\cdot h_\eta\}=h_\beta,
\]
which proves the assertion by continuous mapping. No change-of-measure assertion is needed to obtain the centered weak limit because it has been assumed explicitly.
\end{proof}

\begin{proof}[Proof of Corollary~\ref{cor:power-comparison}]
Fix \(h\) and write \(P_{n,h}=P_{\theta_n(h)}\). The proofs of the MH and PW set sandwiches use the observed release through tightness of \(B_n^{(0)}\), in addition to the stated cloud, direction, cutoff and localization bounds. Tightness follows from Lemma~\ref{lem:app-nuisance-cancellation}; the other bounds hold under \(P_{n,h}\) by the hypotheses of the corollary. The same sandwich proofs therefore apply under \(P_{n,h}\), with center \(X_n^{(0)}\), fixed precision \(\Ieff\), and errors tending to zero in \(P_{n,h}\)-probability.

Let \(T_n^{(0)}=(X_n^{(0)})^\top\Ieff X_n^{(0)}\). For PW, the rejection event is \(\{\beta_0\notin\CI^{\mathrm{PW}}_{\beta,n}\}\). On its sandwich event it is bounded by
\[
\{T_n^{(0)}>c_{p,\alpha}+\delta_n\}
\subseteq\{\beta_0\notin\CI^{\mathrm{PW}}_{\beta,n}\}
\subseteq\{T_n^{(0)}>c_{p,\alpha}-\delta_n\},
\qquad \delta_n=o_{P_{n,h}}(1).
\]
Lemma~\ref{lem:app-nuisance-cancellation} gives
\[
T_n^{(0)}\dto T_h:=(h_\beta+X)^\top\Ieff(h_\beta+X).
\]
The vector \(X\) has a Lebesgue density on \(\R^p\). For every fixed \(c>0\), the set \(\{x:(h_\beta+x)^\top\Ieff(h_\beta+x)=c\}\) is a translated ellipsoidal surface of Lebesgue measure zero. Thus \(\Prob(T_h=c)=0\), in particular at each of the two cutoffs. Intersecting the event bounds with \(\{\delta_n\le t\}\), passing to limits for fixed \(t>0\), and then letting \(t\downarrow0\) proves that the PW rejection probability tends to \(\Prob(T_h>c_{p,\alpha})\).

For the projected MH procedure, Theorem~\ref{thm:projection-cost} supplies the same sandwich with \(c_{m,\alpha}\) in place of \(c_{p,\alpha}\). The identical boundary argument gives limiting rejection probability \(\Prob(T_h>c_{m,\alpha})\). Their difference is
\[
\Prob\{c_{p,\alpha}<T_h\le c_{m,\alpha}\}\ge0,
\]
which proves the stated comparison and the exact condition for strictness. At \(h_\beta=0\), \(T_h\) has distribution function \(F_p\), so the first limit is \(\alpha\). When \(p<m\), positivity of the marginal density between the two radial cutoffs gives \(\Prob(T_h>c_{m,\alpha})<\alpha\), as in Corollary~\ref{cor:PW-exact}; when \(p=m\), the cutoffs coincide. In the Gaussian case \(T_0\sim\chi^2_p\).
All limiting expressions involve \(h_\beta\) alone. This proves pointwise invariance in the fixed nuisance displacement \(h_\eta\); it makes no assertion of uniform convergence over nuisance displacements.
\end{proof}

\subsection{Numerical values of the projection cost}
\label{app:cutoff-values}

Under a Gaussian limit the cutoff ratios of Theorem~\ref{thm:projection-cost} and the over-coverage in Corollary~\ref{cor:PW-exact} are explicit.
For a scalar target the limiting width inflation is \(\mathcal C_{m}(\alpha) =\{\chi^2_{m,1-\alpha}/\chi^2_{1,1-\alpha}\}^{1/2}\), and the limiting marginal coverage of the projected joint region is \(\Prob\{\chi^2_1\le\chi^2_{m,1-\alpha}\}\).

\begin{table}[htbp]
\centering
\small
\begin{tabular}{@{}c rrr rrr@{}}
\toprule
& \multicolumn{3}{c}{\(\alpha=0.05\)}
& \multicolumn{3}{c}{\(\alpha=0.10\)}\\
\cmidrule(lr){2-4}\cmidrule(lr){5-7}
\(m\) & width ratio & coverage & size
      & width ratio & coverage & size\\
\midrule
1 & 1.000 & 0.9500 & $5.00\times10^{-2}$ & 1.000 & 0.9000 & $1.00\times10^{-1}$\\
2 & 1.249 & 0.9856 & $1.44\times10^{-2}$ & 1.305 & 0.9681 & $3.19\times10^{-2}$\\
3 & 1.426 & 0.9948 & $5.18\times10^{-3}$ & 1.520 & 0.9876 & $1.24\times10^{-2}$\\
4 & 1.572 & 0.9979 & $2.07\times10^{-3}$ & 1.696 & 0.9947 & $5.28\times10^{-3}$\\
5 & 1.698 & 0.9991 & $8.77\times10^{-4}$ & 1.848 & 0.9976 & $2.37\times10^{-3}$\\
\bottomrule
\end{tabular}
\caption{First-order cost of projecting a Mahalanobis joint region onto a scalar target under a Gaussian limit. ``Width ratio'' is \(\mathcal C_m(\alpha)\); ``coverage'' is the limiting marginal coverage \(\Prob\{\chi^2_1\le\chi^2_{m,1-\alpha}\}\) of Corollary~\ref{cor:PW-exact}; ``size'' is its complement, the limiting rejection probability of the projected test at the null value, from Corollary~\ref{cor:power-comparison}.
The Penalized Wald procedure attains the \(m=1\) row for every \(m\).}
\label{tab:conservativeness}
\end{table}

Our calculation differs from the one used previously in this literature in how the cost grows with \(m\).
\citet[Section~6.1]{awan2024simulation} estimate the inflation by treating the joint region as a rectangle and applying a Šidák correction, giving \(\mathcal S_m(\alpha) =z_{\{1+(1-\alpha)^{1/m}\}/2}/z_{1-\alpha/2}\), which grows like \((\log m)^{1/2}\).
The region a Mahalanobis rule actually produces is an ellipsoid, and by Theorem~\ref{thm:projection-cost} its coordinate projections inflate by \(\mathcal C_m(\alpha)\), which grows like \(m^{1/2}\) because \(\chi^2_{m,1-\alpha}=m+O(\sqrt m)\).

\begin{table}[htbp]
\centering
\small
\begin{tabular}{@{}l *{8}{r}@{}}
\toprule
\(m\) & 1 & 2 & 3 & 4 & 5 & 10 & 100 & 1000\\
\midrule
Ellipsoidal, \(\mathcal C_m(0.05)\)
  & 1.000 & 1.249 & 1.426 & 1.572 & 1.698 & 2.183 & 5.689 & 16.726\\
Rectangular, \(\mathcal S_m(0.05)\)
  & 1.000 & 1.141 & 1.218 & 1.271 & 1.311 & 1.428 & 1.772 & 2.066\\
Ratio
  & 1.00 & 1.09 & 1.17 & 1.24 & 1.30 & 1.53 & 3.21 & 8.10\\
\bottomrule
\end{tabular}
\caption{Width inflation for a scalar target at \(\alpha=0.05\): the exact ellipsoidal projection cost of Theorem~\ref{thm:projection-cost} against the rectangular Šidák heuristic.
The two agree at \(m=1\) and diverge because the first grows like \(m^{1/2}\) and the second like \((\log m)^{1/2}\).
The \(\mathcal S_m\) row reproduces the values tabulated by \citet{awan2024simulation}.}
\label{tab:cutoff-growth}
\end{table}

\begin{remark}[Reconciliation with previously reported values]
\label{rem:validation}
Three sources report the marginal coverage of \textsc{SimBaRepro} with Mahalanobis depth in a private location--scale design with \(m=2\) and \(\alpha=0.05\), and we compare them with the prediction \(0.9856\) of Table~\ref{tab:conservativeness}.
Our own recomputation in Section~\ref{sec:sim-exp1} gives \(0.991\) for \(\mu\) and \(0.985\) for \(\sigma\); \citet{awan2024simulation} report \(0.989\) and \(0.984\); and \citet{wang2025optimal} report \(0.989\) and \(0.998\).
Measured in Monte Carlo standard errors of the prediction itself, \(\{0.9856(0.0144)/1000\}^{1/2}=0.0038\), five of these six numbers lie within two standard errors of \(0.9856\).
The discreteness of the rank rule at \(R=200\) makes the coverage bound exceed \(1-\alpha\) by only \(\alpha-(a_{R,\alpha}-1)/(R+1)=0.00025\), so it explains little of the remaining differences; ties, interval-widening fallbacks and Monte Carlo error are other possible contributors.
The one clear outlier is \(0.998\) for the \(\sigma\) target, about \(3.3\) standard errors above the prediction and above every other reported value for the same quantity; we have not been able to reproduce it and do not know its origin.
The reported normal-model comparisons use the same principal statistical design, including \(n=100\), \((\mu^\ast,\sigma^\ast)=(1,1)\), clamping to \([0,3]\), and noise standard deviations \((0.03,0.09)\). Numerical search, optimization and failure handling can nevertheless differ, so matching the design does not establish equality of the implementations. The theoretical marginal-projection benchmark for judging these coverages is \(0.9856\), subject to finite-sample effects and Monte Carlo variation.
\end{remark}

\subsection{Rank-deficient first-order identification}
\label{app:MH-rank-deficient}

\begin{remark}[Rank-deficient local identification]
\label{rem:MH-rank-deficient}
If \(1\le r=\rank(J_\ast)<m\), first-order perturbations in \(\ker(J_\ast)\) are invisible, the confidence geometry is cylindrical along those directions, and ordinary \(m\)-dimensional volume is not a meaningful criterion.
The appropriate analog restricts attention to the \(r\)-dimensional identified coordinate.
In the reduced limit experiment the same Mahalanobis geometry applies there and, under the hypotheses of Theorem~\ref{thm:app-rank-optimal}, gives minimum expected volume \(\omega_rc_{r,\alpha}^{r/2}\pdet(K_\ast)^{-1/2}\), where \(\pdet\) is the product of the nonzero eigenvalues; see Proposition~\ref{prop:app-rank-deficient} and Theorem~\ref{thm:app-rank-optimal}.
Transferring this to the projection of the finite-sample region requires the expansion to hold uniformly over the unidentified directions, which a local expansion at \(\theta^\ast\) does not give (Remark~\ref{rem:app-rank-uniform}).
Rank deficiency therefore changes the space on which volume is compared rather than the underlying geometry.
This is a fixed-rank first-order statement: it describes what is attainable at a known \(r\), not a feasible procedure, which would additionally require a permutation-equivariant rule for selecting the rank.
It is not a treatment of weak identification in the sense of singular values vanishing at differing rates.
\end{remark}

The rest of this subsection supplies the statements announced in Remark~\ref{rem:MH-rank-deficient}.
Theorem~\ref{thm:MH-optimal} assumes \(\rank(J_\ast)=m\).
If \(1\le r=\rank(J_\ast)<m\) the first-order geometry degenerates along \(\mathcal N_\ast=\ker(J_\ast)\), and \(m\)-dimensional volume is no longer an informative criterion; the case \(r=0\), in which nothing is identified at first order, needs separate treatment.
This subsection records what survives.
Here we replace the full-column-rank condition in Assumption~\ref{ass:local-elliptical} by \(1\le\rank(J_\ast)=r<m\), and the ambient dimensional restriction \(k\ge m\) by \(k\ge r\), retaining its other conditions.
Let \(\mathcal I_\ast=\mathcal N_\ast^\perp\) and let \(U_\ast\in\R^{m\times r}\) have orthonormal columns spanning \(\mathcal I_\ast\), so that \(h=U_\ast q+w\) with \(q=U_\ast^\top h\in\R^r\) and \(w\in\mathcal N_\ast\).
In this subsection \(q\) denotes this identified coordinate, not the nuisance dimension, which plays no role here.
Put
\begin{equation}
\label{eq:app-rank-KI}
\Jid=J_\ast U_\ast\in\R^{k\times r},
\qquad
K_{\ast,I}=\Jid^\top\Sigma_\ast^{-1}\Jid\in\R^{r\times r},
\end{equation}
and note that \(\Jid\) has full column rank \(r\), since \(\Jid q=0\) forces \(U_\ast q\in\mathcal N_\ast\cap\mathcal I_\ast=\{0\}\); hence \(K_{\ast,I}\succ0\).
Throughout this subsection the rank-\(r\) population projection and quadratic matrix are
\[
P_\ast=\Jid K_{\ast,I}^{-1}\Jid^\top\Sigma_\ast^{-1},
\qquad
M_\ast=\Sigma_\ast^{-1}P_\ast.
\]

\begin{proposition}[Cylindrical degeneracy and identified geometry]
\label{prop:app-rank-deficient}
Under the modified local-elliptical conditions just stated, the population local Mahalanobis quadratic satisfies, for \(h=U_\ast q+w\),
\begin{equation}
\label{eq:app-rank-quadratic}
(B_n-J_\ast h)^\top M_\ast(B_n-J_\ast h)
=
(q-\widehat q_n)^\top K_{\ast,I}(q-\widehat q_n),
\qquad
\widehat q_n=K_{\ast,I}^{-1}\Jid^\top\Sigma_\ast^{-1}B_n,
\end{equation}
so it does not depend on \(w\), and its sublevel set at \(c_{r,\alpha}\) is the cylinder
\begin{equation}
\label{eq:app-rank-cylinder}
\bigl\{U_\ast q+w:
(q-\widehat q_n)^\top K_{\ast,I}(q-\widehat q_n)\le c_{r,\alpha},\
w\in\mathcal N_\ast\bigr\},
\end{equation}
which has infinite \(m\)-dimensional volume whenever \(r<m\).
In the finite-sample statement below, \(Q^{\mathrm{MH}}_{n,\theta}\) is computed from a specified measurable \(k\times r\) estimated basis, using the rank-\(r\) version of the projection formula and the same permutation-equivariant fallback on singular outcomes. The \(m\)-column formula cannot be used when its Gram matrix is singular. Let
\(H_{n,I}=U_\ast^\top\sqrt n\{\Gamma_{n,\alpha}^{\mathrm{MH}}-\theta^\ast\}\).
Suppose in addition that, for every fixed \(M<\infty\),
\begin{equation}
\label{eq:app-rank-uniform}
\sup\bigl|Q^{\mathrm{MH}}_{n,\theta_n(h)}(S_n)-(q-\widehat q_n)^\top K_{\ast,I}(q-\widehat q_n)\bigr|\pto0,
\end{equation}
the supremum being over all \(h=U_\ast q+w\) with \(\norm q\le M\), \(w\in\mathcal N_\ast\) and \(\theta_n(h)\in\Theta\). Require also the explicit uniform cutoff condition
\[
\sup_{\substack{\norm q\le M,\ w\in\mathcal N_\ast\\
                 \theta_n(U_\ast q+w)\in\Theta}}
\bigl|\widehat c^{\mathrm{MH}}_{n,\theta_n(U_\ast q+w)}
-c_{r,\alpha}\bigr|\pto0
\]
for every fixed \(M\), and tightness of the entire identified projection:
\[
\lim_{M\to\infty}\limsup_{n\to\infty}
\Prob\{H_{n,I}\not\subseteq\overline B_r(0,M)\}=0 .
\]
These conditions control all unidentified directions that can contribute to the projection; they do not follow from a local expansion with bounded \(w\).
Then the identified coordinate of the finite-sample region satisfies
\begin{equation}
\label{eq:app-rank-identified}
d_H\!\left(
U_\ast^\top\sqrt n\{\Gamma_{n,\alpha}^{\mathrm{MH}}-\theta^\ast\},
\{q:(q-\widehat q_n)^\top K_{\ast,I}(q-\widehat q_n)\le c_{r,\alpha}\}
\right)\pto0 .
\end{equation}
\end{proposition}

\begin{proof}
For \(h=U_\ast q+w\), \(J_\ast w=0\) gives \(J_\ast h=\Jid q\). Moreover
\(P_\ast B_n=\Jid\widehat q_n\) and \(P_\ast\Jid=\Jid\), so
\[
\begin{aligned}
(B_n-J_\ast h)^\top M_\ast(B_n-J_\ast h)
&=\{\Jid(\widehat q_n-q)\}^\top
  \Sigma_\ast^{-1}\{\Jid(\widehat q_n-q)\}\\
&=(q-\widehat q_n)^\top K_{\ast,I}(q-\widehat q_n).
\end{aligned}
\]
This proves \eqref{eq:app-rank-quadratic}. The sublevel set is the product of a nondegenerate \(r\)-dimensional ellipsoid and \(\mathcal N_\ast\), in orthogonal coordinates, so it is \eqref{eq:app-rank-cylinder} and has infinite \(m\)-dimensional volume by Fubini's theorem.

For the finite-sample assertion, put
\(f_n(q)=(q-\widehat q_n)^\top K_{\ast,I}(q-\widehat q_n)\)
and \(c=c_{r,\alpha}>0\). Since \(B_n=O_P(1)\), \(\widehat q_n=O_P(1)\).
Fix \(\varepsilon>0\). Projected tightness and this bound allow a fixed \(M\) such that, with probability at least \(1-2\varepsilon+o(1)\), \(H_{n,I}\subseteq\overline B_r(0,M)\) and the ellipsoid \(\{q:f_n(q)\le c+1\}\) is contained in that ball. Let \(a_n(M)\) be the supremum in \eqref{eq:app-rank-uniform} and \(b_n(M)\) the cutoff supremum just stated, and put \(\delta_n(M)=2\{a_n(M)+b_n(M)\}=o_P(1)\). Work also on the event \(\delta_n(M)<\min(1,c/2)\).

If \(f_n(q)\le c-\delta_n(M)\), choose the particular unidentified coordinate \(w=0\). Interiority of \(\theta^\ast\) ensures that \(\theta_n(U_\ast q)\in\Theta\) for every \(\norm q\le M\) once \(n\) is large. Then
\[
Q^{\mathrm{MH}}_{n,\theta_n(U_\ast q)}(S_n)
\le f_n(q)+a_n(M)
\le c-b_n(M)
\le\widehat c^{\mathrm{MH}}_{n,\theta_n(U_\ast q)}.
\]
Thus \(q\in H_{n,I}\), and the inner inclusion is shown by an explicit accepted point.
Conversely, if \(q\in H_{n,I}\), some admissible \(w\) makes \(\theta_n(U_\ast q+w)\) accepted. On the projected-tightness event \(\norm q\le M\), and the estimates hold uniformly over this \(w\), giving
\[
f_n(q)\le
Q^{\mathrm{MH}}_{n,\theta_n(U_\ast q+w)}(S_n)+a_n(M)
\le c+a_n(M)+b_n(M)
\le c+\delta_n(M).
\]
We have proved the full quadratic sandwich in the identified coordinate on an event of probability at least \(1-2\varepsilon+o(1)\).

Apply the explicit diagonal construction in the proof of Lemma~\ref{thm:MH-hausdorff} to \(\varepsilon_j=2^{-j}\) and these error sequences: choose \(N_j\) so that the failure probability is at most \(3\varepsilon_j\) and \(\Prob\{\delta_n(M_j)>\varepsilon_j\}\le\varepsilon_j\) for \(n\ge N_j\), and use the \(j\)-th sequence for \(N_j\le n<N_{j+1}\). This yields a single \(\delta_n=o_P(1)\) whose identified-coordinate sandwich holds with probability tending to one. Lemma~\ref{lem:app-sandwich}, applied directly in \(\R^r\) with matrix \(K_{\ast,I}\), proves nonemptiness, \eqref{eq:app-rank-identified}, and the volume sandwich used by Corollary~\ref{cor:app-rank-volume}.
\end{proof}

\begin{remark}[Why the uniform condition is needed]
\label{rem:app-rank-uniform}
Condition \eqref{eq:app-rank-uniform} requires the identified-coordinate expansion to hold over every value of the unidentified direction that can contribute to the projection, and a local expansion at \(\theta^\ast\) does not give this.
Take \(\theta=(\beta,\eta)\) with \(\eta\in[-1/2,1/2]\), \(\mu(\beta,\eta)=(\beta(1+\eta),0)^\top\) and \(S_n\sim N_2\{\mu(\beta,\eta),I_2/n\}\), with \((\beta^\ast,\eta^\ast)=(0,0)\).
The Jacobian has rank one everywhere, and the identified coordinate at the truth is \(\beta\).
With \(Z=\ \sqrt n\,S_n^{(1)}\), \(t=\sqrt n\,\beta\) and exact population moments, \(\theta\) is accepted when \(\abs{Z-t(1+\eta)}\le a\) for the calibrated cutoff \(a\), so the projection onto \(t\) is the union over \(\eta\) of the intervals \([(Z-a)/(1+\eta),(Z+a)/(1+\eta)]\).
On the event \(\abs Z<a\), which has positive probability, this union is \([2(Z-a),2(Z+a)]\), twice as long as the interval \([Z-a,Z+a]\) given by \eqref{eq:app-rank-identified}, although every accepted \(t\) satisfies \(\abs t\le2(\abs Z+a)\).
The identified coordinate is tight, but changes in the unidentified coordinate still alter the projected region at first order, and \eqref{eq:app-rank-uniform} fails.
\end{remark}

\begin{lemma}[Pseudo-determinant identity]
\label{lem:app-pdet}
With \(K_\ast=J_\ast^\top\Sigma_\ast^{-1}J_\ast\) of rank \(r\),
\begin{equation}
\label{eq:app-pdet}
\det(K_{\ast,I})=\pdet(K_\ast).
\end{equation}
\end{lemma}

\begin{proof}
First \(\ker(K_\ast)=\ker(J_\ast)=\mathcal N_\ast\): if \(J_\ast x=0\) then \(K_\ast x=0\), and conversely \(K_\ast x=0\) gives \(0=x^\top K_\ast x=(J_\ast x)^\top\Sigma_\ast^{-1}(J_\ast x)\), so \(J_\ast x=0\) because \(\Sigma_\ast^{-1}\succ0\).
Since \(K_\ast\) is symmetric, \(\mathcal I_\ast=\mathcal N_\ast^\perp\) is the sum of its eigenspaces with nonzero eigenvalues and is \(K_\ast\)-invariant.
The columns of \(U_\ast\) are an orthonormal basis of \(\mathcal I_\ast\), so \(U_\ast^\top K_\ast U_\ast\) is the matrix of the restriction of \(K_\ast\) to \(\mathcal I_\ast\) in an orthonormal basis, and its determinant is the product of the nonzero eigenvalues of \(K_\ast\), that is \(\pdet(K_\ast)\).
Finally \(U_\ast^\top K_\ast U_\ast =U_\ast^\top J_\ast^\top\Sigma_\ast^{-1}J_\ast U_\ast =\Jid^\top\Sigma_\ast^{-1}\Jid=K_{\ast,I}\).
\end{proof}

\begin{corollary}[Identified-coordinate volume]
\label{cor:app-rank-volume}
Under the conditions of Proposition~\ref{prop:app-rank-deficient}, including \eqref{eq:app-rank-uniform},
\begin{equation}
\label{eq:app-rank-volume}
n^{r/2}\Leb_r\bigl[
U_\ast^\top\{\Gamma_{n,\alpha}^{\mathrm{MH}}-\theta^\ast\}\bigr]
\pto
\omega_rc_{r,\alpha}^{r/2}\pdet(K_\ast)^{-1/2}.
\end{equation}
\end{corollary}

\begin{proof}
Apply Lemma~\ref{lem:app-sandwich} in the coordinate \(q\), with \(A=K_{\ast,I}\succ0\), \(c=c_{r,\alpha}\) and \(d=r\), using the sandwich supplied by the proof of Proposition~\ref{prop:app-rank-deficient}; then substitute \(\det(K_{\ast,I})=\pdet(K_\ast)\) from Lemma~\ref{lem:app-pdet}.
\end{proof}

\begin{theorem}[First-order optimality under rank deficiency]
\label{thm:app-rank-optimal}
Under the modified local-elliptical conditions of this subsection, suppose that either \(k=r\) or \(g\) is Gaussian. Consider the reduced limit experiment \(Z=\Jid q+B\) with identified local parameter \(q\in\R^r\).
Every procedure that is equivariant in this experiment, in the sense of \eqref{eq:sec3-equivariance} with \(\Jid\) in place of \(J_\ast\), and has coverage at least \(1-\alpha\) has expected identified-coordinate volume at least
\begin{equation}
\label{eq:app-rank-optimal}
\omega_rc_{r,\alpha}^{r/2}\pdet(K_\ast)^{-1/2},
\end{equation}
and the procedure \(\widehat q(Z)+\{q:q^\top K_{\ast,I}q\le c_{r,\alpha}\}\), with \(\widehat q(z)=K_{\ast,I}^{-1}\Jid^\top\Sigma_\ast^{-1}z\), attains it. This is a statement about the reduced limit experiment, and it describes finite-sample regions only when \eqref{eq:app-rank-uniform} holds.
\end{theorem}

\begin{proof}
Define
\(\widehat q(z)=K_{\ast,I}^{-1}\Jid^\top\Sigma_\ast^{-1}z\)
and \(W_I=(I_k-P_\ast)Z\). Since \(\Jid\) has rank \(r\),
\(\widehat q(z+\Jid a)=\widehat q(z)+a\) and \(W_I\) is unchanged.
The orbit decomposition and representation argument of Lemmas~\ref{lem:app-maximal-invariant} and \ref{lem:app-equivariant-representation}, now with the full-column-rank matrix \(\Jid\), therefore give
\[
C_I(Z)=\widehat q(Z)+D(W_I).
\]
Writing \(U_I=\widehat q(B)\), its coverage is
\(\Exp[Q^I_{W_I}\{D(W_I)\}]\) and expected identified volume is
\(\Exp[\Leb_r\{D(W_I)\}]\), where \(Q^I_w\) is the conditional law of \(U_I\) given \(W_I=w\).

If \(k=r\), \(W_I\) is degenerate. If \(g\) is Gaussian, \(U_I\) and \(W_I\) are independent by their zero cross-covariance. In either case \(Q^I_w\) is the same elliptical law for almost every \(w\), with shape \(K_{\ast,I}^{-1}\), generator \(g_{k\to r}\), and density strictly decreasing in \(q^\top K_{\ast,I}q\). Lemma~\ref{lem:app-conditional-NP} with \(d=r\) therefore minimizes expected volume at the constant ellipsoid
\(\{q:q^\top K_{\ast,I}q\le c_{r,\alpha}\}\).
Its probability is \(1-\alpha\) and its volume is
\(\omega_rc_{r,\alpha}^{r/2}\det(K_{\ast,I})^{-1/2}\).
Lemma~\ref{lem:app-pdet} identifies this determinant with \(\pdet(K_\ast)\), proving the bound and its attainment. This argument is entirely in the reduced limit experiment; transfer to the finite-sample projection uses the separate uniform conditions and sandwich of Proposition~\ref{prop:app-rank-deficient}.
\end{proof}

This is a statement about what is attainable at a known rank, not a feasible procedure: implementing it requires selecting \(r\) and \(U_\ast\), and a data-driven selection would have to be permutation equivariant to preserve finite-sample validity through Proposition~\ref{prop:conditional-validity}.
It is also a fixed-rank result and says nothing about weak identification, in which singular values of \(J_\ast\) vanish at rates depending on \(n\).

\subsection{Scope of the theory}
\label{app:theory-scope}

\begin{remark}[What is and is not asymptotic]
\label{rem:app-finite-validity}
The coverage guarantee \eqref{eq:repro_finite_validity} rests only on exchangeability, permutation invariance and the inclusive rank of Lemma~\ref{lem:app-inclusive-rank}; with an auxiliary cloud it rests additionally on Proposition~\ref{prop:conditional-validity}.
None of the asymptotic assumptions of Sections~\ref{sec:setup}--\ref{sec:nuisance} or Supplement~\ref{app:technical-conditions} is used.
If every assumption of Sections~\ref{sec:setup}--\ref{sec:nuisance} fails, the procedures remain valid and lose only their efficiency and shape properties.
This is the sense in which validity and efficiency are separated.
\end{remark}

\begin{remark}[Ties and discreteness]
\label{rem:app-ties}
No continuity or no-ties condition appears anywhere in the finite-sample argument.
Lemma~\ref{lem:app-inclusive-rank} shows that the inclusive count is exactly an order-statistic comparison whatever the tie pattern, and by Remark~\ref{rem:repro-ties} ties make the rule weakly more conservative.
The continuity conditions in Assumption~\ref{ass:local-elliptical} are used only for the asymptotic results, where they make the radial distribution functions continuous and strictly increasing at their quantiles so that Lemma~\ref{lem:app-quantile} applies.
\end{remark}

\begin{remark}[Asymptotic tuning sequences versus fixed numerical tuning]
\label{rem:app-tuning}
Assumption~\ref{ass:PW-rates} constrains sequences, and the numerical implementation uses fixed constants; the two are related but not the same, and the relation should be stated explicitly.

The sufficient norm rate \eqref{eq:sec3-C-rate}, for the stated normalization, is \(o_P(\lambda_n^{1/2})\) because in Lemma~\ref{lem:app-Wald-expansion} the direction error multiplies a fluctuation of order \(\lambda_n^{-1/2}\); \(o_P(1)\) alone does not generally control that product.
When the direction is computed by finite differencing the simulated binding function with step \(h\), the twice differentiability of Assumption~\ref{ass:PW-rates} gives a deterministic bias of order \(O(h)\) for a one-sided difference and \(o(h)\) for a central difference.
The rate \(O(h^2)\) for a central difference needs more smoothness, for example a locally Lipschitz second derivative: \(f(x)=x+\operatorname{sgn}(x)\abs x^{2+\gamma}\) with \(0<\gamma<1\) is twice continuously differentiable, and its central difference at zero has error \(h^{1+\gamma}\).
What \eqref{eq:sec3-C-rate} needs from the deterministic part is an error of order \(o(\lambda_n^{1/2})\).
Under twice differentiability this holds for a central difference with \(h_n=O(\lambda_n^{1/2})\) and for a one-sided difference with \(h_n=o(\lambda_n^{1/2})\); with a locally Lipschitz second derivative, a central difference with \(h_n=o(\lambda_n^{1/4})\) suffices.
Common random numbers reduce the stochastic part of the error, but they do not control it on their own when \(h_n\to0\); the required stochastic rate has to be established from the regularity of the simulator under a joint condition on \(n\), \(R_{\mathrm{aux}}\), \(h_n\) and \(\lambda_n\).
For example, let \(\mu(\theta)=\theta\) be simulated by indicators \(\ind\{U\le\theta\}\), with the same \(N=nR_{\mathrm{aux}}\) uniforms reused at \(\theta\pm h\).
At \(\theta=1/2\) the central difference is \(\operatorname{Bin}(N,2h)/(2hN)\), with mean one and variance \((1-2h)/(2hN)\), so there is no deterministic bias.
With \(R_{\mathrm{aux}}=n\) and \(h_n=n^{-3}\), however, \(Nh_n\to0\) and the estimate equals zero with probability tending to one.
In this example the stochastic error is \(o_P(\lambda_n^{1/2})\) when \(nR_{\mathrm{aux}}h_n\lambda_n\to\infty\); this is an illustration rather than a general rate, and uniform control of the direction needs further arguments.
The rate \eqref{eq:sec3-C-rate} is therefore a condition relating several tuning sequences and the simulator.
The indicator simulator above is not Lipschitz in the parameter; under the Lipschitz condition (S1) of Supplement~\ref{app:primitive}, common random numbers do control the stochastic part, and Proposition~\ref{prop:app-direction-derived} derives \eqref{eq:sec3-C-rate} for central differences with \(\varepsilon_n=o(\lambda_n^{1/2})\) and \(R'_n\lambda_n\ge n^{\gamma}\).
Similarly, local Lipschitz continuity bounds the interpolation error by a constant times the mesh. A mesh of order \(o(\lambda_n^{1/2})\) therefore suffices for this part of \eqref{eq:sec3-C-rate}, while a mesh of exact order \(\lambda_n^{1/2}\) does not in general guarantee it; special directions or interpolation schemes can have smaller errors.

The constants used in Supplement~\ref{app:implementation}, a fixed finite-difference step and a mesh proportional to \(\lambda_n^{1/2}\), are finite-sample approximations to these asymptotic objects.
Their empirical adequacy at the sample sizes simulated does not constitute a numerical verification of Assumption~\ref{ass:PW-rates}, and we do not claim it as one; Supplement~\ref{app:add-lambda} reports the sensitivity that is available.
\end{remark}

\begin{remark}[Scope of the optimality statements]
\label{rem:app-optimality-scope}
Theorems~\ref{thm:MH-optimal} and \ref{thm:PW-optimal} compare the expected volumes of equivariant procedures in the limit experiment, and a truncation argument turns them into lower bounds for finite-sample procedures in the classes of Definitions~\ref{def:equivariant-joint} and~\ref{def:equivariant-target}.
The proposed procedures attain these bounds in probability, and in expectation when their scaled volumes are uniformly integrable (Corollaries~\ref{cor:MH-expected} and~\ref{cor:PW-expected}), which holds when \(k=m\) under the full simulator and tuning conditions of Theorem~\ref{thm:app-primitive}.
Three limitations should be kept in view.
First, some restriction of the class is necessary, because in the Gaussian case with \(m\ge3\) the limiting ellipsoid is inadmissible (Remark~\ref{rem:app-stein}); we make no admissibility claim and no minimax claim (Remark~\ref{rem:app-minimax}).
Second, without the hypothesis that \(k=m\) or that the limit is Gaussian, the constant rules are optimal exactly when the boundary-level conditions of Theorems~\ref{thm:MH-dominated} and~\ref{thm:PW-dominated} hold; these conditions fail for multivariate \(t\) limits and hold for certain two-point scale mixtures at particular levels.
Third, the passage from finite-sample procedures to the limit experiment is built into the class definitions (Remark~\ref{rem:app-limit-bridge}) and is not derived.
\end{remark}

\section{Deriving the Technical Conditions from Simulator and Tuning Conditions}
\label{app:primitive}

The efficiency results of Sections~\ref{sec:joint} and~\ref{sec:nuisance} use conditions stated at a high level: the uniform cloud approximation (Assumption~\ref{ass:cloud-approximation}), the empirical-cutoff conditions (Assumption~\ref{ass:MH-cutoff} and \eqref{eq:app-Wald-EDF}), localization (Assumptions~\ref{ass:MH-localization} and~\ref{ass:PW-localization}, and \eqref{eq:app-PW-global}), the rate for the estimated direction \eqref{eq:sec3-C-rate}, and uniform integrability of the scaled volumes (Corollaries~\ref{cor:MH-expected} and~\ref{cor:PW-expected}).
This supplement derives all of them from the five simulator conditions of Assumption~\ref{ass:simulator}, together with the simulation-size and tuning conditions of Assumption~\ref{ass:tuning}, in the case \(k=m\) that covers every design of Section~\ref{sec:simulations}.
We retain the standing convention \(L_n\to\infty\) and \(L_n/\sqrt n\to0\).
The derivation rests on two exact facts about the rank construction, which hold for every sample and every candidate (Lemmas~\ref{lem:app-cutoff-bound} and~\ref{lem:app-observed-member}), and on maximal inequalities over finite nets of the local parameter space.
Proposition~\ref{prop:app-primitive-ls} verifies the five simulator conditions in the location--scale design of Section~\ref{sec:sim-exp1}; the simulation-size and tuning conditions are additional requirements on the asymptotic implementation.

\subsection{Conditions}
\label{app:primitive-conditions}

For \(\theta\in\Theta\) and a seed \(U_r\), write \(S_{n,r}(\theta)=G(\theta,U_r)\) for the simulated release and
\[
Y_{n,r}(\theta)=\sqrt n\{S_{n,r}(\theta)-\mu_n(\theta)\},
\]
so that \(\Exp Y_{n,r}(\theta)=0\) and \(\Cov\{Y_{n,r}(\theta)\}=n\Var_\theta(S_n)\).
The observed release has the law of \(S_{n,0}(\theta^\ast)\) for a seed \(U_0\) independent of the inference seeds \(U_1,\ldots,U_{R_n}\) and of the auxiliary seeds \(U_1',\ldots,U'_{R_n'}\).
Write \(\overline x_{n,\theta}\) and \(\widetilde\Sigma_{n,\theta}\) for the mean and the covariance, with divisor \(R_n\), of the \(R_n\) simulated releases at \(\theta\); the observed release is not included.
Throughout this supplement every matrix inverse in a comparison statistic is the Moore--Penrose pseudo-inverse, which equals the inverse when the matrix is nonsingular.
The convention is deterministic and is applied to every member of the cloud alike, so finite-sample validity is unaffected (Proposition~\ref{prop:conditional-validity}); on the events used below all relevant matrices are nonsingular, so the asymptotic statements are those of the main text.
When \(k=m\), the projected Mahalanobis statistic is the ordinary Mahalanobis quadratic \(n(z-\widehat\mu_{n,\theta})^\top(n\widehat\Sigma_{n,\theta})^{+}(z-\widehat\mu_{n,\theta})\) (Remark~\ref{rem:MH-just-identified}).
Let \(\mathcal N\) be a fixed closed ball around \(\theta^\ast\) contained in the interior of \(\Theta\).

\begin{assumption}[Simulator conditions]
\label{ass:simulator}
\begin{enumerate}[label=(S\arabic*),leftmargin=*]
\item \emph{Lipschitz dependence under common random numbers.}
There are measurable functions \(D_n\ge0\) such that, with \(D_{n,r}=D_n(U_r)\),
\[
\norm{Y_{n,r}(\theta)-Y_{n,r}(\theta')}\le\sqrt n\,D_{n,r}\norm{\theta-\theta'}
\qquad\text{for all }\theta,\theta'\in\mathcal N,
\]
and the same holds for the auxiliary draws.
\item \emph{Moments.}
For every \(s<\infty\), \(\sup_n\Exp D_{n,1}^s<\infty\) and \(\sup_n\sup_{\theta\in\mathcal N}\Exp\norm{Y_{n,1}(\theta)}^s<\infty\).
\item \emph{Local limit.}
For every deterministic sequence \(\theta_n\in\mathcal N\) with \(\theta_n\to\theta^\ast\), \(Y_{n,1}(\theta_n)\dto B\), where \(B\sim\Ell_k(0,\Sigma_\ast,g)\) satisfies the conditions of Assumption~\ref{ass:local-elliptical}.
Moreover \(\Sigma\) is locally Lipschitz on \(\mathcal N\), \(\Sigma_\ast\succ0\), and \(\sup_{\theta\in\mathcal N}\norm{n\Var_\theta(S_n)-\Sigma(\theta)}\le Cn^{-1/2}\).
\item \emph{Smooth binding function.}
\(\mu_n\) and \(\mu\) are twice continuously differentiable on \(\mathcal N\) with \(\sup_n\sup_{\mathcal N}(\norm{D^2\mu_n}+\norm{D^2\mu})<\infty\), \(J_\ast\) has full column rank, \(\sup_{\mathcal N}\sqrt n\norm{\mu_n-\mu}\to0\), and \(\sup_{\mathcal N}\norm{D\mu_n-D\mu}\le Cn^{-1/2}\).
\item \emph{Global conditions.}
The parameter space \(\Theta\) is compact, \(\mu\) is continuous and injective on \(\Theta\), and, for every \(s<\infty\),
\[
\sup_n\sup_{\theta\in\Theta}\sqrt n\norm{\mu_n(\theta)-\mu(\theta)}<\infty,
\qquad
\sup_n\Exp\sup_{\theta\in\Theta}\norm{Y_{n,1}(\theta)}^s<\infty .
\]
\end{enumerate}
\end{assumption}

\begin{assumption}[Simulation sizes and tuning]
\label{ass:tuning}
\begin{enumerate}[label=(M\arabic*),leftmargin=*]
\item \(R_n\to\infty\) and \(L_n^2/R_n\to0\).
\item For the Penalized Wald statistic: \(\lambda_n\le1\), \(M_n\le L_n\) and \eqref{eq:sec3-lambda-rates} hold; the direction is estimated as in Algorithm~\ref{alg:PW-statistic}, by central differences with step \(\varepsilon_n\) of the auxiliary-cloud mean and by the auxiliary-cloud covariance \(n\widehat\Sigma_{\mathrm{aux}}\), from \(R_n'\) auxiliary draws; and there is \(\gamma\in(0,1)\) with \(\varepsilon_n=o(\lambda_n^{1/2})\), \(\varepsilon_n\ge n^{-1/\gamma}\), \(\lambda_n\ge n^{-1/\gamma}\), \(R_n'\lambda_n\ge n^{\gamma}\) and \(M_n\ge n^{\gamma}\lambda_n^{-1/2}\).
\end{enumerate}
\end{assumption}

Condition (S1) asks that, with the seed held fixed, the simulated release depend on the parameter in a Lipschitz way, which is the case for smooth data generators followed by clamping and additive noise.
Conditions (S2)--(S4) are the usual moment, central limit and smoothness conditions, required along sequences of parameters.
Condition (S5) is identifiability on a compact parameter space together with a moment bound for the supremum of the centered release over the parameter space; empirical-process maximal inequalities give such bounds for releases built from averages (Proposition~\ref{prop:app-primitive-ls}).
All moments are required in (S2) and (S5) only for simplicity: each argument below uses finitely many, and the number needed depends on the polynomial rates in (M2).

\begin{theorem}[Technical conditions from simulator and tuning conditions]
\label{thm:app-primitive}
Let \(k=m\), and suppose that \(\theta^\ast\) is an interior point of \(\Theta\) and that Assumptions~\ref{ass:simulator} and the condition (M1) of Assumption~\ref{ass:tuning} hold.
Then:
\begin{enumerate}[label=(\alph*),leftmargin=*]
\item Assumptions~\ref{ass:local-elliptical}, \ref{ass:local-linearization} and~\ref{ass:cloud-approximation} hold, and Assumption~\ref{ass:MH-jacobian} is vacuous;
\item Assumption~\ref{ass:MH-cutoff} holds;
\item Assumption~\ref{ass:MH-localization} holds;
\item Assumption~\ref{ass:tail} holds for \(\mathcal A_n=\Gamma_{n,\alpha}^{\mathrm{MH}}\) with every \(\kappa<\infty\), and the scaled volumes \(n^{m/2}\Leb_m(\Gamma_{n,\alpha}^{\mathrm{MH}})\) are uniformly integrable.
\end{enumerate}
If in addition (M2) holds, then:
\begin{enumerate}[label=(\alph*),leftmargin=*,resume]
\item \(C(\cdot)\) is locally Lipschitz at \(\theta^\ast\), \eqref{eq:sec3-C-rate} holds, and Assumptions~\ref{ass:PW-rates}, \ref{ass:PW-technical} and~\ref{ass:PW-localization} hold;
\item the scaled target volumes \(n^{p/2}\Leb_p(\CI_{\beta,n}^{\mathrm{PW}})\) are uniformly integrable.
\end{enumerate}
Consequently, when \(k=m\), Lemmas~\ref{thm:MH-hausdorff} and~\ref{thm:PW-target-Hausdorff}, Theorems~\ref{thm:MH-optimal-cyl}, \ref{thm:MH-optimal}, \ref{thm:PW-localization}, \ref{thm:PW-optimal-lin}, \ref{thm:PW-optimal} and~\ref{thm:projection-cost}, and Corollaries~\ref{cor:MH-expected} and~\ref{cor:PW-expected} hold under Assumptions~\ref{ass:simulator} and~\ref{ass:tuning} alone.
\end{theorem}

The proof is in Supplement~\ref{app:primitive-proof}, after the lemmas below.

\subsection{Two exact facts about the rank construction}
\label{app:primitive-exact}

\begin{lemma}[Identifiability gives separation]
\label{lem:app-separation}
Under (S4) and (S5) there are constants \(c_1>0\) and \(\delta_0>0\) such that
\[
\norm{\mu(\theta)-\mu(\theta^\ast)}\ge c_1\min\{\norm{\theta-\theta^\ast},\delta_0\}
\qquad\text{for every }\theta\in\Theta .
\]
\end{lemma}

\begin{proof}
Let \(\sigma_0>0\) be the smallest singular value of \(J_\ast\), and choose \(\delta_0>0\) so that the closed ball of radius \(\delta_0\) about \(\theta^\ast\) lies in \(\mathcal N\) and \(\norm{J(\theta)-J_\ast}\le\sigma_0/2\) on it, which is possible by (S4).
For \(\norm{\theta-\theta^\ast}\le\delta_0\), \(\mu(\theta)-\mu(\theta^\ast)=\int_0^1J(\theta^\ast+t(\theta-\theta^\ast))\,dt\,(\theta-\theta^\ast)\), so \(\norm{\mu(\theta)-\mu(\theta^\ast)}\ge(\sigma_0/2)\norm{\theta-\theta^\ast}\).
The set \(\{\theta\in\Theta:\norm{\theta-\theta^\ast}\ge\delta_0\}\) is compact, and \(\theta\mapsto\norm{\mu(\theta)-\mu(\theta^\ast)}\) is continuous and, by injectivity, positive on it; let \(m_0>0\) be its minimum, or \(m_0=\infty\) if the set is empty.
The claim holds with \(c_1=\min\{\sigma_0/2,m_0/\delta_0\}\).
\end{proof}

\begin{lemma}[A bound on the empirical critical value that holds for every sample]
\label{lem:app-cutoff-bound}
Let \(Q_0,\ldots,Q_R\ge0\) have average at most \(\nu\), and let \(a=a_{R,\alpha}\). Then
\[
Q_{(R+2-a)}\le\frac{(R+1)\nu}{a}<\frac{\nu}{\alpha}.
\]
For the Mahalanobis statistic with \(k=m\), the average of the \(R+1\) augmented discrepancies at any candidate equals \(\operatorname{rank}(\widehat\Sigma_{n,\theta})\le m\); for the Penalized Wald statistic it is at most \(p+m\lambda_n\).
Consequently \(\widehat c_{n,\theta}^{\mathrm{MH}}<m/\alpha\) and \(\widehat c_{n,\theta}^{\mathrm{PW}}<(p+m\lambda_n)/\alpha\) for every \(n\), \(R\), candidate and sample.
\end{lemma}

\begin{proof}
At least \(a\) of the values are at least \(Q_{(R+2-a)}\), so \(aQ_{(R+2-a)}\le\sum_iQ_i\le(R+1)\nu\); and \(a=\lfloor\alpha(R+1)\rfloor+1>\alpha(R+1)\).
For the averages, let \(x_r=\sqrt n(Z_r-\widehat\mu_{n,\theta})\) for the members \(Z_0,\ldots,Z_R\) of the augmented cloud, so that \(A:=n\widehat\Sigma_{n,\theta}=(R+1)^{-1}\sum_rx_rx_r^\top\).
For a symmetric matrix \(E\), \((R+1)^{-1}\sum_rx_r^\top Ex_r=\operatorname{tr}(EA)\).
With \(E=A^{+}\) this is \(\operatorname{tr}(A^{+}A)=\operatorname{rank}(A)\le k=m\).
For the Wald part, \(E=\widehat C(\widehat C^\top A\widehat C)^{+}\widehat C^\top\) gives \(\operatorname{tr}\{(\widehat C^\top A\widehat C)^{+}\widehat C^\top A\widehat C\}=\operatorname{rank}(\widehat C^\top A\widehat C)\le p\), and the penalty adds \(\lambda_n\) times the Mahalanobis average.
\end{proof}

\begin{lemma}[The discrepancy of the observed release]
\label{lem:app-observed-member}
Fix a candidate \(\theta\), and let \(w=\sqrt n(S_n-\overline x_{n,\theta})\) and \(\Lambda=\lambda_{\max}(n\widetilde\Sigma_{n,\theta})\).
Then
\[
Q^{\mathrm{MH}}_{n,\theta}(S_n)\ge\varphi_R(\norm w^2/\Lambda),
\qquad
\varphi_R(t)=\frac{Rt}{R+1+t},
\]
with the conventions \(\varphi_R(\infty)=R\) and \(\varphi_R(0/0)=0\).
The same bound holds for the Wald discrepancy \(Q^{\mathrm W}_{n,\theta}(S_n)\), with \(w\) replaced by \(\widehat C_n^\top w\) and \(\Lambda\) by \(\lambda_{\max}(\widehat C_n^\top n\widetilde\Sigma_{n,\theta}\widehat C_n)\).
\end{lemma}

\begin{proof}
Write \(v=S_n-\overline x_{n,\theta}\).
The augmented mean is \(\widehat\mu_{n,\theta}=\overline x_{n,\theta}+v/(R+1)\), and expanding the augmented covariance around it gives
\[
(R+1)\widehat\Sigma_{n,\theta}=R\widetilde\Sigma_{n,\theta}+\frac{R}{(R+1)^2}vv^\top+\frac{R^2}{(R+1)^2}vv^\top
=R\widetilde\Sigma_{n,\theta}+\frac{R}{R+1}vv^\top .
\]
Hence \(A:=n\widehat\Sigma_{n,\theta}=\{R/(R+1)\}\{n\widetilde\Sigma_{n,\theta}+ww^\top/(R+1)\}\) and \(x:=\sqrt n(S_n-\widehat\mu_{n,\theta})=\{R/(R+1)\}w\).
The vector \(x\) is one of the centered members of the cloud, so it lies in the range of \(A=(R+1)^{-1}\sum_rx_rx_r^\top\); for such a vector, expanding in the eigenvectors of \(A\) with positive eigenvalues gives \(x^\top A^{+}x\ge\norm x^2/\lambda_{\max}(A)\), and \(x=0\) if \(A=0\).
Since \(\lambda_{\max}(A)\le\{R/(R+1)\}\{\Lambda+\norm w^2/(R+1)\}\),
\[
Q^{\mathrm{MH}}_{n,\theta}(S_n)=x^\top A^{+}x
\ge\frac{\{R/(R+1)\}^2\norm w^2}{\{R/(R+1)\}\{\Lambda+\norm w^2/(R+1)\}}
=\frac{R\norm w^2}{(R+1)\Lambda+\norm w^2},
\]
which is \(\varphi_R(\norm w^2/\Lambda)\) with the stated conventions.
The Wald discrepancy is the Mahalanobis discrepancy, with pseudo-inverse, of the projected cloud \(\widehat C_n^\top Z_0,\ldots,\widehat C_n^\top Z_R\), whose simulated-member mean and covariance are \(\widehat C_n^\top\overline x_{n,\theta}\) and \(\widehat C_n^\top \widetilde\Sigma_{n,\theta}\widehat C_n\), so the same algebra applies.
\end{proof}

\begin{corollary}[Which candidates can be accepted]
\label{cor:app-accept-region}
Let \(\varsigma\in(0,1]\), \(\nu>0\), \(A_\ast=\nu/(\alpha\varsigma)\) and \(R\ge2A_\ast+1\).
Suppose a comparison statistic has augmented average at most \(\nu\) and satisfies \(Q_{n,\theta}(S_n)\ge\varsigma\varphi_R(t_\theta)\) for some \(t_\theta\in[0,\infty]\).
If \(t_\theta\ge2A_\ast\), then \(Q_{n,\theta}(S_n)-\widehat c_{n,\theta}\ge g_R:=\nu/\alpha-(R+1)\nu/a_{R,\alpha}>0\), so \(\theta\) is rejected.
If \(\theta\) is accepted, then \(t_\theta<2A_\ast\).
\end{corollary}

\begin{proof}
\(\varphi_R\) is increasing, and \(\varphi_R(2A_\ast)=2A_\ast R/(R+1+2A_\ast)\ge A_\ast\) because \(R\ge2A_\ast+1\).
So \(t_\theta\ge2A_\ast\) gives \(Q_{n,\theta}(S_n)\ge\varsigma A_\ast=\nu/\alpha\), while \(\widehat c_{n,\theta}\le(R+1)\nu/a_{R,\alpha}\) by Lemma~\ref{lem:app-cutoff-bound}; and \(g_R>0\) because \(a_{R,\alpha}>\alpha(R+1)\).
The last statement is the contrapositive, by \eqref{eq:acceptance-Q}.
\end{proof}

Lemmas~\ref{lem:app-cutoff-bound} and~\ref{lem:app-observed-member} hold for every sample: the empirical critical value is bounded by a constant, and the observed release cannot be accepted when it is far from the simulated cloud relative to the spread of that cloud.
Localization therefore reduces to a property of the simulator.

\begin{proposition}[Localization and tail bounds from separation]
\label{prop:app-localization-derived}
Let \(k=m\), let (S4) and (S5) hold, and let \(c_1,\delta_0\) be as in Lemma~\ref{lem:app-separation}.
Put \(\Lambda_n=\sup_{\theta\in\Theta}\lambda_{\max}(n\widetilde\Sigma_{n,\theta})\), \(E_n=\sup_{\theta\in\Theta}\sqrt n\norm{\overline x_{n,\theta}-\mu(\theta)}\),
\[
\Xi_n=(2m\Lambda_n/\alpha)^{1/2}+\norm{B_n}+E_n,
\qquad
\Xi_n^{\mathrm{PW}}=\{2(p+m)\Lambda_n/\alpha\}^{1/2}+\norm{B_n}+E_n,
\]
and \(\rho_n(\theta)=\sqrt n\norm{\theta-\theta^\ast}\).
\begin{enumerate}[label=(\roman*),leftmargin=*]
\item If \(R_n\ge2m/\alpha+1\), every \(\theta\in\Theta\) with \(c_1\min\{\rho_n(\theta),\delta_0\sqrt n\}>\Xi_n\) satisfies \(Q^{\mathrm{MH}}_{n,\theta}(S_n)-\widehat c^{\mathrm{MH}}_{n,\theta}\ge g_{R_n}>0\).
\item If \(R_n\lambda_n\ge2(p+m)/\alpha+1\), every \(\theta\in\Theta\) with \(c_1\min\{\rho_n(\theta),\delta_0\sqrt n\}>\lambda_n^{-1/2}\Xi_n^{\mathrm{PW}}\) satisfies \(Q^{\mathrm{PW}}_{n,\theta}(S_n)-\widehat c^{\mathrm{PW}}_{n,\theta}\ge g'_{R_n}>0\), where \(g'_{R}=\nu/\alpha-(R+1)\nu/a_{R,\alpha}\) with \(\nu=p+m\lambda_n\).
\item For every \(s<\infty\), \(\sup_n\Exp\{\Xi_n^s+(\Xi_n^{\mathrm{PW}})^s\}<\infty\).
\end{enumerate}
\end{proposition}

\begin{proof}
(i) Since \(w(\theta)=\sqrt n(S_n-\overline x_{n,\theta})=B_n-\sqrt n\{\mu(\theta)-\mu_\ast\}-\sqrt n\{\overline x_{n,\theta}-\mu(\theta)\}\), Lemma~\ref{lem:app-separation} gives
\[
\norm{w(\theta)}\ge c_1\min\{\rho_n(\theta),\delta_0\sqrt n\}-\norm{B_n}-E_n>(2m\Lambda_n/\alpha)^{1/2}
\]
under the stated condition, so \(\norm{w(\theta)}^2/\lambda_{\max}(n\widetilde\Sigma_{n,\theta})>2m/\alpha\).
Lemmas~\ref{lem:app-cutoff-bound} and~\ref{lem:app-observed-member} and Corollary~\ref{cor:app-accept-region}, with \(\varsigma=1\) and \(\nu=m\), give the claim.

(ii) The Wald part is nonnegative, so \(Q^{\mathrm{PW}}_{n,\theta}(S_n)\ge\lambda_nQ^{\mathrm{MH}}_{n,\theta}(S_n)\ge\lambda_n\varphi_R(t_\theta)\) with \(t_\theta=\norm{w(\theta)}^2/\lambda_{\max}(n\widetilde\Sigma_{n,\theta})\), and the augmented average is at most \(\nu=p+m\lambda_n\le p+m\).
Apply Corollary~\ref{cor:app-accept-region} with \(\varsigma=\lambda_n\); then \(A_\ast\le(p+m)/(\alpha\lambda_n)\), and \(R_n\ge2A_\ast+1\) holds because \(R_n\lambda_n\ge2(p+m)/\alpha+1\) and \(\lambda_n\le1\).
Under the stated condition, \(\norm{w(\theta)}>\lambda_n^{-1/2}\{2(p+m)\Lambda_n/\alpha\}^{1/2}\), because \(\lambda_n^{-1/2}\ge1\); hence \(t_\theta>2(p+m)/(\alpha\lambda_n)\ge2A_\ast\).

(iii) Let \(Z_r=\sup_{\theta\in\Theta}\norm{Y_{n,r}(\theta)}\) for \(r=0,1,\ldots,R_n\).
A covariance is unchanged by a common shift, so \(\operatorname{tr}(n\widetilde\Sigma_{n,\theta})=R^{-1}\sum_r\norm{Y_{n,r}(\theta)-\overline Y_n(\theta)}^2\le R^{-1}\sum_r\norm{Y_{n,r}(\theta)}^2\), where \(\overline Y_n\) is the average over \(r\ge1\); hence \(\Lambda_n\le R^{-1}\sum_rZ_r^2\).
Next, \(\sqrt n\{\overline x_{n,\theta}-\mu(\theta)\}=\overline Y_n(\theta)+\sqrt n\{\mu_n(\theta)-\mu(\theta)\}\), so \(E_n\le R^{-1}\sum_rZ_r+C_\mu\) with \(C_\mu=\sup_n\sup_\Theta\sqrt n\norm{\mu_n-\mu}<\infty\).
Finally \(B_n=Y_{n,0}(\theta^\ast)+\sqrt n\{\mu_n(\theta^\ast)-\mu(\theta^\ast)\}\), so \(\norm{B_n}\le Z_0+C_\mu\).
For \(s\ge2\), Jensen's inequality gives \(\Exp(R^{-1}\sum_rZ_r^2)^{s/2}\le\Exp Z_1^s\) and \(\Exp(R^{-1}\sum_rZ_r)^s\le\Exp Z_1^s\), which are bounded uniformly in \(n\) by (S5); the bound \((x+y+z)^s\le3^{s-1}(x^s+y^s+z^s)\) completes the proof.
\end{proof}

\subsection{Maximal inequalities on nets}
\label{app:primitive-maximal}

The local statements require uniformity over balls of the local parameter whose radius grows with \(n\).
We obtain it from finite nets, using three standard inequalities: the moment inequality of Marcinkiewicz and Zygmund \citep{gut2013probability}, the inequality of Dvoretzky, Kiefer and Wolfowitz with the constant of \citet{massart1990tight}, and Hoeffding's inequality \citep{hoeffding1963probability}.
Let \(X_1,\ldots,X_R\in\R^d\) be i.i.d.\ with mean zero, and let \(s\ge2\).
Applying the scalar inequality of Marcinkiewicz and Zygmund to each coordinate and using the elementary bounds
\[
\norm x^s\le d^{s/2-1}\sum_{j=1}^d\abs{x_j}^s,
\qquad
\Bigl(\sum_{r=1}^Ra_r\Bigr)^{s/2}\le R^{s/2-1}\sum_{r=1}^Ra_r^{s/2}\quad(a_r\ge0),
\]
we obtain
\begin{equation}
\label{eq:app-MZ}
\Exp\Bigl\|\sum_{r=1}^RX_r\Bigr\|^s\le d^{s/2}B_sR^{s/2}\Exp\norm{X_1}^s,
\end{equation}
with \(B_s\) the constant of the scalar inequality.

\begin{lemma}[Maximal inequality on a net]
\label{lem:app-net-maximal}
Let \(K\subset\R^m\) be a closed ball of radius \(L\ge1\), and let \(\varepsilon\in(0,1]\).
Let \(X_1(h),\ldots,X_R(h)\), \(h\in K\), be random fields with values in \(\R^d\), i.i.d.\ over \(r\), with \(\Exp X_1(h)=0\) and \(\Exp\norm{X_1(h)}^s\le\kappa_s\) for all \(h\) and some \(s\ge2\), and with \(\norm{X_r(h)-X_r(h')}\le D_r\norm{h-h'}\), where \(\Exp D_1\le\delta_1\).
Then, for every \(\eta>0\),
\[
\Prob\Bigl(\sup_{h\in K}\Bigl\|R^{-1}\sum_{r=1}^RX_r(h)\Bigr\|>2\eta\Bigr)
\le\Bigl(\frac{3L}{\varepsilon}\Bigr)^md^{s/2}B_s\kappa_sR^{-s/2}\eta^{-s}+\frac{\varepsilon\delta_1}{\eta}.
\]
\end{lemma}

\begin{proof}
A maximal \(\varepsilon\)-separated subset \(\mathcal G\) of \(K\) has at most \((3L/\varepsilon)^m\) points, because the balls of radius \(\varepsilon/2\) about its points are disjoint and lie in a ball of radius \(L+\varepsilon/2\le3L/2\); every \(h\in K\) is within \(\varepsilon\) of \(\mathcal G\).
For such \(h\) and its nearest \(g\in\mathcal G\), \(\norm{R^{-1}\sum_rX_r(h)}\le\norm{R^{-1}\sum_rX_r(g)}+\varepsilon R^{-1}\sum_rD_r\).
Markov's inequality with \eqref{eq:app-MZ} bounds the probability that \(\max_{g\in\mathcal G}\norm{R^{-1}\sum_rX_r(g)}>\eta\) by the first term, and Markov's inequality bounds the probability that \(\varepsilon R^{-1}\sum_rD_r>\eta\) by the second.
\end{proof}

\begin{lemma}[Uniform convergence of empirical score distributions]
\label{lem:app-uniform-edf}
Let \(R_n\to\infty\) and \(K_n=\{h:\norm h\le\ell_n\}\), where \(\ell_n\ge1\) and \(\log\ell_n=o(R_n)\).
For each \(n\) let \(X_1(h),\ldots,X_{R_n}(h)\), \(h\in K_n\), be random fields with values in \(\R^k\), with nonnegative random variables \(D_1,\ldots,D_{R_n}\), such that the pairs \((X_r,D_r)\) are i.i.d.\ over \(r\), \(\norm{X_r(h)-X_r(h')}\le D_r\norm{h-h'}\), \(\sup_n\Exp D_1<\infty\), \(\sup_n\sup_{h\in K_n}\Exp\norm{X_1(h)}^2<\infty\), and \(X_1(h_n)\dto B\) for every sequence \(h_n\in K_n\).
Let \(A\) be a fixed symmetric \(k\times k\) matrix for which \(F(x)=\Prob(B^\top AB\le x)\) is continuous, and let \(A_n(h)\) and \(m_n(h)\) be random, symmetric and vector-valued respectively, with \(\sup_{h\in K_n}\norm{A_n(h)-A}\pto0\) and \(\sup_{h\in K_n}\norm{m_n(h)}\pto0\).
Put \(q_r(h)=\{X_r(h)-m_n(h)\}^\top A_n(h)\{X_r(h)-m_n(h)\}\) and \(\widehat F_h(x)=R_n^{-1}\sum_r\ind\{q_r(h)\le x\}\).
Then \(\sup_{h\in K_n}\sup_x\abs{\widehat F_h(x)-F(x)}\pto0\).
\end{lemma}

\begin{proof}
\emph{Step 1.} Let \(\xi_r(h)=X_r(h)^\top AX_r(h)\) and \(G_{n,h}(x)=\Prob\{\xi_1(h)\le x\}\). We claim that
\[
\sup_{h\in K_n}\sup_x\abs{G_{n,h}(x)-F(x)}\to0 .
\]
If not, there are \(\eta>0\), infinitely many \(n\), and points \(h_n\in K_n\) at which the inner supremum exceeds \(\eta\).
Complete \((h_n)\) arbitrarily to a sequence in \(K_n\).
Then \(X_1(h_n)\dto B\), hence \(\xi_1(h_n)\dto B^\top AB\), and P\'olya's theorem gives uniform convergence of the distribution functions along the whole sequence, a contradiction.

\emph{Step 2.} Fix \(\eta\in(0,1)\).
Choose \(K\ge1\) with \(\sup_n\Prob(D_1>K)\le\eta\) and \(\sup_n\sup_h\Prob\{\norm{X_1(h)}>K\}\le\eta\), and put \(\varepsilon=\min\{1,\eta/(3K^2(\norm A+1))\}\).
Let \(\mathcal G_n\) be an \(\varepsilon\)-net of \(K_n\) with at most \((3\ell_n/\varepsilon)^m\) points.
By the inequality of Dvoretzky, Kiefer and Wolfowitz, for each \(g\in\mathcal G_n\) the empirical distribution function of \(\xi_1(g),\ldots,\xi_R(g)\) is within \(\eta\) of \(G_{n,g}\) except with probability \(2e^{-2R\eta^2}\); by Hoeffding's inequality, the fraction of \(r\) with \(\norm{X_r(g)}>K\) is at most \(2\eta\) except with probability \(e^{-2R\eta^2}\), and the same holds for the fraction with \(D_r>K\).
Since \(\log\abs{\mathcal G_n}=O(1+\log\ell_n)=o(R_n)\), all these bounds hold simultaneously over \(\mathcal G_n\) with probability tending to one.
Choose \(\delta\in(0,1]\) so small that \(\delta(2K+1)^2+4K\norm A\delta+\norm A\delta^2\le\eta\), and let \(\Omega_n\) be the event on which, in addition, \(\sup_h\norm{A_n(h)-A}\le\delta\) and \(\sup_h\norm{m_n(h)}\le\delta\); then \(\Prob(\Omega_n)\to1\).

\emph{Step 3.} On \(\Omega_n\), fix \(h\in K_n\) and \(g\in\mathcal G_n\) with \(\norm{h-g}\le\varepsilon\), and call \(r\) good if \(D_r\le K\) and \(\norm{X_r(g)}\le K\); at most \(4\eta R\) indices are bad.
For good \(r\), \(\norm{X_r(h)}\le2K\),
\[
\abs{\xi_r(h)-\xi_r(g)}\le\norm A\{\norm{X_r(h)}+\norm{X_r(g)}\}\norm{X_r(h)-X_r(g)}\le3K^2\norm A\varepsilon\le\eta,
\]
and
\[
\abs{q_r(h)-\xi_r(h)}\le\norm{A_n-A}(\norm{X_r(h)}+\norm{m_n})^2+2\norm A\norm{m_n}\norm{X_r(h)}+\norm A\norm{m_n}^2\le\eta .
\]
Hence, for every \(x\), \(\widehat F_h(x)\) lies between \(R^{-1}\sum_r\ind\{\xi_r(g)\le x-2\eta\}-4\eta\) and \(R^{-1}\sum_r\ind\{\xi_r(g)\le x+2\eta\}+4\eta\).

\emph{Step 4.} On \(\Omega_n\) the two empirical distribution functions of Step~3 are within \(\eta\) of \(G_{n,g}\), and \(G_{n,g}\) is uniformly close to \(F\) by Step~1.
With \(\omega_F(t)=\sup_x\{F(x+t)-F(x)\}\), which tends to zero as \(t\to0\) because \(F\) is a continuous distribution function, we obtain \(\sup_h\sup_x\abs{\widehat F_h(x)-F(x)}\le5\eta+\omega_F(2\eta)+o(1)\) on \(\Omega_n\).
Since \(\eta\) is arbitrary and \(\Prob(\Omega_n)\to1\), the claim follows.
\end{proof}

\subsection{The cloud, the cutoffs and the direction}
\label{app:primitive-local}

\begin{proposition}[Uniform cloud approximation]
\label{prop:app-cloud-derived}
Under (S1)--(S4) and (M1), Assumption~\ref{ass:cloud-approximation} holds.
\end{proposition}

\begin{proof}
For \(\norm h\le L_n\) write \(\theta=\theta_n(h)\); for large \(n\) all such \(\theta\) lie in \(\mathcal N\), since \(L_n/\sqrt n\to0\).
Put \(X_r(h)=Y_{n,r}(\theta_n(h))\) for \(r\ge1\); by (S1), \(\norm{X_r(h)-X_r(h')}\le D_{n,r}\norm{h-h'}\), and by (S2) all moments of \(X_1(h)\) and \(D_{n,1}\) are bounded uniformly in \(n\) and \(h\).

\emph{Mean.} With \(\overline X=R^{-1}\sum_{r\ge1}X_r\),
\[
\sqrt n\{\widehat\mu_{n,\theta}-\mu(\theta)\}
=\frac{R}{R+1}\overline X(h)+\frac{R}{R+1}\sqrt n\{\mu_n(\theta)-\mu(\theta)\}+\frac{1}{R+1}\sqrt n\{S_n-\mu(\theta)\}.
\]
The second term tends to zero uniformly by (S4).
For the third, \(\sqrt n\{S_n-\mu(\theta)\}=B_n-\sqrt n\{\mu(\theta_n(h))-\mu_\ast\}\), the second part is at most \(C\norm h\le CL_n\) because \(\mu\) is Lipschitz on \(\mathcal N\), and \(B_n=O_P(1)\) by (S3) and (S4); so the third term is \(O_P(L_n/R_n)=o_P(1)\).
For the first, apply Lemma~\ref{lem:app-net-maximal} with any \(s>m\), \(L=L_n\) and mesh \(R_n^{-(s-m)/(4m)}\).
Since \(L_n^m=o(R_n^{m/2})\), the first term of the bound is \(o(R_n^{(m-s)/4})\to0\), and the second is \(O\{R_n^{-(s-m)/(4m)}\}\to0\).
Hence \(\sup_h\norm{\overline X(h)}=o_P(1)\) and the mean statement holds.

\emph{Covariance.} By the identity in the proof of Lemma~\ref{lem:app-observed-member},
\[
n\widehat\Sigma_{n,\theta}-\Sigma(\theta)
=\frac{R}{R+1}\{n\widetilde\Sigma_{n,\theta}-\Sigma(\theta)\}-\frac{\Sigma(\theta)}{R+1}+\frac{R}{(R+1)^2}ww^\top,
\]
with \(w=\sqrt n(S_n-\overline x_{n,\theta})\).
Uniformly in \(h\), \(\norm w\le\norm{B_n}+CL_n+\norm{\overline X(h)}+\sqrt n\norm{\mu_n-\mu}=O_P(L_n)\), so the last term is \(O_P(L_n^2/R_n)=o_P(1)\), and the middle term is \(O(R_n^{-1})\).
Since a covariance is unchanged by a shift, \(n\widetilde\Sigma_{n,\theta}=R^{-1}\sum_rX_rX_r^\top-\overline X\,\overline X^\top\), and \(\overline X\,\overline X^\top=o_P(1)\) uniformly.
The matrix fields \(V_r(h)=X_r(h)X_r(h)^\top-\Exp X_1(h)X_1(h)^\top\) have mean zero and bounded moments of every order.
With \(\kappa_2=\sup_{n,h}\Exp\norm{X_1(h)}^2\) and \(\delta_2=\sup_n\Exp D_{n,1}^2\), they satisfy \(\norm{V_r(h)-V_r(h')}\le D'_r\norm{h-h'}\) with
\[
D'_r=2\{\norm{X_r(0)}+D_{n,r}L_n\}D_{n,r}+2(\kappa_2\delta_2)^{1/2},
\]
because \(\norm{X_r(h)}\le\norm{X_r(0)}+D_{n,r}L_n\) on the ball and by the Cauchy--Schwarz inequality for the expectation; thus \(\Exp D'_1\le C(1+L_n)\).
Apply Lemma~\ref{lem:app-net-maximal} with \(d=k^2\), exponent \(s/2\) for some \(s>4m\), and mesh \(L_n^{-1}R_n^{-\vartheta}\), where \(\vartheta=(s-4m)/(8m)\).
The first term of the bound is at most \(CL_n^{2m}R_n^{m\vartheta-s/4}=o(R_n^{(4m-s)/8})\to0\), and the second is \(O(R_n^{-\vartheta})\to0\).
Finally \(\norm{\Exp X_1(h)X_1(h)^\top-\Sigma(\theta_n(h))}=\norm{n\Var_\theta(S_n)-\Sigma(\theta)}\le Cn^{-1/2}\) by (S3), and \(\Sigma\) is bounded on \(\mathcal N\).
\end{proof}

\begin{proposition}[Empirical cutoffs and conditioning]
\label{prop:app-cutoff-derived}
Let \(k=m\) and suppose (S1)--(S4) and (M1) hold.
Then Assumption~\ref{ass:MH-cutoff} holds.
If, in addition, \(\sup_{\theta\in\Theta_n^{\mathrm{PW}}}\norm{\widehat C_n(\theta)-C(\theta)}=o_P(1)\) and \(M_n\le L_n\), then \eqref{eq:app-PW-conditioning}, \eqref{eq:app-PW-Gram} and \eqref{eq:app-Wald-EDF} hold.
\end{proposition}

\begin{proof}
For \(\norm h\le L_n\) let \(X_r(h)=\sqrt n\{S_{n,r}(\theta_n(h))-\mu(\theta_n(h))\}=Y_{n,r}(\theta_n(h))+\sqrt n\{\mu_n-\mu\}(\theta_n(h))\).
By (S1) and (S4), \(\norm{X_r(h)-X_r(h')}\le(D_{n,r}+Cn^{-1/2})\norm{h-h'}\), its moments are bounded by (S2) and (S4), and for every sequence \(h_n\) in the ball, \(\theta_n(h_n)\to\theta^\ast\), so \(X_1(h_n)\dto B\) by (S3) and (S4).
The realized discrepancy of a simulated member is
\[
Q^{\mathrm{MH}}_{n,\theta}(S_{n,r}(\theta))=\{X_r(h)-m_n(h)\}^\top A_n(h)\{X_r(h)-m_n(h)\},
\]
with \(m_n(h)=\sqrt n\{\widehat\mu_{n,\theta}-\mu(\theta)\}\) and \(A_n(h)=(n\widehat\Sigma_{n,\theta})^{+}\).
By Proposition~\ref{prop:app-cloud-derived}, \(\sup_h\norm{m_n(h)}=o_P(1)\) and \(\sup_h\norm{n\widehat\Sigma_{n,\theta}-\Sigma(\theta)}=o_P(1)\); since \(\Sigma\) is continuous with \(\Sigma_\ast\succ0\) and the ball shrinks to \(\theta^\ast\), \(n\widehat\Sigma_{n,\theta}\) is nonsingular for all such \(\theta\) with probability tending to one, and \(\sup_h\norm{A_n(h)-\Sigma_\ast^{-1}}=o_P(1)\) by continuity of inversion.
With \(A=\Sigma_\ast^{-1}\), \(F\) is the distribution function \(F_m\) of \(B^\top\Sigma_\ast^{-1}B\), which is continuous by Assumption~\ref{ass:local-elliptical}.
Lemma~\ref{lem:app-uniform-edf} with \(\ell_n=L_n\), for which \(\log L_n=o(R_n)\), gives \eqref{eq:app-MH-EDF}.

For the second statement, restrict to \(\norm h\le M_n\).
The direction consistency, continuity of \(C\) and \(\sup_h\norm{n\widehat\Sigma_{n,\theta}-\Sigma_\ast}=o_P(1)\) give \(\widehat C_n^\top n\widehat\Sigma_{n,\theta}\widehat C_n\to C_\ast^\top\Sigma_\ast C_\ast=\Ieff\succ0\) uniformly in probability, which yields \eqref{eq:app-PW-conditioning} and \eqref{eq:app-PW-Gram} with \(\underline c=\min\{\lambda_{\min}(\Sigma_\ast),\lambda_{\min}(\Ieff)\}/2\) and \(\overline c=2\lambda_{\max}(\Sigma_\ast)\).
The realized Wald discrepancy of a simulated member is \(\{X_r-m_n\}^\top A^{\mathrm W}_n\{X_r-m_n\}\) with \(A^{\mathrm W}_n=\widehat C_n(\widehat C_n^\top n\widehat\Sigma_{n,\theta}\widehat C_n)^{+}\widehat C_n^\top\to A^{\mathrm W}=C_\ast\Ieff^{-1}C_\ast^\top\) uniformly in probability, and \(B^\top A^{\mathrm W}B=\norm{\Ieff^{-1/2}C_\ast^\top B}^2\) has the continuous distribution function \(F_p\).
Lemma~\ref{lem:app-uniform-edf} with \(\ell_n=M_n\) gives \eqref{eq:app-Wald-EDF}.
\end{proof}

\begin{proposition}[The estimated direction]
\label{prop:app-direction-derived}
Under (S1)--(S4) and (M2), \(C(\cdot)\) is locally Lipschitz at \(\theta^\ast\), and for every \(\eta>0\) and \(t<\infty\),
\[
\Prob\Bigl(\sup_{\theta\in\Theta_n^{\mathrm{PW}}}\norm{\widehat C_n(\theta)-C(\theta)}>\eta\lambda_n^{1/2}\Bigr)=O(n^{-t});
\]
in particular \eqref{eq:sec3-C-rate} holds.
\end{proposition}

\begin{proof}
The map \(\Upsilon(S,J)=S^{-1}\{I_k-J_\eta(J_\eta^\top S^{-1}J_\eta)^{-1}J_\eta^\top S^{-1}\}J_\beta\) is infinitely differentiable on the open set of pairs with \(S\succ0\) and \(J_\eta\) of full column rank, which contains \((\Sigma_\ast,J_\ast)\) by Lemma~\ref{lem:identification}.
Fix a compact neighborhood \(\mathcal U\) of \((\Sigma_\ast,J_\ast)\) in that set, on which \(\Upsilon\) is Lipschitz with constant \(L_\Upsilon\) and bounded by \(C_\Upsilon\).
Since \(C(\theta)=\Upsilon(\Sigma(\theta),J(\theta))\) and \(\Sigma\) and \(J\) are locally Lipschitz by (S3) and (S4), \(C\) is locally Lipschitz at \(\theta^\ast\).
Algorithm~\ref{alg:PW-statistic} sets \(\widehat C_n(\theta)=\Upsilon(\widehat S(\theta),\widehat J(\theta))\) with \(\widehat S(\theta)=n\widehat\Sigma_{\mathrm{aux}}(\theta)\) and \(\widehat J(\theta)\) the central differences of the auxiliary mean.
It therefore suffices to show that \(\sup_{\theta\in\Theta_n^{\mathrm{PW}}}\{\norm{\widehat S(\theta)-\Sigma(\theta)}+\norm{\widehat J(\theta)-J(\theta)}\}\le\eta\lambda_n^{1/2}\) except with probability \(O(n^{-t})\): for large \(n\), \((\Sigma(\theta),J(\theta))\) then lies in a smaller compact neighborhood for every \(\theta\in\Theta_n^{\mathrm{PW}}\), the perturbed pair lies in \(\mathcal U\), and \(\norm{\widehat C_n(\theta)-C(\theta)}\le2L_\Upsilon\eta\lambda_n^{1/2}\).

Write \(Y'_j(\theta)\) for the centered, rescaled auxiliary releases and \(D'_j\) for their Lipschitz constants from (S1).
For the \(l\)th column of \(\widehat J\),
\[
\begin{aligned}
\widehat J(\theta)e_l-J(\theta)e_l
&=\Bigl[\frac{\mu_n(\theta+\varepsilon_ne_l)-\mu_n(\theta-\varepsilon_ne_l)}{2\varepsilon_n}-D\mu_n(\theta)e_l\Bigr]\\
&\quad +(D\mu_n-D\mu)(\theta)e_l
+\frac{1}{R'_n}\sum_{j=1}^{R'_n}V_{jl}(\theta).
\end{aligned}
\]
with \(V_{jl}(\theta)=\{Y'_j(\theta+\varepsilon_ne_l)-Y'_j(\theta-\varepsilon_ne_l)\}/(2\varepsilon_n\sqrt n)\).
By (S4) the first two terms are \(O(\varepsilon_n)+O(n^{-1/2})=o(\lambda_n^{1/2})\), because \(\varepsilon_n=o(\lambda_n^{1/2})\) and \(n\lambda_n\to\infty\).
The \(V_{jl}\) have mean zero, \(\norm{V_{jl}(\theta)}\le D'_j\) by (S1), and, as fields in the local parameter \(h\) with \(\theta=\theta_n(h)\), they are Lipschitz with constant \(D'_j/(\varepsilon_n\sqrt n)\).
Apply Lemma~\ref{lem:app-net-maximal} on the ball of radius \(M_n\le\sqrt n\) with mesh \(n^{-t'}\) and threshold \(\eta\lambda_n^{1/2}/2\).
The first term of the bound is at most \(C(3\sqrt n\,n^{t'})^m(R'_n\lambda_n)^{-s/2}\le Cn^{m(1/2+t')-\gamma s/2}\), and the second is at most \(Cn^{-t'}/(\varepsilon_n\sqrt n\lambda_n^{1/2})\le Cn^{-t'+3/(2\gamma)}\); both are \(O(n^{-t})\) for \(t'\) and then \(s\) large enough.
For the covariance, \(\widehat S(\theta)-\Sigma(\theta)=\{\widehat S(\theta)-\Cov Y'_1(\theta)\}+\{n\Var_\theta(S_n)-\Sigma(\theta)\}\); the second term is \(O(n^{-1/2})=o(\lambda_n^{1/2})\) by (S3).
The first equals \(R'^{-1}_n\sum_j\{Y'_jY'^\top_j-\Exp Y'_1Y'^\top_1\}-\overline Y'\,\overline Y'^\top\), and both parts are handled by Lemma~\ref{lem:app-net-maximal} exactly as in the proof of Proposition~\ref{prop:app-cloud-derived}, now with threshold \(\eta\lambda_n^{1/2}\), Lipschitz constants of mean \(O(M_n)\), and mesh \(n^{-t'}\); the resulting bounds are \(O(n^{-t})\) by the same choice of \(t'\) and \(s\).
\end{proof}

\begin{proposition}[Uniform integrability of the Penalized Wald target volumes]
\label{prop:app-PW-UI}
Let \(k=m\) and suppose that Assumptions~\ref{ass:simulator} and~\ref{ass:tuning} hold.
Then \(\sup_n\Exp\{n^{p/2}\Leb_p(\CI_{\beta,n}^{\mathrm{PW}})\}^{1+\delta}<\infty\) for every \(\delta>0\).
\end{proposition}

\begin{proof}
Let \(V_n=n^{p/2}\Leb_p(\CI_{\beta,n}^{\mathrm{PW}})\) and let \(T_\beta\) be the projection of \(\Theta\) onto the target coordinates, a bounded set; then \(V_n\le n^{p/2}\Leb_p(T_\beta)\), and \(V_n\le\omega_p(\rho^\beta_n)^p\) with \(\rho^\beta_n=\sqrt n\sup\{\norm{\beta-\beta^\ast}:\beta\in\CI_{\beta,n}^{\mathrm{PW}}\}\).
For large \(n\), \(R_n\lambda_n\ge L_n^2\lambda_n\ge M_n^2\lambda_n\to\infty\), so Proposition~\ref{prop:app-localization-derived}(ii) applies.

Let \(\mathcal E_1=\{\Xi_n^{\mathrm{PW}}\le c_1n^{\gamma/2}\}\).
Since \(n^{\gamma}\lambda_n^{-1/2}\le M_n=o(\sqrt n)\), on \(\mathcal E_1\) and for large \(n\) every accepted \(\theta\) satisfies \(\rho_n(\theta)\le\lambda_n^{-1/2}\Xi_n^{\mathrm{PW}}/c_1\le M_n\), so the accepted region lies in \(\Theta_n^{\mathrm{PW}}\).
Let \(\mathcal E_2\) be the event of Proposition~\ref{prop:app-direction-derived} on which \(\sup_{\Theta_n^{\mathrm{PW}}}\norm{\widehat C_n-C}\le\eta_0\lambda_n^{1/2}\) and the perturbed pairs lie in \(\mathcal U\), so that \(\norm{\widehat C_n(\theta)}\le C_\Upsilon\); here \(\eta_0>0\) is fixed.
By Markov's inequality and Proposition~\ref{prop:app-localization-derived}(iii), \(\Prob(\mathcal E_1^c)=O(n^{-t})\) for every \(t\), and \(\Prob(\mathcal E_2^c)=O(n^{-t})\) by Proposition~\ref{prop:app-direction-derived}.

On \(\mathcal E_1\cap\mathcal E_2\), let \(\theta=\theta_n(h)\), \(h=(b,e)\), be accepted, and let \(\rho=\norm h\).
Since \(Q^{\mathrm W}_{n,\theta}(S_n)\le Q^{\mathrm{PW}}_{n,\theta}(S_n)\le\widehat c^{\mathrm{PW}}_{n,\theta}<(p+m)/\alpha\), Lemma~\ref{lem:app-observed-member} for the Wald discrepancy and the argument of Corollary~\ref{cor:app-accept-region} with \(\varsigma=1\) and \(\nu=p+m\) give \(\norm{\widehat C_n^\top w}^2\le\{2(p+m)/\alpha\}C_\Upsilon^2\Lambda_n\) for large \(n\).
Write \(\sqrt n\{\mu(\theta)-\mu_\ast\}=\overline J(\theta)h\) with \(\overline J(\theta)=\int_0^1J(\theta^\ast+t(\theta-\theta^\ast))\,dt\), so \(\norm{\overline J(\theta)-J(\theta)}\le C_2\rho/\sqrt n\) with \(C_2=\sup_{\mathcal N}\norm{D^2\mu}\).
The identities \eqref{eq:sec3-C-identities}, applied at \(\theta\), give \(C(\theta)^\top J(\theta)h=\Ieff(\theta)b\), so
\[
\Ieff(\theta)b=\widehat C_n^\top B_n-\widehat C_n^\top w-\widehat C_n^\top\sqrt n\{\overline x_{n,\theta}-\mu(\theta)\}-(\widehat C_n-C)^\top\overline J h-C^\top(\overline J-J)h .
\]
For the last two terms, \(\rho\le\lambda_n^{-1/2}\Xi_n^{\mathrm{PW}}/c_1\) gives
\[
\norm{(\widehat C_n-C)^\top\overline Jh}\le\eta_0\lambda_n^{1/2}\norm{\overline J}\rho\le\frac{\eta_0\norm{\overline J}\,\Xi_n^{\mathrm{PW}}}{c_1},
\]
\[
\norm{C^\top(\overline J-J)h}\le\frac{C_\Upsilon C_2\rho^2}{\sqrt n}\le\frac{C_\Upsilon C_2(\Xi_n^{\mathrm{PW}})^2}{c_1^2\sqrt n\,\lambda_n}\le\frac{C_\Upsilon C_2(\Xi_n^{\mathrm{PW}})^2}{c_1^2}
\]
for large \(n\), since \(\sqrt n\lambda_n\to\infty\).
With \(\iota_0=\inf_{\mathcal N}\lambda_{\min}\{\Ieff(\theta)\}>0\), after shrinking \(\mathcal N\) if necessary, this gives \(\norm b\le G_n\), where
\[
G_n=\iota_0^{-1}\Bigl[C_\Upsilon\bigl\{\norm{B_n}+(2(p+m)\Lambda_n/\alpha)^{1/2}+E_n\bigr\}+\eta_0\sup_{\mathcal N}\norm{\overline J}\,\Xi_n^{\mathrm{PW}}/c_1+C_\Upsilon C_2(\Xi_n^{\mathrm{PW}})^2/c_1^2\Bigr]
\]
does not depend on \(\theta\) and has bounded moments of every order by Proposition~\ref{prop:app-localization-derived}(iii).
Hence \(\rho^\beta_n\le G_n\) on \(\mathcal E_1\cap\mathcal E_2\), and
\[
\Exp V_n^{1+\delta}\le\omega_p^{1+\delta}\Exp G_n^{p(1+\delta)}+n^{p(1+\delta)/2}\Leb_p(T_\beta)^{1+\delta}\{\Prob(\mathcal E_1^c)+\Prob(\mathcal E_2^c)\},
\]
which is bounded once \(t>p(1+\delta)/2\).
\end{proof}

\subsection{Proof of Theorem~\ref{thm:app-primitive}}
\label{app:primitive-proof}

\begin{proof}[Proof of Theorem~\ref{thm:app-primitive}]
(a) By (S3) along the constant sequence \(\theta^\ast\) and (S4), \(B_n=Y_{n,0}(\theta^\ast)+\sqrt n\{\mu_n-\mu\}(\theta^\ast)\dto B\); together with (S3) and (S4) this gives Assumption~\ref{ass:local-elliptical}.
Taylor's theorem with the bound on \(D^2\mu\) gives \(\norm{\sqrt n\{\mu(\theta_n(h))-\mu_\ast\}-J_\ast h}\le C_2\norm h^2/(2\sqrt n)\le\{C_2L_n/(2\sqrt n)\}\norm h\) and \(\norm{J(\theta_n(h))-J_\ast}\le C_2L_n/\sqrt n\) for \(\norm h\le L_n\), which gives Assumption~\ref{ass:local-linearization}.
Assumption~\ref{ass:cloud-approximation} is Proposition~\ref{prop:app-cloud-derived}, and Assumption~\ref{ass:MH-jacobian} is vacuous when \(k=m\).

(b) This is Proposition~\ref{prop:app-cutoff-derived}.

(c) For large \(n\), \(R_n\ge2m/\alpha+1\).
Given \(\varepsilon>0\), Proposition~\ref{prop:app-localization-derived}(iii) and Markov's inequality give \(M\) with \(\Prob(\Xi_n\ge c_1M)\le\varepsilon\) for all \(n\).
For \(n\) so large that \(M\le\delta_0\sqrt n\), on \(\{\Xi_n<c_1M\}\) every \(\theta\) with \(\rho_n(\theta)\ge M\) satisfies \(c_1\min\{\rho_n(\theta),\delta_0\sqrt n\}\ge c_1M>\Xi_n\), so Proposition~\ref{prop:app-localization-derived}(i) gives \(Q^{\mathrm{MH}}_{n,\theta}(S_n)-\widehat c^{\mathrm{MH}}_{n,\theta}\ge g_{R_n}>0\) uniformly over such \(\theta\).
This gives \eqref{eq:app-MH-annulus}, and the same argument with \(\Prob\{\Xi_n\ge c_1\min(L_n,\delta_0\sqrt n)\}\to0\) gives the global part.

(d) If \(\rho_n=\sup\{\rho_n(\theta):\theta\in\Gamma^{\mathrm{MH}}_{n,\alpha}\}>r\), some accepted \(\theta\) has \(\rho_n(\theta)>r\), and by Proposition~\ref{prop:app-localization-derived}(i), \(c_1\min\{r,\delta_0\sqrt n\}\le\Xi_n\).
Hence, for \(r\le\delta_0\sqrt n\) and every \(\kappa\), \(\Prob(\rho_n>r)\le(c_1r)^{-\kappa}\sup_n\Exp\Xi_n^\kappa\), which is Assumption~\ref{ass:tail} with \(c_0=\delta_0\); \(\Theta\) is bounded by (S5).
Uniform integrability follows from Proposition~\ref{prop:app-tail-UI}.

(e) Local Lipschitz continuity of \(C\) and \eqref{eq:sec3-C-rate} are Proposition~\ref{prop:app-direction-derived}; the remaining parts of Assumption~\ref{ass:PW-rates} are (M2) and (S4).
In Assumption~\ref{ass:PW-technical}, \eqref{eq:app-PW-conditioning}, \eqref{eq:app-PW-Gram} and \eqref{eq:app-Wald-EDF} follow from Proposition~\ref{prop:app-cutoff-derived}.
For \eqref{eq:app-PW-global} and Assumption~\ref{ass:PW-localization}, note that \(R_n\lambda_n\to\infty\), as in the proof of Proposition~\ref{prop:app-PW-UI}.
Given \(\varepsilon>0\), choose \(C_0\) with \(\Prob(\Xi^{\mathrm{PW}}_n\ge c_1C_0)\le\varepsilon\) for all \(n\); for large \(n\), \(C_0\lambda_n^{-1/2}\le\delta_0\sqrt n\), and on \(\{\Xi^{\mathrm{PW}}_n<c_1C_0\}\) every \(\theta\) with \(\rho_n(\theta)\ge C_0\lambda_n^{-1/2}\) has \(c_1\min\{\rho_n(\theta),\delta_0\sqrt n\}\ge c_1C_0\lambda_n^{-1/2}>\lambda_n^{-1/2}\Xi^{\mathrm{PW}}_n\), so Proposition~\ref{prop:app-localization-derived}(ii) gives a uniform positive gap.
This gives \eqref{eq:app-PW-annulus}, and, because \(\lambda_n^{1/2}M_n\to\infty\) and \(\lambda_n^{1/2}\delta_0\sqrt n\to\infty\), also \eqref{eq:app-PW-global}.

(f) This is Proposition~\ref{prop:app-PW-UI}.

The final statement follows because each listed result requires only assumptions established in (a)--(f), together with \(k=m\) where Theorems~\ref{thm:MH-optimal} and~\ref{thm:PW-optimal} require \(k=m\) or a Gaussian limit.
\end{proof}

\begin{remark}[The overidentified case]
\label{rem:app-primitive-overid}
When \(k>m\), Propositions~\ref{prop:app-cloud-derived}, \ref{prop:app-cutoff-derived} and~\ref{prop:app-direction-derived} extend with the auxiliary Jacobian estimated as in Proposition~\ref{prop:app-direction-derived}, which then gives Assumption~\ref{ass:MH-jacobian}.
Localization does not: the projected statistic discards the directions in \(\Vperp\), and separation of the binding function does not imply separation of its projection (Remark~\ref{rem:app-no-global}).
A projected form of Lemma~\ref{lem:app-separation} would restore Proposition~\ref{prop:app-localization-derived}, but it is a condition on the model that we do not reduce further.
\end{remark}

\begin{proposition}[The location--scale design satisfies the simulator conditions]
\label{prop:app-primitive-ls}
Let the release be \eqref{eq:app-ver-release}, let \(\Theta\) be a compact box in \(\R\times(0,\infty)\) with \(\theta^\ast\) in its interior, and let \(\mathcal N\) be a closed ball around \(\theta^\ast\) in the interior of \(\Theta\).
Then Assumption~\ref{ass:simulator} holds.
\end{proposition}

\begin{proof}
Write \(\psi_i(\theta)=[\mu+\sigma U_i]_L^U\) with \(U_i\) as in \eqref{eq:app-ver-release}, \(\psi=\psi_1\), \(P_n\) for the empirical average over \(i=1,\ldots,n\), and \(P\) for the expectation.
Clamping is \(1\)-Lipschitz, so \(\abs{\psi_i(\theta)-\psi_i(\theta')}\le(1+\abs{U_i})\norm{\theta-\theta'}\), and \(\psi_i\in[L,U]\).

(S1) The noise terms of \eqref{eq:app-ver-release} do not depend on \(\theta\), and \(\mu_n=\mu\) by Lemma~\ref{lem:app-ver-binding}.
The first coordinate changes by at most \(n^{-1}\sum_{i\le n}(1+\abs{U_i})\norm{\theta-\theta'}\).
For the second, with \(a_i=\psi_i(\theta)\) and \(b_i=\psi_i(\theta')\), the identity \((a_i-\overline a)^2-(b_i-\overline b)^2=\{(a_i-\overline a)-(b_i-\overline b)\}\{(a_i-\overline a)+(b_i-\overline b)\}\) gives a change of at most \(\{4(U-L)n/(n-1)\}n^{-1}\sum_{i\le n}(1+\abs{U_i})\norm{\theta-\theta'}\).
Since \(\mu\) is analytic, it is Lipschitz on \(\mathcal N\) with some constant \(L_\mu\), and (S1) holds with \(D_n=\{1+8(U-L)\}n^{-1}\sum_{i\le n}(1+\abs{U_i})+L_\mu\) for \(n\ge2\); by Jensen's inequality \(\Exp D_n^s\le C_s\) uniformly in \(n\).

(S2) The first coordinate of \(Y_{n,1}(\theta)\) is \(\sqrt n(P_n-P)\psi\) plus the noise \((U-L)Z_1/(\sqrt n\epsilon)\).
The second, from the identity \(S^2=\{n/(n-1)\}\{P_n(\psi-P\psi)^2-(P_n\psi-P\psi)^2\}\), is
\[
\frac{n}{n-1}\Bigl[\sqrt n(P_n-P)(\psi-P\psi)^2-n^{-1/2}\{\sqrt n(P_n-P)\psi\}^2\Bigr]+\frac{\sqrt n\Var(\psi)}{n-1}
\]
plus its noise term.
Each normalized sum is a sum of bounded, centered i.i.d.\ variables, so by the inequality of Marcinkiewicz and Zygmund all its moments are bounded uniformly in \(n\) and \(\theta\); the noise terms are Gaussian with variances of order \(n^{-1}\).

(S3) Lemma~\ref{lem:app-ver-limit} gives the central limit theorem along every deterministic sequence \(\theta_n\to\theta^\ast\), with a nondegenerate normal limit, which satisfies the conditions of Assumption~\ref{ass:local-elliptical}; \(\Sigma\) is analytic and hence locally Lipschitz.
The display above shows that \(n\Var_\theta(S_n)\) differs from \(\Sigma(\theta)\) by the noise variances, of order \(n^{-1}\), and by covariances involving the \(O(n^{-1/2})\) remainder terms, whose moments are bounded; so the difference is \(O(n^{-1/2})\) uniformly on \(\mathcal N\).

(S4) \(\mu_n=\mu\) is analytic (Lemma~\ref{lem:app-ver-binding}), and its Jacobian is nonsingular everywhere (Lemma~\ref{lem:app-ver-jacobian}).

(S5) \(\Theta\) is compact, \(\mu\) is continuous, and it is injective on \(\R\times(0,\infty)\) by the argument in the proof of Lemma~\ref{lem:app-ver-cloud}(ii).
The classes \(\{\psi_\theta:\theta\in\Theta\}\) and \(\{(\psi_\theta-P\psi_\theta)^2:\theta\in\Theta\}\) are uniformly bounded and Lipschitz in \(\theta\) with square-integrable Lipschitz constants \(1+\abs u\) and \(2(U-L)(3+\abs u)\), so their bracketing numbers grow polynomially, and the bracketing maximal inequalities give \(\sup_n\Exp\sup_{\theta\in\Theta}\abs{\sqrt n(P_n-P)f_\theta}^s<\infty\) for every \(s\) and both classes \citep[Sections~2.7.4 and~2.14]{vandervaart1996weak}.
By the display in (S2), \(\sup_\theta\norm{Y_{n,1}(\theta)}\) is bounded by a polynomial in these suprema and the Gaussian noise terms, so all its moments are bounded uniformly in \(n\).
\end{proof}

\section{Verification of the Model-Level Conditions in a Worked Example}
\label{app:verification}

The conditions of Section~\ref{subsec:setup} and Supplement~\ref{app:technical-conditions} are high level, and a reasonable objection is that they might be vacuous or mutually inconsistent.
This supplement answers that objection in one model, the private location--scale design of Section~\ref{sec:sim-exp1}, which is also the design used for Table~\ref{tab:exp1-main}.
We verify the conditions that concern the model itself: the binding function is exact, its Jacobian is nonsingular everywhere, and the release has a Gaussian limit.
These give Assumptions~\ref{ass:local-elliptical} and~\ref{ass:local-linearization} and the smoothness parts of Assumption~\ref{ass:PW-rates}, and Assumption~\ref{ass:MH-jacobian} is vacuous because \(k=m\).
We also show that the annulus part of the localization assumption follows from the cloud and cutoff conditions.
The remaining conditions, namely the uniform cloud approximation, the empirical-cutoff conditions, the global part of localization and the direction rate, are derived from Assumptions~\ref{ass:simulator} and~\ref{ass:tuning} in Supplement~\ref{app:primitive}.
Proposition~\ref{prop:app-primitive-ls} verifies the simulator conditions in this design; the simulation-size and tuning conditions remain additional requirements, and Remark~\ref{rem:app-ver-residual} states what the verification covers.

\subsection{The model and its binding function}
\label{app:ver-model}

Let \(\theta=(\mu,\sigma)\in\Theta=\R\times(0,\infty)\), let \(X_i=\mu+\sigma U_i\) with \(U_i\) independent standard normal, fix clamping bounds \(L<U\), and write \(\psi(x)=[x]_L^U\).
The release is the pair of Supplement~\ref{app:impl-exp1},
\begin{equation}
\label{eq:app-ver-release}
S_n
=
\begin{pmatrix}
n^{-1}\sum_{i\le n}\psi(X_i)\\[2pt]
(n-1)^{-1}\sum_{i\le n}\{\psi(X_i)-\overline{\psi}\}^2
\end{pmatrix}
+
\frac1n
\begin{pmatrix}
(U-L)\epsilon^{-1}Z_1\\[2pt]
(U-L)^2\epsilon^{-1}Z_2
\end{pmatrix},
\end{equation}
with \(\overline\psi=n^{-1}\sum_i\psi(X_i)\) and \(Z_1,Z_2\) independent standard normal, independent of the sample.
Here \(k=m=2\) and \(p=q=1\).

Write \(\Phi\) and \(\phi\) for the standard normal distribution and density functions and put
\begin{equation}
\label{eq:app-ver-ab}
a=a(\theta)=\frac{L-\mu}{\sigma},
\qquad
b=b(\theta)=\frac{U-\mu}{\sigma},
\qquad
\Delta\Phi=\Phi(b)-\Phi(a).
\end{equation}

\begin{lemma}[Binding function and its exact \(n\)-freeness]
\label{lem:app-ver-binding}
For every \(n\ge2\) and every \(\theta\in\Theta\), \(\Exp_\theta(S_n)=\mu_n(\theta)=\mu(\theta)\), where
\begin{equation}
\label{eq:app-ver-mu}
\mu(\theta)
=
\begin{pmatrix}
m_1(\theta)\\
v(\theta)
\end{pmatrix},
\qquad
m_1(\theta)=\Exp_\theta\{\psi(X)\},
\qquad
v(\theta)=\Var_\theta\{\psi(X)\},
\end{equation}
and \(m_1,v\) are given in closed form by
\begin{align}
\label{eq:app-ver-m1}
m_1(\theta)
&=
L\,\Phi(a)+U\{1-\Phi(b)\}
+\mu\,\Delta\Phi-\sigma\{\phi(b)-\phi(a)\},\\
\label{eq:app-ver-m2}
m_2(\theta)
&=
\begin{aligned}[t]
&L^2\Phi(a)+U^2\{1-\Phi(b)\}
+(\mu^2+\sigma^2)\Delta\Phi\\
&\quad{}-2\mu\sigma\{\phi(b)-\phi(a)\}
-\sigma^2\{b\phi(b)-a\phi(a)\},
\end{aligned}
\end{align}
with \(v=m_2-m_1^2\).
In particular \eqref{eq:sec3-binding-limit} holds with zero error, so the finite-\(n\) and limiting binding functions coincide and no approximation is incurred at that step.
\end{lemma}

\begin{proof}
The privacy noise has mean zero and is independent of the sample, so it does not affect the expectation.
The first coordinate is an average of identically distributed terms, with expectation \(\Exp_\theta\{\psi(X)\}=m_1(\theta)\).
The second is the sample variance of \(\{\psi(X_i)\}\) with divisor \(n-1\), which is exactly unbiased for \(\Var_\theta\{\psi(X)\}=v(\theta)\) for every \(n\ge2\).
Hence \(\Exp_\theta(S_n)\) does not depend on \(n\), which is \eqref{eq:app-ver-mu}, and \eqref{eq:sec3-binding-limit} holds identically.

For \eqref{eq:app-ver-m1}, decompose \(\Exp\{\psi(X)\}=L\Prob(X<L)+\Exp\{X\ind(L\le X\le U)\}+U\Prob(X>U)\) and use \(\Exp\{X\ind(L\le X\le U)\}=\mu\,\Delta\Phi-\sigma\{\phi(b)-\phi(a)\}\), which follows from \(\int_a^b(\mu+\sigma u)\phi(u)\,du\) and \(\int_a^bu\phi(u)\,du=\phi(a)-\phi(b)\).
Equation \eqref{eq:app-ver-m2} follows in the same way from \(\int_a^b(\mu+\sigma u)^2\phi(u)\,du\) together with \(\int_a^bu^2\phi(u)\,du=\Delta\Phi+a\phi(a)-b\phi(b)\).
\end{proof}

\begin{lemma}[Smoothness and full rank of the Jacobian]
\label{lem:app-ver-jacobian}
The map \(\mu\) of \eqref{eq:app-ver-mu} is real analytic on \(\Theta\).
Let \(V\) be standard normal, let \(a,b\) be as in \eqref{eq:app-ver-ab}, and let \(\Delta\Phi=\Phi(b)-\Phi(a)=\Prob(a<V<b)\).
Then
\begin{equation}
\label{eq:app-ver-J1}
\frac{\partial m_1}{\partial\mu}=\Delta\Phi,
\qquad
\frac{\partial m_1}{\partial\sigma}=\phi(a)-\phi(b),
\qquad
\det J(\theta)=2\sigma(\Delta\Phi)^2\Var(V\mid a<V<b)>0 .
\end{equation}
Consequently \(J(\theta)\) is nonsingular at every \(\theta\in\Theta\), and Assumption~\ref{ass:local-linearization} holds for every \(L_n\) with \(L_n/\sqrt n\to0\).
\end{lemma}

\begin{proof}
Analyticity follows from \eqref{eq:app-ver-mu}, because \(a\) and \(b\) are analytic in \(\theta\) on \(\sigma>0\).
Write \(X=\mu+\sigma V\) and \(I=\ind\{a<V<b\}\).
The clamp \(\psi\) is Lipschitz, and \(\partial\psi(\mu+\sigma V)/\partial\mu=I\) and \(\partial\psi(\mu+\sigma V)/\partial\sigma=VI\) outside the null event \(\{V\in\{a,b\}\}\), so dominated convergence justifies differentiation under the expectation.
This gives \(\partial m_1/\partial\mu=\Exp(I)=\Delta\Phi\) and \(\partial m_1/\partial\sigma=\Exp(VI)=\phi(a)-\phi(b)\), and, for the second coordinate \(v=\Exp\{\psi(X)^2\}-m_1^2\),
\[
\frac{\partial v}{\partial\mu}=2\Exp\{(\psi(X)-m_1)I\},
\qquad
\frac{\partial v}{\partial\sigma}=2\Exp\{(\psi(X)-m_1)VI\}.
\]
On \(\{I=1\}\), \(\psi(X)-m_1=(\mu-m_1)+\sigma V\).
Substituting, the terms containing \(\mu-m_1\) cancel and
\[
\begin{aligned}
\det J(\theta)
&=2\bigl[\Exp(I)\Exp\{(\psi(X)-m_1)VI\}\\
&\qquad{}-\Exp(VI)\Exp\{(\psi(X)-m_1)I\}\bigr]\\
&=2\sigma\bigl[\Exp(I)\Exp(V^2I)-\{\Exp(VI)\}^2\bigr].
\end{aligned}
\]
The bracket equals \((\Delta\Phi)^2\Var(V\mid a<V<b)\), which is positive because \(a<b\).
For Assumption~\ref{ass:local-linearization}, the second derivative of \(\mu\) is bounded on a compact neighborhood of \(\theta^\ast\), and \(\theta_n(h)\) lies in that neighborhood when \(\norm h\le L_n\) and \(n\) is large, so Taylor's theorem gives \(\sqrt n\{\mu(\theta_n(h))-\mu_\ast\}-J_\ast h=O(\norm h^2/\sqrt n)=o(1+\norm h)\) uniformly.
\end{proof}

\subsection{The elliptical limit, and why the mechanism is second order}
\label{app:ver-elliptical}

\begin{lemma}[Gaussian local limit]
\label{lem:app-ver-limit}
Let \(\Sigma_\ast\) be the covariance matrix of the vector \(\bigl(\psi(X),\{\psi(X)-m_1\}^2\bigr)\) under \(\theta^\ast\), which is finite because \(\psi\) is bounded and positive definite provided \(\psi(X)\) is nondegenerate, that is provided \(\Prob_{\theta^\ast}(L<X<U)>0\).
Then
\begin{equation}
\label{eq:app-ver-clt}
B_n=\sqrt n\{S_n-\mu_\ast\}\dto N_2(0,\Sigma_\ast),
\end{equation}
so the limit is elliptical with Gaussian generator, and the continuity and strict-monotonicity requirements of Assumption~\ref{ass:local-elliptical} hold with \(c_{j,\alpha}=\chi^2_{j,1-\alpha}\). More generally, for every deterministic sequence \(\theta_n\to\theta^\ast\),
\(\sqrt n\{S_n-\mu(\theta_n)\}\dto N_2(0,\Sigma_\ast)\) under \(P_{\theta_n}\). The matrix \(\Sigma(\theta)\) is continuous and real analytic on \(\Theta\).
\end{lemma}

\begin{proof}
Let \(Y_i=\psi(X_i)\), \(m_1=\Exp_\theta Y_i\), \(v=\Var_\theta Y_i\), and \(T_n\) denote the nonprivate pair. Put
\[
H_\theta(Y_i)=
\begin{pmatrix}
Y_i-m_1\\ (Y_i-m_1)^2-v
\end{pmatrix}.
\]
The sample-variance identity gives
\[
\sqrt n\{T_n-\mu(\theta)\}
=\frac1{\sqrt n}\sum_{i=1}^n H_\theta(Y_i)
+\begin{pmatrix}0\\ r_{n,\theta}\end{pmatrix},
\]
where
\[
r_{n,\theta}
=\frac{1}{n-1}\frac1{\sqrt n}
 \sum_{i=1}^n\{(Y_i-m_1)^2-v\}
-\frac{n\sqrt n}{n-1}(\overline Y-m_1)^2
+\frac{\sqrt n}{n-1}v .
\]
Because \(Y_i\) is bounded, the first sum divided by \(\sqrt n\) is \(O_P(1)\), and \(\overline Y-m_1=O_P(n^{-1/2})\), so \(r_{n,\theta}=O_P(n^{-1/2})\). These bounds hold uniformly in moment bounds over any compact parameter neighborhood. The covariance of \(H_\theta(Y_i)\) is exactly \(\Sigma(\theta)\). At a fixed \(\theta^\ast\), the multivariate central limit theorem for the bounded independent summands proves the stated Gaussian limit for \(T_n\).

For a deterministic \(\theta_n\to\theta^\ast\), the summands form an independent identically distributed row of a triangular array, are uniformly bounded, have mean zero, and have covariance \(\Sigma(\theta_n)\to\Sigma_\ast\). The Lindeberg condition is then immediate, and the multivariate triangular-array central limit theorem gives the same centered limit. The privacy contribution is \(n^{-1/2}\xi\), where \(\xi\) is a fixed-scale Gaussian vector at fixed \(\epsilon>0\); it tends to zero in probability, so Slutsky's theorem yields the assertions for \(S_n\).

For continuity and analyticity, for every integer \(j\le4\),
\[
m_j(\theta)
=L^j\Phi(a)+U^j\{1-\Phi(b)\}
+\int_a^b(\mu+\sigma z)^j\phi(z)\,dz .
\]
Expansion of the polynomial and the Gaussian integration recurrence express this as a finite combination of analytic functions of \(a,b,\mu,\sigma\) on \(\sigma>0\). The entries of \(\Sigma(\theta)\) are polynomials in \(m_1,\ldots,m_4\), and hence are analytic.

Finally, for a nonzero vector \((a_1,a_2)\), the polynomial
\(a_1y+a_2(y-m_1)^2\) is nonconstant. The distribution of \(Y\) has positive density on \((L,U)\), so this polynomial cannot be almost surely constant. Its variance is positive, which proves \(\Sigma_\ast\succ0\).
\end{proof}

Lemma~\ref{lem:app-ver-limit} is the first regime of Remark~\ref{rem:elliptical-scope} made concrete: the mechanism is \(O_P(n^{-1})\) and therefore second order relative to sampling, so the limit is Gaussian even though the finite-sample release is a Gaussian perturbation of a clamped, hence non-Gaussian, average.
Note the consequence for Section~\ref{subsec:mh-opt}: because \(k=m=2\) here, both Lemma~\ref{lem:app-class-inclusion} and Lemma~\ref{lem:app-conditional-free} apply, so the equivariant and cylindrical bounds coincide and Theorem~\ref{thm:MH-dominated} is vacuous in this design.

\subsection{The cloud approximation}
\label{app:ver-cloud}

\begin{lemma}[What the cloud approximation requires in this model]
\label{lem:app-ver-cloud}
Let \(\widehat\mu^{\,\mathrm{sim}}_{n,\theta}\) and \(\widehat\Sigma^{\,\mathrm{sim}}_{n,\theta}\) be the mean and covariance, with divisor \(R_n\), of the \(R_n\) simulated releases at \(\theta\), excluding the observed release.
\begin{enumerate}[label=\upshape(\roman*),leftmargin=*]
\item For each fixed \(\theta\), \(n\Var_\theta(S_n)\to\Sigma(\theta)\), and as \(n,R_n\to\infty\), \(\sqrt n\{\widehat\mu^{\,\mathrm{sim}}_{n,\theta}-\mu(\theta)\}=O_P(R_n^{-1/2})\) and \(n\widehat\Sigma^{\,\mathrm{sim}}_{n,\theta}-\Sigma(\theta)=o_P(1)\). The same assertions hold along each deterministic sequence \(\theta_n\to\theta_0\in\Theta\); this is not a uniform supremum over a set of parameter values.
\item Adding the observed release to the cloud changes the scaled mean by \(\sqrt n(S_n-\widehat\mu^{\,\mathrm{sim}}_{n,\theta})/(R_n+1)\) and the scaled covariance by \(R_n(R_n+1)^{-2}\,n(S_n-\widehat\mu^{\,\mathrm{sim}}_{n,\theta})(S_n-\widehat\mu^{\,\mathrm{sim}}_{n,\theta})^\top\), up to the factor \(R_n/(R_n+1)\) on \(n\widehat\Sigma^{\,\mathrm{sim}}_{n,\theta}\).
For fixed \(h\) and \(\theta=\theta_n(h)\), the covariance term is \(O_P\{(1+\norm h^2)/R_n\}\).
At a fixed \(\theta\neq\theta^\ast\) it is of exact order \(n/R_n\), which need not vanish, because \(\mu(\theta)\neq\mu(\theta^\ast)\): at fixed \(\sigma\) the mean \(m_1\) is strictly increasing in the location, and along a curve of fixed \(m_1\) the variance is strictly increasing in \(\sigma\), since its derivative there is \(\det J/(\partial m_1/\partial\mu)>0\).
\end{enumerate}
\end{lemma}

\begin{proof}
(i) Use the exact decomposition from the proof of Lemma~\ref{lem:app-ver-limit}. For independent bounded centered variables, expansion of a fourth or eighth moment of their sum leaves only index patterns in which each index occurs at least twice. Consequently
\[
\Exp_\theta|\overline Y-m_1|^4=O(n^{-2}),
\qquad
\Exp_\theta|\overline Y-m_1|^8=O(n^{-4}),
\]
and the fourth moment of each normalized centered sum is \(O(1)\). The bounds are uniform on compact parameter neighborhoods (indeed the bounds from clamping itself are uniform). The displayed formula for \(r_{n,\theta}\) therefore gives
\(\|r_{n,\theta}\|_{L^2}=O(n^{-1/2})\) and
\(\|r_{n,\theta}\|_{L^4}=O(n^{-1/2})\).
The scaled privacy noise also tends to zero in \(L^4\). Thus, with \(V_{n,\theta}=\sqrt n\{S_n-\mu(\theta)\}\),
\[
\Exp V_{n,\theta}=0,\qquad
\Cov(V_{n,\theta})\to\Sigma(\theta),\qquad
\sup_n\Exp\|V_{n,\theta}\|^4<\infty .
\]
These statements also hold along any deterministic \(\theta_n\to\theta_0\), by the same bounds and continuity of \(\Sigma\).

For the independent simulated vectors \(V_{n,\theta,1},\ldots,V_{n,\theta,R_n}\), write \(\overline V=R_n^{-1}\sum_rV_{n,\theta,r}\).
Chebyshev's inequality gives \(\overline V=O_P(R_n^{-1/2})\).
Each entry of their empirical second-moment matrix has variance bounded by a constant times \(R_n^{-1}\), by the fourth-moment bound. Since
\[
n\widehat\Sigma^{\,\mathrm{sim}}_{n,\theta}
=\frac1{R_n}\sum_{r=1}^{R_n}V_{n,\theta,r}V_{n,\theta,r}^\top
-\overline V\,\overline V^\top,
\]
its difference from \(\Cov(V_{n,\theta})\) is \(o_P(1)\), proving (i) without a relation between the rates of \(n\) and \(R_n\).

(ii) Adding a point \(x_0\) to a sample of size \(R\) with mean \(\bar x\) and divisor-\(R\) covariance \(S\) gives mean
\(\bar x+(x_0-\bar x)/(R+1)\) and covariance
\[
\frac{R}{R+1}S
+\frac{R}{(R+1)^2}(x_0-\bar x)(x_0-\bar x)^\top .
\]
This follows by expanding the centered sums about the new mean; the cross terms vanish because \(\sum_{r=1}^R(x_r-\bar x)=0\).
Set \(x_0=S_n\). At a local candidate \(\theta_n(h)\), the identity
\[
\sqrt n(S_n-\widehat\mu^{\,\mathrm{sim}}_{n,\theta})
=B_n-\sqrt n\{\mu(\theta)-\mu_\ast\}
-\sqrt n\{\widehat\mu^{\,\mathrm{sim}}_{n,\theta}-\mu(\theta)\}
\]
and (i) along this deterministic sequence give \(O_P(1+\norm h)\), proving the stated local covariance order.

For completeness, the binding map is injective in this model. For each \(\sigma>0\), \(m_1(\mu,\sigma)\) is strictly increasing in \(\mu\), with limits \(L\) and \(U\) as \(\mu\to-\infty\) and \(+\infty\). For each fixed \(t\in(L,U)\), therefore, the level equation \(m_1(\mu,\sigma)=t\) defines a unique smooth \(\mu=\mu_t(\sigma)\) for every \(\sigma>0\). Along that curve,
\[
\frac{d}{d\sigma}v(\mu_t(\sigma),\sigma)
=\frac{\det J(\mu_t(\sigma),\sigma)}
       {\partial m_1(\mu_t(\sigma),\sigma)/\partial\mu}>0
\]
by Lemma~\ref{lem:app-ver-jacobian}. Two distinct parameter values consequently cannot have both the same mean and variance. For fixed \(\theta\ne\theta^\ast\),
\(S_n-\widehat\mu^{\,\mathrm{sim}}_{n,\theta}\pto
d_\theta:=\mu_\ast-\mu(\theta)\ne0\).
Dividing the added scaled-covariance term by \(n/R_n\) gives a matrix converging to \(d_\theta d_\theta^\top\), whose operator norm is positive. This is the claimed exact order \(n/R_n\).
\end{proof}

Assumption~\ref{ass:cloud-approximation} needs more than Lemma~\ref{lem:app-ver-cloud}: it needs the statements of part~(i) uniformly over \(\Theta_n^L\), and the bound of part~(ii) uniformly over \(\norm h\le L_n\), which then gives an observed-release contribution of order \(L_n^2/R_n\).
Uniformity follows from the Lipschitz dependence of \(\theta\mapsto\sqrt n\{S_{n,r}(\theta)-\mu(\theta)\}\) on the parameter under common random numbers, together with a maximal inequality over nets (Proposition~\ref{prop:app-cloud-derived}); this design satisfies the required conditions by Proposition~\ref{prop:app-primitive-ls}.
The simulations of Section~\ref{sec:simulations} use fixed \(R=200\) and \(R_{\mathrm{aux}}=400\), so even the pointwise statements describe an idealization of the implemented procedure.
The finite-\(R\) coverage guarantee of Theorem~\ref{thm:repro_coverage} does not depend on any of this (Remark~\ref{rem:app-finite-validity}), and Supplement~\ref{app:add-clouds} reports how the results change with \(R\) and \(R_{\mathrm{aux}}\).

\subsection{Localization, conditioning, and the residual condition}
\label{app:ver-localization}

\begin{proposition}[Localization on the local annulus in this model]
\label{prop:app-ver-localization}
Suppose Assumptions~\ref{ass:cloud-approximation} and~\ref{ass:MH-cutoff} hold in this model.
Then the annulus condition \eqref{eq:app-MH-annulus} holds.
\end{proposition}

\begin{proof}
Since \(k=m\), \(Q^{\mathrm{MH}}_{n,\theta}(S_n)=n(S_n-\widehat\mu_{n,\theta})^\top(n\widehat\Sigma_{n,\theta})^{-1}(S_n-\widehat\mu_{n,\theta})\).
By Assumption~\ref{ass:cloud-approximation} and continuity of \(\Sigma(\cdot)\), \(\lambda_{\max}(n\widehat\Sigma_{n,\theta})\le2\lambda_{\max}(\Sigma_\ast)=:C\) uniformly on \(\Theta_n^L\) with probability tending to one, and then \(Q^{\mathrm{MH}}_{n,\theta}(S_n)\ge C^{-1}n\norm{S_n-\widehat\mu_{n,\theta}}^2\).
For \(\theta=\theta_n(h)\) with \(\norm h\le L_n\), Lemma~\ref{lem:app-ver-jacobian} and Assumption~\ref{ass:cloud-approximation} give
\[
\sqrt n(S_n-\widehat\mu_{n,\theta})=B_n-J_\ast h+o(1+\norm h)+o_P(1)
\]
uniformly.
With \(\sigma_{\min}>0\) the smallest singular value of \(J_\ast\), it follows that \(\sqrt n\norm{S_n-\widehat\mu_{n,\theta}}\ge\sigma_{\min}\norm h/2-O_P(1)\) uniformly over \(M\le\norm h\le L_n\) once \(M\) and \(n\) are large.
The critical values \(\widehat c^{\mathrm{MH}}_{n,\theta}\) are \(O_P(1)\) uniformly on \(\Theta_n^L\) by Lemma~\ref{lem:app-MH-cutoff}, so choosing \(M\) large makes the infimum in \eqref{eq:app-MH-annulus} positive with probability at least \(1-\varepsilon+o(1)\).
\end{proof}

Proposition~\ref{prop:app-ver-localization} derives the annulus part of Assumption~\ref{ass:MH-localization} from the cloud and cutoff conditions, which Remark~\ref{rem:app-localization} could not do from the fixed-ball expansion alone.
This local argument does not give the global part \eqref{eq:app-MH-global}, which also concerns candidates at a fixed distance from \(\theta^\ast\). There the observed member contributes a scaled-covariance term of order \(n/R_n\), which need not be negligible (Lemma~\ref{lem:app-ver-cloud}(ii)); Theorem~\ref{thm:app-primitive} handles this term and derives global localization under Assumption~\ref{ass:simulator} and condition (M1) of Assumption~\ref{ass:tuning}.

The conditioning bounds \eqref{eq:app-PW-conditioning} and \eqref{eq:app-PW-Gram} follow from Assumption~\ref{ass:cloud-approximation}, the direction consistency \eqref{eq:sec3-C-rate} together with continuity of \(C(\cdot)\), and \(\Sigma_\ast\succ0\) and \(\Ieff>0\), since a uniformly convergent sequence of matrices with positive definite limit has eigenvalues eventually bounded away from zero and infinity.
The rate conditions \eqref{eq:sec3-lambda-rates} hold for \(\lambda_n=1/\log n\) with any \(M_n\) satisfying \(\log n\ll M_n^2\) and \(M_n\le L_n\), and \(C(\cdot)\) is locally Lipschitz by analyticity of \(\mu\) and \(\Sigma(\cdot)\) on \(\mathcal N\), giving Assumption~\ref{ass:PW-rates} apart from \eqref{eq:sec3-C-rate}, which is a statement about the estimator and is governed by Remark~\ref{rem:app-tuning}.

\begin{remark}[What the verification covers]
\label{rem:app-ver-residual}
Together with Theorem~\ref{thm:app-primitive} and Proposition~\ref{prop:app-primitive-ls}, the lemmas of this supplement verify every assumption used by the efficiency theory of Sections~\ref{sec:setup}--\ref{sec:nuisance} in this design, for sequences \(R_n\), \(R_n'\), \(\lambda_n\), \(M_n\) and \(\varepsilon_n\) satisfying Assumption~\ref{ass:tuning}.
What remains is the gap between these sequences and the fixed constants of the implementation (\(R=200\), \(R_{\mathrm{aux}}=400\), a fixed finite-difference step and a small ridge), and the finite nuisance search; the theory describes the exact procedure in the limit, and Supplements~\ref{app:add-clouds} and~\ref{app:failure-rates} examine the implementation numerically.
\end{remark}

\section{Theoretical Extensions and Calibration Tables}
\label{app:extensions}

This supplement collects results and computations that extend Sections~\ref{sec:joint} and~\ref{sec:nuisance} without being needed for any statement made there.
Supplement~\ref{app:ext-multitarget} treats a target of dimension \(p\ge2\), which the main text states only in general form.
Supplement~\ref{app:ext-localization} shows which part of the localization assumptions follows from the other assumptions, and gives a counterexample for the remaining part.
Supplement~\ref{app:ext-dominating} describes what implementing the dominating rule of Theorem~\ref{thm:MH-dominated} would require, and works it out explicitly for a multivariate \(t\) limit.
Supplement~\ref{app:ext-tables} tabulates the calibration constants used throughout, and Supplement~\ref{app:ext-map} records which result depends on which assumption.

\subsection{Targets of dimension two and higher}
\label{app:ext-multitarget}

The three main experiments of Section~\ref{sec:simulations} take \(p=1\), Section~\ref{sec:sim-exp2} adds a joint target with \(p=2\), and the width comparisons of Table~\ref{tab:conservativeness} are stated for a scalar target.
The theory is not restricted to that case, and the projection cost behaves differently in \(p\), so we record the general form.

\begin{proposition}[Projection cost for a target of dimension \(p\)]
\label{prop:app-multitarget}
Under the assumptions of Theorem~\ref{thm:projection-cost}, the limiting ratio of the projected joint volume to the direct target volume is
\begin{equation}
\label{eq:app-multitarget-ratio}
\mathcal R_{m,p}(\alpha)
=
\left(\frac{c_{m,\alpha}}{c_{p,\alpha}}\right)^{p/2},
\end{equation}
which under a Gaussian limit equals \(\{\chi^2_{m,1-\alpha}/\chi^2_{p,1-\alpha}\}^{p/2}\).
As a function of \(p\) at fixed \(m\) and \(\alpha\) it need not be monotone: under a Gaussian limit with \(m=5\) and \(\alpha=0.05\) its values at \(p=1,\ldots,5\) are approximately \(1.698\), \(1.848\), \(1.686\), \(1.361\) and \(1\), whereas for \(m=2\) and \(m=3\) it decreases in \(p\).
The cost \emph{per linear dimension} of the target, \(\mathcal R_{m,p}(\alpha)^{1/p}=\{c_{m,\alpha}/c_{p,\alpha}\}^{1/2}\), is strictly decreasing in \(p\), so a higher-dimensional target suffers less per coordinate.
\end{proposition}

\begin{proof}
Equation \eqref{eq:app-multitarget-ratio} is \eqref{eq:sec3-projection-ratio}.
The Gaussian values follow by direct computation: at \(m=5\) they are as stated, at \(m=2\) they are \(1.249\) and \(1\), and at \(m=3\) they are \(1.426\), \(1.304\) and \(1\); the value at \(p=m\) is one because \(c_{m,\alpha}=c_{p,\alpha}\) there.
Monotonicity of the per-dimension cost follows from Lemma~\ref{lem:app-radial-monotonicity}, which gives \(c_{p,\alpha}\) strictly increasing in \(p\), so \(c_{m,\alpha}/c_{p,\alpha}\) is strictly decreasing.
\end{proof}

The \(p=2\) case is the one most likely to arise in practice, since a joint region for two coefficients is a common report.
Taking \(m=5\) and \(\alpha=0.05\), as in Section~\ref{sec:sim-exp2},
\[
\frac{\chi^2_{5,0.95}}{\chi^2_{2,0.95}}
=
\frac{11.0705}{5.9915}
=
1.8477,
\]
so the projected joint region has \(1.8477\) times the \emph{area} of the direct two-dimensional Penalized Wald region, which is \(1.8477^{1/2}=1.3593\) per linear dimension against \(1.6976\) for a scalar target.
A two-dimensional target therefore loses more in total area than a scalar target loses in length, but less per coordinate, and the direct construction remains strictly preferable at every \(p<m\).
Section~\ref{sec:sim-exp2} reports this case with \(m=5\).
The realized area ratio rises from \(1.119\) at \(n=100\) to \(1.509\) at \(n=1000\), below the limit \(1.848\), for the reasons given in Supplement~\ref{app:add-joint}.

\begin{remark}[The penalty share at \(p\ge2\)]
\label{rem:app-multitarget-penalty}
The cloud identity of Corollary~\ref{cor:app-penalty-share}, exact for the unregularized statistic, gives penalty share \(m\lambda_n/(p+m\lambda_n)\), which decreases in \(p\).
At \(\lambda_n=1/\log n\), \(m=5\) and \(n=100\) it falls from \(0.521\) at \(p=1\) to \(0.352\) at \(p=2\) and \(0.266\) at \(p=3\).
The identity controls the average penalty share over the augmented cloud; by itself it does not bound distortion of the target geometry.
The smaller share motivated the expectation that the first-order predictions might be more accurate at \(p\ge2\), but it does not prove that conclusion.
The joint-target study of Section~\ref{sec:sim-exp2} has a realized projection ratio of \(1.509\) against the limit \(1.848\); Supplement~\ref{app:add-joint} discusses the penalty share and other possible contributions without isolating their effects.
\end{remark}

\subsection{When localization can be derived}
\label{app:ext-localization}

The localization assumptions have two parts: an annulus condition for candidates whose local parameter has norm between \(M\) and \(L_n\), and a global condition for all other candidates.
The annulus part follows from the other assumptions, as the next proposition shows.
The global part does not (Remark~\ref{rem:app-no-global}).

\begin{proposition}[Localization on the local annulus]
\label{prop:app-derived-localization}
Under Assumptions~\ref{ass:local-elliptical}, \ref{ass:local-linearization}, \ref{ass:cloud-approximation}, \ref{ass:MH-jacobian} and~\ref{ass:MH-cutoff}, the annulus condition \eqref{eq:app-MH-annulus} holds.
If in addition Assumptions~\ref{ass:PW-rates} and~\ref{ass:PW-technical} hold, then \eqref{eq:app-PW-annulus} holds.
\end{proposition}

\begin{proof}
When \(k=m\), set \(\widehat P_{n,\theta}=I_k\). When \(k>m\), use
\(\widehat P_{n,\theta}
=\widehat J(\widehat J^\top\widehat W\widehat J)^{-1}\widehat J^\top\widehat W\),
where \(\widehat W=(n\widehat\Sigma_{n,\theta})^{-1}\) and \(\widehat J=\widehat J_n(\theta)\).
The cloud and Jacobian assumptions, continuity of \(\Sigma\), and the uniform linearization give
\[
\sup_{\theta\in\Theta_n^L}\|\widehat P_{n,\theta}-P_\ast\|_{\mathrm{op}}
=o_P(1),\qquad
\sup_{\theta\in\Theta_n^L}\lambda_{\max}(n\widehat\Sigma_{n,\theta})
\le C:=2\lambda_{\max}(\Sigma_\ast)
\]
with probability tending to one. The matrices defining the projected statistic are nonsingular on this event.

Write \(x_n(h)=\sqrt n\{S_n-\widehat\mu_{n,\theta_n(h)}\}\) and
\(\sigma_0=\sigma_{\min}(J_\ast)>0\).
The uniform assumptions imply
\(x_n(h)=B_n-J_\ast h+r_n(h)\), where
\(\sup_{\norm h\le L_n}\norm{r_n(h)}/(1+\norm h)=o_P(1)\).
Since \(P_\ast J_\ast=J_\ast\), \(\widehat P_{n,\theta}\) is uniformly bounded in probability and \(B_n=O_P(1)\), the triangle inequality supplies nonnegative random variables \(a_n=o_P(1)\) and \(K_n=O_P(1)\) with
\[
\|\widehat P_{n,\theta_n(h)}x_n(h)\|
\ge(\sigma_0-a_n)\norm h-K_n
\qquad(\norm h\le L_n).
\]
The weighted projection identity therefore gives the uniform bound
\[
Q^{\mathrm{MH}}_{n,\theta_n(h)}(S_n)
\ge C^{-1}\bigl[(\sigma_0-a_n)\norm h-K_n\bigr]_+^2,
\qquad [x]_+=\max(x,0).
\]
The positive part makes the inequality valid even where the preceding lower bound is negative.

For Mahalanobis localization, Lemma~\ref{lem:app-MH-cutoff} gives a uniform upper cutoff \(c_{m,\alpha}+1\) with probability tending to one. Given \(\varepsilon>0\), choose \(K<\infty\) such that \(\limsup_n\Prob(K_n>K)<\varepsilon\), and choose \(M\) so that
\[
\sigma_0M/2-K>\sqrt{C(c_{m,\alpha}+1)}+1.
\]
On the event \(a_n<\sigma_0/2\), \(K_n\le K\), and the stated covariance and cutoff bounds, the discrepancy exceeds its cutoff by a positive amount uniformly for \(M\le\norm h\le L_n\). The event has limiting probability at least \(1-\varepsilon\), proving \eqref{eq:app-MH-annulus}.

For Penalized Wald, \(Q^{\mathrm{PW}}\ge\lambda_nQ^{\mathrm{MH}}\). On the annulus \(C_0\lambda_n^{-1/2}\le\norm h\le M_n\),
\[
\lambda_nQ^{\mathrm{MH}}_{n,\theta_n(h)}(S_n)
\ge C^{-1}
\bigl[(\sigma_0-a_n)C_0-\sqrt{\lambda_n}K_n\bigr]_+^2 .
\]
Here \(a_n=o_P(1)\) and \(\sqrt{\lambda_n}K_n=o_P(1)\), while Lemma~\ref{lem:app-PW-cutoff} gives a uniform upper cutoff \(c_{p,\alpha}+1\) with probability tending to one. Choosing \(C_0\) with
\(\sigma_0C_0/2>\sqrt{C(c_{p,\alpha}+1)}+1\)
makes the last lower bound strictly larger than every cutoff on an event of probability tending to one. This proves \eqref{eq:app-PW-annulus}.
\end{proof}

\begin{remark}[Separation of the binding function does not give global localization]
\label{rem:app-no-global}
When \(k>m\), the global conditions \eqref{eq:app-MH-global} and \eqref{eq:app-PW-global} do not follow from separation of the binding function, because the projection in the comparison statistic can remove the discrepancy that separates a distant candidate from the truth.
Take \(m=1\), \(k=2\), \(\mu(\theta)=(\cos\theta,\sin\theta)^\top\), \(S_n\sim N_2\{\mu(\theta^\ast),I_2/n\}\) with \(\theta^\ast=0\), and a parameter interval that contains \(0\) and \(\pi\) but not a full circle.
The Jacobian \(J(\theta)=(-\sin\theta,\cos\theta)^\top\) has rank one everywhere and \(\mu\) is injective on the interval.
At \(\theta=\pi\), however, the discrepancy \(\mu(\pi)-\mu(0)=(-2,0)^\top\) is orthogonal to \(J(\pi)=(0,-1)^\top\).
The projected statistic at \(\pi\) therefore depends on the release only through its second coordinate, which has the same distribution under \(\theta^\ast\) and under \(\pi\).
Even with an exact Jacobian and arbitrarily many simulations, the value \(\pi\) is accepted with probability tending to \(1-\alpha\).
Global localization needs separation of the projected signal, together with global control of the estimated projection, the cloud moments and the critical values, and we impose it as an assumption.
\end{remark}

\subsection{Implementing the dominating rule}
\label{app:ext-dominating}

When \(k>m\) and the boundary-level condition of Theorem~\ref{thm:MH-dominated} fails, as it does for every multivariate \(t\) limit, the theorem gives a rule that strictly improves on the projected Mahalanobis region, and \eqref{eq:app-dominating-explicit} shows it is again a \(K_\ast\)-ellipsoid whose radius adapts to the invariant.
This subsection records what would be needed to use it, and what it looks like concretely.

By Lemma~\ref{lem:app-conditional-elliptical} the conditional generator depends on \(w\) only through the scalar \(\varrho(w)=w^\top\Sigma_\ast^{-1}w\), so the adaptive radius is a function of one number.
Writing \(\varkappa(\varrho)\) for that radius, the rule accepts \(\theta_n(h)\) when
\begin{equation}
\label{eq:app-dominating-implementable}
(h-\widehat h_n)^\top K_\ast(h-\widehat h_n)
\le
\varkappa\bigl(\varrho(W_n)\bigr),
\qquad
W_n=(I_k-P_\ast)B_n,
\end{equation}
which requires three ingredients beyond the existing implementation: the invariant \(W_n\), which as defined involves the unknown \(\mu_\ast\) through \(B_n\), so that a computable version would use a candidate-centered residual such as \((I_k-\widehat P_{n,\theta})\sqrt n(S_n-\widehat\mu_{n,\theta})\) and would need its own approximation argument; the generator \(g\), or an estimate of it; and the calibration of \(\varkappa\) so that the marginal coverage is \(1-\alpha\).

\begin{proposition}[Conditional law and dominating rule for a multivariate
\(t\) limit]
\label{prop:app-dominating-t}
Let \(B\) be multivariate \(t_\nu\) in dimension \(k>m\) with scatter \(\Sigma\), \(\nu>2\), and let \(U,W\) be as in Lemma~\ref{lem:app-maximal-invariant}, with \(\varrho=\varrho_\Sigma(w)=w^\top\Sigma^{-1}w\) and \(\widetilde K_\ast=J_\ast^\top\Sigma^{-1}J_\ast\).
Then
\begin{equation}
\label{eq:app-t-conditional}
U\mid W=w
\;\sim\;
t_{\nu+k-m}\!\left(0,\
\frac{\nu+\varrho}{\nu+k-m}\,\widetilde K_\ast^{-1}\right),
\end{equation}
a multivariate \(t\) in dimension \(m\) with \(\nu+k-m\) degrees of freedom and scatter inflated by the factor \((\nu+\varrho)/\nu\) relative to \(\varrho=0\).
The common-level rule \eqref{eq:app-common-level-HDR} therefore accepts exactly when
\begin{equation}
\label{eq:app-dominating-t}
u^\top\widetilde K_\ast u\le\kappa(\varrho),
\qquad
\kappa(\varrho)
=
\lambda\,(\nu+\varrho)^{\frac{\nu+k-m}{\nu+k}}-(\nu+\varrho),
\end{equation}
with \(\lambda>0\) calibrated so that the marginal coverage is \(1-\alpha\).
The function \(\kappa\) is strictly positive for \(\nu+\varrho<\lambda^{(\nu+k)/m}\), zero at equality and negative beyond, so with \(\overline\varrho=\lambda^{(\nu+k)/m}-\nu\) the accepted set is empty on the event \(\{\varrho_\Sigma(W)>\overline\varrho\}\) and a single point on the event \(\{\varrho_\Sigma(W)=\overline\varrho\}\), which has probability zero; and, with \(\lambda=\lambda_\nu\) calibrated as above, \(\kappa(\varrho)\to\chi^2_{m,1-\alpha}\) as \(\nu\to\infty\) for each fixed \(\varrho\ge0\), uniformly for \(\varrho\) in compact sets.
The convergence is not uniform on \([0,\infty)\), because for each fixed \(\nu\), \(\kappa(\varrho)\to-\infty\) as \(\varrho\to\infty\).
\end{proposition}

\begin{proof}
By Lemma~\ref{lem:app-conditional-elliptical} the conditional density of \(U\) given \(W=w\) is proportional to \(g(u^\top\widetilde K_\ast u+\varrho)\) with \(g(t)=(1+t/\nu)^{-(\nu+k)/2}\).
Writing \(v=u^\top\widetilde K_\ast u\) and factoring,
\begin{equation}
\label{eq:app-t-factor}
1+\frac{v+\varrho}{\nu}
=
\left(1+\frac{\varrho}{\nu}\right)
\left(1+\frac{v}{\nu+\varrho}\right),
\end{equation}
so the conditional density is proportional to \((1+v/(\nu+\varrho))^{-(\nu+k)/2}\), the \(\varrho\)-dependent prefactor being absorbed into the normalizing constant.
Setting \(d=\nu+k-m\), so that \((d+m)/2=(\nu+k)/2\), this is the density of a multivariate \(t_d\) in dimension \(m\) with scatter \(S\) satisfying \(S^{-1}/d=\widetilde K_\ast/(\nu+\varrho)\), that is \(S=\{(\nu+\varrho)/d\}\widetilde K_\ast^{-1}\); this is \eqref{eq:app-t-conditional}.

For \eqref{eq:app-dominating-t}, compute the normalizing constant.
With \(y=\{(\nu+\varrho)\}^{-1/2}\widetilde K_\ast^{1/2}u\),
\[
\begin{aligned}
&\int_{\R^m}\left(1+\frac{v}{\nu+\varrho}\right)^{-(d+m)/2}du\\
&\quad=
(\nu+\varrho)^{m/2}\det(\widetilde K_\ast)^{-1/2}
\int_{\R^m}(1+\norm y^2)^{-(d+m)/2}dy\\
&\quad=
C_0(\nu+\varrho)^{m/2},
\end{aligned}
\]
with \(C_0>0\) finite and free of \(\varrho\) because \(d>0\).
Hence
\begin{equation}
\label{eq:app-t-density}
q_w(u)
=
\frac{1}{C_0}(\nu+\varrho)^{-m/2}
\left(1+\frac{v}{\nu+\varrho}\right)^{-(d+m)/2},
\end{equation}
whose peak value \(q_w(0)=C_0^{-1}(\nu+\varrho)^{-m/2}\) is strictly decreasing in \(\varrho\): a release far from the tangent space has a uniformly flatter conditional law.
The level set \(\{q_w\ge t\}\) is obtained by solving \eqref{eq:app-t-density} for \(v\): the condition is
\[
\left(1+\frac{v}{\nu+\varrho}\right)^{-(d+m)/2}
\ge
tC_0(\nu+\varrho)^{m/2},
\]
equivalently, raising both sides to the power \(-2/(d+m)<0\) and reversing,
\[
1+\frac{v}{\nu+\varrho}
\le
(tC_0)^{-2/(d+m)}(\nu+\varrho)^{-m/(d+m)} .
\]
Multiplying by \(\nu+\varrho\) and setting \(\lambda=(tC_0)^{-2/(d+m)}\) gives \(v\le\lambda(\nu+\varrho)^{1-m/(d+m)}-(\nu+\varrho)\), and \(1-m/(d+m)=d/(d+m)=(\nu+k-m)/(\nu+k)\), which is \eqref{eq:app-dominating-t}.

Positivity: \(\kappa(\varrho)>0\) iff \(\lambda>(\nu+\varrho)^{m/(\nu+k)}\), that is \(\nu+\varrho<\lambda^{(\nu+k)/m}\), giving the threshold \(\overline\varrho\). At \(\varrho=\overline\varrho\) the accepted set is the single point \(u=0\), and beyond it the conditional density never reaches the level \(t\) and the accepted set is empty.

For the limit, write \(\log\lambda_\nu=\{m/(\nu+k)\}\log\nu+\tau_\nu/\nu\).
For \(\varrho\) in a compact set and \(\tau_\nu\) bounded, expanding \(\log(\nu+\varrho)=\log\nu+\varrho/\nu+O(\nu^{-2})\) gives \(\lambda_\nu(\nu+\varrho)^{-m/(\nu+k)}=1+\tau_\nu/\nu+O(\nu^{-2})\), hence \(\kappa(\varrho)=\tau_\nu+O(\nu^{-1})\) uniformly in \(\varrho\).
It remains to show that \(\tau_\nu\to\chi^2_{m,1-\alpha}\).
For fixed \(\tau\in\R\), let \(\kappa_{\nu,\tau}\) be the radius \eqref{eq:app-dominating-t} with \(\log\lambda=\{m/(\nu+k)\}\log\nu+\tau/\nu\), and let \(\pi_\nu(\tau)\) be the coverage of the corresponding rule; \(\pi_\nu\) is nondecreasing in \(\tau\) because the radius is.
By \eqref{eq:app-t-conditional}, conditionally on \(W\) the variable \(V=U^\top\widetilde K_\ast U\) has the law of \(\{m(\nu+\varrho)/d\}\,F\) with \(F\sim F(m,d)\) and \(d=\nu+k-m\), so
\[
\pi_\nu(\tau)=\Exp_\nu\bigl[H_\nu\{\varrho_\Sigma(W)\}\bigr],
\qquad
H_\nu(\varrho)=F_{m,d}\Bigl\{\frac{d\,\kappa_{\nu,\tau}(\varrho)}{m(\nu+\varrho)}\Bigr\},
\]
where \(F_{m,d}\) is the \(F(m,d)\) distribution function, extended by zero on \((-\infty,0)\).
Fix \(M<\infty\).
The expansion above gives \(\sup_{\varrho\le M}\abs{\kappa_{\nu,\tau}(\varrho)-\tau}\to0\), and \(d/\{m(\nu+\varrho)\}\to1/m\) uniformly on \([0,M]\).
Since \(mF(m,d)\dto\chi^2_m\) as \(d\to\infty\) and the limit distribution function is continuous, Pólya's theorem gives \(\sup_x\abs{F_{m,d}(x/m)-\Prob(\chi^2_m\le x)}\to0\); combined with the uniform continuity of the \(\chi^2_m\) distribution function, this yields \(\sup_{\varrho\le M}\abs{H_\nu(\varrho)-\Prob(\chi^2_m\le\tau)}\to0\).
In whitened coordinates \(\varrho_\Sigma(W)\le\norm{\Sigma^{-1/2}B}^2\), and \(\norm{\Sigma^{-1/2}B}^2\) has the law of \(\chi^2_k/(\chi^2_\nu/\nu)\) with independent numerator and denominator, so for every \(M\)
\[
\Prob_\nu\{\varrho_\Sigma(W)>M\}
\le\Prob(\chi^2_k>M/2)+\Prob(\chi^2_\nu/\nu<1/2);
\]
the first term is small for large \(M\), and the second tends to zero as \(\nu\to\infty\) by the law of large numbers.
Since \(0\le H_\nu\le1\), splitting the expectation over \(\{\varrho_\Sigma(W)\le M\}\) and its complement and letting first \(\nu\to\infty\) and then \(M\to\infty\) gives \(\pi_\nu(\tau)\to\Prob(\chi^2_m\le\tau)\) for each fixed \(\tau\).
If \(\tau'<\chi^2_{m,1-\alpha}<\tau''\), then \(\pi_\nu(\tau')<1-\alpha<\pi_\nu(\tau'')\) for all large \(\nu\), and monotonicity places the calibrated value \(\tau_\nu\) in \((\tau',\tau'')\).
Hence \(\tau_\nu\to\chi^2_{m,1-\alpha}\); in particular \(\tau_\nu\) is bounded, and the expansion gives \(\kappa(\varrho)\to\chi^2_{m,1-\alpha}\) uniformly for \(\varrho\) in compact sets.
For fixed \(\nu\), \(\kappa(\varrho)\to-\infty\) as \(\varrho\to\infty\), because \((\nu+\varrho)^{(\nu+k-m)/(\nu+k)}\) grows more slowly than \(\nu+\varrho\).
\end{proof}

Two features of this rule differ from a first guess.
The conditional law is \emph{not} a \(t_\nu\) but a \(t_{\nu+k-m}\): conditioning on the invariant buys \(k-m\) degrees of freedom, so the conditional law has lighter tails than the marginal.
And \(\kappa\) is not proportional to \(1+\varrho/\nu\); it is the difference of a sublinear power and a linear term in \eqref{eq:app-dominating-t}, so it is eventually decreasing and eventually negative.
The rule therefore does not simply widen as \(\varrho\) grows.
Since \(\kappa'(\varrho)=\lambda a(\nu+\varrho)^{a-1}-1\) with \(a=(\nu+k-m)/(\nu+k)<1\), the radius may initially widen as \(\varrho\) grows, depending on \(\lambda\), but it eventually narrows, and the accepted set is empty once \(\kappa(\varrho)<0\), that is, once the conditional density is everywhere below the common level.

An empty report on a low-probability event is not a defect of validity, since coverage in \eqref{eq:app-equivariant-coverage} is a marginal statement and \(C^\ast\) attains \(1-\alpha\) exactly.
It is nonetheless a feature a user should know about, and it is a consequence of equalizing the boundary density level rather than the coverage level, which by Lemma~\ref{lem:app-conditional-NP} is what minimum expected volume requires.

\begin{example}[Numerical confirmation of the dominance]
\label{ex:app-dominance-numeric}
Take \(k=3\), \(m=2\), \(\nu=5\), \(\Sigma=I_3\), \(\widetilde K_\ast=I_2\) and \(\alpha=0.05\), so that \(W\) is scalar and \(\varrho=W^2\).
The marginal law of \(U\) is \(t_5\) in dimension two, so, in the scatter units of Proposition~\ref{prop:app-dominating-t}, the constant rule of \eqref{eq:app-MH-equivariant-opt} has radius \(c_{2,\alpha}=2F_{2,5,0.95}=11.5723\) and volume \(\omega_2c_{2,\alpha}\), whereas solving the calibration equation for \eqref{eq:app-dominating-t} gives \(\lambda=4.3376\) and expected volume \(\omega_2\times11.0343\).
The common-level rule therefore has
\begin{equation}
\label{eq:app-dominance-ratio}
\frac{\Exp[\Leb_2\{D^\ast_t(W)\}]}{\Leb_2(D^\ast)}
=
\frac{11.0343}{11.5723} = 0.9535,
\end{equation}
a volume reduction of \(4.65\%\) at coverage exactly \(0.95\), confirming Theorem~\ref{thm:MH-dominated} in this instance.
The empty-set event has probability \(8.1\times10^{-6}\) here, the threshold being \(\overline\varrho=349.0\), so the phenomenon discussed above is present but numerically negligible at these parameters.
\end{example}

The multivariate \(t\) is a scale mixture of normal distributions.
A large \(\varrho_\Sigma(W)\) means that the release landed far from the tangent space, which for this family is evidence that the mixing scale was large, so the informative component is also more dispersed than usual; by \eqref{eq:app-t-conditional} the conditional scatter grows with \(\varrho_\Sigma(W)\).
The direction of this dependence is specific to the family and is not shared by every elliptical generator.
A \(w\)-free rule cannot read that signal, and Theorem~\ref{thm:MH-dominated} is the statement that ignoring it costs volume, quantified in Example~\ref{ex:app-dominance-numeric}.
Note that the improvement is available only when \(k>m\), since otherwise there is no \(W\) to read, and that it requires knowing or estimating \(\nu\).
If \(\nu\) enters only through a comparison score used inside the rank construction, and the inference cloud is simulated from the correctly specified model, a wrong \(\nu\) changes power and width but not finite-sample validity, by Proposition~\ref{prop:conditional-validity}.
This protection does not extend to a region whose radius \(\varkappa\) is calibrated directly under a wrong distribution.
For example, if the limit is covariance-normalized \(t_5\) with \(k=3\) and \(m=2\) but the radius is calibrated under the Gaussian limit, the squared cutoff is \(\chi^2_{2,0.95}=5.991\), whereas the squared radius has the law of \(\tfrac65F_{2,5}\), so the coverage is \(0.936\) rather than \(0.95\).

\subsection{Calibration tables}
\label{app:ext-tables}

\begin{table}[htbp]
\centering
\small
\begin{tabular}{@{}r rrr rrr@{}}
\toprule
& \multicolumn{3}{c}{\(\alpha=0.05\)}
& \multicolumn{3}{c}{\(\alpha=0.10\)}\\
\cmidrule(lr){2-4}\cmidrule(lr){5-7}
\(R\) & \(a_{R,\alpha}\) & attainable size & coverage bound
      & \(a_{R,\alpha}\) & attainable size & coverage bound\\
\midrule
50   &  3 & 0.03922 & 0.96078 &  6 & 0.09804 & 0.90196\\
100  &  6 & 0.04950 & 0.95050 & 11 & 0.09901 & 0.90099\\
200  & 11 & 0.04975 & 0.95025 & 21 & 0.09950 & 0.90050\\
400  & 21 & 0.04988 & 0.95012 & 41 & 0.09975 & 0.90025\\
800  & 41 & 0.04994 & 0.95006 & 81 & 0.09988 & 0.90012\\
1000 & 51 & 0.04995 & 0.95005 &101 & 0.09990 & 0.90010\\
\bottomrule
\end{tabular}
\caption{Finite-\(R\) calibration of the inclusive rank rule.
The cutoff is \(a_{R,\alpha}=\lfloor\alpha(R+1)\rfloor+1\) from \eqref{eq:aRalpha}, the attainable size is \((a_{R,\alpha}-1)/(R+1)\) from Remark~\ref{rem:finite_sample_validity}, and the coverage bound is its complement.
Empirical repro coverages in Section~\ref{sec:simulations} are compared with the bound in the corresponding row, with numerical-search and failure conventions stated separately. Bootstrap coverages are compared with their nominal levels.
The excess of the coverage bound over \(1-\alpha\), namely \(\alpha-(a_{R,\alpha}-1)/(R+1)\), is \(0.0108\) at \(R=50\) for \(\alpha=0.05\), and \(0.00025\) and \(0.00050\) at \(R=200\) for \(\alpha=0.05\) and \(0.10\); on the displayed grid it first falls below \(10^{-4}\) at \(R=800\) for \(\alpha=0.05\) and at \(R=1000\) for \(\alpha=0.10\). The calibration gain from increasing \(R\) beyond \(200\) is therefore small, in line with Supplement~\ref{app:add-clouds}.}
\label{tab:app-finite-R}
\end{table}

\begin{table}[htbp]
\centering
\small
\begin{tabular}{@{}r rrr rrr@{}}
\toprule
& \multicolumn{3}{c}{\(p=1\)}
& \multicolumn{3}{c}{\(p=2\)}\\
\cmidrule(lr){2-4}\cmidrule(lr){5-7}
\(n\) & \(m=2\) & \(m=4\) & \(m=5\)
      & \(m=2\) & \(m=4\) & \(m=5\)\\
\midrule
100    & 0.303 & 0.465 & 0.521 & 0.178 & 0.303 & 0.352\\
200    & 0.274 & 0.430 & 0.486 & 0.159 & 0.274 & 0.321\\
300    & 0.260 & 0.412 & 0.467 & 0.149 & 0.260 & 0.305\\
400    & 0.250 & 0.400 & 0.455 & 0.143 & 0.250 & 0.294\\
500    & 0.243 & 0.392 & 0.446 & 0.139 & 0.243 & 0.287\\
1000   & 0.225 & 0.367 & 0.420 & 0.126 & 0.225 & 0.266\\
10000  & 0.178 & 0.303 & 0.352 & 0.098 & 0.178 & 0.213\\
\bottomrule
\end{tabular}
\caption{Exact cloud-average penalty share \(m\lambda_n/(p+m\lambda_n)\) from Corollary~\ref{cor:app-penalty-share}, at \(\lambda_n=1/\log n\).
The share decreases in \(n\) only logarithmically, so the Mahalanobis component of \eqref{eq:sec3-QPW} remains substantial at every simulated sample size: this is the quantity referred to in Supplements~\ref{app:limitations} and~\ref{app:further-sims}, and it is one candidate explanation for the shortfall in Section~\ref{sec:sim-exp3}.
It decreases in \(p\), which is the content of Remark~\ref{rem:app-multitarget-penalty}.}
\label{tab:app-penalty-share}
\end{table}

\subsection{Which result uses which assumption}
\label{app:ext-map}

The conditions for the repro theory fall into four groups. The bootstrap benchmark rests on the assumptions of \citet{wang2025optimal}.
The dependence of the repro results is as follows.

\emph{Group 0, used by nothing asymptotic.}
The finite-sample guarantee \eqref{eq:repro_finite_validity}, Theorems~\ref{thm:repro_coverage} and \ref{thm:repro_pvalue}, Proposition~\ref{prop:conditional-validity} and Remark~\ref{rem:PW-finite-validity} use exchangeability, permutation invariance and Lemma~\ref{lem:app-inclusive-rank}, and nothing else.
They hold if every other condition in the paper fails; see Remark~\ref{rem:app-finite-validity}.

\emph{Group 1, the local experiment.}
The binding-function condition \eqref{eq:sec3-binding-limit} and Assumptions~\ref{ass:local-elliptical}, \ref{ass:local-linearization}, \ref{ass:cloud-approximation} and \ref{ass:MH-jacobian} give the standing local conditions for the Mahalanobis and Penalized Wald results, with the explicit modifications stated for the rank-deficient extension.
Their model-based parts are verified for the location--scale model in Supplement~\ref{app:verification}, and Remark~\ref{rem:app-ver-residual} lists what is not verified there.

\emph{Group 2, cutoffs and localization.}
Assumptions~\ref{ass:MH-cutoff} and \ref{ass:MH-localization} are used by Lemma~\ref{thm:MH-hausdorff} and hence by everything downstream of it; Assumptions~\ref{ass:PW-rates}, \ref{ass:PW-technical} and \ref{ass:PW-localization} play the same role for Theorem~\ref{thm:PW-localization}. The Penalized Wald rates include the penalty, neighborhood and direction-error conditions, so the cloud and localization assumptions alone do not suffice for those conclusions.
The annulus part of the localization assumptions is derived from the other conditions in Proposition~\ref{prop:app-derived-localization}; when \(k=m\), Theorem~\ref{thm:app-primitive} derives every condition of this group, including the global part and the empirical-cutoff conditions, from Assumptions~\ref{ass:simulator} and~\ref{ass:tuning}.

\emph{Group 3, only for the optimality statements.}
The class definitions \ref{def:MH-cylindrical-class}, \ref{def:equivariant-joint}, \ref{def:PW-linear-class} and \ref{def:equivariant-target} are used only by Theorems~\ref{thm:MH-optimal-cyl}, \ref{thm:MH-optimal}, \ref{thm:PW-optimal-lin}, \ref{thm:PW-optimal} and the two dominance results.
Uniform integrability, and Assumption~\ref{ass:tail} as a sufficient condition for it, are used only by Corollaries~\ref{cor:MH-expected} and~\ref{cor:PW-expected}, which concern expected volumes.
The Gaussian or \(k=m\) restriction is needed for the equivariant optimality pair, and Theorems~\ref{thm:MH-dominated} and \ref{thm:PW-dominated} address its failure. Gaussian specializations elsewhere also give explicit coverage and width formulas.
The coverage, shape and width results do not depend on the optimality-class restrictions in Group 3.

Two consequences follow.
First, without the elliptical framework the large-sample conclusions of Sections~\ref{sec:joint} and~\ref{sec:nuisance} do not apply. The exact rank guarantees remain valid under their exchangeability assumptions, while the simulation figures remain empirical summaries subject to the numerical-search and reporting conventions described in Supplement~\ref{app:implementation}.
Second, a reader who accepts Groups 1 and 2 but doubts the optimality classes keeps the shape and volume results, Lemmas~\ref{thm:MH-hausdorff} and~\ref{thm:PW-target-Hausdorff} and Theorems~\ref{thm:PW-localization} and~\ref{thm:projection-cost}. Corollary~\ref{cor:power-comparison} additionally requires its stated convergence conditions along local alternatives. These are the results that motivate the simulation comparisons.
The optimality theorems explain why those shapes are the right ones; they are not needed to use them.

\section{Implementation Details}
\label{app:implementation}

This supplement documents how every result in Section~\ref{sec:simulations} and Supplement~\ref{app:additional} was computed.
It is a record of the numerical choices made in the code; the estimands, assumptions and proofs are in Sections~\ref{sec:setup}--\ref{sec:nuisance} and Supplement~\ref{app:additional-theory}.
The finite-sample validity of the exact rule depends on none of these choices, by Remark~\ref{rem:app-finite-validity}; they determine only how closely the implemented procedure tracks the exact one, and what the reported coverages measure.

The repro implementations build on \citet{awan2024simulation}, and PB--ADI follows \citet{wang2025optimal}; the actual searches and comparator archives are specified separately for each experiment.
Building on these implementations makes the Mahalanobis and PB--ADI marginal coverages and widths in Section~\ref{sec:sim-exp1} directly comparable with the published ones, which they match to within Monte Carlo error (Supplement~\ref{app:impl-exp1}).
In Experiment~1 the two repro statistics use the same interval-search framework. PB--ADI uses its own estimation and bootstrap construction, so the three procedures do not differ only in their comparison statistic; in the other experiments the repro searches can also differ.

\subsection{Core computational scheme}
\label{app:core}

\paragraph*{Common random numbers and clouds.}
In each replication the observed release is drawn first, then the inference cloud of size \(R\), then the auxiliary cloud of size \(R_{\mathrm{aux}}\), as consecutive blocks of one random-number stream.
The seeds are drawn once and reused at every candidate \(\theta\), so every simulated quantity is a deterministic function of \(\theta\) given the seeds, and the profiled objective is deterministic.
The inference cloud supplies the augmented sample whose ranks determine acceptance through \eqref{eq:acceptance-Q}; the auxiliary cloud supplies \(\widehat J_n(\theta)\) and \(\widehat C_n(\theta)\).
The two blocks are independent, which is what Proposition~\ref{prop:conditional-validity} requires: conditionally on the auxiliary cloud, the comparison statistic is a fixed permutation-invariant function of the augmented inference cloud.

\paragraph*{Jacobian and direction.}
Except in the scale-target study of Supplement~\ref{app:add-sigma}, the Jacobian is computed by finite differencing the auxiliary-cloud mean release with common random numbers, one coordinate of \(\theta\) at a time; the step and the one-sided rule at the bounds are given for each experiment below.
Reusing the seeds is essential here: differencing two independently seeded simulations would give a derivative estimate with variance of order \(h^{-2}R_{\mathrm{aux}}^{-1}\), whereas with common random numbers, and a simulator that is smooth in \(\theta\), the difference behaves like the derivative of a single realization; Remark~\ref{rem:app-tuning} explains why the smoothness of the simulator matters.
Given \(\widehat J_n\) and the auxiliary covariance \(\widehat\Sigma_{\mathrm{aux}}\), the direction is formed as in \eqref{eq:sec3-Peta} and \eqref{eq:sec3-Ieff},
\[
\widehat P_\eta
=
\widehat J_\eta(\widehat J_\eta^\top\widehat\Sigma_{\mathrm{aux}}^{-1}
\widehat J_\eta)^{-1}\widehat J_\eta^\top\widehat\Sigma_{\mathrm{aux}}^{-1},
\qquad
\widehat C_n=\widehat\Sigma_{\mathrm{aux}}^{-1}(I_k-\widehat P_\eta)
\widehat J_\beta .
\]
Here \(\widehat\Sigma_{\mathrm{aux}}\) is the covariance of the raw auxiliary releases, which estimates \(\Sigma(\theta)/n\), so this \(\widehat C_n\) is \(n\) times the normalized direction of Algorithm~\ref{alg:PW-statistic}, to which \eqref{eq:sec3-C-rate} refers.
The Wald quadratic is unchanged by this rescaling, but two numerical safeguards are applied on the raw scale and are not invariant to it: the scalar code compares the projected variance with a fixed threshold, and the joint-target code applies an eigenvalue floor to the projected covariance.
For a scalar target the Wald component is \(\{\widehat C_n^\top(z-\overline Z)\}^2/ \widehat C_n^\top\widehat\Sigma\widehat C_n\), where \(\overline Z\) and \(\widehat\Sigma\) are the mean and covariance of the augmented inference cloud; for the two-dimensional target of Section~\ref{sec:sim-exp2} it is the corresponding quadratic form \eqref{eq:sec3-QW}.

\paragraph*{Covariances and ranks.}
The augmented-cloud covariance entering the Penalized Wald statistic uses the divisor \(R+1\) in every experiment, which, apart from the ridges described below, is what makes the exact identities of Lemma~\ref{lem:app-Wald-average} hold.
The Mahalanobis depth of Experiment~1 and of the boundary study uses the divisor \(R\), as in \citet{awan2024simulation}; since a common rescaling of all quadratics leaves every rank unchanged (Supplement~\ref{app:mahalanobis-background}), this affects no decision.
Small ridges or eigenvalue floors, of order \(10^{-10}\) for the inference covariance and \(10^{-8}\) for the auxiliary covariance, are added before inversion.
They are deterministic and treat every member of the augmented cloud alike, so they preserve the finite-sample validity of the rank construction.
They do perturb the exact identities of Lemma~\ref{lem:app-Wald-average}, so the penalty shares quoted in Section~\ref{sec:simulations} are the unregularized values.
For the asymptotic theory, a ridge added to a raw covariance of order \(n^{-1}\) must be of smaller order than \(n^{-1}\); the fixed values above are not asymptotically negligible, and their finite-sample effect has not been quantified.
Ranks are computed with \verb|ties.method="max"|, the inclusive convention of \eqref{eq:NR}.
In Experiments~1 and~3 and in the \(\beta_1\) power study, acceptance compares the augmented score \(N_R(\theta)+1+T_{\mathrm{obs}}(\theta)\) of Algorithm~\ref{alg:accept} with \(a_{R,\alpha}\). This is pointwise equivalent to the integer rule; for a composite null an unattained supremum can make the augmented rule a conservative relaxation (Supplement~\ref{app:acceptance_routine}). The joint-target code adds the smaller tie-breaking term \(T_{\mathrm{obs}}(\theta)/2\), which likewise cannot change a pointwise decision, and the scale-target study decides on the integer rank alone.

\paragraph*{Penalty.}
Unless stated otherwise \(\lambda_n=1/\log n\), which satisfies \(\lambda_n\to0\), \(n\lambda_n\to\infty\) and \(\sqrt n\lambda_n\to\infty\).
At the simulated sample sizes the penalty share \eqref{eq:app-penalty-share} is large; Supplement~\ref{app:limitations} records the values.

\subsection{Nuisance search}
\label{app:search}

The integer-rank component is piecewise constant in the nuisance parameter and changes only when a simulated discrepancy crosses the observed one. The augmented score also contains the continuous tie-breaking term \(T_{\mathrm{obs}}\), which can provide local gradient information between rank changes; neither that information nor a local optimum determines the global profiled rank.
Where local optimization is used, the searches combine direct evaluations at starting points with optimization of the augmented rank-plus-score objective, which remains discontinuous at rank changes.
Finding one accepted value proves acceptance, and every search stops at the first accepted point it evaluates.
No optimizer proves that no accepted value exists, so a recorded non-acceptance may be either a genuine rejection or a search failure.
At a fixed target, missing an accepted nuisance value can turn an acceptance into a rejection when the remaining evaluations and reporting conventions are held fixed, thereby reducing coverage. This pointwise statement does not give a set-inclusion guarantee for the reported midpoint-grid or outer-bracket regions.

Table~\ref{tab:app-search} summarizes the searches.
Two features recur.
First, intervals are inverted by the slab bisection of Algorithm~\ref{alg:confidence_interval}, in which each slab \([\beta_{\mathrm{lo}},\beta_{\mathrm{hi}}]\times\mathcal H\) is tested by a bounded search over target and nuisance jointly, and the reported interval is the outer bracket at the final tolerance.
Second, in the scripts that follow the implementation of \citet{awan2024simulation}, the data-generating value is among the starting points.

\begin{table}[htbp]
\centering
\small
\renewcommand{\arraystretch}{1.15}
\begin{tabularx}{\textwidth}{@{}>{\raggedright\arraybackslash}p{0.19\textwidth}
  >{\raggedright\arraybackslash}X
  >{\raggedright\arraybackslash}p{0.20\textwidth}
  >{\raggedright\arraybackslash}p{0.14\textwidth}@{}}
\toprule
Study & Starting points & Local search & Tolerance \\
\midrule
Exp.~1 (main) &
initial test: \((\mu^\ast,\sigma^\ast)\), the center and the four quartile
points of the box; each slab: the slab end paired with the nuisance value of
the initial witness, and the center and quartile points of the slab &
\texttt{L-BFGS-B}, \(100\) iterations, from each start & \(10^{-3}\) \\
Exp.~1 (sweeps) &
initial test: \((\mu^\ast,\sigma^\ast)\); each slab: the slab end paired
with the nuisance value of the initial witness &
one \texttt{L-BFGS-B} run & \(0.1\) \\
Exp.~2, \(\beta_1\) test and clamping study &
\((\beta_0^\ast,\mu^\ast,\tau^\ast,\sigma^\ast)\), a moment anchor, and
\((0,0,1,0.5)\) &
\texttt{L-BFGS-B}, \(100\) iterations, from each start & test only \\
Exp.~2, \(\sigma\) target &
moment anchor, \((0,0,0,1)\), box midpoint, \(24\) Halton points, and the
previous witness &
compass search from the six best & scan \(0.05\), then \(0.01\) \\
Exp.~2, joint target &
calibrated \((\widehat\mu,\widehat\tau,\widehat\sigma(\beta))\), four
perturbations of it, and \((0,1,1)\) &
none (finite profile) & grid \\
Exp.~3 &
latest witness, data anchor, and two slab-centered points &
Nelder--Mead on the unit cube, \(100\) iterations, from each start &
\(10^{-4}\) \\
Boundary study &
initial test: \((S^{(1)},{S^{(2)}}^{1/2})\) from the release; each slab: the slab end
paired with the nuisance value of the initial witness &
one \texttt{L-BFGS-B} run & \(0.1\) \\
\bottomrule
\end{tabularx}
\caption{Nuisance searches by study.
Starting points are listed in the order in which they are evaluated.
A witness is an accepted parameter returned by a previous test.}
\label{tab:app-search}
\end{table}

\paragraph*{Consequence of the data-generating starting value.}
In Experiment~1 the first point evaluated is the true \((\mu^\ast,\sigma^\ast)\), and if it is accepted the interval is bisected outward from it, so the reported interval contains the true target.
The reported marginal coverage is therefore at least the pointwise coverage of the exact test at \(\theta^\ast\), which is at least \(0.95025\) by Theorem~\ref{thm:repro_coverage}.
In the \(\beta_1\) test of Experiment~2, at \(\beta_1^\ast=0\) the starting value is \(\theta^\ast\) itself, so the implemented null rejection probability is at most that of the exact test at \(\theta^\ast\), namely \(0.04975\).
Under the alternatives, adding candidate evaluations can only enlarge the accepted set when all other evaluations are held fixed; this comparison does not assert that rerunning a search without the starting value leaves its other evaluations unchanged.
The scale-target study, Experiment~3 and the boundary study use data-based starting values only; the joint-target study builds its nuisance candidates without the data-generating nuisance value, but its target grid is centered at the true target (Supplement~\ref{app:impl-exp2}).

\subsection{Experiment 1: private location--scale model}
\label{app:impl-exp1}

\paragraph*{Release.}
Observations \(X_i=\mu+\sigma U_i\) with \(U_i\) standard normal are clamped to \([L,U]=[0,3]\), and the release is
\[
S_n
=
\Bigl(
\frac1n\sum_{i=1}^n[X_i]_L^U+\frac{U-L}{n\epsilon}Z_1,
\ \
\frac1{n-1}\sum_{i=1}^n\bigl([X_i]_L^U-\overline{[X]}\bigr)^2
+\frac{(U-L)^2}{n\epsilon}Z_2
\Bigr),
\]
with \(Z_1,Z_2\) independent standard normal and \(\epsilon=1\).
The two statistics have replace-one sensitivities \((U-L)/n\) and \((U-L)^2/n\), so each coordinate is \(1\)-GDP and the pair is \(\sqrt2\)-GDP by the composition rule of Supplement~\ref{app:dp-background}.
The divisor \(n-1\) makes \(\Exp_\theta(S_n)\) exactly free of \(n\), so \eqref{eq:sec3-binding-limit} holds with zero error; the binding function is nonetheless not the identity, because clamping biases both coordinates (Example~\ref{ex:clamping}).

\paragraph*{Statistics.}
The search box is \(\mu\in[-2,5]\), \(\sigma\in[0.1,5]\), with \(n=100\), \(R=200\) and \(R_{\mathrm{aux}}=400\).
The Jacobian is computed by central differences with step \(10^{-3}\), replaced by a one-sided difference when a coordinate lies within one step of the boundary of the box; the auxiliary covariance is the sample covariance of the auxiliary cloud.
The two Penalized Wald statistics, for the \(\mu\) and the \(\sigma\) target, use the direction of Supplement~\ref{app:core} with the other coordinate as nuisance.
Directions are cached by \(\theta\).

\paragraph*{Intervals.}
Each interval is computed by the slab bisection of Table~\ref{tab:app-search}, with endpoint tolerance \(10^{-3}\).
The initial test is over the whole box.
In each slab the six starting points are evaluated directly and then used as starts for \texttt{L-BFGS-B}, and the slab is recorded as unresolved if any evaluation or optimizer run fails without an acceptance; when a slab is accepted, the bracket is tightened to the target coordinate of the accepted witness rather than to the slab midpoint.
The same procedure produces the Mahalanobis interval and both Penalized Wald intervals; the Penalized Wald interval for each target uses the statistic for that target.

\paragraph*{Joint coverage and area.}
Joint coverage is the pointwise test at \((\mu^\ast,\sigma^\ast)\).
The area of each joint region is computed on the rectangle spanned by the two marginal intervals of the same method, divided into \(49\times49\) cells; a cell contributes its area when the test at its midpoint accepts, and unresolved midpoints are counted as accepted.
This midpoint rule is a Riemann approximation to the area of the accepted set and differs from the cell rule of Algorithm~\ref{alg:confidence_grid}.

\paragraph*{PB--ADI.}
The adaptive indirect estimator of \citet{wang2025optimal} minimizes the Mahalanobis distance of the observed release from a fresh cloud of \(R_{\mathrm{ADI}}=50\) simulated releases by \texttt{L-BFGS-B} over the same box, started at \((S^{(1)},\max(S^{(2)},0)^{1/2})\).
The parametric bootstrap draws \(B=200\) releases from the fitted model and refits each by the same procedure, including its own moment start and a fresh simulation cloud; at least \(160\) successful refits are required.
Marginal intervals are basic bootstrap intervals, the \(\alpha/2\) and \(1-\alpha/2\) empirical quantiles of \(2\widehat\theta-\widehat\theta^{\ast}_b\), computed with R's default interpolated quantiles (type~7) rather than with an order-statistic convention, and truncated to the box.
The joint region is the ellipse \(\{\theta:(\theta-\widehat\theta)^\top S^{-1}(\theta-\widehat\theta)\le c\}\), where \(S\) is the covariance of the reflected draws and \(c\) is the empirical \((1-\alpha)\)-quantile of their squared Mahalanobis distances; its area is \(\pi c\det(S)^{1/2}\).
These follow the procedure of \citet{wang2025optimal}, with the optimization box of the repro search rather than theirs, and the resulting coverages and widths agree with their published coverages \(0.959\) and \(0.951\) and widths \(0.463\) and \(0.580\) to within Monte Carlo error.

\paragraph*{Seeds.}
Replication \(s\) is seeded by \verb|set.seed(s + 123)|.
The PB--ADI draws follow the repro clouds in the same stream.

\subsection{Experiment 2: private linear regression}
\label{app:impl-exp2}

\paragraph*{Release.}
The release is the vector of five clamped and noised empirical moments, in the coordinate order used throughout the implementation,
\begin{equation}
\label{eq:app-exp2-release}
S_n
=
\Bigl(
\overline{[X]},\ \overline{[Y]},\ \overline{[X]^2},\
\overline{[Y]^2},\ \overline{[XY]}
\Bigr)
+
\frac{1}{n\epsilon_{\mathrm{coord}}}
\bigl(2\Delta,\,2\Delta,\,\Delta^2,\,\Delta^2,\,2\Delta^2\bigr)\odot Z,
\qquad
Z\sim N_5(0,I_5),
\end{equation}
where \(\odot\) is coordinatewise multiplication, \(\Delta=2\), and \(\epsilon_{\mathrm{coord}}=\epsilon/\sqrt5\) with \(\epsilon=1\).
\(X\) and \(Y\) are clamped to \([-\Delta,\Delta]\); the third and fourth coordinates are the means of the squares of the clamped variables, each summand lying in \([0,\Delta^2]\) with replace-one sensitivity \(\Delta^2/n\); and the fifth coordinate clamps the product of the unclamped \(X\) and \(Y\) to \([-\Delta^2,\Delta^2]\), with sensitivity \(2\Delta^2/n\).
The first two coordinates have sensitivity \(2\Delta/n\).
Each coordinate is therefore \(\epsilon_{\mathrm{coord}}\)-GDP, and by the Euclidean composition rule the released vector satisfies \(\epsilon\)-GDP.
The noise scales are of order \(n^{-1}\), so the mechanism is second order relative to sampling, which is the first regime of Remark~\ref{rem:elliptical-scope}.
Corollary~\ref{cor:app-affine-binding} does not apply to this release.
Even without clamping, \(\Exp(Y^2)=(\beta_0+\beta_1\mu)^2+\beta_1^2\tau^2+\sigma^2\) is quadratic in the regression coefficients and \(\Var(Y)=\beta_1^2\tau^2+\sigma^2\) depends on the parameter, and since Gaussian tails exceed every finite clamping threshold with positive probability, there is no neighborhood in which clamping is absent.
The general rate conditions \eqref{eq:sec3-lambda-rates} are therefore the relevant ones for this design.

\paragraph*{The \(\beta_1\) test and the clamping study.}
Each replication tests \(H_0:\beta_1=0\) with nuisance \((\beta_0,\mu,\tau,\sigma)\) in the box \([-5,5]^2\times[0.001,5]^2\).
The Jacobian is computed by central differences with step \(h=10^{-3}\) and common random numbers.
Perturbations of \(\beta_1\), \(\beta_0\) and \(\sigma\) leave the generated \(X\) unchanged, so the two \(X\)-only coordinates are computed once per auxiliary cloud and reused for those three columns; and a forward difference replaces the central one when \(\tau\) or \(\sigma\) lies within \(h\) of its lower bound.
The auxiliary covariance is the sample covariance of the auxiliary cloud plus \(10^{-8}I_5\).
The search evaluates the three starting points of Table~\ref{tab:app-search} and then runs \texttt{L-BFGS-B} from each.
The moment anchor at \(\beta_1=0\) is \(\widehat\mu=S^{(1)}\), \(\widehat\tau=(S^{(3)}-{S^{(1)}}^2)^{1/2}\), \(\widehat\beta_0=S^{(2)}\) and \(\widehat\sigma=(S^{(4)}-{S^{(2)}}^2)^{1/2}\), with the two scale estimates bounded below by \(0.001\) and the anchor clamped to the box.
The null is rejected when no starting point and no optimizer output is accepted and every evaluation resolved.
The clamping study of Supplement~\ref{app:add-clamping} runs the same code over \(\Delta\in\{0.5,1,2,5,10\}\), \(n\in\{100,200,500,1000\}\) and \(\beta_1^\ast\in\{0,1\}\), with the noise scales of \eqref{eq:app-exp2-release} recomputed for each \(\Delta\).

\paragraph*{The scale target.}
The study of Supplement~\ref{app:add-sigma} targets \(\sigma\) with nuisance \((\beta_1,\beta_0,\mu,\tau)\), in the box \([-3,3]^3\times[0.05,3]\) for the nuisance and \(\sigma\in[0.05,1.5]\).
It differs from the \(\beta_1\) study in three respects.
The Jacobian of the auxiliary-cloud mean is computed analytically, by pathwise differentiation of the clamped moments: each clamped summand contributes the derivative of its argument times the indicator that the argument lies inside the clamp, which is valid because clamping is Lipschitz with kinks of measure zero.
The nuisance search evaluates the moment anchor \(\widehat\beta_1=(S^{(5)}-S^{(1)}S^{(2)})/(S^{(3)}-{S^{(1)}}^2)\), \(\widehat\beta_0=S^{(2)}-\widehat\beta_1S^{(1)}\), \(\widehat\mu=S^{(1)}\), \(\widehat\tau=(S^{(3)}-{S^{(1)}}^2)^{1/2}\), the point \((0,0,0,1)\), the box midpoint, \(24\) Halton points over the box and the witness from the previous \(\sigma\), and then runs a compass search from the six best by score, with initial steps \((0.4,0.4,0.4,0.3)\) halved to \(0.025\) over at most \(50\) passes.
The interval is obtained by scanning \(\sigma\) over \([0.05,1.5]\) with step \(0.05\) and bisecting each endpoint to tolerance \(0.01\); an endpoint at an end of the scan is reported as that end.
A replication fails, and is scored as non-coverage, when no grid value is accepted, when the accepted grid values form more than one connected component, or when a positive-definiteness check on a covariance or Gram matrix fails.
Acceptance uses the integer rank.
The search audit repeats the profile at every rejected grid value of the first \(100\) replications with \(64\) Halton points and \(12\) refinements.
The level-set study uses \(100\) separate replications on a \(41\times41\) grid of \((\beta_1,\beta_0)\) within \(\pm0.8\) of the truth, with \((\mu,\tau,\sigma)\) fixed at their data-generating values, and involves no search.

\paragraph*{The joint target.}
The study of Section~\ref{sec:sim-exp2} with target \((\beta_1,\beta_0)\) uses the release \eqref{eq:app-exp2-release} with nuisance box \(\mu\in[-5,5]\), \(\tau,\sigma\in[0.001,5]\).
The Penalized Wald direction is the \(5\times2\) matrix of \eqref{eq:sec3-Ieff}, estimated by central differences of the auxiliary-cloud mean with step \(10^{-3}\max(1,\abs{\theta_j})\), capped at \(0.45\) times the distance to the lower bound for \(\tau\) and \(\sigma\), with a forward difference at the bound; the auxiliary covariance uses divisor \(R_{\mathrm{aux}}\) plus \(10^{-8}I_5\).
No nuisance candidate uses the data-generating parameter.
In each replication \((\widehat\mu,\widehat\tau)\) is calibrated once, by \texttt{L-BFGS-B} with at most \(60\) iterations started at the moment values, by matching the simulated means of the clamped first and second \(x\)-moments, over the first \(50\) inference seeds, to \(S^{(1)}\) and \(S^{(3)}\); at each candidate \(\beta\), \(\widehat\sigma(\beta)\) minimizes the corresponding squared matching error for the three \(y\)-coordinates on the same seeds, by one-dimensional minimization over \(\sigma\in[0.001,5]\) with tolerance \(0.02\).
The candidate set, with each point clamped to the nuisance box, is
\[
(\widehat\mu,\widehat\tau,\widehat\sigma),\quad
(\widehat\mu,\widehat\tau,0.85\,\widehat\sigma),\quad
(\widehat\mu,\widehat\tau,1.18\,\widehat\sigma),\quad
(\widehat\mu,\widehat\tau\pm n^{-1/2},\widehat\sigma),\quad
(0,1,1),
\]
and \(\beta\) is accepted when any candidate is accepted.
Each resolved acceptance exhibits an accepted nuisance candidate, but restricting the nuisance search to this finite set can miss accepted target points. The reported area also fills midpoint cells and includes unresolved tests, so it is not a certified inner or outer approximation to the continuous profiled region; coverage is assessed by the test at the true target.
Each region is computed on a coarse-to-fine midpoint grid over a square box centered at \((\beta_1^\ast,\beta_0^\ast)\), with half-width, coarse step and fine step \((2,0.2,0.05)\), \((1.2,0.1,0.025)\), \((0.8,0.1,0.02)\) and \((0.4,0.05,0.01)\) at \(n=100,200,500,1000\).
The fine grid covers the bounding rectangle of the coarse cells whose midpoint test is accepted or unresolved, enlarged by two coarse cells on each side and clipped to the box. If no coarse midpoint is accepted or unresolved, the full fine-grid box is searched.
The code records two areas: the squared fine step times the number of accepted fine midpoints, and the same quantity with unresolved midpoints included. Table~\ref{tab:exp2-joint} reports the second; the two coincide when, as recorded, no midpoint is unresolved.
Because the box is centered at the data-generating value, a region reaching its edge would be truncated.
The reported average areas are much smaller than the box, but this alone does not exclude truncation. The available code records boundary-hit and refined-window indicators; the supplied table does not retain these diagnostics or identify the version used to generate the reported run.
Coverage is the test at \(\beta^\ast\) with the same candidate set; an unresolved test is counted as coverage, which is conservative.
The code also records the strict coverage, which counts only acceptances found at an evaluated point, the coverage after a local \texttt{L-BFGS-B} refinement from three of the candidates, and the coverage of the test at the full data-generating parameter.
PB--ADI uses \(R_{\mathrm{ADI}}=50\), two starting values (the closed-form moment estimator and \((0,0,0,1,1)\)), \texttt{L-BFGS-B} with \(100\) iterations over the box \([-5,5]^3\times[0.001,5]^2\), and \(B=200\) bootstrap releases, each refitted from its own moment start.
Let \(S\) be the sample covariance of the bootstrap errors \(\widehat\beta^{\ast}_b-\widehat\beta\), regularized by adding \(10^{-10}I_2\); its inverse is computed with eigenvalues floored at \(10^{-10}\). The region is the ellipse \(\{\beta:(\beta-\widehat\beta)^\top S^{-1}(\beta-\widehat\beta)\le\widehat c\}\), where \(B'\ge160\) is the number of finite squared Mahalanobis distances from the usable refits and \(\widehat c\) is their \(\lceil(B'+1)(1-\alpha)\rceil\)-th order statistic; its reported area is \(\pi\widehat c\det(S)^{1/2}\).
Usable fits and refits return finite parameter vectors; neither a zero optimizer convergence code nor a small matching objective is required. Replications without a usable fit or enough finite bootstrap distances are excluded, and the PB--ADI summaries retain only replications with both finite coverage and finite area.

\paragraph*{Seeds.}
The \(\beta_1\) test, the clamping study and the scale target pass the seed \(r+1000\) to \texttt{set.seed} for replication \(r\), and the level-set study passes \(100000+r\).
The joint target uses the seed \(10^7+10^4n+r\) for replication \(r\) at sample size \(n\), so that all three of its procedures share the observed release and the two repro procedures share the inference cloud.

\subsection{Experiment 3: objective perturbation}
\label{app:impl-exp3}

\paragraph*{Release.}
The parameter is \(\theta=(\beta_1,\beta_0,\log a,\log b)\), with \(Z_i=F^{-1}_{a,b}(V_i)\) for uniform \(V_i\), \(X_i=2Z_i-1\) and \(Y_i=\ind\{W_i\le\operatorname{expit}(\beta_0+\beta_1X_i)\}\) for uniform \(W_i\).
With \(\epsilon_1=0.9\epsilon\) and \(\epsilon_2=0.1\epsilon\), the first two coordinates of the release solve the \(\ell_\infty\) objective-perturbation problem of \citet{awan2021structure},
\[
\widehat b=\argmin_{b\in\R^2}
\Bigl\{\frac1n\sum_{i=1}^n\ell(b;X_i,Y_i)
+\frac{\Delta_\epsilon}{2n}\norm b^2
+\frac{2}{0.85\,\epsilon_1n}\,\xi_1^\top b\Bigr\},
\qquad
\Delta_\epsilon=\frac{0.5}{e^{0.15\epsilon_1}-1},
\]
where \(\ell\) is the logistic loss and \(\xi_1=G_1V_1\) is a \(K\)-norm draw, with \(G_1\sim\operatorname{Gamma}(3,1)\) and \(V_1\) uniform on \([-1,1]^2\).
The last two coordinates are \(\overline Z+\xi_{2,1}/(\epsilon_2n)\) and \(\overline{Z^2}+\xi_{2,2}/(\epsilon_2n)\), with \(\xi_2=G_2V_2\), \(G_2\sim\operatorname{Gamma}(3,1)\), and \(V_2\) uniform on the convex hull of the sensitivity space of \((Z,Z^2)\) for \(Z\in[0,1]\), drawn by rejection sampling.
Both components are \(K\)-norm mechanisms, so the release is \(\epsilon\)-DP by composition, accounted in the pure-DP notion of Definition~\ref{def:epsilon_dp}.

\paragraph*{Scale separation.}
For fixed \(\epsilon\) the perturbing linear term enters the first-order conditions with a coefficient of order \(n^{-1}\), and the moment coordinates have sensitivity of order \(n^{-1}\).
The mechanism therefore contributes \(O_P(n^{-1})\) to the release and is second order relative to the \(O_P(n^{-1/2})\) sampling fluctuation, so the local limit is the Gaussian limit of the unperturbed \(M\)-estimator.
This places the design in the first regime of Remark~\ref{rem:elliptical-scope}.
Under a shrinking budget \(\epsilon_n\propto n^{-1/2}\) the separation fails; that regime is not simulated.

\paragraph*{Solving the perturbed problem.}
For every simulated release the perturbed problem is solved by a vectorized damped Newton iteration, with at most \(100\) iterations, steps of length at most \(2\), convergence at gradient norm \(10^{-7}\) and acceptance at \(10^{-5}\).
Rows that fail are passed to \texttt{BFGS} with at most \(300\) iterations and then to \texttt{nlminb} with at most \(500\), and a solution is accepted only if its gradient norm is at most \(10^{-6}\); otherwise the release is recorded as not evaluable.

\paragraph*{Statistic and search.}
The Jacobian is computed by forward differences with step \(0.05\) in each coordinate of \(\theta\), reusing the generated \(Z\) for the two regression coefficients.
Before the direction is computed, \(\theta\) is rounded to a lattice of spacing \(\lambda_n^{1/2}/10\), and directions are cached on that lattice.
The auxiliary covariance uses divisor \(R_{\mathrm{aux}}\) with eigenvalue floor \(10^{-10}\).
The target range is \(\beta_1\in[-10,10]\) and the nuisance box is \(\beta_0\in[-10,10]\), \(\log a,\log b\in[-5,5]\).
The data anchor takes \((\beta_1,\beta_0)\) from the released coefficients, truncated to the box, and \((\log a,\log b)\) from the method-of-moments Beta fit to the released moments.
Each slab test evaluates the four starting points of Table~\ref{tab:app-search} directly and then runs Nelder--Mead on the unit cube of the slab from each, with at most \(100\) iterations and relative tolerance \(10^{-7}\); any visited point that reaches the threshold proves acceptance.
A slab is recorded as rejected only if at least one evaluation resolved and at least one optimizer run completed, and as unresolved otherwise.
Intervals are inverted by slab bisection to tolerance \(10^{-4}\), carrying the latest witness forward as the starting point.

\paragraph*{Seeds.}
Replication \(r\) is seeded by \verb|set.seed(r + 1000)|.

\subsection{Sensitivity and boundary studies}
\label{app:impl-additional}

\paragraph*{Sensitivity sweeps.}
The sweeps of Supplements~\ref{app:add-lambda} and~\ref{app:add-clouds} use the release, box and statistics of Supplement~\ref{app:impl-exp1}, \(1000\) replications per grid point and seeds \verb|set.seed(s + 123)|.
They vary one constant at a time: \(\lambda\in\{0,0.1,0.5,1,2,4,8\}\) at \((R,R_{\mathrm{aux}})=(200,400)\); \(R\in\{50,100,200,400,800\}\) at \(R_{\mathrm{aux}}=400\); and \(R_{\mathrm{aux}}\in\{50,100,200,400,800\}\) at \(R=200\), the last two with \(\lambda_n=1/\log n\).
Their search is simpler than that of the main study: each test evaluates its starting point and runs \texttt{L-BFGS-B} once from it, the endpoint tolerance is \(0.1\), an unresolved slab is treated as a rejection, and an interval whose initial test fails is scored as non-coverage.
Widths are therefore comparable within a sweep but not with Table~\ref{tab:exp1-main}.
The \(\lambda\) script additionally selects a value by minimizing width subject to a coverage floor and validates it on independent seeds \verb|set.seed(s + 100000)|; that selection uses coverage at the known truth and is not used anywhere in the paper.

\paragraph*{Boundary study.}
The study of Supplement~\ref{app:add-boundary} uses the release of Supplement~\ref{app:impl-exp1} with \(\mu^\ast\in\{1,1.5,2,2.5,3\}\), \(\sigma^\ast=1\), \(\epsilon\in\{0.1,0.2,0.5,1\}\), \(n=100\), \(R=200\), \(R_{\mathrm{aux}}=400\), \(100\) replications per cell and seeds \verb|set.seed(s + 123)|.
The search starts at \((S^{(1)},\max(S^{(2)},10^{-6})^{1/2})\), computed from the release, and otherwise follows the sweeps above.
Marginal coverage is read from the intervals.
Repro joint coverage records whether the cell of the \(49\times49\) grid over the marginal rectangle that contains the true parameter has an accepted midpoint; this is a property of the discretized implementation, not an evaluation of the score at the true parameter.
Failed \textsc{SimBaRepro} constructions are scored as non-coverage, whereas failed PB--ADI fits, or fits with too few successful bootstrap replicates, are excluded from the PB--ADI averages, so the PB--ADI coverages in this study are complete-case estimates and the two methods can use different denominators.
PB--ADI uses the settings of Supplement~\ref{app:impl-exp1} on the box \([-2,10]\times[10^{-6},10]\) of \citet{wang2025optimal}, and its joint coverage is the event that both of its marginal \(95\%\) intervals cover.
If both marginal intervals attain their nominal \(95\%\) coverage, the Bonferroni inequality gives joint coverage at least \(0.90\); if the two coverage events are independent and each has probability \(0.95\), the joint coverage is \(0.9025\). These facts do not give an exact \(0.90\) calibration or a finite-sample bootstrap guarantee.
The soft-clamp variant replaces \([x]_L^U\) by \(L+(U-L)/[1+\exp\{-1.5(x-(L+U)/2)\}]\) in the release, the acceptance test, the indirect estimator and the bootstrap.

\subsection{Numerical failures and reporting conventions}
\label{app:failure-rates}

Numerical failure and statistical rejection are distinct.
The exact rule \eqref{eq:acceptance-Q} is valid by Theorem~\ref{thm:repro_coverage} regardless of geometry or conditioning; an implementation must approximate the supremum in \eqref{eq:profile_pvalue}, and how it encodes an unresolved search determines what an empirical coverage figure means.
Four conventions appear in the paper, and they are not interchangeable.

\emph{Interval widening} (Experiment~1).
An unresolved initial test returns the whole search range, and an unresolved slab sets the corresponding endpoint to the end of the range.
This is conservative for coverage and inflates width.
The available code includes widening and boundary-hit flags, but the archived table does not retain those diagnostics or identify the code version that generated it. Thus the recorded failure rate of zero for Experiment~1 shows that every interval was returned, not that none was widened or reached a search boundary.

\emph{Rejection of unresolved slabs} (the sensitivity sweeps and the boundary study).
An unresolved slab is treated as a rejection, and a failed interval is scored as non-coverage.
This convention is not conservative: it can shorten an interval and convert a search failure into a reported miss.

\emph{Non-rejection} (the \(\beta_1\) test and the clamping study).
An unresolved test is counted as a non-rejection, which is conservative for size and for power; resolved-only rejection rates are recorded alongside.

\emph{Separate accounting} (Experiment~3, the scale target and the joint target).
Unresolved replications and replications with no accepted value are counted separately.
In Experiment~3 every replication records the status of its interval search.
None of the \(16\,000\) attempted replications was unresolved, and six, at most two in any cell, accepted no value of \(\beta_1\); Table~\ref{tab:app-exp3-status} reports the counts by cell.
Counting these six as non-coverage, the coverage over all \(1000\) replications is at least \(0.937\) in every cell, above the finite-\(R\) bound \(0.90050\). At \(\epsilon=0.1\), between \(743\) and \(995\) of the resolved intervals in each cell have width at least \(19\), against the full search width \(20\), so their widths are not informative.

\begin{table}[htbp]
\centering
\small
\caption{Experiment~3: status and coverage of the Penalized Wald intervals for \(\beta_1\), with \(1000\) attempted replications per cell. A replication is resolved when the interval search reached a decision at every candidate it needed, unresolved when the search stopped without such a decision, and empty when no value of \(\beta_1\) was accepted. Coverage is given among resolved replications, as plotted in Figure~\ref{fig:exp3-comparison}, and over all \(1000\) replications with every empty or unresolved replication counted as a miss. The finite-\(R\) bound for the exact rank rule is \(0.90050\). The last two columns give the mean width of the resolved intervals and the number with width at least \(19\), against the full search width \(20\).}
\label{tab:app-exp3-status}
\begin{tabular}{@{}rr rrr cc rr@{}}
\toprule
& & \multicolumn{3}{c}{Replications} & \multicolumn{2}{c}{Coverage} & \multicolumn{2}{c}{Width} \\
\cmidrule(lr){3-5}\cmidrule(lr){6-7}\cmidrule(lr){8-9}
\(n\) & \(\epsilon\) & resolved & unresolved & empty & resolved & all & mean & \(\ge19\) \\
\midrule
100 & 0.1 & 998 & 0 & 2 & 0.999 & 0.997 & 19.97 & 995 \\
100 & 0.3 & 1000 & 0 & 0 & 1.000 & 1.000 & 19.91 & 988 \\
100 & 1 & 999 & 0 & 1 & 1.000 & 0.999 & 17.37 & 617 \\
100 & 3 & 1000 & 0 & 0 & 0.993 & 0.993 & 5.15 & 15 \\
\addlinespace
200 & 0.1 & 999 & 0 & 1 & 0.999 & 0.998 & 19.96 & 994 \\
200 & 0.3 & 999 & 0 & 1 & 0.999 & 0.998 & 19.58 & 926 \\
200 & 1 & 1000 & 0 & 0 & 0.997 & 0.997 & 9.66 & 158 \\
200 & 3 & 1000 & 0 & 0 & 0.978 & 0.978 & 1.87 & 0 \\
\addlinespace
500 & 0.1 & 1000 & 0 & 0 & 1.000 & 1.000 & 19.86 & 975 \\
500 & 0.3 & 1000 & 0 & 0 & 0.998 & 0.998 & 13.75 & 363 \\
500 & 1 & 1000 & 0 & 0 & 0.983 & 0.983 & 1.65 & 0 \\
500 & 3 & 1000 & 0 & 0 & 0.945 & 0.945 & 0.88 & 0 \\
\addlinespace
1000 & 0.1 & 999 & 0 & 1 & 0.999 & 0.998 & 18.24 & 743 \\
1000 & 0.3 & 1000 & 0 & 0 & 0.980 & 0.980 & 3.80 & 10 \\
1000 & 1 & 1000 & 0 & 0 & 0.946 & 0.946 & 0.74 & 0 \\
1000 & 3 & 1000 & 0 & 0 & 0.937 & 0.937 & 0.57 & 0 \\
\bottomrule
\end{tabular}
\end{table}
In the scale target failed replications stay in the denominator and are scored as non-coverage, with \(11\) of \(1000\) failing.
The joint-target code counts an unresolved test at the truth as coverage and records the strict coverage separately. No unresolved truth tests or grid cells were reported for the repro runs; the reported and strict coverage coincide if every attempted replication is retained, but the aggregate table does not retain the counts needed to verify that additional condition.

The asymmetry described in Supplement~\ref{app:search} drives all of this.
The bound concerns the population coverage of the exact rule, so an empirical coverage can fall below it by Monte Carlo variation alone; a value well below the bound, relative to its binomial standard error, points to the numerical search or to the failure convention, but does not by itself identify the cause.

\subsection{Reproducibility}
\label{app:reproducibility}

All experiments are implemented in \textsf{R}.
The repository cited in the Data and Code Availability statement is organized as \texttt{codes/}, \texttt{results/} and \texttt{tabulation/}.
Table~\ref{tab:app-scripts} lists the script behind each reported result.

\begin{table}[htbp]
\centering
\small
\renewcommand{\arraystretch}{1.15}
\begin{tabularx}{\textwidth}{@{}>{\raggedright\arraybackslash}p{0.40\textwidth}X@{}}
\toprule
Script & Result \\
\midrule
\texttt{exp1\_coverage.R} & Table~\ref{tab:exp1-main} \\
\texttt{exp1\_lambda\_grid\_optimal.R} & Supplement~\ref{app:add-lambda} \\
\path|exp1_R_point_cloud_sensitivity.R| & Supplement~\ref{app:add-clouds}, inference cloud \\
\texttt{exp1\_R\_aux\_sensitivity.R} & Supplement~\ref{app:add-clouds}, auxiliary cloud \\
\texttt{exp2\_linearreg\_eff.R} & Figure~\ref{fig:exp2-comparison}, Penalized Wald results \\
\path|two_target_dim_mh_pw_pbadi.R| & Table~\ref{tab:exp2-joint} \\
\texttt{clamp\_sensitivity.R} & Supplement~\ref{app:add-clamping}, Penalized Wald results \\
\path|exp2_sigma_penalized_efficient.R| & Supplement~\ref{app:add-sigma} 
\\
\texttt{eff.R} & Figure~\ref{fig:exp3-comparison}, Penalized Wald results \\
\path|aggregate_exp3_status.R| & Table~\ref{tab:app-exp3-status} and the Experiment~3 counts in Supplement~\ref{app:failure-rates} \\
\texttt{failure\_v1.R} & Supplement~\ref{app:add-boundary}, hard clamp \\
\texttt{failure\_v2.R} & Supplement~\ref{app:add-boundary}, hard and soft clamp at \(\mu^\ast=3\) \\
\texttt{tabulate\_all\_aligned.R} & the LaTeX tables, and Figures~\ref{fig:exp2-comparison} and~\ref{fig:exp3-comparison} and Figure~\ref{fig:delta-sensitivity}, from the archived results and the published comparator values \\
\bottomrule
\end{tabularx}
\caption{Scripts and the results they produce.
The tabulation script reads the saved results and reruns no simulation.}
\label{tab:app-scripts}
\end{table}

The seed of each replication is fixed as stated in Supplements~\ref{app:impl-exp1}--\ref{app:impl-additional}.
Within a replication the observed release, the inference cloud and the auxiliary cloud are drawn as consecutive blocks of one stream in a fixed order, so the randomness assigned to a replication does not depend on the order in which parallel workers finish.
Parallel execution uses PSOCK clusters through \texttt{foreach} and \texttt{doSNOW}, with BLAS and OpenMP thread counts restricted to one inside workers; the number of workers affects elapsed time but not any reported number.
Searches use \texttt{optim} with \texttt{method="L-BFGS-B"} and \texttt{maxit}\,\(=100\) unless stated otherwise.
The archived comparator values for the scalar-slope study in Section~\ref{sec:sim-exp2} and the logistic study in Section~\ref{sec:sim-exp3} come from the public repository of \citet{wang2025optimal}, \texttt{JordanAwan/debiased\_dp\_parametric\_bootstrap}, at commit \texttt{232ec0b}. The comparators in Section~\ref{sec:sim-exp1} and the joint-target study in Section~\ref{sec:sim-exp2} are recomputed with our implementation.
For the scalar-slope study in Section~\ref{sec:sim-exp2}, the Mahalanobis-depth, naive-bootstrap and PB--ADI rejection rates are the archived files \texttt{Figure5/results/*.csv}; the implemented settings there match our design, although the text of that paper lists a different intercept and error scale, and the Mahalanobis-depth values coincide with those published by \citet{awan2024simulation}.
For Section~\ref{sec:sim-exp3}, the Mahalanobis-depth widths are the \(90\%\) values committed in \texttt{Figure6/plot\_objpert.py}; that repository does not contain the underlying interval files, so these values are verified against the archive rather than reproduced from all replications.

\subsection{Known limitations of the numerical study}
\label{app:limitations}

\begin{enumerate}[leftmargin=*]

\item \emph{Just-identified designs only.}
All experiments have \(k=m\) with a nonsingular release Jacobian, so by Remark~\ref{rem:MH-just-identified} the projected Mahalanobis statistic coincides with the ordinary Mahalanobis statistic and Assumption~\ref{ass:MH-jacobian} is vacuous for the joint procedure.
The overidentified case \(k>m\), where projection matters, and the rank-deficient case of Supplement~\ref{app:MH-rank-deficient} are not simulated.

\item \emph{Data-generating starting values.}
Experiment~1 and the \(\beta_1\) test of Experiment~2 follow the implementation of \citet{awan2024simulation}, which includes the data-generating value among the starting points.
As Supplement~\ref{app:search} explains, this makes the population marginal coverages of the repro intervals in Experiment~1 at least \(0.95025\) and the population null rejection probabilities of the Penalized Wald test in Experiment~2 at most \(0.04975\) by construction; empirical estimates remain subject to Monte Carlo variation. Starting points can also affect which accepted values the search finds, and hence the reported widths and power, so the results in those sections are properties of the implementation described here.

\item \emph{Failure conventions differ across studies.}
As set out in Supplement~\ref{app:failure-rates}, coverage figures are not strictly comparable across studies.
In particular the boundary-study figures, which use the non-conservative convention, should not be read as properties of the exact rule.

\item \emph{Sensitivity studies use a simpler search.}
The sweeps of Supplements~\ref{app:add-lambda} and~\ref{app:add-clouds} use one start per slab and an endpoint tolerance of \(0.1\), against six starts and \(10^{-3}\) in the main Experiment~1 implementation.
Absolute widths from those subsections are not comparable with Table~\ref{tab:exp1-main}; only the within-sweep comparisons are meaningful.

\item \emph{Different joint regions in the boundary study.}
The PB--ADI joint region of Supplement~\ref{app:add-boundary} is a rectangle of two marginal \(95\%\) intervals. If both marginal coverages attain that level, its joint coverage is at least \(0.90\), without an exact \(0.90\) calibration; the repro joint rules are calibrated at level \(0.95\).

\item \emph{Tuning is fixed, not sequential.}
The finite-difference steps and the direction lattice of Supplements~\ref{app:impl-exp1}--\ref{app:impl-exp3} are constants.
By Remark~\ref{rem:app-tuning} they are finite-sample approximations to sequences satisfying Assumption~\ref{ass:PW-rates}, and their adequacy at these sample sizes is not a verification of that assumption.
In particular local Lipschitz continuity and a lattice of exact order \(\lambda_n^{1/2}\) do not by themselves establish the sufficient \(o(\lambda_n^{1/2})\) direction-error bound.

\item \emph{The penalty is far from negligible.}
The cloud-average penalty share is \(m\lambda_n/(p+m\lambda_n)\) by Corollary~\ref{cor:app-penalty-share}.
With \(\lambda_n=1/\log n\) it is \(0.303\) in Experiment~1 at \(n=100\); in Experiment~2 with \(m=5\) and \(p=1\) it is \(0.521\), \(0.486\), \(0.467\), \(0.455\), \(0.446\) and \(0.420\) at \(n=100,200,300,400,500,1000\), and with \(p=2\) it is \(0.352\), \(0.321\), \(0.287\) and \(0.266\) at \(n=100,200,500,1000\); and in Experiment~3 with \(m=4\) it is \(0.465\), \(0.430\), \(0.392\) and \(0.367\) at \(n=100,200,500,1000\).
The Mahalanobis component therefore still carries a large fraction of the discrepancy at every simulated sample size, which is one candidate explanation for the shortfalls in Section~\ref{sec:sim-exp3} and in the joint target of Section~\ref{sec:sim-exp2}, discussed further in Supplement~\ref{app:add-joint}.

\item \emph{Elliptical limits are assumed, not verified.}
The mechanism noise of Experiment~3 is not elliptical in finite samples; the theory applies through the scale-separation argument of Supplement~\ref{app:impl-exp3}, which makes the mechanism second order at fixed \(\epsilon\).
We do not verify the resulting Gaussian approximation numerically, and its quality at \(n=100\) with small \(\epsilon\) is the second candidate explanation for that shortfall.

\item \emph{Privacy notions differ by experiment.}
Experiments~1 and~2 are calibrated in GDP, at \(\sqrt2\)-GDP and \(1\)-GDP respectively, while Experiment~3 is calibrated in \(\epsilon\)-DP.
Privacy budgets are therefore not comparable across experiments.

\item \emph{Monte Carlo resolution.}
With \(1000\) replications the standard error of a coverage estimate near \(0.95\) is \(0.0069\), so the approximate \(95\%\) Monte Carlo margin of error of a single coverage estimate is \(0.014\); for a difference between two estimates it depends on whether they come from paired replications.
Coverage differences must be assessed at this resolution, while width differences require their own Monte Carlo standard errors. The auxiliary-cloud width differences in Supplement~\ref{app:add-clouds} are below their width-specific errors, but the positive-penalty width variation in Supplement~\ref{app:add-lambda} is appreciably larger than those errors.

\item \emph{No decomposition of the Experiment~3 gap.}
Three candidate mechanisms are named in Supplement~\ref{app:further-sims}, but we have not designed an experiment separating their contributions.
The shortfall relative to the predicted \(41\%\) is therefore documented rather than explained.

\item \emph{Comparisons between implemented procedures.}
The comparator values of Sections~\ref{sec:sim-exp2} and~\ref{sec:sim-exp3} are archived results of the public implementation of \citet{wang2025optimal}, whose numerical search differs from ours (Supplement~\ref{app:reproducibility}).
\end{enumerate}

\section{Additional Simulation Studies}
\label{app:additional}

This supplement reports the boundary stress test and the sensitivity studies referred to in Remark~\ref{rem:additional}, together with the complete scale-target experiment and additional diagnostics for the joint-target experiment in Section~\ref{sec:sim-exp2}.
Supplement~\ref{app:add-boundary} reports the hard- and soft-clamping stress test.
Supplements~\ref{app:add-lambda} and~\ref{app:add-clouds} examine the numerical constants the user must choose: the penalty weight \(\lambda_n\), the auxiliary cloud size \(R_{\mathrm{aux}}\) and the inference cloud size \(R\).
Supplement~\ref{app:add-clamping} examines the clamping range \(\Delta\), Supplement~\ref{app:add-sigma} reports the scale target, and Supplement~\ref{app:add-joint} discusses the joint target.
None of these studies changes the qualitative conclusions of Section~\ref{sec:simulations}.
Their implementation is described in Supplements~\ref{app:impl-exp2} and~\ref{app:impl-additional}.

Two of the three constants do not change the universal rank cutoff: for fixed \(\lambda_n\) and \(R_{\mathrm{aux}}\) the acceptance rule \eqref{eq:acceptance-Q} is calibrated exactly as in Supplement~\ref{app:core}, although these constants affect the scores and hence the accepted set. Coverage is reported as a Monte Carlo diagnostic and as a check on numerical profiling rather than as a test of calibration.
The inference cloud is different: changing \(R\) changes the cutoff \(a_{R,\alpha}=\lfloor\alpha(R+1)\rfloor+1\) and hence the finite-\(R\) coverage bound itself.
The reporting conventions of Supplement~\ref{app:failure-rates} apply throughout, and they matter specifically for Supplement~\ref{app:add-boundary}.

Unless stated otherwise these studies use the clamped location--scale model of Section~\ref{sec:sim-exp1} with \(n=100\), \(\epsilon=1\) per coordinate, hence \(\sqrt2\)-GDP overall, \((\mu^\ast,\sigma^\ast)=(1,1)\), \(\alpha=0.05\) and \(1000\) replications per design point, varying one constant at a time with the rest at baseline.

\subsection{Behavior at the clamping boundary}
\label{app:add-boundary}

The main experiments operate where the mean release varies regularly with the parameter.
Hard clamping is a useful stress test because that regularity deteriorates once a substantial fraction of the observations reaches the boundary.
We therefore move the true mean toward the upper clamp, retaining the release of Section~\ref{sec:sim-exp1} with \([L,U]=[0,3]\), \(\sigma^\ast=1\), \(R=200\), \(R_{\mathrm{aux}}=400\), \(\alpha=0.05\), and varying
\[
\mu^\ast\in\{1,1.5,2,2.5,3\},
\qquad
\epsilon\in\{0.1,0.2,0.5,1\}.
\]
At \(\mu^\ast=3\) the latent distribution is centered on the boundary, so \(\Prob(X>U)=0.5\) and about half the sample saturates before clamping.
Each of the twenty cells uses \(100\) replications, giving a Monte Carlo standard error near \(0.95\) of about \(0.022\); only deviations large relative to that are interpreted.
Unlike Experiment~1, this study starts every search from the release rather than from the data-generating value (Supplement~\ref{app:impl-additional}), so its empirical coverages are sensitive to the numerical search and grid approximation as well as to Monte Carlo variation; the starting-point argument used for Experiment~1 does not apply.

\paragraph*{What clamping does and does not do to the Jacobian.}
One might attribute any deterioration to non-differentiability, but expectation smooths the pointwise kink.
For \(X\sim N(\mu,\sigma^2)\),
\begin{equation}
\label{eq:clamp-mean-derivative}
\frac{\partial}{\partial\mu}\Exp\bigl[[X]_L^U\bigr]
=
\Phi\!\left(\frac{U-\mu}{\sigma}\right)
-\Phi\!\left(\frac{L-\mu}{\sigma}\right),
\end{equation}
which at \(L=0\), \(U=3\), \(\sigma=1\) equals \(0.819\), \(0.866\), \(0.819\), \(0.685\) and \(0.499\) at \(\mu^\ast=1,1.5,2,2.5,3\).
Two features matter.
The sequence is not monotone in \(\mu^\ast\), rising between \(1\) and \(1.5\) before falling; and at the worst cell it is merely halved, not close to zero.
These values show that the derivative of the mean release with respect to \(\mu\) remains nonzero; alone they do not establish the rank or conditioning of the full two-coordinate Jacobian. Full rank follows separately from Lemma~\ref{lem:app-ver-jacobian}.
Reduced sensitivity of the mean coordinate may make the estimated target and nuisance directions harder to separate numerically, but this derivative calculation does not quantify that effect.
Such instability would bear on the Penalized Wald statistic specifically, because only it builds a target-specific direction from an estimated Jacobian.

To probe whether smoothness of the release map is implicated we repeat the hardest column with the bounded smooth surrogate clamp
\[
T(x)=L+\frac{U-L}{1+\exp\{-\kappa(x-(L+U)/2)\}},
\qquad \kappa=1.5,
\]
applied identically in the release, the repro acceptance calculation, the indirect estimator and the bootstrap resampler.
Because both maps take values in \([L,U]\), the replace-one sensitivity bounds and hence the noise calibration are unchanged.
The two versions are nevertheless not information-equivalent, so the comparison is diagnostic and does not decompose numerical Jacobian error from intrinsic information loss.

\begin{figure}[!htbp]
\centering
\includegraphics[width=0.95\linewidth]{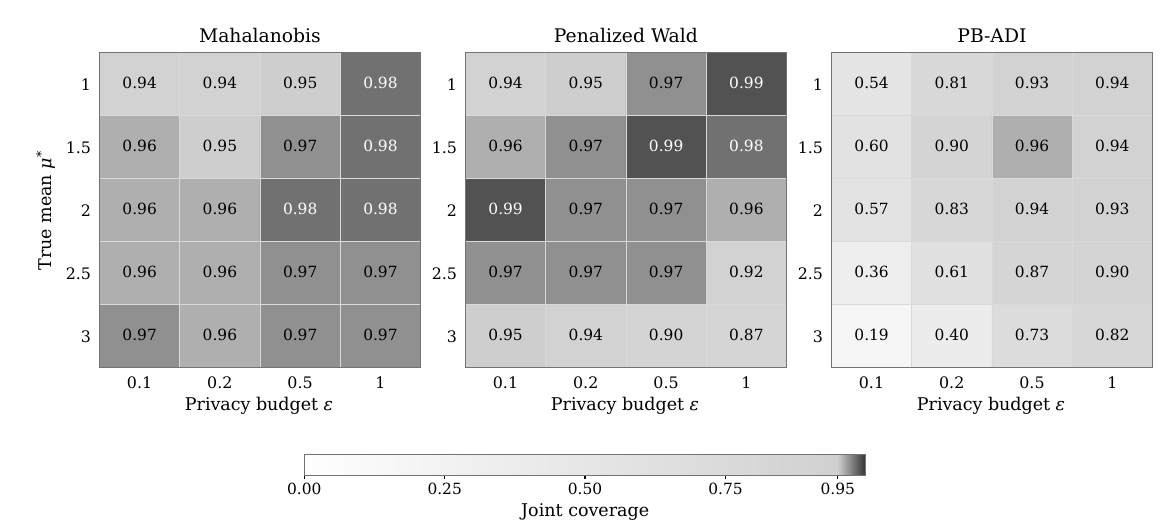}
\caption{Joint coverage for $(\mu,\sigma)$ as the true mean approaches the
upper clamp $U=3$, where half the latent distribution lies above the upper
bound. Rows are $\mu^\ast$ and columns are the GDP parameter
$\epsilon$ per coordinate; the released pair satisfies
$\sqrt{2}\epsilon$-GDP. Mahalanobis and Penalized Wald approximate
nominal $95\%$ joint regions, with lower bound $0.95025$ for the exact rank
rules. PB--ADI instead uses a rectangle of two nominal $95\%$ marginal
intervals; valid marginal calibration would imply a joint lower bound of
$0.90$, not an exact joint level. The gray scale breaks at $0.95$, so light
cells indicate observed coverage below that reference, not by themselves
population undercoverage. Each cell has $100$ attempted replications:
failed repro constructions count as non-coverage, whereas failed PB--ADI
fits are excluded from its averages. The Monte Carlo standard error near
coverage $0.95$ is about $0.022$ when all $100$ replications contribute.}
\label{fig:boundary-joint}
\end{figure}
\begin{figure}[!htbp]
\centering
\includegraphics[width=0.78\linewidth]{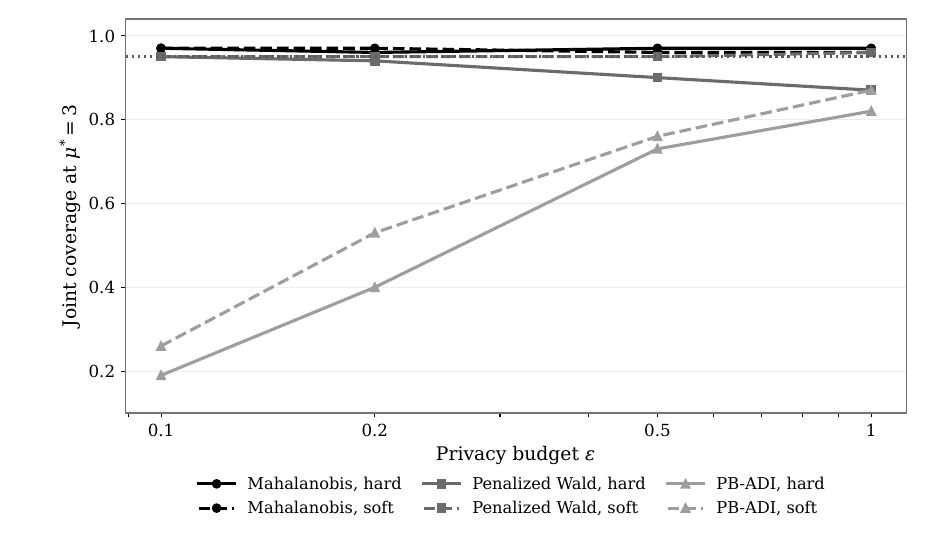}
\caption{Joint coverage at $\mu^\ast=3$ under hard (solid) and soft (dashed)
clamping. The horizontal axis is the GDP parameter $\epsilon$
per coordinate; the released pair satisfies
$\sqrt{2}\epsilon$-GDP. Both maps use the same sensitivity bounds
and privacy-noise calibration, but smoothing changes the information
retained as well as differentiability, so this comparison does not isolate
numerical derivative error. Each map is used consistently in the release,
repro calculation, indirect estimator and bootstrap. The dotted line is
the exact repro coverage bound $0.95025$; it is not a joint-coverage bound
for the PB--ADI rectangle of two nominal $95\%$ marginal intervals. Each
cell has $100$ attempted replications. Failed repro constructions count as
non-coverage, whereas PB--ADI averages exclude failed fits. The Monte Carlo
standard error near $0.95$ is about $0.022$ when all $100$ replications
contribute.}
\label{fig:boundary-soft}
\end{figure}

\paragraph*{Results.}
Under hard clamping, PB--ADI deteriorates sharply: its joint coverage falls to \(0.19\) at \(\mu^\ast=3\), \(\epsilon=0.1\), and is below \(0.75\) in eight of the twenty cells.
Its joint region is the rectangle of two marginal \(95\%\) intervals. If those marginal coverages attain their nominal levels, its joint coverage is at least \(0.90\) by Bonferroni (Supplement~\ref{app:impl-additional}); \(0.90\) is therefore a conditional lower reference, not an exact target or a finite-sample guarantee for PB--ADI.
Mahalanobis depth is the most stable, between \(0.94\) and \(0.98\) across the grid, which is consistent with its requiring no target-specific Jacobian.
The Penalized Wald procedure is well calibrated over most of the grid but degrades in the last row, reaching \(0.87\) at \(\mu^\ast=3\), \(\epsilon=1\).

Replacing the hard clamp by the smooth surrogate raises Penalized Wald coverage at \(\mu^\ast=3\) to roughly \(0.95\)--\(0.96\) while leaving Mahalanobis essentially unchanged.
PB--ADI improves only partially, from
\[
(0.19,\ 0.40,\ 0.73,\ 0.82)
\qquad\text{to}\qquad
(0.26,\ 0.53,\ 0.76,\ 0.87)
\]
across \(\epsilon\in\{0.1,0.2,0.5,1\}\), so smoothing does not repair it at the strongest privacy levels.

\paragraph*{How these numbers should be read.}
Two of the figures just quoted, \(0.87\) for Penalized Wald and \(0.94\) for Mahalanobis, are below the finite-\(R\) bound \(0.95025\), which bounds the population coverage of the exact rule.
By Theorem~\ref{thm:repro_coverage}, with Proposition~\ref{prop:conditional-validity} covering the auxiliary cloud, the exact rule \eqref{eq:acceptance-Q} has coverage at least \(0.95025\) at \(R=200\) for any permutation-invariant comparison statistic, unconditionally: no ellipticity, no rank condition on the Jacobian, no bound on clamping, and no accuracy requirement whatever on \(\widehat C_n\).
An empirical coverage can fall below this bound by Monte Carlo variation alone: with \(100\) replications and true coverage \(0.95025\), a value of \(0.94\) or less has probability about \(0.38\), so the Mahalanobis \(0.94\) is unremarkable, while a value of \(0.87\) or less has probability about \(0.0014\), so the Penalized Wald \(0.87\) is strong evidence of undercoverage of the implemented procedure, although it does not by itself identify the cause.
Two features of the implementation are plausible causes.
The search uses one starting point per slab, started from the release, so it can miss accepted values that a stronger search would find.
And an unresolved slab is treated as a rejection, the convention of Supplement~\ref{app:failure-rates} that, unlike the widening convention of Supplement~\ref{app:impl-exp1}, is not conservative and converts search failures into reported misses.

What the experiment suggests is that the profiled search degrades near the boundary, and more for the target-specific statistic.
Two structural features could contribute: by Corollary~\ref{cor:app-scale-separation} the Penalized Wald accepted region has a different, wider nuisance scale, which may interact with the finite search budget; and only it is exposed to instability in \(\widehat C_n\). A wider cross-section alone does not establish that a search is harder.
The recovery under the smooth surrogate is consistent with this reading, but the surrogate also changes the statistical experiment, so it does not isolate a numerical cause.
The practical recommendation is the one given in Section~\ref{sec:discussion}: near a clamp boundary, or whenever the estimated direction looks unstable, prefer the Mahalanobis comparison, which uses no derivative information.
This is guidance about numerical robustness, not about validity, which holds in both cases.

\subsection{Penalty weight}
\label{app:add-lambda}

\begin{figure}[!htbp]
\centering
\includegraphics[width=0.78\linewidth]{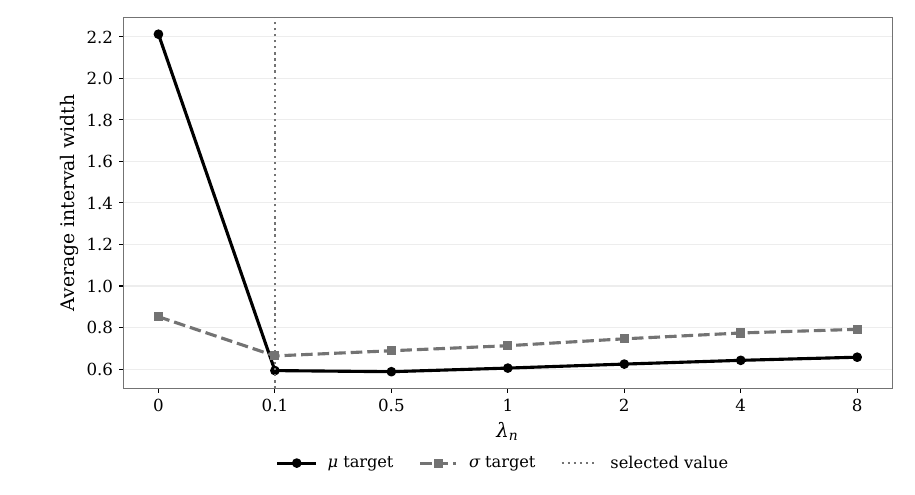}
\caption{Sensitivity to the penalty weight: mean interval width for each
target, over $1000$ replications per grid point. The tested weights are
displayed as equally spaced categories. This is a sensitivity study, not
the tuning rule used in the main experiments, which prespecify
$\lambda_n=1/\log n\approx0.217$ at $n=100$. The $\mu$-target width falls
from $2.213$ at zero penalty to $0.593$ at $\lambda=0.1$ and $0.587$ at
$\lambda=0.5$, before increasing at larger weights. The corresponding
reduction for the $\sigma$ target is smaller. Recorded coverage exceeds
the Monte-Carlo-adjusted screening floor $0.9365$ throughout; this
screening criterion is not a coverage guarantee. The simpler search and
coarser endpoint tolerance differ from those used for
Table~\ref{tab:exp1-main}, so absolute widths should be compared within
this sweep rather than with that table.}
\label{fig:lambda-sensitivity}
\end{figure}

Figure~\ref{fig:lambda-sensitivity} examines \(\lambda\in\{0,0.1,0.5,1,2,4,8\}\), with \(\lambda=0\) giving the unpenalized Wald statistic.
The reported experiments of Section~\ref{sec:simulations} do not use a value from this grid: they use the prespecified sequence \(\lambda_n=1/\log n\), which equals \(0.217\) at \(n=100\) and lies between the second and third grid points.
The sweep is a sensitivity study, not a tuning procedure.

The decisive change is between \(\lambda=0\) and \(\lambda=0.1\).
For the \(\mu\) target average width falls from \(2.213\) to \(0.593\), a reduction by a factor of about \(3.7\); for the \(\sigma\) target it falls from \(0.852\) to \(0.663\), a factor of about \(1.3\). Among positive penalties the \(\mu\)-target width first falls to \(0.587\) at \(\lambda=0.5\), then rises to \(0.657\) at \(\lambda=8\), so it is not monotone over the full grid. This positive-penalty variation is appreciably larger than the width-specific Monte Carlo standard errors, about \(0.003\), and should not be dismissed as simulation noise.
This is the pattern that Theorem~\ref{thm:PW-localization} suggests.
At \(\lambda=0\) the comparison depends on the release only through a one-dimensional nuisance-orthogonalized projection, and its first-order approximation, the leading term of \eqref{eq:sec3-PW-expansion} without the penalty, is flat in the nuisance directions, so it does not localize \(\eta\); any positive penalty restores curvature in the remaining release directions.
The expansion is proved only for penalties that satisfy Assumption~\ref{ass:PW-rates}, so this explains the observed widths heuristically rather than as a theorem about \(\lambda=0\).
Empirical coverage exceeds the Monte-Carlo-adjusted screening level \(0.95-1.96\{0.95(0.05)/1000\}^{1/2}=0.9365\) throughout the grid, so this screen detects no coverage failure while the width changes substantially; it does not establish equality of the underlying coverages.

Two qualifications.
The sweep uses the coarser endpoint tolerance and the simpler search of Supplement~\ref{app:impl-additional}, so its absolute widths are not comparable with Table~\ref{tab:exp1-main}; only comparisons across \(\lambda\) under the common settings are meaningful.
And any selection made here would use coverage at the known simulation truth, which is an oracle exercise; the reported experiments use the prespecified sequence instead.

\subsection{Monte Carlo sizes}
\label{app:add-clouds}

\paragraph*{Auxiliary cloud.}
Table~\ref{tab:sens-raux} varies \(R_{\mathrm{aux}}\in\{50,100,200,400,800\}\) at \(R=200\).
Across this sixteenfold range the \(\mu\)-target width stays between \(0.581\) and \(0.582\) and the \(\sigma\)-target width between \(0.668\) and \(0.670\), with coverage in \([0.978,0.983]\) and \([0.974,0.977]\) respectively.
The width ranges, about \(0.0010\) for \(\mu\) and \(0.0015\) for \(\sigma\), are below the width-specific Monte Carlo standard errors of about \(0.0028\) and \(0.0035\), and the coverage ranges, \(0.005\) and \(0.003\), are no larger than the binomial standard error of the coverage estimates, about \(0.005\) at \(1000\) replications.
The results are therefore consistent with the auxiliary cloud not being a binding constraint in this model, and they give no evidence that width is monotone in it.
That is consistent with \eqref{eq:sec3-C-rate} being a rate condition rather than a demand for accuracy at fixed \(n\), and it makes the baseline \(R_{\mathrm{aux}}=400\) conservative.

\begin{table}[!htbp]
\centering
\caption{Sensitivity to the auxiliary cloud size $R_{\mathrm{aux}}$,
$1000$ replications per grid point. $R_{\mathrm{aux}}$ affects the estimated
direction and hence the statistic and individual acceptance decisions, but
does not change the rank cut-off or the exact coverage lower bound
$0.95025$. The sweep assesses width and numerical behavior under this
common calibration. Failed interval constructions count as non-coverage
and are excluded from width summaries.}
\label{tab:sens-raux}
\small
\begin{tabular}{cccccc}
\toprule
& \multicolumn{2}{c}{$\mu$ target} & \multicolumn{2}{c}{$\sigma$ target} & \\
\cmidrule(lr){2-3}\cmidrule(lr){4-5}
$R_{\mathrm{aux}}$ & Coverage & Width & Coverage & Width & Failure $\mu$ / $\sigma$ \\
\midrule
50 & 0.979\,(0.005) & 0.582\,(0.003) & 0.976\,(0.005) & 0.668\,(0.003) & 0.005 / 0.008 \\
100 & 0.979\,(0.005) & 0.582\,(0.003) & 0.976\,(0.005) & 0.669\,(0.004) & 0.006 / 0.005 \\
200 & 0.978\,(0.005) & 0.582\,(0.003) & 0.977\,(0.005) & 0.670\,(0.004) & 0.010 / 0.006 \\
400 & 0.981\,(0.004) & 0.582\,(0.003) & 0.976\,(0.005) & 0.669\,(0.004) & 0.005 / 0.007 \\
800 & 0.983\,(0.004) & 0.581\,(0.003) & 0.974\,(0.005) & 0.669\,(0.004) & 0.005 / 0.005 \\
\bottomrule
\end{tabular}

\vspace{2pt}
\begin{minipage}{.94\linewidth}\footnotesize
Over a sixteen-fold range the $\mu$-target width varies by $0.001$ and the
$\sigma$-target width by $0.002$, both small relative to the reported
single-estimate Monte Carlo standard errors. The observed widths are
therefore insensitive to auxiliary-cloud size at this resolution in this
model; this comparison does not establish consistency or stability of
the estimated direction itself.
\end{minipage}
\end{table}

\paragraph*{Inference cloud.}
Table~\ref{tab:sens-R} varies \(R\in\{50,100,200,400,800\}\), which changes the calibration itself:
\[
\begin{array}{lccccc}
R & 50 & 100 & 200 & 400 & 800\\
a_{R,0.05} & 3 & 6 & 11 & 21 & 41\\
1-(a_{R,\alpha}-1)/(R+1)
  & 0.96078 & 0.95050 & 0.95025 & 0.95012 & 0.95006
\end{array}
\]
so coverage at each \(R\) must be judged against the bound in its own row rather than against a common reference.
Width falls monotonically from \(0.642\) at \(R=50\) to \(0.574\) at \(R=800\) for the \(\mu\) target, about \(11\%\), and from \(0.739\) to \(0.662\) for \(\sigma\); most of the gain is realized by \(R=200\).
Since cost grows linearly in \(R\), while the excess of the rank-based coverage bound above nominal coverage is always less than \(1/(R+1)\), \(R=200\) is a reasonable default.
The recorded numerical failure rate rises overall from about \(0.003\) to \(0.014\) over the same grid; we report the pattern without claiming a causal mechanism.

\begin{table}[!htbp]
\centering
\caption{Sensitivity to the inference cloud size $R$, $1000$ replications
per grid point. The acceptance rule depends on $R$ through the cut-off
$a_{R,\alpha}=\lfloor\alpha(R+1)\rfloor+1$. The corresponding lower bound
for the exact rank rule is given in its own column and changes with $R$;
it is a reference for the empirical coverage, not its attained value.
Failed interval constructions count as non-coverage and are excluded from
width summaries.}
\label{tab:sens-R}
\small
\begin{tabular}{cccccccc}
\toprule
& & & \multicolumn{2}{c}{$\mu$ target} & \multicolumn{2}{c}{$\sigma$ target} & \\
\cmidrule(lr){4-5}\cmidrule(lr){6-7}
$R$ & $a_{R,\alpha}$ & Bound & Coverage & Width & Coverage & Width & Failure $\mu$ / $\sigma$ \\
\midrule
50 & 3 & 0.96078 & 0.984\,(0.004) & 0.642 & 0.986\,(0.004) & 0.739 & 0.003 / 0.002 \\
100 & 6 & 0.95050 & 0.979\,(0.005) & 0.587 & 0.980\,(0.004) & 0.679 & 0.006 / 0.001 \\
200 & 11 & 0.95025 & 0.981\,(0.004) & 0.582 & 0.976\,(0.005) & 0.669 & 0.005 / 0.007 \\
400 & 21 & 0.95012 & 0.975\,(0.005) & 0.578 & 0.974\,(0.005) & 0.662 & 0.012 / 0.011 \\
800 & 41 & 0.95006 & 0.975\,(0.005) & 0.574 & 0.976\,(0.005) & 0.662 & 0.014 / 0.008 \\
\bottomrule
\end{tabular}

\vspace{2pt}
\begin{minipage}{.94\linewidth}\footnotesize
Width falls monotonically in $R$, from $0.642$ to $0.574$ for the $\mu$
target, a reduction of about $11\%$ over a sixteen-fold increase in cloud
size. The recorded $\mu$-target failure rate rises overall from $0.003$
to $0.014$; this sweep does not identify the cause. From $R=200$ to $800$,
the coverage bound changes by less than $0.0002$, and each doubling reduces
width by less than $1.5\%$ for either target.
\end{minipage}
\end{table}

Both studies use the settings of Supplement~\ref{app:impl-additional}, like Supplement~\ref{app:add-lambda}.
In particular the sweep reports \(\mu\)-target width near \(0.582\) and coverage near \(0.98\) at the baseline \((R,R_{\mathrm{aux}})=(200,400)\), where Table~\ref{tab:exp1-main} reports \(0.504\) and \(0.966\). The implementations differ in endpoint tolerance and search strategy, so these are not matched comparisons and the separate contributions to the difference have not been isolated.

\subsection{Clamping range in private linear regression}
\label{app:add-clamping}

The clamping range governs both the information retained and the noise injected: small \(\Delta\) destroys signal by clipping, while large \(\Delta\) raises the sensitivity of the second-moment coordinates, whose noise scale grows like \(\Delta^2/n\).
We repeat Section~\ref{sec:sim-exp2} over
\[
\Delta\in\{0.5,1,2,5,10\},
\qquad
n\in\{100,200,500,1000\},
\qquad
\beta_1^\ast\in\{0,1\},
\]
with \(1000\) replications per cell, and report the published values of \citet{awan2024simulation} for Mahalanobis depth and for the parametric bootstrap test of \citet{alabi2022hypothesis} alongside.

\begin{figure}[!htbp]
\centering
\includegraphics[width=0.95\linewidth]{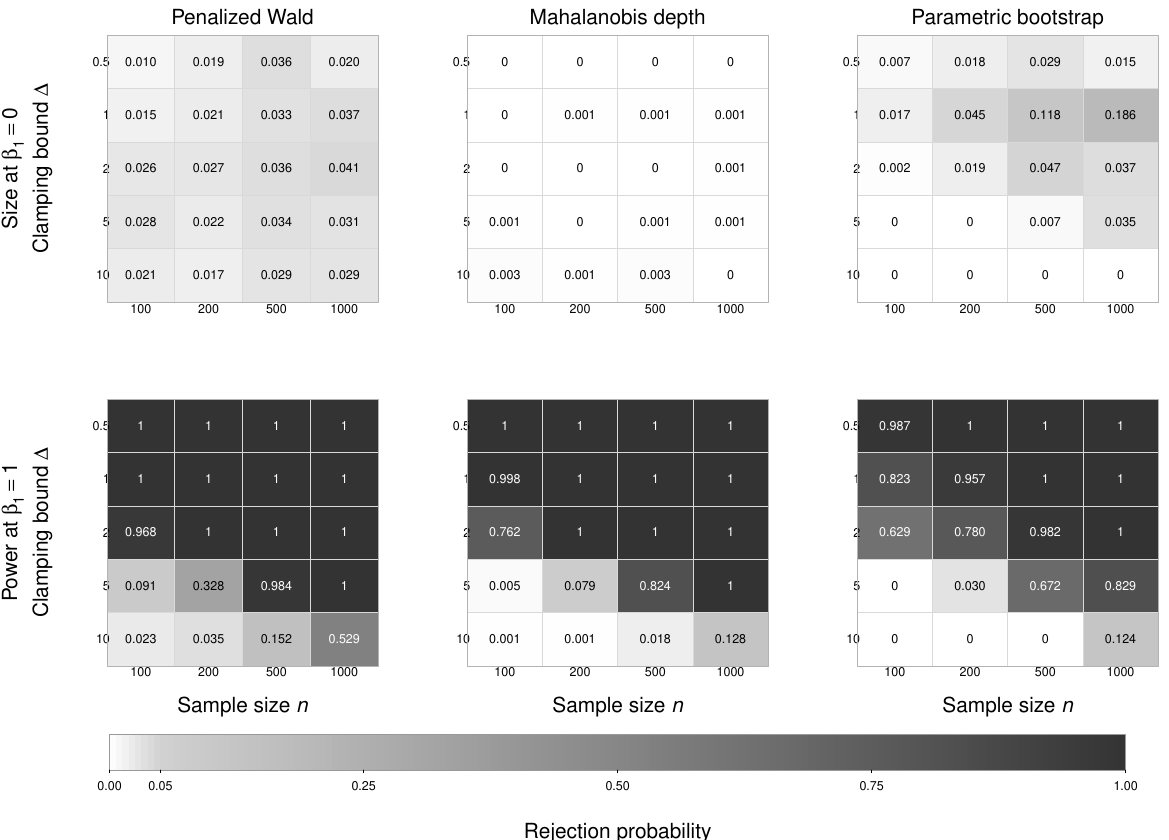}
\caption{Sensitivity to the clamping range. The first row of panels shows
empirical size at $\beta_1^\ast=0$ and the second shows power at
$\beta_1^\ast=1$. Rows within each heat map are clamping bounds and columns
are sample sizes, with $1000$ replications per cell. Unresolved Penalized
Wald tests are counted as non-rejections. The gray scale breaks at $0.05$:
dark cells in the size panels have observed rejection rates above nominal,
which alone does not establish population size inflation. The bound
$0.04975$ applies to the exact finite-$R$ rank tests, not to the bootstrap.
Larger clamping bounds retain more of the latent observations but increase
the second-moment noise scale as $\Delta^2/n$. On this grid, Penalized Wald
power is high at the smaller bounds and decreases at larger bounds.
Comparator values are those reported by \citet[Fig.~6]{awan2024simulation},
restricted to this design; their parametric bootstrap is the test of
\citet{alabi2022hypothesis}. Alternative rejection probabilities are not
size-matched power comparisons when the procedures' null rejection rates
differ.}
\label{fig:delta-sensitivity}
\end{figure}

The observed Penalized Wald null rejection rates range from \(0.010\) to \(0.041\), below the finite-\(R\) bound \(0.04975\) in every cell, against \(0.000\) to \(0.003\) for the published Mahalanobis-depth values.
As in Section~\ref{sec:sim-exp2}, the search includes the data-generating nuisance value among its starting points (Supplement~\ref{app:search}), so this bound holds for the implemented test by construction.
The published parametric-bootstrap size is not uniformly controlled, reaching \(0.186\) at \(\Delta=1\), \(n=1000\).
That figure is not in tension with the well-calibrated PB--ADI coverages of \(0.959\) and \(0.960\) in Section~\ref{sec:sim-exp1}: it is a different model, a different target and a published implementation rather than ours.
The bootstrap rejection rates under the alternative are empirical power estimates, but they do not provide size-matched power comparisons when the procedures' null rejection probabilities differ by an order of magnitude.

Observed power is nonincreasing in \(\Delta\) over the reported grid; the general clipping--noise tradeoff does not imply an interior optimum in this experiment.
For \(\Delta\le2\) Penalized Wald attains power at least \(0.968\) at every sample size.
At \(\Delta=5\) its power over \(n=(100,200,500,1000)\) is \((0.091,0.328,0.984,1.000)\) against published Mahalanobis-depth values \((0.005,0.079,0.824,1.000)\); at \(\Delta=10\) both degrade, Penalized Wald from \(0.023\) to \(0.529\) and Mahalanobis depth from \(0.001\) to \(0.128\).
The baseline \(\Delta=2\) has power \(0.968\) at \(n=100\) against \(0.762\) for published Mahalanobis depth; these results do not establish that it is the power-maximizing clamping range.

At \(\Delta=2\) this study shares eight design points with the slope study of Section~\ref{sec:sim-exp2}: \(\beta_1^\ast\in\{0,1\}\) at \(n=100,200,500,1000\). Their archived rejection rates differ at five points---all four null cells and the alternative cell at \(n=100\)---and agree at the three remaining alternative cells. We retain the values from each archive as reported.
The available programs share the seed schedule and principal settings, but the archived results do not identify their generating versions and numerical execution details sufficiently to explain the differences. They therefore should not be treated as independently replicated Monte Carlo estimates or pooled.

\subsection{Scale target in private linear regression}
\label{app:add-sigma}

This subsection reports in full the companion experiment summarized in Section~\ref{sec:sim-exp2}, in which the target is \(\sigma\) and the nuisance block is \((\beta_1,\beta_0,\mu,\tau)\).
It has the largest nuisance dimension considered here and a different target direction within the same release, making it a further test of nuisance profiling. Under clamping, the release mean can also depend on scale, so this target is not generally confined to second-moment coordinates.
The implementation is described in Supplement~\ref{app:impl-exp2}; the design uses \(n=100\), \(\Delta=2\), \(\epsilon=1\), \(R=200\), \(R_{\mathrm{aux}}=400\), \(\alpha=0.05\), \(\lambda_n=1/\log100\approx0.217\) and \(1000\) replications, under the separate-accounting convention of Supplement~\ref{app:failure-rates}.

\begin{table}[!htbp]
\centering
\caption{Experiment 2 with $\sigma$ as the target and
$(\beta_1,\beta_0,\mathbb{E}X,\sqrt{\operatorname{Var}X})$ profiled out,
over $1000$ interval replications. The lower bound $0.95025$ is the
reference for the exact finite-$R$ rank rule; numerical profiling and
failure conventions can affect the implemented coverage. The search audit
and pointwise inclusion diagnostic use $100$ replications each, as
specified below.}
\label{tab:exp2-sigma}
\small
\begin{tabular}{lc}
\toprule
Quantity & Value \\
\midrule
Sample size $n$ & 100 \\
Privacy ($\epsilon$-GDP) & 1.0 \\
Clamping range $\Delta$ & 2.0 \\
Inference cloud $R$ & 200 \\
Auxiliary cloud $R_{\mathrm{aux}}$ & 400 \\
Penalty weight $\lambda_n$ & 0.217 \\[2pt]
Empirical coverage & $0.967\,(0.006)$ \\
Finite-$R$ coverage bound & $0.95025$ \\
Mean interval width & $1.308\,(0.006)$ \\
Failure rate & 0.011 \\
Disconnected-set rate & 0.010 \\[2pt]
Search-audit overturn rate & 0.0065 \\
Inclusion probability at the truth & 0.980 \\
\bottomrule
\end{tabular}

\vspace{2pt}
\begin{minipage}{.94\linewidth}\footnotesize
Monte Carlo standard errors are in parentheses. Failed interval
constructions, including empty or disconnected accepted grids, remain in
the $1000$-replication denominator and are scored as non-coverage; they
are excluded from width summaries. Taking the hull of computed components
would weakly increase coverage relative to this convention, but would not
prove recovery of the exact profiled set. In the first $100$ interval
replications, a stronger finite search reversed $2$ of $308$ audited
rejections. This diagnostic does not bound unobserved profiling error or
coverage loss. The inclusion probability at the truth uses $100$ separate
replications and no nuisance search, so it checks the statistic directly.
\end{minipage}
\end{table}

Coverage is \(0.967\) against the bound \(0.95025\), with mean interval width \(1.308\).
Two diagnostics accompany it, because an imperfect supremum over four nuisance coordinates depresses coverage rather than inflating it, so the excess over the bound is not by itself evidence about the first-order theory.
Among the \(308\) rejected values of \(\sigma\) examined in the first \(100\) replications, a stronger search, with \(64\) Halton starts and \(12\) local refinements instead of \(24\) and \(6\), reversed \(2\) decisions.
This is a diagnostic for the audited points only: both searches have finite budgets and neither proves a global rejection, so the reversal fraction does not bound the profiling error or the coverage loss, and the audit starts from a cold baseline whereas the production scan uses warm starts.
And the inclusion probability at the truth, \(0.980\), involves no nuisance search at all, so it checks the statistic directly.

The numerical failure rate is \(11/1000=0.011\).
These replications remain in the \(1000\)-replication denominator and are scored as non-coverage; they are excluded from width summaries because the implementation did not return a finite interval.
Failures arise when no accepted grid value is found, the accepted grid has more than one connected component, or a covariance or Jacobian positive-definiteness check fails.
The reported coverage is therefore not a complete-case calculation.
We do not report a width ratio against the projected Mahalanobis procedure here, because at \(n=100\) its intervals frequently reach the search boundary in this design and the ratio would reflect the search range.

\begin{figure}[htbp]
\centering
\includegraphicsifexists[width=0.94\linewidth]%
  {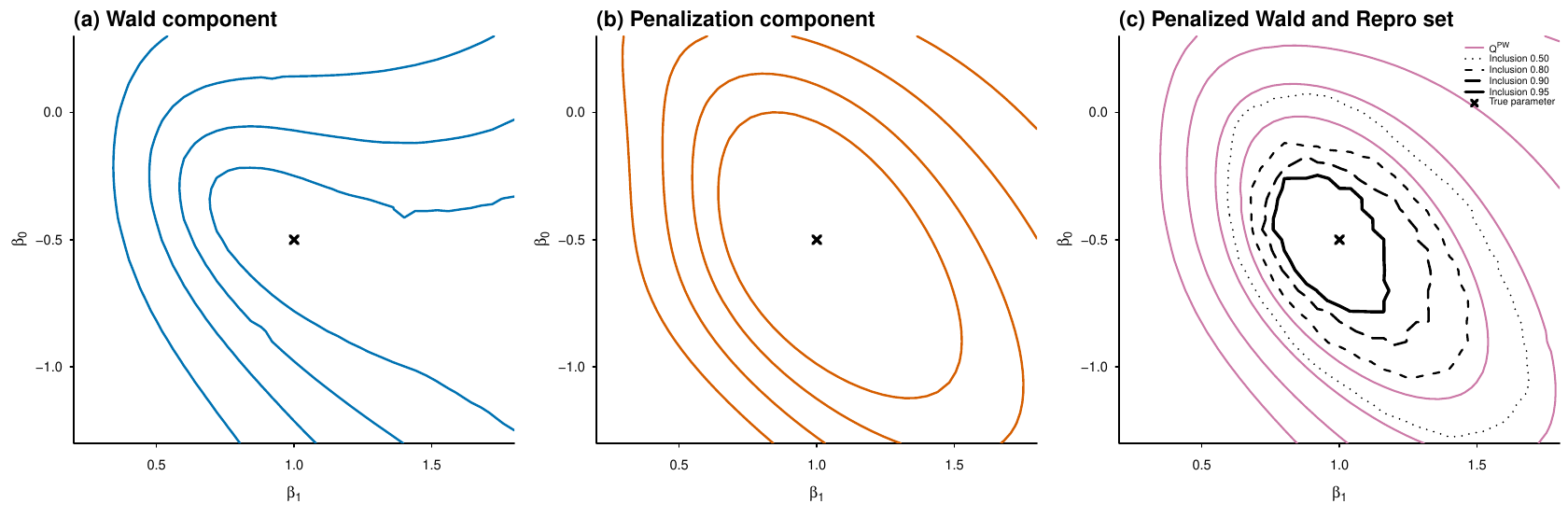}
\caption{Experiment~2, scale target.
Monte Carlo mean level sets, averaged over \(100\) replications, in the \((\beta_1,\beta_0)\) nuisance section with the remaining coordinates fixed at their data-generating values: (a) the Wald component \(Q^{\mathrm W}\), (b) the Mahalanobis penalty \(\lambda_nQ^{\mathrm{MH}}\), and (c) the Penalized Wald statistic \(Q^{\mathrm{PW}}\) in pink. Black contours of repeated-sampling inclusion probability are overlaid in panel~(c); they are not the boundary of one realized confidence set.
The cross marks \((\beta_1^\ast,\beta_0^\ast)\).}
\label{fig:exp2-sigma-geometry}
\end{figure}

Figure~\ref{fig:exp2-sigma-geometry} illustrates the two components of \eqref{eq:sec3-QPW} in the roles described by Theorem~\ref{thm:PW-localization}.
The nuisance-orthogonal Wald component is relatively flat along the nuisance section, consistent with the first-order identity \(C_\ast^\top J_\eta=0\). Adding the Mahalanobis penalty supplies curvature in those directions and localizes the displayed Penalized Wald contours; the Mahalanobis component can also have closed level sets on its own.
This qualitative geometry is consistent with Corollary~\ref{cor:app-scale-separation}; a fixed-sample contour plot does not verify its asymptotic rates.

\begin{figure}[htbp]
\centering
\includegraphicsifexists[width=0.94\linewidth]%
  {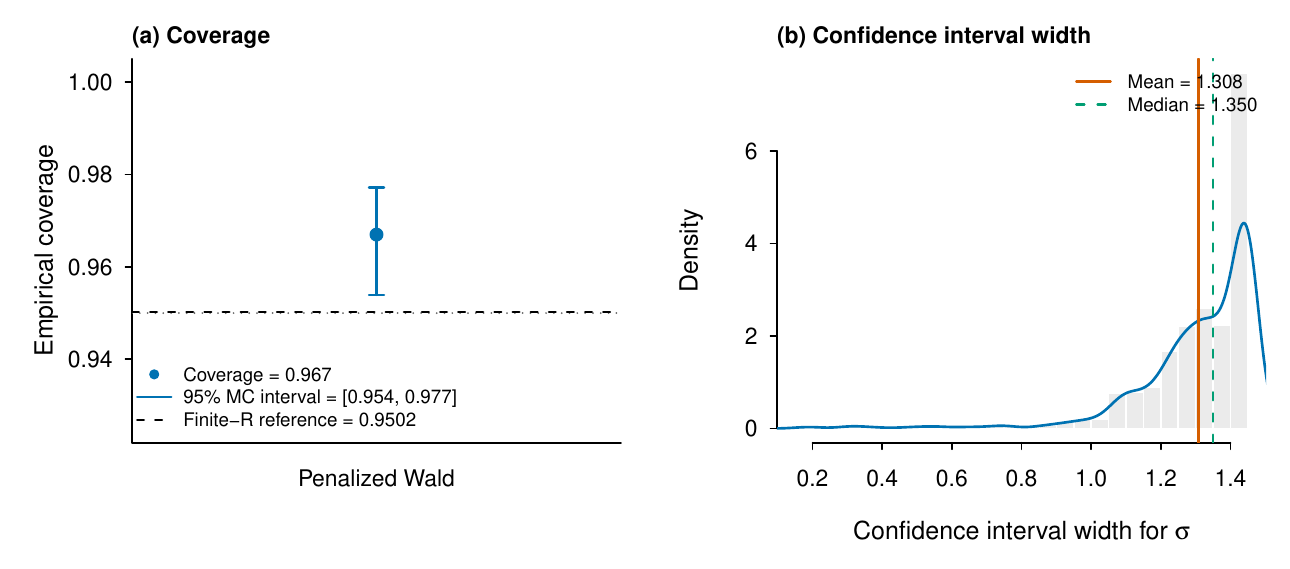}
\caption{Experiment~2, scale target.
Empirical coverage over \(1000\) interval replications, with an exact \(95\%\) Clopper--Pearson Monte Carlo interval, compared with the nominal level and the exact-rule finite-\(R\) reference \(0.95025\). The second panel gives the width distribution over replications returning a finite interval, with mean and median marked. The \(11\) failed constructions, including disconnected accepted grids, remain in the coverage denominator as non-coverage and are excluded from the width distribution.}
\label{fig:exp2-sigma-performance}
\end{figure}

Figure~\ref{fig:exp2-sigma-performance} reports coverage with an exact Clopper--Pearson Monte Carlo interval, which is the appropriate comparison against a bound as close as \(0.95025\) at this replication count, together with the width distribution over replications returning a finite interval.
The archived summary gives mean width \(1.308\), median \(1.35\) and upper quartile \(1.45\); the last is the full width of the search range \([0.05,1.5]\), so many intervals reach the limits of the search range and the reported widths are constrained by it.

\begin{figure}[htbp]
\centering
\includegraphicsifexists[width=0.72\linewidth]%
  {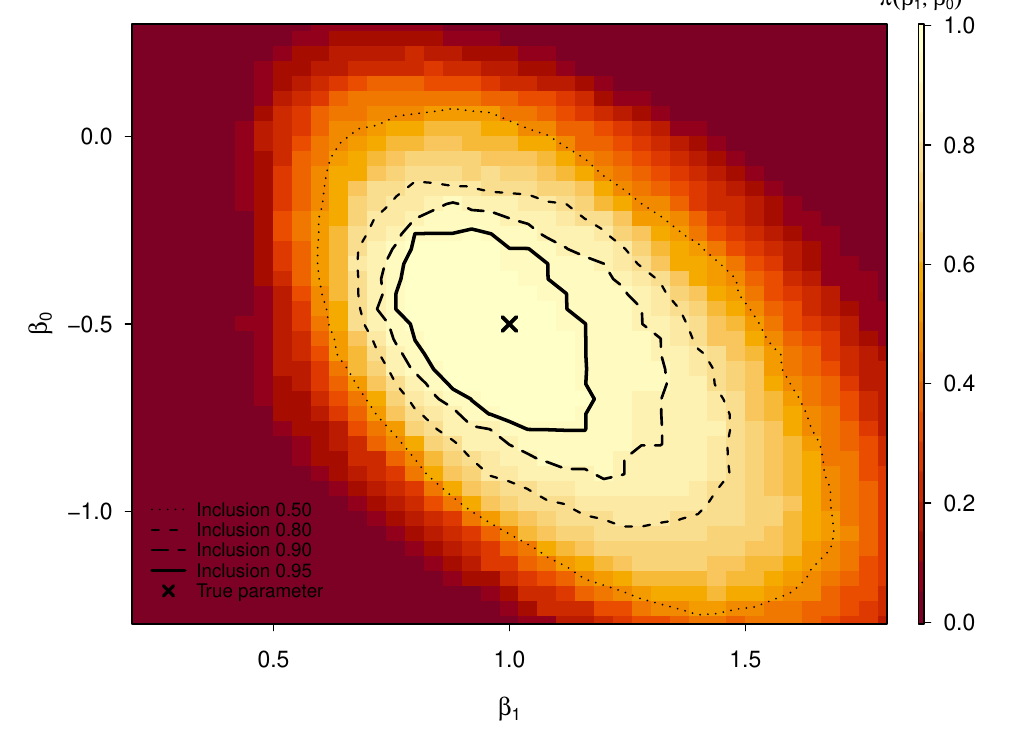}
\caption{Experiment~2, scale target.
Empirical inclusion probability \(\widehat\pi(\beta_1,\beta_0)\), using \(100\) replications per point on a \(41\times41\) grid, with the remaining coordinates fixed at their data-generating values. At the true parameter this estimates implemented pointwise coverage; elsewhere it is a repeated-sampling inclusion probability. Unresolved evaluations count as non-acceptance. The contours are not boundaries of a single realized confidence set.}
\label{fig:exp2-sigma-region}
\end{figure}

Figure~\ref{fig:exp2-sigma-region} gives the empirical inclusion probability \(\widehat\pi(\beta_1,\beta_0)\) on a \(41\times41\) grid, the fraction of replications in which the indicated parameter is accepted.
Two readings must be kept apart.
At the true parameter \(\widehat\pi\) estimates the coverage of the implemented pointwise acceptance rule. The finite-\(R\) lower bound applies to the exact rank rule; scoring unresolved evaluations as non-acceptance can reduce the implemented coverage below that bound.
Away from the truth it is a repeated-sampling inclusion probability, not a realized confidence region, so the \(0.95\) contour is a level set of \(\widehat\pi\) and not the boundary of any single realized set.
At \(100\) replications per grid point the standard error at that level is \(0.022\), so the contour is coarse, and unresolved evaluations are counted as non-acceptance, which biases the surface downward.

\subsection{Joint target in private linear regression}
\label{app:add-joint}

This subsection gives the design and further diagnostics for the joint-target experiment of Section~\ref{sec:sim-exp2} and Table~\ref{tab:exp2-joint}.
Taking \(\beta=(\beta_1,\beta_0)\) as the target and \((\mu,\tau,\sigma)\) as nuisance, so that \(p=2\), \(q=3\) and \(m=5\), we fix \(\beta_1^\ast=1\) and compare three regions at \(n\in\{100,200,500,1000\}\), with \(1000\) attempted replications per cell: the projection of the five-dimensional Mahalanobis region (MH), the two-dimensional Penalized Wald region (PW), and the bootstrap-calibrated PB--ADI ellipse.
All three procedures see the same observed release in every replication; the nuisance candidates are built without the data-generating nuisance value, although the target grid is centered at the true target. The implementation is described in Supplement~\ref{app:impl-exp2}.

Table~\ref{tab:exp2-joint} reports empirical coverage under the implementation and reporting conventions of Supplement~\ref{app:impl-exp2}.
The observed Penalized Wald coverage lies at or above the finite-\(R\) bound \(0.95025\) at every \(n\), and the value at the largest \(n\) is close to \(0.95\), consistent with Corollary~\ref{cor:PW-exact}.
The Mahalanobis projection over-covers, close to the predicted value \(1-\Prob\{\chi^2_2>\chi^2_{5,0.95}\}=0.9961\) of the same corollary, although it falls to \(0.987\) at \(n=1000\); a possible explanation is discussed below.
PB--ADI has reported complete-case coverage \(0.971\) at \(n=100\), \(0.934\) at \(n=500\) and \(0.938\) at \(n=1000\); the latter two estimates are below the nominal level. Their Monte Carlo uncertainty depends on the retained replication and covered counts, which are not reported in the table.
The exact \textsc{SimBaRepro} procedures have the finite-sample guarantee at every \(n\); the reported regions approximate them with a finite nuisance search, so their coverage is an empirical property of the implementation (Supplement~\ref{app:search}).

The areas agree with the theory in direction.
The ratio of the Penalized Wald area to the PB--ADI area falls from \(1.313\) at \(n=100\) to approximately \(1.08\) at \(n=1000\), moving toward the ideal first-order benchmark of one from Lemma~\ref{thm:PW-target-Hausdorff} and the identity \((V^\ast)_{\beta\beta}=\Ieff^{-1}\) of Corollary~\ref{cor:PW-benchmark}. That benchmark assumes the asymptotic simulation and bootstrap conditions of the corresponding results; it is not a limit established for the literal implementations with fixed Monte Carlo budgets and a finite nuisance search.
The ratio of the Mahalanobis area to the Penalized Wald area rises from \(1.119\) to \(1.509\), but stays below the first-order prediction \(\chi^2_{5,0.95}/\chi^2_{2,0.95}=1.848\) of Proposition~\ref{prop:app-multitarget}.
The penalty is a plausible contributor: its unregularized share \(m\lambda_n/(p+m\lambda_n)\) is still \(0.266\) at \(n=1000\) (Table~\ref{tab:app-penalty-share}).
A possible numerical contribution from the finite nuisance search is discussed below.

No unresolved truth tests or grid cells were reported for the repro runs, so the two recorded grid-area conventions coincide on retained replications. The absence of unresolved truth tests guarantees equality of reported and strict coverage when all \(1000\) attempted replications are retained; the aggregate table omits the retained and task-error counts needed to verify this condition.

\paragraph*{Mahalanobis coverage.}
If all \(1000\) attempted replications were retained, the Mahalanobis coverage at \(n=100\) and \(n=500\) lies within about one Monte Carlo standard error of the asymptotic benchmark \(0.9961\).
Under the same denominator assumption, the values \(0.991\) and \(0.987\) at \(n=200\) and \(n=1000\) are respectively about \(2.6\) and \(4.6\) standard errors below that benchmark, using \(\{0.9961(1-0.9961)/1000\}^{1/2}\approx0.00197\); both estimates remain above the finite-\(R\) bound. These comparisons concern an asymptotic benchmark, not a finite-sample coverage prediction.
One possible mechanism is the finite nuisance search.
By Corollary~\ref{cor:app-scale-separation}, the nuisance cross-section of the accepted Mahalanobis region shrinks like \(n^{-1/2}\), whereas the candidate set perturbs \(\sigma\) by fixed multiplicative steps of \(15\)--\(18\%\) and never perturbs \(\mu\).
As \(n\) grows, acceptance at \(\beta^\ast\) therefore rests increasingly on \(\widehat\sigma(\beta^\ast)\) and \(\widehat\mu\) alone.
The Penalized Wald cross-section is wider, of order \((n\lambda_n)^{-1/2}\), which could make it less likely to be missed by the same candidate set. This is consistent with the absence of a comparable loss in the Penalized Wald column, but the experiment does not isolate that effect.

\paragraph*{Areas.}
Two possible effects could compress the Mahalanobis-to-Penalized-Wald area ratio below its first-order value \(1.848\).
The first is the penalty share reported in Table~\ref{tab:app-penalty-share}.
The second is the search mechanism just described: if the finite candidate set misses more accepted values for Mahalanobis, it can lower the reported ratio. Their separate contributions have not been isolated.
The scaled areas \(n\,\Leb_2\) are not yet constant: they fall from \(96.1\), \(85.9\) and \(65.4\) at \(n=100\) to \(22.3\), \(14.8\) and \(13.7\) at \(n=1000\) for MH, PW and PB--ADI respectively.
The mechanism noise, whose variance is of order \(n^{-2}\) against \(n^{-1}\) for sampling, still contributes appreciably to the release covariance at these sample sizes, so the first-order regime is approached but not reached.
Both ratio predictions involve the same covariance, however, so this slow convergence of the absolute areas does not by itself bias the ratios.

\subsection{Summary of the supplementary evidence}
\label{app:add-summary}

\begin{remark}[Summary of the numerical evidence]
\label{rem:additional}
Four conclusions emerge.
Target-specific inference improves efficiency: Penalized Wald produces shorter intervals than the marginal projection of the Mahalanobis region in Section~\ref{sec:sim-exp1}, where the Mahalanobis coverages are consistent with the predicted \(0.9856\); it gives substantially greater power in Section~\ref{sec:sim-exp2}; and for the joint target of Section~\ref{sec:sim-exp2} (Table~\ref{tab:exp2-joint}) its area approaches the PB--ADI area while its observed coverage stays above the finite-\(R\) bound.
The penalty supplies nuisance curvature: the Wald component fixes the target geometry while the penalty localizes the directions the target projection removes. In Supplement~\ref{app:add-lambda}, the unpenalized interval is about \(3.7\) times as wide as the interval at \(\lambda=0.1\) for the \(\mu\) target, and about \(1.3\) times as wide for \(\sigma\); positive penalty values also produce width differences larger than Monte Carlo error.
Numerical profiling is separate from rank calibration, and Supplement~\ref{app:failure-rates} reports unresolved evaluations and their treatment.
Finally, the boundary study of Supplement~\ref{app:add-boundary} shows a practical limitation of the implemented target-specific procedure near the clamp boundary. Instability of the estimated target direction and finite nuisance search are possible contributors, whose effects have not been separated; the Mahalanobis comparison, which requires no target-specific Jacobian, is more stable in that study.
\end{remark}

\section{Further Discussion of the Main Text}
\label{app:further}

This supplement collects discussion that the main text summarizes.

\subsection{Privacy accounting and the likelihood of a release}
\label{app:further-privacy}

Each release in the paper is described in the notion under which its noise was calibrated: Experiments~1 and~2 of Section~\ref{sec:simulations} are calibrated in GDP (Definition~\ref{def:gaussian_dp}) and Experiment~3 in \(\epsilon\)-DP (Definition~\ref{def:epsilon_dp}); in both cases \(\epsilon\) denotes the privacy parameter.
Two properties of these definitions are used repeatedly.
First, under post-processing, any function of a private release that does not use the confidential data is private at the same level, so inference computed from \(S\) alone uses no additional privacy budget.
Second, privacy guarantees compose: if several statistics are released with independent noise, \(\epsilon_j\)-DP releases are jointly \((\sum_j\epsilon_j)\)-DP and \(\epsilon_j\)-GDP releases are jointly \((\sum_j\epsilon_j^2)^{1/2}\)-GDP, and the same bounds hold for adaptive releases when each is private given the earlier ones \citep{dwork2014algorithmic,dong2022gaussian}.
Example~\ref{ex:clamping} in Supplement~\ref{app:dp-background} shows why clamping biases the release.

The likelihood of a private release is usually intractable.
If the confidential data have density \(f_\theta\) and the mechanism has conditional density \(p_M(s\mid x)\), the likelihood of the release is \(\int f_\theta(x)p_M(s\mid x)\,dx\), an integral over the whole confidential dataset.
Clamping, rounding and other nonlinear steps make even an approximation to this integral hard to obtain, and this is the reason for using methods that only require simulating the data and the mechanism.

\subsection{The Monte Carlo rate and elliptical limits}
\label{app:further-setup}

The condition \(L_n^2/R_n\to0\) is needed because the observed release, unlike the other members of the augmented cloud, is generated at \(\theta^\ast\) rather than at the candidate.
At the candidate \(\theta_n(h)\), it therefore shifts the rescaled cloud mean by a term of order \((1+\norm h)/R_n\) and the rescaled covariance by a term of order \((1+\norm h)^2/R_n\).
Over \(\Theta_n^L\) both shifts are at most of order \(L_n^2/R_n\), which the condition makes negligible.
Proposition~\ref{prop:app-cloud-derived} derives the two uniform convergence statements from Assumption~\ref{ass:simulator} and condition (M1) of Assumption~\ref{ass:tuning}, and Remark~\ref{rem:app-cloud-rate} explains how they follow from pointwise versions under a stochastic equicontinuity condition.

\begin{remark}[Which private releases have elliptical limits]
\label{rem:elliptical-scope}
Whether the local limit is elliptical depends on how fast the privacy noise shrinks relative to the sampling error.
In the usual case the privacy parameter is fixed and the released statistic has sensitivity of order \(n^{-1}\), so the privacy noise is of order \(n^{-1}\), smaller than the sampling error of order \(n^{-1/2}\).
If the confidential statistic satisfies a multivariate central limit theorem, the local limit is then normal, whatever the distribution of the noise.
If instead the privacy budget shrinks with \(n\) so that the noise is of order \(n^{-1/2}\), the limit is the convolution of the normal sampling limit with the limiting noise.
This convolution is elliptical for a Gaussian mechanism, and for the \(\ell_2\) \(K\)-norm mechanism when the sampling covariance is proportional to the identity, but it need not be elliptical for coordinatewise Laplace noise, other \(K\)-norm mechanisms or objective perturbation.
Our results apply whenever the local limit is elliptical.
Supplement~\ref{app:impl-exp3} verifies that the mechanism of Section~\ref{sec:sim-exp3} falls in the first case.
\end{remark}

\subsection{Overidentified releases}
\label{app:further-overid}

When \(k>m\) and the limit is not normal, the Mahalanobis rule can sometimes be improved by letting its radius depend on the uninformative component.
The reason is that the uninformative component may then carry information about the spread of the informative one.
For a multivariate \(t\) limit, a release far from \(V_\ast\) suggests a large mixing scale, so the informative component is likely to be more dispersed than usual, and the optimal rule adjusts its radius to the observed value of the uninformative component (Proposition~\ref{prop:app-dominating-t}).
Theorem~\ref{thm:MH-dominated} gives the exact condition under which the constant radius is optimal: normal limits satisfy it at every level, multivariate \(t\) limits never do, and certain two-point scale mixtures satisfy it at particular levels.
The improved rule keeps the ellipsoidal shape of the Mahalanobis region, so the shape is correct even when the radius is not.
None of our simulated designs has \(k>m\), and Supplement~\ref{app:MH-rank-deficient} treats a Jacobian of deficient rank.

\begin{remark}[Why the projection matters when \(k>m\)]
\label{rem:project-overidentified}
Ordinary Mahalanobis depth uses the full quadratic form in the inverse cloud covariance.
By the argument of Lemma~\ref{lem:app-population-MH}, its population counterpart at the candidate \(\theta_n(h)\) is \((B_n-J_\ast h)^\top\Sigma_\ast^{-1}(B_n-J_\ast h)\).
Write \(W_n=(I_k-P_\ast)B_n\) and \(\varrho(w)=w^\top\Sigma_\ast^{-1}w\).
Since \(B_n-J_\ast h=J_\ast(\widehat h_n-h)+W_n\), and the two terms are orthogonal in the inner product \(\langle x,y\rangle=x^\top\Sigma_\ast^{-1}y\) (Lemma~\ref{lem:app-weighted-projection}),
\[
(B_n-J_\ast h)^\top\Sigma_\ast^{-1}(B_n-J_\ast h)
=(h-\widehat h_n)^\top K_\ast(h-\widehat h_n)+\varrho(W_n).
\]
The cutoff of the full quadratic is the \((1-\alpha)\)-quantile \(c_{k,\alpha}\) of \(B^\top\Sigma_\ast^{-1}B\).
In the limit experiment, ordinary depth therefore corresponds to the equivariant rule that accepts \(h\) when
\[
(h-\widehat h(Z))^\top K_\ast(h-\widehat h(Z))\le c_{k,\alpha}-\varrho(W),
\]
an ellipsoid with the correct shape whose squared radius \(c_{k,\alpha}-\varrho(W)\) shrinks as the release moves away from the tangent space, and which is empty when \(\varrho(W)>c_{k,\alpha}\).
The same decomposition applied to \(B\) shows that its coverage is exactly \(\Prob(B^\top\Sigma_\ast^{-1}B\le c_{k,\alpha})=1-\alpha\).
Under a Gaussian limit with \(k>m\), \(\varrho(W)\) has a continuous distribution, so this radius is not almost surely equal to \(c_{m,\alpha}\), and the equality clause of Theorem~\ref{thm:MH-optimal} shows that its expected volume is strictly larger than the bound.
For example, let \(k=3\), \(m=2\) and \(\alpha=0.05\).
Then \(\varrho(W)\sim\chi^2_1\), because \(\Sigma_\ast^{-1/2}W\) is the orthogonal projection of a standard normal vector in \(\R^3\) onto a line, and the expected area of the rule is \(\omega_2\det(K_\ast)^{-1/2}\,\Exp\{(c_{3,\alpha}-\chi^2_1)_+\}\).
Since \(xf_1(x)=f_3(x)\) for the \(\chi^2_1\) and \(\chi^2_3\) densities \(f_1\) and \(f_3\),
\[
\Exp\{(c-\chi^2_1)_+\}=c\,\Prob(\chi^2_1\le c)-\Prob(\chi^2_3\le c),
\]
which at \(c=c_{3,\alpha}=7.815\) equals \(7.815\times0.9948-0.95=6.824\), against \(c_{2,\alpha}=5.991\) for the projected rule.
Ordinary depth thus gives a region with about 14\% more expected area.
The projection removes this loss, and when \(k=m\) it changes nothing (Remark~\ref{rem:MH-just-identified}).
\end{remark}

\subsection{The two scales of the Penalized Wald statistic}
\label{app:further-PW}

The two parts of the statistic act on different scales, and this determines the shape of the accepted region.
Write a local parameter as \(h=(b,e)\), with target part \(b\) and nuisance part \(e\).
The Wald part behaves like \((X_n-b)^\top\Ieff(X_n-b)\): it penalizes departures of \(b\) from \(X_n\) at full strength, and because \(C_\ast^\top J_\eta=0\) it does not depend on \(e\).
The penalty behaves like \(\lambda_n\) times the Mahalanobis quadratic, which penalizes departures in every direction but only with weight \(\lambda_n\).
The accepted target values therefore stay within a bounded distance of \(X_n\) in local units, while the accepted nuisance values can spread over a distance of order \(\lambda_n^{-1/2}\).
The next assumption controls the statistic on a neighborhood large enough to contain this spread.

Each condition in Assumption~\ref{ass:PW-rates} has a simple role.
The condition \(\lambda_n\to0\) makes the penalty vanish, so it does not change the limiting shape of the target set.
The condition \(\lambda_nM_n^2\to\infty\) makes the neighborhood \(\Theta_n^{\mathrm{PW}}\) wider than the spread \(\lambda_n^{-1/2}\) of the accepted nuisance values.
The condition \(\sqrt n\lambda_n\to\infty\) makes the curvature of the binding function and the variation of the direction \(C(\theta)\) negligible over that spread; it can be dropped when the binding function is linear and the covariance is constant near \(\theta^\ast\) (Corollary~\ref{cor:app-affine-binding}).
Finally, \(o_P(\lambda_n^{1/2})\) is a sufficient direction-error rate in the stated normalization: it controls errors multiplied by nuisance deviations of order \(\lambda_n^{-1/2}\). It is not claimed to be necessary (Remark~\ref{rem:PW-rates}).
The choice \(\lambda_n=1/\log n\) used in our simulations satisfies the first three conditions whenever \(M_n^2/\log n\to\infty\).

Two implementation details do not affect the theory.
First, any fallback for a singular matrix is applied to every member of the cloud alike, which preserves finite-sample validity.
The asymptotic results concern the unregularized formulas, which are well defined throughout the relevant neighborhood with probability tending to one; a ridge kept on nonsingular matrices would need its own verification of the approximation and cutoff conditions.
Second, the Wald quadratic does not change when \(\widehat C_n\) is multiplied by a nonzero constant.
The normalization by \(\widehat S_{\mathrm{aux}}=n\widehat\Sigma_{\mathrm{aux}}\) is the one used in \eqref{eq:sec3-C-rate}, and Supplement~\ref{app:core} describes the proportional direction used in our code.

\subsection{Further notes on the simulations}
\label{app:further-sims}

\emph{Location--scale model.}
All reported repro coverages exceed the finite-\(R\) bound; because the interval search starts at the data-generating value (Supplement~\ref{app:search}), the population coverage of the implemented repro intervals cannot fall below that bound, and since the start can also affect which accepted values the search finds, the widths describe this implementation.
Mahalanobis depth over-covers by about the amount that Corollary~\ref{cor:PW-exact} predicts for projecting a two-dimensional region onto one coordinate (Table~\ref{tab:conservativeness}), and its coverages agree with those published by \citet{awan2024simulation}.
The Penalized Wald intervals are shorter for both targets, by close to the first-order factor of Theorem~\ref{thm:projection-cost}.
PB--ADI, recomputed with the procedure of \citet{wang2025optimal}, agrees with their published marginal coverages and widths to within Monte Carlo error and gives slightly shorter intervals than the Penalized Wald statistic, but it is valid only asymptotically.
The remaining gap is consistent with Corollary~\ref{cor:PW-benchmark} together with three finite-sample effects: the penalty still carries a sizeable share of the discrepancy at this sample size (Table~\ref{tab:app-penalty-share}), the rank cutoff is discrete, and the profiled supremum is conservative at the true nuisance value.
Every replication returned an interval; the archived table does not retain separate widening or boundary-hit flags, so it does not establish how often either occurred (Supplement~\ref{app:failure-rates}).

\emph{Linear regression.}
The comparator values are the archived results of the public implementation of \citet{wang2025optimal}, whose data-generating model, release mechanism and nominal test level match ours, and its Mahalanobis-depth values coincide with those published by \citet{awan2024simulation} (Supplement~\ref{app:reproducibility}).
Because the nuisance search includes the data-generating nuisance value among its starting points (Supplement~\ref{app:search}), the null rejection probabilities of the Penalized Wald test confirm the rank calibration rather than the quality of the search, and adding candidate evaluations can only increase acceptance when all other evaluations are held fixed.

\emph{Logistic regression.}
Every interval search reached a decision, and only six of the \(16\,000\) replications accepted no value of \(\beta_1\) (Table~\ref{tab:app-exp3-status}).
The Mahalanobis-depth values are archived results of the public implementation of \citet{wang2025optimal}, whose search differs from ours and starts at the true parameter, so the width comparison is between implemented procedures and does not isolate the effect of the statistic.
The gain of the Penalized Wald intervals is well below the first-order prediction of \(41\%\), and three features plausibly contribute: the penalty still carries a large share of the discrepancy at these sample sizes (Table~\ref{tab:app-penalty-share}); the Gaussian limit treats the \(O_P(n^{-1})\) mechanism perturbations as negligible, which is less accurate at small \(n\) and strong privacy; and finite-sample nuisance profiling may also affect the ratio, with different searches used for the two procedures.
We have not separated these effects.
The direction of the gain and its persistence across \(\epsilon\) and \(n\) are what the theory predicts; its size at these sample sizes is not.

\end{document}